\documentclass[11pt,letterpaper]{article}
\usepackage[margin=1.0in,includefoot,footskip=21pt]{geometry}
\usepackage{amsmath,amssymb,amsthm,booktabs,array,xcolor}
\usepackage{tikz}
\usepackage{capt-of}
\definecolor{ink}{RGB}{17,57,86}
\definecolor{greenink}{RGB}{5,97,94}
\usepackage[colorlinks=true,linkcolor=ink,citecolor=greenink,urlcolor=greenink,pdftitle={Absolute continuity and sharp L\string^r thresholds for rational Bernoulli convolutions},pdfauthor={Guozheng Cheng, Xiang Fang, Xueqing Ma, Hongli Zhang}]{hyperref}
\newtheorem{theorem}{Theorem}[section]
\newtheorem{lemma}[theorem]{Lemma}
\newtheorem{remark}[theorem]{Remark}
\newtheorem{proposition}[theorem]{Proposition}
\newtheorem{corollary}[theorem]{Corollary}
\newtheorem{mainthm}{Theorem}

\newtheorem{maincor}[mainthm]{Corollary}
\theoremstyle{remark}
\newtheorem{example}[theorem]{Example}
\theoremstyle{definition}
\newtheorem{note}[theorem]{Note}
\newcommand{\E}{\mathbb E}
\newcommand{\Prob}{\mathbb P}
\newcommand{\Z}{\mathbb Z}
\newcommand{\R}{\mathbb R}

\newcommand{\ind}{\mathbf 1}

\DeclareMathOperator{\Var}{Var}
\DeclareMathOperator{\dist}{dist}
\newcommand{\HH}{\mathsf H}

\newcommand{\cH}{\mathcal H}

\newcommand{\norm}[1]{\left\|#1\right\|}

\newcommand{\T}{\mathbb T}
\newcommand{\Law}{\operatorname{Law}}
\newcommand{\cost}{\mathcal L}

\newcommand{\stage}[1]{\par\medskip{\bfseries\sffamily\color{greenink}#1}\par\nopagebreak}
\newcommand{\ee}{\mathrm e}
\newcommand{\supp}{\operatorname{supp}}
\newcommand{\op}{\mathrm{op}}

\newcommand{\Comp}{\mathcal I}
\newcommand{\mH}{\mathfrak m}
\newcommand{\maths}{\mathcal S}

\title{\LARGE\bfseries\color{black}Absolute continuity and sharp $L^r$ thresholds\\
for rational Bernoulli convolutions}
\author{Guozheng Cheng\quad Xiang Fang\quad Xueqing Ma\quad Hongli Zhang}
\date{}
\usepackage{etoolbox}
\usepackage{tikz}
\usetikzlibrary{arrows.meta}
\hypersetup{linktoc=all,bookmarksdepth=2}
\tikzset{chart/.style={x=1pt,y=-1pt,>=Stealth,font=\small},
panel/.style={draw=black!78,rounded corners=2pt,align=center,inner sep=4pt,
text width=117pt,minimum height=39pt,line width=.5pt},
result/.style={panel,draw=black,line width=.85pt,fill=black!4},
flow/.style={-{Stealth[length=5pt,width=4pt]},line width=.65pt,draw=black!85},
big/.style={panel,text width=190pt,minimum height=41pt},
final/.style={result,text width=235pt,minimum height=40pt}}
\newcommand{\nodehead}[1]{{\bfseries #1}}
\makeatletter
\renewcommand{\@makecaption}[2]{\vskip\abovecaptionskip
\noindent #1. #2\par\vskip\belowcaptionskip}
\makeatother
\begin{document}
\setlength{\parskip}{0pt}
\makeatletter
\begin{center}
{\@title\par}
\medskip
{\large\@author\par}
\end{center}
\makeatother

\begin{abstract}

A Bernoulli convolution with contraction ratio $\lambda\in(0,1)$
and digit bias $v\in(0,1)$ is the law of the random series
\( 
\sum_{j=0}^{\infty}\lambda^j X_j,
\)
where the $(X_j)_{j\ge0}$ are independent binary random variables with
$\mathbb{P}(X_j=1)=v$ and $\mathbb{P}(X_j=0)=1-v$.
For $1<r<\infty$, the R\'enyi entropy of order $r$ of one digit is
\[
H_r(v)=\frac{1}{1-r}\log\bigl(v^r+(1-v)^r\bigr).
\]
As $r\downarrow 1$, it converges to the Shannon entropy
\( 
H(v)=-v\log v-(1-v)\log(1-v).
\)

We prove that a Bernoulli convolution with a rational  $\lambda \in (1/2,1)$ is absolutely continuous exactly when the Shannon
entropy exceeds $\log(1/\lambda)$. 
If a density exists, then for each $r\in(1,\infty)$,
it belongs to $L^r(\mathbb{R})$ exactly when the R\'enyi entropy
of order $r$ exceeds the same threshold.
Consequently, a single density belongs to all
$L^r$, $1\le r<\infty$, exactly when $\max(v,1-v)\le\lambda$.
In particular, the fair Bernoulli convolution has such a density
for every rational $\lambda\in(1/2,1)$.

In the proof we take a geometric progression with ratio $\lambda$,
round each term to the nearest integer, and count how often the
pattern breaks.
\end{abstract}

\pdfbookmark[1]{Contents}{contents}
\begingroup
\small\setlength{\baselineskip}{11pt}
\setlength{\parskip}{0pt}
\makeatletter
\patchcmd{\l@section}{1.0em}{.12em}{}{}
\makeatother
\hypersetup{linkcolor=black}
\tableofcontents
\endgroup
\clearpage

\setlength{\parskip}{3pt}
\section{Three questions about one random series}\label{sec:main}
We fix a rational number $\lambda$ in $(1/2,1)$, say $4/7$.
Let $X_0,X_1,\ldots$ record independent tosses of a fair coin,
with $1$ for heads and $0$ for tails. Does the random sum
\[
S=X_0+\lambda X_1+\lambda^2 X_2+\cdots
\]
have a density? That is, can we find a function $f\ge0$ such that
$\Prob(S\in I)=\int_I f(x)\,dx$ for every interval $I$?

This is a special case of an old problem at the intersection of probability, arithmetic, and fractal geometry. 
In 2014 Hochman \cite[p.~784]{Hochman}
singled out this question for rational ratios. We prove that
for every rational $\lambda\in(1/2,1)$ and for every $1 \le r <\infty$, the sum has a density $f\in L^r(\R)$. For a biased
coin we determine exactly when a density exists and which of its
powers are integrable.

The   law  of $S$ is called a \emph{Bernoulli convolution}.\footnote{Many
authors use signs. Replacing $X_j$ by $2X_j-1$ replaces $S$ by
$2S-1/(1-\lambda)$ and preserves the existence of a density and its
range of integrable powers.}
A law with a density is \emph{absolutely continuous}. It is well known that a Bernoulli convolution is either absolutely continuous or singular.
At $\lambda=1/2$ the fair digits give the binary expansion of $S/2$,
so $S$ is uniform on $[0,2]$.

Why fix $\lambda$ in advance? For a fair coin, Solomyak \cite{Sol}
proved that $S$ has a square-integrable density for almost every
$\lambda\in(1/2,1)$.\footnote{Erd\H os \cite[pp.~181, 186]{Erdos40}
had proved absolute continuity for almost every ratio sufficiently
close to one. See Breuillard and Varj\'u \cite[Section~1.1]{BV}.}
Shmerkin \cite[Theorem~1.3(i)]{Shmerkin} proved that outside a set
of ratios of length zero, $f\in L^r(\R)$ for every $1\le r<\infty$.\footnote{For every $t>0$ this set can be covered by intervals
$I_j$ with $\sum_j |I_j|^t$ arbitrarily small. This means that the
set has Hausdorff dimension zero.}
But a countable set could contain every rational in the interval. Much of the beauty of Bernoulli convolutions lies in the behavior at exceptional parameters.
So the size of the exceptional set alone leaves $4/7$ undecided. Indeed, rational parameters are often expected to give rise to strong arithmetic resonances.

The arithmetic of the ratio matters. At $\lambda=(\sqrt5-1)/2$ the
strings $100$ and $011$ give the same partial sum, since
$1=\lambda+\lambda^2$. At this ratio Erd\H os \cite[p.~975]{Erdos39}
proved that $S$ lies with probability one in a set of length zero.
Such a distribution is   \emph{singular}.

For a rational $\lambda=P/Q\in(1/2,1)$ in lowest terms,
the $2^n$ partial sums of length $n$ are distinct multiples of
$Q^{1-n}$. Indeed, suppose that two different strings give the
same partial sum, and let $j$ be the last index at which they
differ. Subtracting the two sums and multiplying by $Q^j$ gives
$Q\mid P^j$, which is impossible.

If the first $n$ digits form the string $u$, then $S$ lies in
the interval $I_u$ of length $\ell_n=\lambda^n/(1-\lambda)$
beginning at the corresponding partial sum. The left endpoints
are distinct, but the intervals can overlap. How much probability
mass can one such interval contain? The probability $p_u$ of
the string $u$ gives only a lower bound for $\Prob(S\in I_u)$,
since other strings can also give sums in $I_u$.

At $4/7$ the possible sums fill $[0,7/3]$. We can choose $X_0=0$
for $x\in[0,4/3]$ and $X_0=1$ for $x\in[1,7/3]$. In either case
$(x-X_0)/\lambda$ lies in $[0,7/3]$, so we can repeat the choice.
Each of the $2^n$ intervals has length $(7/3)(4/7)^n$.
A point chosen uniformly from $[0,7/3]$ belongs on average to
$2^n(4/7)^n=(8/7)^n$ of them.

Now we keep $\lambda=4/7$ and change   the coin bias. The intervals are unchanged, but the probabilities of the strings change. If the probability
of a $1$ is $3/10$, the sum has a density in $L^{3/2}$ whose square
is not integrable (Example~\ref{ex:low}). Lower the probability to
$1/5$ and the law is singular (Section~\ref{sub:bias}).

\newpage 
For any rational $\lambda\in(1/2,1)$, we put $\beta=1/\lambda$ and write
$\mu_{\lambda,v}$ for the law of $S$ when the digits are independent
and each equals $1$ with probability $v\in(0,1)$.
In this paper we shall determine when the law has a density $f$. For a given $r>1$, we determine when $f^r$ is integrable. We also determine when a single density belongs to every $L^r$ with $1\le r <\infty$.

If $u$ has $k$ ones among its $n$ digits, then $p_u=v^k(1-v)^{n-k}$.
Spread each $p_u$ uniformly over $I_u$ to obtain the density
$g_n(x)=\ell_n^{-1}\sum_{u:\,x\in I_u}p_u$.
For $1<r<\infty$, the sum $S$ has an $L^r$ density exactly
when $\int_{\R}g_n^r$ stays bounded as $n$ increases.\footnote{Replacing
the tail by an independent uniform variable on $[0,\ell_n]$ gives density $g_n$
and changes $S$ by at most $\ell_n$. If the $L^r$ norms are bounded,
a subsequence converges weakly in $L^r$ to a density of $S$.
Conversely, the strings counted at $x$ are disjoint events, each forcing
$|S-x|\le\ell_n$. Hence $\ell_n g_n(x)\le\Prob(|S-x|\le\ell_n)$,
and averaging gives $\|g_n\|_r\le2\|f\|_r$.}

Where intervals overlap, we must add the contribution before taking the $r$th power.
Reversing the order gives the lower bound
\[
\int_{\R} g_n^r\ge\sum_u\frac{p_u^r}{\ell_n^{r-1}}
=(1-\lambda)^{r-1}
\left(\frac{v^r+(1-v)^r}{\lambda^{r-1}}\right)^n.
\]
This gives the necessary condition $v^r+(1-v)^r\le\lambda^{r-1}$
of Peres and Solomyak \cite[Theorem~1.3(c)]{PS}.
If the inequality is strict, the sum over strings tends to zero.
Yet $\int_{\R}g_n^r\ge(1-\lambda)^{r-1}$ by H\"older's inequality on
$[0,1/(1-\lambda)]$. Outside the overlaps the two calculations agree.
Thus almost all of the integral comes from overlaps as $n$ grows.
For a fair coin at $4/7$, at most a fraction $(7/8)^n$ of
$\int_{\R}g_n^2$ comes from outside the overlaps.

For $v^r+(1-v)^r\le\lambda^{r-1}$, the separation above and
Shmerkin's formula \cite[Definition~1.6 and
Theorem~6.2]{Shmerkin} give $\log\int_{\R}g_n^r=o(n)$.\footnote{Take
$J=[kd,(k+1)d)$, $k\in\Z$, with $d=2^{-m}\in[\ell_n,2\ell_n)$.
For $x\in J$, only $J$ and its two neighbors meet $[x-\ell_n,x+\ell_n]$.
The preceding probability bound and convexity give
$\int g_n^r\le6^r d^{1-r}\sum_J\Prob(S\in J)^r$. Shmerkin's
formula makes the right side $e^{o(n)}$.}
This allows growth like $n$. By Theorem~\ref{thm:main}, the integral
stays bounded in $n$ under strict inequality and is unbounded at equality.

Now the question is when $S$ has a density. At $r=1$ both sides of
$v^r+(1-v)^r\le\lambda^{r-1}$ equal one. Their derivatives
are $-H(v)$ and $-\log\beta$, where
$H(v)=-v\log v-(1-v)\log(1-v)$ is the entropy of one digit.
We use natural logarithms. If $H(v)>\log\beta$, the inequality
is strict for every $r>1$ sufficiently close to one.
To prove that a density exists, one such exponent is enough.

\begin{mainthm}[Absolute continuity and singularity]\label{thm:ac}
Let $\lambda\in\mathbb{Q}\cap(1/2,1)$ and $v\in(0,1)$.
Put $\beta=1/\lambda$.
\begin{itemize}
\item[(i)] If $H(v)>\log\beta$, then $\mu_{\lambda,v}$ is
absolutely continuous with respect to Lebesgue measure on $\R$.

\item[(ii)] If $H(v)\le\log\beta$, then $\mu_{\lambda,v}$ is
singular with respect to Lebesgue measure on $\R$.
\end{itemize}
\end{mainthm}

\begin{mainthm}[A prescribed power]\label{thm:main}
Let $\lambda\in\mathbb{Q}\cap(1/2,1)$ and $v\in(0,1)$.
For every $r\in(1,\infty)$,
\begin{equation}\label{eq:crit}
\mu_{\lambda,v}\text{ has an }L^r(\R)\text{ density}
\quad\Longleftrightarrow\quad
v^r+(1-v)^r<\lambda^{r-1}.
\end{equation}
Equality excludes an $L^r$ density, even for $r=2$.
\end{mainthm}

\begin{maincor}[All finite powers]\label{cor:all}
Let $\lambda\in\mathbb{Q}\cap(1/2,1)$ and $v\in(0,1)$.
Then
\begin{equation}\label{eq:all}
\mu_{\lambda,v}\text{ has a density in }
\bigcap_{1\le r<\infty}L^r(\R)
\quad\Longleftrightarrow\quad
\max\{v,1-v\}\le\lambda.
\end{equation}
In particular, for every rational $\lambda\in(1/2,1)$,
the fair Bernoulli convolution $\mu_{\lambda,1/2}$ has a density
in $L^r(\R)$ for every $1\le r<\infty$.
\end{maincor}

\subsection*{What earlier results give}

The strict inequalities in Theorems~\ref{thm:ac} and~\ref{thm:main}
are necessary for every real $\lambda\in(1/2,1)$. For rational
$\lambda$ we prove that each is also sufficient.
We write $\mu=\mu_{\lambda,v}$ and $h=\log(1/\lambda)$. When $\mu$ has
a density, denote it by $f$. Peres and Solomyak
\cite[Theorem~1.3(c)]{PS} showed that for every ratio and every
$r>1$, an $L^r$ density requires $v^r+(1-v)^r\le\lambda^{r-1}$.
Section~\ref{sec:easy} rules out equality. In Section~\ref{sub:sing}
we follow the argument of Ngai and Wang \cite[Theorem~1.1]{NW}
to prove singularity when $H(v)\le h$.

\stage{Two predictions}
We write $S=X_0+\lambda S'$, where $S'$ has law $\mu$ and is
independent of $X_0$. Each digit $i$ gives a map $x\mapsto\lambda x+i$.
A word of $n$ digits gives a composition of $n$ such maps.

Now we ask whether we can recover the word from the map. Its slope $\lambda^n$ gives
the length. For $\lambda=P/Q$ in lowest terms, that is,   where $P$ and $Q$ are relatively prime, $1<P<Q<2P$, the
translation identifies the word, since the partial sums are distinct.
An \emph{exact overlap} would mean that two different words give
the same map. The intervals $I_u$ can overlap even when the maps
are distinct.

The random map has entropy $nH(v)$, or $H(v)$ per step. Each map
multiplies lengths by $\lambda$, so $h$ is the absolute value of
the Lyapunov exponent. The folklore
conjecture recorded by Kittle and Kogler \cite[Conjecture 1.3]{KKnear}
therefore predicts absolute continuity when $H(v)>h$. The two maps
have no common fixed point. Irreducibility is automatic since the
line has no nonzero proper linear subspace.

For $r>1$ the heavier prefixes matter more. Next we put $C_r=v^r+(1-v)^r$.
In the calculation with $g_n$ we used $\sum_{|u|=n}p_u^r=C_r^n$.
Taking logarithms in $C_r<\lambda^{r-1}$ gives $-\log C_r/(r-1)>h$.
Thus Theorem~\ref{thm:main} replaces the Shannon entropy of one
digit by its R\'enyi entropy of order $r$. The threshold stays the same.

Dividing this entropy by $h$ gives the similarity dimension at order
$r$. In the absence of exact overlaps, Shmerkin \cite[p.~285]{ShSurvey}
suggests that a value greater than one should give an $L^r$ density.
Both predictions concern sufficiency. Section~\ref{sec:easy} treats equality.

Both predictions can fail for general self-similar
measures on the real line. Simon and V\'ag\'o
\cite[Example 1, Remark 1 and Theorem 14]{SV} give directions in which
the natural measure on the Sierpi\'nski carpet has a singular projection
without exact overlaps. The eight maps have ratio $1/3$ and equal weights.
Thus the entropy per step is $\log 8>\log 3$, and the similarity dimension
at every finite order $r>1$ is $\log 8/\log 3>1$.

Varj\'u \cite[Section~6.2, after (10)]{VarjuSurvey} noted that,
for fair Bernoulli convolutions with $\lambda>1/2$,
the absence of exact overlaps might still imply absolute continuity.
For our two maps, Theorems~\ref{thm:ac} and~\ref{thm:main} confirm
both predictions at every rational ratio in $(1/2,1)$ and for every bias.

\stage{The thresholds in a family}
We next examine Solomyak's almost-everywhere result for biased
digits. Now we view the sums as functions of $\lambda$. On an interval
$J$, suppose that whenever two distinct sequences give the same
sum, the derivatives differ. This is the transversality condition.

For fixed $v$, Peres and Solomyak \cite[Theorem~1.3(a)]{PS}
proved absolute continuity for almost every $\lambda\in J$
satisfying $H(v)>h$. For fixed $v$ and $1<r\le2$, their
Theorem~1.3(b) gives an $L^r$ density for almost every
$\lambda\in J$ satisfying $C_r<\lambda^{r-1}$.
For $1/3\le v\le2/3$, their Corollary~1.4 removes the transversality
restriction on $\lambda\in(1/2,1)$ while retaining the respective
threshold conditions.

Now we address three small questions.

Can we choose the exceptional set before fixing the bias?
Shmerkin \cite[Theorem~1.1]{ShmerkinAC} proved absolute continuity
when $H(v)>h$, outside a set of Hausdorff dimension zero independent
of $v$. Under the same entropy condition, Shmerkin and Solomyak
\cite[Theorem~A and Remark~1.2(3)]{SS} obtained an $L^s$ density
for some $s=s(\lambda,v)>1$, again with such an exceptional set.

Can we prescribe the exponent $r$? Distinct digit sequences give
different power series, so their sums cannot agree throughout an
interval. Shmerkin's theorem \cite[Theorem~9.2 and its proof]{Shmerkin}
therefore gives an $L^r$ density under the strict test in \eqref{eq:crit},
outside a single set of Hausdorff dimension zero common to all
biases and finite orders $r>1$.

Can we prescribe a rational ratio? For fair digits Shmerkin
\cite[Definition~1.4 and Theorem~1.5]{Shmerkin} bounds the mass of
short intervals by $\mu(I)\le C_{\lambda,\epsilon}|I|^{1-\epsilon}$
for $0<|I|\le1$ and $0<\epsilon<1$. The exceptional set for this
bound contains no rational ratio in $(1/2,1)$. The density theorem
alone gives no such exclusion.

\stage{Individual parameters}
Varj\'u \cite[Theorem~1]{Varju} obtains a density in $L\log L$ for
algebraic ratios sufficiently close to one. The required closeness
depends on the bias and the Mahler measure, which is $Q$ for $P/Q$.

How close can two distinct compositions of at most $n$ maps be?
In the metric of Kittle and Kogler \cite[(1.4) and Theorem~1.4, (1.5)]{KKnear}, 
their distance is at least $h$ for different lengths and at least
$Q^{1-n}$ for equal lengths. Hence the minimum distance $D_n$
gives a splitting rate $\limsup_{n\to\infty}(-n^{-1}\log D_n)\le\log Q$.
For $0<\epsilon<1/2$ and $v\in[\epsilon,1-\epsilon]$, their theorem
gives absolute continuity if
\[
H(v)/h>C_\epsilon\big(\max\{1,\log((\log Q)/H(v))\}\big)^2.
\]
For fair digits see also \cite[Corollary 1.15]{KKnear}.

\stage{A continuous density or a square-integrable one?}
For fair digits Kittle and Kogler give an explicit test
\cite[Theorem 1.3 and Corollary 1.4]{KK}, based on \cite{KKsup}.
When a ratio satisfies their condition, the law has a continuous density at
that ratio and the law at the squared ratio has an $L^2$ density. Testing $P/Q$
directly gives continuity when $Q-P\le Q/(2+\log Q)^3$.

To obtain an $L^2$ density at $P/Q$ we can instead test its square
root. If $\sqrt{P/Q}$ is irrational, it has degree two and Mahler
measure $Q$ by its primitive polynomial $QX^2-P$.
Thus $\sqrt{P/Q}\ge 1-(3+\log Q)^{-3}$ suffices in this case.
The continuity conclusion of this application concerns the square root.

For instance $399/400$ passes the second test but fails the first.
Indeed $5.5<\log400<6$ gives $400/(2+\log400)^3<1$
and $(1-(3+\log400)^{-3})^2<(1-1/729)^2<399/400$.

\stage{The fair law at two thirds}
Calkin, Davis, Delcourt, Engberg, Jacob and James \cite[p.~1580]{CDDEJJ}
studied discrete approximations at this ratio. Banthia
\cite[Theorem~1]{Banthia} proves $\int f^2\le6/5$ in our digit
convention.

Our Fourier estimate for $\int f^2$ involves products along paths
$x,\beta x,\ldots,\beta^n x$. Read backwards, each path is a
geometric progression with ratio $\lambda$. We borrow Banthia's
way of grouping these paths \cite[Section~2, (1)--(3)]{Banthia}.
Divide the line into unit intervals and fix the starting interval.
For each possible final interval, we take the supremum of the
product over paths ending there. Then we add these suprema.
Section~\ref{sec:generalrows} allows any start and a common shift of
the boundaries. In Section~\ref{sec:square} we round the terms to
the nearest integers $a_j$ and fix the number of steps at which
$Pa_{j+1}\ne Qa_j$.

\stage{An arithmetic criterion}
Our concern here is how closely certain algebraic numbers can approach $\lambda$ from above. For fair digits OpenAI \cite[Theorem 2.1, (2.3)]{OAI}
characterizes singularity by such approximations, using the signed
convention. We write $R_*(n,d,j)$ for the set of algebraic units
selected there. In our interval the law is singular exactly when,
for some fixed integer $d\ge2$ and every integer $j\ge1$, infinitely
many $n$ admit $u\in R_*(n,d,j)$ with $0<u-\lambda\le4^{-n}$.
Excluding equality alone gives no bound on the distance.
The fair case of Theorem~\ref{thm:ac} rules out this approximation
condition at every rational ratio in our interval.

\stage{Where dimension is not enough}
Recall that for $\lambda=P/Q$ the $2^n$ partial sums of length $n$
are distinct points of $Q^{1-n}\Z$. This separation gives
$\dim_H\mu=\min\{1,H(v)/h\}$ by Hochman's theorem
\cite[Theorem~1.1]{Hochman}. Since the entropy per step is $H(v)$,
the same conclusion follows from the general dimension formula
proved independently by Kittle and Kogler \cite[Theorem~1.1]{KKentropy}
and OpenAI \cite[Theorem~1.1]{OAEntropy}.
For fair digits, Varj\'u \cite[Theorem~3]{VarjuAnnals} proved that
$\dim_H\mu_{\lambda,1/2}=1$ for every transcendental
$\lambda\in(1/2,1)$.

For rational $\lambda$, at $H(v)=h$ the law has dimension one, yet the sum lies with
probability one in a set of length zero. At $C_r=\lambda^{r-1}$,
Shmerkin's formula \cite[Theorem 6.2]{Shmerkin} gives full $L^r$
dimension, yet there is no $L^r$ density. Here $\log\int g_n^r=o(n)$
while $\int g_n^r$ is unbounded. Section~\ref{sec:easy} proves
both obstructions.

\stage{Why absolute continuity requires strict inequality}
Now we study how much the sum tells us about the first digit. The first
digit is independent of the tail, so its entropy given the tail is
$H(v)$. Given the whole sum, its remaining uncertainty is
$\HH(X_0\mid S)$. Feng and Hu's formula for projection entropy
\cite[Definition 2.1 and Theorem 2.8]{FH} gives
\[
h\dim_H\mu=H(v)-\HH(X_0\mid S).
\]
If $\mu$ has a density, its dimension is one. Section~\ref{sec:easy}
shows that the contributions to the density from $X_0=0$ and $X_0=1$
are both positive on a set of positive length. On this set, almost
everywhere, both digits have positive conditional probability.
Thus $\HH(X_0\mid S)>0$ and $H(v)>h$.

For rational $\lambda$, combining the two dimension formulas gives
$\HH(X_0\mid S)=\max\{H(v)-h,0\}$. This entropy vanishes exactly
when the sum determines the first digit almost surely.

Now we return to $\lambda=4/7$, where $H(1/5)<\log(7/4)<H(3/10)$.
Every number in $[1,4/3]$ has an expansion starting with $0$ and
another starting with $1$. Yet with $v=1/5$ the sum determines
the first digit almost surely. With $v=3/10$ both digits have
positive conditional probability on a set of positive $\mu$-measure.

We recall why failure of absolute continuity implies singularity in this setting.
Both maps and their inverses preserve sets of length zero.
Thus the singular part, if nonzero, can be normalized to give
a probability satisfying the same equation in law as $\mu$.
By uniqueness it must be $\mu$.
The pure-type theorem for infinite convolutions of discrete laws
goes back to Jessen and Wintner. Peres, Schlag and Solomyak
\cite[Section~3]{PSS} give a short invariance proof for self-similar
laws, including unequal weights. We give that argument after a
direct estimate of prefix probabilities.

We now keep both the ratio and the bias fixed. The next question is the range of the exponent $r$ so that $f\in L^r(\mathbb{R})$.

\newpage

\section{The range of admissible exponents}\label{sec:spectrum}

As in Section~\ref{sec:main}, let $\mu=\mu_{\lambda,v}$ and
$h=\log\beta=\log(1/\lambda)$. We put $M=\max\{v,1-v\}$. An exponent
$r\in[1,\infty)$ is \emph{admissible} if $\mu$ has a density in
$L^r(\R)$. For $r>1$ the R\'enyi entropy of order $r$ of one digit is
\[
H_r=-\frac{\log C_r}{r-1},\qquad C_r=v^r+(1-v)^r.
\]
Thus $C_r<\lambda^{r-1}$ if and only if $H_r>h$. We also set $C_1=1$.

\begin{proposition}
The function $r\mapsto H_r$ is continuous on $(1,\infty)$.
It is strictly decreasing if $v\ne1/2$ and identically equal
to $\log 2$ if $v=1/2$. In either case,
\[
\lim_{r\downarrow1}H_r=H(v),\qquad
\lim_{r\to\infty}H_r=-\log M.
\]
\end{proposition}

\begin{proof}
We put $G(r)=\log C_r$ for $r\ge1$. Then $G(1)=0$ and
\[
G''(r)=\frac{v^r(1-v)^r}{C_r^2}
\left(\log\frac{v}{1-v}\right)^2.
\]
This is the variance of a random variable taking the values
$\log v$ and $\log(1-v)$ with probabilities $v^r/C_r$ and
$(1-v)^r/C_r$. If $v\ne1/2$, then $G$ is strictly convex, so
the secant slope $G(r)/(r-1)=-H_r$ is strictly increasing in $r$.
For $v=1/2$ we have $C_r=2^{1-r}$.

The first limit follows from $G'(1)=-H(v)$, and the second
from $M^r\le C_r\le 2M^r$. See also Solomyak
\cite[Remark~7.4]{SolNotes} for the monotonicity of $e^{-H_r}$
and its limit at one.
\end{proof}

\stage{The limit at one and Theorem~\ref{thm:ac}}
If $H(v)>h$, then $H_r>h$ for all $r>1$ sufficiently close to one.
Applying Theorem~\ref{thm:lower} at any such $r\in(1,2)$ gives
an $L^r(\R)$ density. Thus the proof of Theorem~\ref{thm:ac}\textup{(i)}
requires neither the square estimate nor Theorem~\ref{thm:main}.
Section~\ref{sub:sing} proves Theorem~\ref{thm:ac}\textup{(ii)},
including the case $H(v)=h$.

\stage{Consequences of Theorems~\ref{thm:ac} and~\ref{thm:main}}
Set $H_1=H(v)$. Assuming these two theorems, we have
\[
r\text{ is admissible}\quad\Longleftrightarrow\quad H_r>h,
\qquad 1\le r<\infty.
\]
For $r>1$ this is \eqref{eq:crit}. At $r=1$ it follows from
Theorem~\ref{thm:ac}, since every probability density has integral one.

\begin{enumerate}
\item[(i)] If $H(v)\le h$, then $\mu$ is singular and no exponent
is admissible.

\item[(ii)] If $-\log M<h<H(v)$, then $v\ne1/2$. By continuity
and strict monotonicity there is a unique $r_*>1$ with
$H_{r_*}=h$. The admissible interval is $[1,r_*)$.
Since $C_{r_*}=\lambda^{r_*-1}$, \eqref{eq:crit} excludes $r_*$.

\item[(iii)] If $h\le-\log M$, or equivalently $M\le\lambda$,
the admissible interval is $[1,\infty)$. For $M<\lambda$ we have
$H_r\ge-\log M>h$. For $M=\lambda$ the probabilities are unequal,
so $H_r$ decreases strictly to $h$. The strict inequality also
follows directly since $m=1-M<M$ and
$C_r=M\,M^{r-1}+m\,m^{r-1}<\lambda^{r-1}$ for every $r>1$.
\end{enumerate}

In (iii), we fix a density $f$ at $r=2$. By uniqueness up to null sets,
$f$ belongs to every space in \eqref{eq:all}. This is the conclusion
of Corollary~\ref{cor:all}, proved in Section~\ref{sec:fair}.
It makes no assertion about $L^\infty(\R)$. For $M>\lambda$,
Feng and Wang \cite[Lemma~2.1(c)]{FW} also rule out an $L^r$
density for all sufficiently large $r$.

\subsection*{Dependence on the bias for \texorpdfstring{$\lambda=4/7$}{the ratio 4/7}}\label{sub:bias}

Replacing each $X_j$ by $1-X_j$ reflects $S$ about $7/6$, so $v$ and
$1-v$ give the same admissible powers.

The inequalities $5^5/4^4<(7/4)^5$ and $4^8>27\cdot7^4$ give
$H(1/5)<h<H(1/4)$. Since $H'(v)=\log((1-v)/v)>0$ on $(0,1/2)$,
there is a unique $v_0\in(1/5,1/4)$ with $H(v_0)=h$.
At $v_0$ the law is singular. For $v=1/4$ we have $M=3/4>4/7$,
so $r_*$ is finite.

\begin{center}
\begin{tabular}{@{}lll@{}}
\toprule
Bias $v$ & Law & Admissible powers\\
\midrule
$1/5$ & Singular & None\\
$1/4$ & Absolutely continuous & $[1,r_*)$,\quad $1.024<r_*<1.025$\\
$3/10$ & Absolutely continuous & $[1,r_*)$,\quad $1.747<r_*<1.748$\\
$(1-1/\sqrt7)/2$ & Absolutely continuous & $[1,2)$\\
$1/3$ & Absolutely continuous & $[1,r_*)$,\quad $2.704<r_*<2.705$\\
$[3/7,4/7]$ & Absolutely continuous & $[1,\infty)$\\
\bottomrule
\end{tabular}
\end{center}

For $v=(1-1/\sqrt7)/2$, we have $v(1-v)=3/14$ and $C_2=4/7$.
Thus $H(v)>H_r>H_2=h$ for $1<r<2$, so $r_*=2$.
At both endpoints of $[3/7,4/7]$ we have $M=\lambda$.

For each pair of decimal bounds $a<r_*<b$ in the table, put
$D(r)=C_r-(4/7)^{r-1}$ at the given bias. Bounding $v^r$,
$(1-v)^r$ and $(4/7)^{r-1}$ between consecutive multiples of
$10^{-12}$ gives $D(a)<0<D(b)$. Since $1000a$ and $1000b$ are
integers, each comparison reduces to one between rational numbers
upon taking $1000$th powers.

\subsection{Two examples}

\begin{example}\label{ex:low}
Let $\lambda=4/7$ and $v=3/10$. Then
\[
C_{3/2}^2=\frac{370+42\sqrt{21}}{1000}<\frac9{16}<\frac47,
\qquad C_2=\frac{29}{50}>\frac47.
\]
The first inequality follows from $12\sqrt{21}<55$.
Hence Theorem~\ref{thm:main} gives $f\in L^{3/2}(\R)$
and $f\notin L^2(\R)$.
\end{example}

\begin{example}\label{ex:high}
Let $\lambda=4/7$ and $v=1/3$. Then
\[
C_2=\frac59<\frac47,\qquad
C_{5/2}^2=\frac{33+8\sqrt2}{243}<\frac5{27}<\left(\frac47\right)^3,
\qquad C_3=\frac13>\left(\frac47\right)^2.
\]
By Theorem~\ref{thm:main}, $f\in L^{5/2}(\R)$ and $f\notin L^3(\R)$.
However, $\widehat\mu\notin L^{5/3}(\R)$, so the inverse
Hausdorff--Young inequality does not give $f\in L^{5/2}(\R)$ directly.

We put $u=5/3$ and $w=(1-|1-2v|^{u/2})/2$.
For $y\in\R$ we write $z=\sin^2(\pi y)$.
By concavity of $x\mapsto x^{u/2}$ on $[0,1]$,
\[
|1-v+ve^{2\pi i y}|^u
=(1-z+z|1-2v|^2)^{u/2}
\ge 1-z+z|1-2v|^u
=|1-w+we^{2\pi i y}|^2.
\]
Taking the product over $0\le j<n$ with $y=\lambda^j\xi$
and letting $n\to\infty$, we obtain
\[
|\widehat\mu(\xi)|^u\ge
|\widehat{\mu}_{\lambda,w}(\xi)|^2,\qquad \xi\in\R.
\]
If $\widehat\mu\in L^u(\R)$, Plancherel's theorem would give
an $L^2(\R)$ density for $\mu_{\lambda,w}$. This contradicts
the necessary condition in Section~\ref{sec:easy}, since
$7^3>3^5$ gives
\[
w^2+(1-w)^2=\frac{1+3^{-5/3}}2>\frac47.
\]
\end{example}

\subsection{Outline of the proof of Theorem~\ref{thm:main}}

Section~\ref{sec:easy} proves that an $L^r(\R)$ density requires
$H_r>h$ for $1<r<\infty$. We now assume $H_r>h$ and outline the
proof of sufficiency.
Recall that in Section~\ref{sec:main} we added the contributions of overlapping
intervals to form $g_n$. The integrals $\int_{\R}g_n^2$ stay
bounded as $n$ grows exactly when $\mu$ has an $L^2$ density.
By Plancherel's theorem, this is equivalent to
$\int_{\R}|\widehat\mu(\xi)|^2\,d\xi<\infty$.

\stage{The common estimates}
At frequency $\xi$, digit $j$ contributes the factor
$$1-v+ve^{2\pi i\lambda^j\xi}$$ to $\widehat\mu(\xi)$.
Its modulus is one exactly when $\lambda^j\xi$ is an integer.
This leads us to round the terms of the geometric progression
$\xi,\lambda\xi,\lambda^2\xi,\ldots$.

We still write $\lambda=P/Q$ in lowest terms. For $n\ge1$ and
$\beta^{n-1}\le|\xi|<\beta^n$, read the first $n$ terms backwards
and continue one more step. This gives $\beta^j x$ for
$0\le j\le n$, where $x=\beta^{1-n}\xi$. As in
Section~\ref{sec:path}, we put
\[
a_j=\lfloor\beta^j x+1/2\rfloor\quad(0\le j\le n),\qquad
k=\#\{0\le j<n:Pa_{j+1}\ne Qa_j\}.
\]
We call $Pa_{j+1}-Qa_j$ the error at step $j$.
Thus $k$ counts how often rounding breaks the pattern.
In Section~\ref{sec:ar} we apply the Subspace Theorem
\cite[Theorem~2.3]{Bilu} to show that the minimum $k_{\min}(n)$
of $k$ over $1\le|x|\le\beta$ satisfies $k_{\min}(n)/\log n\to\infty$.

At a break the error is a nonzero integer, so one of the two
successive terms must be at least $1/(P+Q)$ from the nearest
integer. For a single frequency this gives
$|\widehat\mu(\xi)|^2\le Ce^{-ck}$ (Section~\ref{sec:path}).
When $k/n$ is small, the $\binom nk$ possible choices of error
positions can more than offset this decay.

Following Banthia \cite[Section~2]{Banthia}, we group the values
of $x$ into cells according to the terminal integer $a_n$.
For fixed $n$, $a_0$ and $k$, take a family $\mathcal X$
with at most one $x$ per cell.
How much of the decay in $k$ survives when we sum over $\mathcal X$?

\stage{The case $r=2$}
We set aside part of the decay in each product before summing.
Since $C_2<\lambda$, we may choose $2(1-\lambda)<t_0<t=4v(1-v)$.
Let $w$ denote the product below with $t$ replaced by $t_0$.
By \eqref{eq:reserve}, for some $c_*>0$,
\[
|\widehat\mu(\xi)|^2\le W_n(x)
=\prod_{j=0}^{n-1}\bigl(1-t\sin^2(\pi\beta^j x)\bigr)
\le e^{-c_*(k-1)}w(x).
\]
Since $1-t_0/2<\lambda$, Section~\ref{sec:generalrows} bounds
the sum of $w$ over $\mathcal X$ by $C_\epsilon e^{\epsilon n}$
using Shmerkin's dimension formula \cite[Theorem~6.2]{Shmerkin}
for a fixed law and finite order. The entropy estimate in
Section~\ref{sec:det} replaces $n$ by $k$ in this bound.
Taking $0<\epsilon<c_*$, we obtain in Section~\ref{sec:square}
\[
\sum_{x\in\mathcal X}W_n(x)
\le e^{-c_*(k-1)}\sum_{x\in\mathcal X}w(x)
\le C_\epsilon e^{-c_*(k-1)+\epsilon k}.
\]
This proves \eqref{eq:square}. The bound on $k_{\min}(n)$ makes
the right-hand side summable over $k_{\min}(n)\le k\le n$ and
$n\ge1$. Thus $\widehat\mu\in L^2(\R)$, and Plancherel's theorem
gives Corollary~\ref{cor:square}.

\stage{The case $1<r<2$}
By Example~\ref{ex:low}, $H_r>h$ need not imply $H_2>h$.
We apply Plancherel's theorem to conditional measures.
We put $\theta=1-1/r$ and divide the digits into blocks of length $b$.
For $0\le i\le b$, the probability of $i$ ones in a block is
$\pi_i=M_i v^i(1-v)^{b-i}$, where $M_i=\binom bi$.
Given $i$, the $M_i$ words are equally likely. By \eqref{eq:margin},
for all sufficiently large $b$,
\[
\sum_{i=0}^b\pi_i(\lambda^b M_i)^{-\theta}
\le (b+1)^\theta
\left(\frac{C_r}{\lambda^{r-1}}\right)^{b/r}
=(b+1)^\theta e^{-b\theta(H_r-h)}<1.
\]

The counts $0$ and $b$ determine the word. 
To obtain uniform Fourier decay, we select each position
independently with a small probability $p>0$.
We leave the unselected digits unchanged.
At each selected position, we independently draw a new digit
that equals $1$ with probability $v$ and $0$ with probability $1-v$.
Given the original counts $\omega$, the refreshed blocks are
independent, though the digits within a block need not be.
The conditional law $\nu_\omega$ of the refreshed series satisfies
$\E_\omega\nu_\omega=\mu$.

In Sections~\ref{sec:counts}--\ref{sec:assemble} we retain the counts
on selected blocks with many errors and average over the others.
For fixed $a_0$ and $k$ we sum over terminal intervals before taking
the power $\theta$. The finite estimate \eqref{eq:finite} and
the bound on $k_{\min}(n)$ give \eqref{eq:target}.

For a centered Gaussian probability density $\varphi_\delta$ of
variance $\delta^2$, Minkowski's inequality, interpolation between
$L^1$ and $L^2$, and Plancherel's theorem give
\[
\|\mu*\varphi_\delta\|_r
\le \E_\omega\|\nu_\omega*\varphi_\delta\|_2^{2\theta}
\le \E_\omega\left[
\left(\int_{\R}|\widehat\nu_\omega(\xi)|^2\,d\xi\right)^\theta
\right]<\infty.
\]
The bound is independent of $\delta$. Weak compactness in
$L^r(\R)$ as $\delta\downarrow0$ gives Theorem~\ref{thm:lower}.

\stage{The case $2<r<\infty$}
By monotonicity and continuity, $H_2\ge H_r>h$ and $H_s>h$
for some finite $s>r$. Corollary~\ref{cor:square} gives an
$L^2(\R)$ density. Example~\ref{ex:high} shows that
$\widehat\mu$ need not belong to $L^{r/(r-1)}(\R)$.

We take $T>(1-\lambda)^{-1}$ and regard $\mu$ as a measure on
$\R/T\Z$. We write $d\mu=F\,d\mH$, where $d\mH=dx/T$ on $[0,T)$.
Then we put $d=1-1/s$, $q=2d$ and
\[
\maths(m)=\sum_{j=0}^\infty\sin^2(\pi\lambda^j m/T),
\qquad E_K=\{m\in\Z:\maths(m)\le K\}.
\]
For $K\ge1$, $\epsilon>0$ and any trigonometric polynomial $G$
with Fourier support in $E_K$, the two estimates we use are
\[
\sum_{m\in\Z\setminus E_K}|\widehat F(m)|^2\le Ce^{-cK},
\qquad
\|G\|_{L^q(\mu)}\le A_\epsilon e^{\epsilon K}\|G\|_{L^2(\mH)}.
\]
Section~\ref{sec:upper} deduces the first estimate from
\eqref{eq:square} and obtains \eqref{eq:weighted} by summation.
Sections~\ref{sec:families}--\ref{sec:fair}
prove the restriction estimate \eqref{eq:rest} by a vector-valued
estimate for families of paths, treating $v=1/2$ separately.

For $t>0$ let $T_t$ be the operator with multiplier $e^{-t\maths(m)}$.
In Section~\ref{sec:iterate} we apply \eqref{eq:rest} with
$\epsilon=t/2$ on each set $\{m\in\Z:j\le\maths(m)<j+1\}$,
$j\ge0$. Summing over $j\ge0$ gives a bounded operator
$T_t:L^2(\mH)\to L^q(\mu)$. Since $T_t$ is convolution by a
probability measure, Jensen's inequality gives
$T_t:L^p(\mH)\to L^{pd}(\mu)$ for $2\le p<\infty$.

Suppose $F\in L^a(\mH)$ and either $2\le p<a$ or $p=a=2$.
Using the exponentially weighted square sum \eqref{eq:weighted}
and interpolation, Lemma~\ref{lem:factor} gives $F=T_tH_t$
for some $t>0$ and $H_t\in L^p(\mH)$. Hence
\[
\int_{[0,T)}F(x)^{1+pd}\,d\mH(x)
=\int_{[0,T)}|T_tH_t(x)|^{pd}\,d\mu(x)<\infty.
\]
We start with $p=a=2$ and at each subsequent step take $p<a$
arbitrarily close to $a$. We put $u_0=2$ and $u_{j+1}=1+du_j$ for
$j\ge0$. After $j\ge1$ steps we obtain $F\in L^w(\mH)$ for every
$2\le w<u_j$. Since $u_j=s-(s-2)d^j\to s>r$, finitely many steps
give $F\in L^r(\mH)$. By \eqref{eq:period}, $f\in L^r(\R)$,
as asserted in Proposition~\ref{prop:upper}.

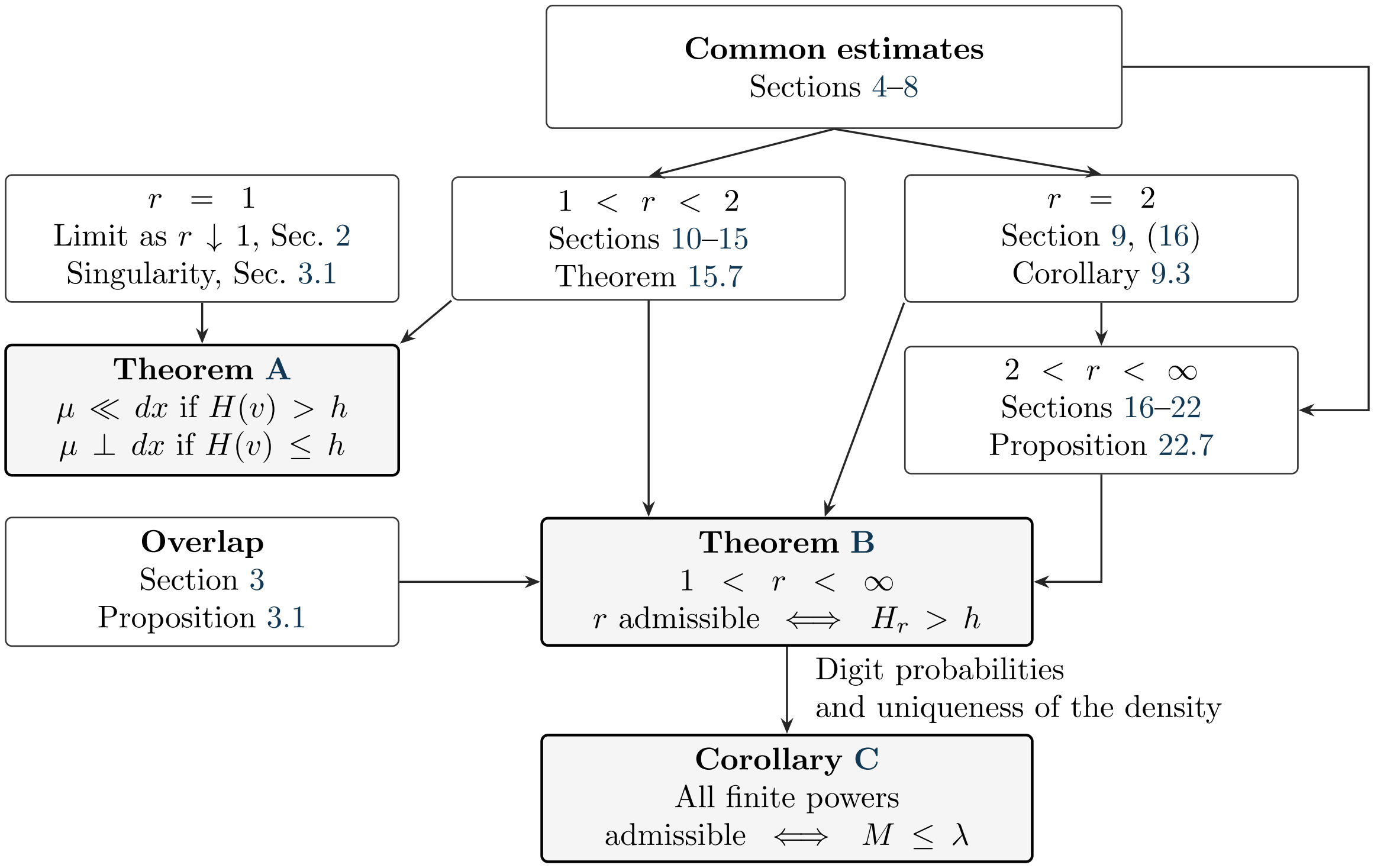
\begin{figure}[!b]
\centering
\begin{tikzpicture}[chart,yscale=0.65]
\node[panel,text width=175pt] (common) at (260,0)
{\nodehead{Common estimates}\\Sections~\ref{sec:path}--\ref{sec:det}};
\node[panel] (one) at (59,84)
{\nodehead{$r=1$}\\Limit as $r\downarrow1$, Sec.~\ref{sec:spectrum}\\
Singularity, Sec.~\ref{sub:sing}};
\node[panel] (below) at (201,84)
{\nodehead{$1<r<2$}\\Sections~\ref{sec:counts}--\ref{sec:assemble}\\
Theorem~\ref{thm:lower}};
\node[panel] (square) at (345,84)
{\nodehead{$r=2$}\\Section~\ref{sec:square}, \eqref{eq:square}\\
Corollary~\ref{cor:square}};
\node[result] (a) at (59,168)
{\nodehead{Theorem~\ref{thm:ac}}\\
$\mu\ll dx$ if $H(v)>h$\\$\mu\perp dx$ if $H(v)\le h$};
\node[panel] (above) at (345,168)
{\nodehead{$2<r<\infty$}\\Sections~\ref{sec:upper}--\ref{sec:fair}\\
Proposition~\ref{prop:upper}};
\node[panel] (necessary) at (59,252)
{\nodehead{Overlap}\\Section~\ref{sec:easy}\\
Proposition~\ref{prop:overlap}};
\node[result,text width=148pt] (b) at (245,252)
{\nodehead{Theorem~\ref{thm:main}}\\
$1<r<\infty$\\$r$ admissible $\iff H_r>h$};
\node[result,text width=148pt] (c) at (245,358)
{\nodehead{Corollary~\ref{cor:all}}\\
All finite powers\\admissible $\iff M\le\lambda$};
\draw[flow] (common.south) -- (below.north);
\draw[flow] (common.south) -- (square.north);
\draw[flow] (common.east) -- (430,0) |- (above.east);
\draw[flow] (one) -- (a);
\draw[flow] (below.south west) -- (a.north east);
\draw[flow] (square.south) -- (above.north);
\draw[flow] (below.south) -- ([xshift=-44pt]b.north);
\draw[flow] (square.south west) -- ([xshift=12pt]b.north);
\draw[flow] (above.south) |- (b.east);
\draw[flow] (necessary) -- (b);
\draw[flow] (b) -- (c) node[midway,right=5pt,align=left,font=\small]
{Digit probabilities\\and uniqueness of the density};
\end{tikzpicture}
\caption{Dependencies in the proofs of Theorems~\ref{thm:ac}
and~\ref{thm:main} and Corollary~\ref{cor:all}.}
\label{fig:proof}
\end{figure}

Figure~\ref{fig:proof} shows how the three cases above combine with
the arguments of Section~\ref{sec:easy} to prove the main results.
Each arrow points from an estimate or argument to a result that uses it.

Section~\ref{sec:ar} uses the Subspace Theorem
\cite[Theorem~2.3]{Bilu}. In Sections~\ref{sec:generalrows}
and~\ref{sec:length} we apply Shmerkin's dimension formula
\cite[Theorem~6.2]{Shmerkin} for a fixed law and a fixed finite
order. To obtain \eqref{eq:mass} uniformly on a compact set of
biases, we compare the probabilities of the same word at nearby
biases and take a finite cover.

\clearpage

\section{Overlap and singularity at the thresholds}\label{sec:easy}

The necessary conditions in Theorems~\ref{thm:ac} and~\ref{thm:main}
hold for every real $\lambda\in(1/2,1)$ and $v\in(0,1)$.
We write $\mu=\mu_{\lambda,v}$, $h=\log(1/\lambda)$ and
$L=(1-\lambda)^{-1}$, and we put $p_0=1-v$ and $p_1=v$.

In the decomposition $S=X_0+\lambda S'$, the random variable $S'$
is independent of $X_0$ and has law $\mu$. Conditioning on $X_0$
gives
\[
\mu=\sum_{i=0}^1 p_i(T_i)_*\mu,\qquad
T_i(x)=\lambda x+i\quad(i=0,1).
\]

\begin{proposition}\label{prop:overlap}
Suppose that $\mu=f\,dx$ with $f\ge0$ and put
$D=\{x\in\R:f(x)>0\}$. Then
\[
|T_0(D)\cap T_1(D)|=(2\lambda-1)|D|>0.
\]
If in addition $f\in L^r(\R)$ for some $1<r<\infty$, then
$C_r<\lambda^{r-1}$, or equivalently $H_r>h$.
\end{proposition}

\begin{proof}
Since $\mu$ is supported on $[0,L]$ and $\int_{\R}f(x)\,dx=1$,
we have $0<|D|\le L$. The self-similarity of $\mu$ gives the
refinement equation (see Solomyak \cite[Section~7.2]{SolNotes})
\[
\lambda f(x)=p_0 f(x/\lambda)+p_1 f((x-1)/\lambda)
\qquad\text{for almost every }x\in\R.
\]
The positivity of $p_0$ and $p_1$ implies that
$D=T_0(D)\cup T_1(D)$ up to a Lebesgue null set.
The first assertion follows since $|T_i(D)|=\lambda|D|$ for $i=0,1$.

Let $f\in L^r(\R)$ with $1<r<\infty$. For $a,b\ge0$ we have
$(a+b)^r\ge a^r+b^r$, with strict inequality if $a,b>0$.
Both terms on the right of the refinement equation are positive
on $T_0(D)\cap T_1(D)$. Raising both sides to the power $r$,
integrating and changing variables, we obtain
\[
\lambda^r\int_{\R}f(x)^r\,dx
>\sum_{i=0}^1 p_i^r\int_{\R}f\left(\frac{x-i}{\lambda}\right)^r\,dx
=\lambda C_r\int_{\R}f(x)^r\,dx.
\]
Since $0<\int_{\R}f(x)^r\,dx<\infty$, it follows that
$C_r<\lambda^{r-1}$.
\end{proof}

Peres and Solomyak \cite[Theorem~1.3(c)]{PS} proved that
the existence of an $L^r$ density requires
$C_r\le\lambda^{r-1}$. This necessary condition is also
stated in Solomyak's notes
\cite[Theorem~7.3(iii)]{SolNotes}.
In our setting, the overlap argument above rules out equality.

\subsection{Singularity at and below the entropy threshold}\label{sub:sing}

For $H(v)<h$, singularity follows from the dimension bound
$\dim_H\mu\le H(v)/h<1$. See Peres and Solomyak \cite[(41)]{PS}
and, for systems contracting on average, Nicol, Sidorov and
Broomhead \cite[Corollary~2.5]{NSB}.

The criterion of Ngai and Wang \cite[Theorem~1.1(i)--(ii)]{NW}
also gives singularity at equality. Indeed, for $H(v)\le h$,
\[
\prod_{i=0}^1\left(\frac{p_i}{\lambda}\right)^{p_i}
=e^{h-H(v)}\ge1.
\]
At equality the criterion requires $p_i\ne\lambda$ for some
$i\in\{0,1\}$. This holds since $p_0+p_1=1<2\lambda$.
We give a probabilistic proof following Ngai and Wang
\cite[Section~2, Lemma~2.1]{NW} to explain why fluctuations
of order $\sqrt n$ in the prefix information still force
singularity at the critical value $H(v)=h$.
For a dyadic analogue of the fluctuations in the prefix
probabilities, see Bhouri and Heurteaux \cite[Proposition~2.1]{BH}.

\begin{proposition}\label{prop:singularity}
If $H(v)\le h$, then $\mu$ is singular with respect to Lebesgue
measure on $\R$.
\end{proposition}

\begin{proof}
For $n\ge1$, we use the notation of Section~\ref{sec:main} and put
\[
\mathcal U_n=\{u\in\{0,1\}^n:-\log p_u\le nh-\sqrt n\},
\qquad E_n=\bigcup_{u\in\mathcal U_n}I_u.
\]
Each $u\in\mathcal U_n$ has probability at least $e^{-nh+\sqrt n}$,
so $\#\mathcal U_n\le e^{nh-\sqrt n}$. Since $|I_u|=L\lambda^n$,
\[
|E_n|\le L\lambda^n\#\mathcal U_n\le Le^{-\sqrt n},
\qquad \sum_{n=1}^\infty |E_n|<\infty.
\]
Thus $E=\limsup_{n\to\infty}E_n$ has Lebesgue measure zero.

We put $I_n=-\log p_{(X_0,\ldots,X_{n-1})}
=-\sum_{j=0}^{n-1}\log p_{X_j}$. The summands are independent
and identically distributed with mean $H(v)$ and variance
\[
\sigma^2=\Var(-\log p_{X_0})
=v(1-v)\left(\log\frac{1-v}{v}\right)^2>0,
\]
since $H(v)\le h<\log 2$ implies $v\ne1/2$.
If $I_n\le nH(v)-\sqrt n$, then $I_n\le nh-\sqrt n$ and hence
$S\in E_n$. Since $\bigcup_{n=m}^\infty E_n$ decreases to $E$
as $m\to\infty$, continuity from above and the central limit
theorem give
\[
\mu(E)\ge\limsup_{n\to\infty}\mu(E_n)
\ge\lim_{n\to\infty}\Prob\left(
\frac{I_n-nH(v)}{\sigma\sqrt n}\le-\frac1\sigma\right)
=\Prob(Z\le-1/\sigma)>0,
\]
where $Z$ is a standard normal random variable.

We use the invariance argument of Peres, Schlag and Solomyak
\cite[Proposition~3.1(i)]{PSS}. The singular part $\mu_{\mathrm{s}}$
of $\mu$ satisfies $\mu_{\mathrm{s}}(E)=\mu(E)>0$.
Since each $T_i$ and its inverse preserve Lebesgue null sets,
$(T_i)_*$ preserves absolute continuity and singularity.
By uniqueness of the Lebesgue decomposition, the probability
measure $\nu=\mu_{\mathrm{s}}/\mu_{\mathrm{s}}(\R)$ satisfies
\[
\nu=\sum_{i=0}^1 p_i(T_i)_*\nu.
\]

To see that this equation determines $\nu$ uniquely, let $Y$ have
law $\nu$ and be independent of $(X_j)_{j\ge0}$. Iteration gives
\[
\nu=\Law\left(\sum_{j=0}^{n-1}\lambda^jX_j+\lambda^nY\right),
\qquad n\ge1.
\]
As $n\to\infty$, the random variables on the right converge
almost surely to $S$. Hence $\nu=\Law(S)=\mu$, so $\mu$ is singular.
\end{proof}
\clearpage

\section{One frequency band}\label{sec:path}

Let $\lambda=P/Q\in(1/2,1)$, where $P$ and $Q$ are relatively prime
positive integers. Let $0<v<1$ and put $\beta=Q/P$,
$\mu=\mu_{\lambda,v}$ and $t=4v(1-v)$.
We reduce the estimate of the integral of $|\widehat\mu|^2$
over one frequency band to estimates for sums over paths with
a fixed starting integer and a fixed number of nonzero errors.
The condition $C_2<\lambda$ will enter in the estimate of these sums.

For $y,\xi\in\R$ we write
\[
\ee(y)=\exp(2\pi i y),\qquad
\widehat\mu(\xi)=\int_{\R}\ee(\xi y)\,d\mu(y).
\]
By independence of the digits and dominated convergence,
\[
|\widehat\mu(\xi)|^2
=\prod_{j=0}^{\infty}|1-v+v\ee(\lambda^j\xi)|^2
=\prod_{j=0}^{\infty}\bigl(1-t\sin^2(\pi\lambda^j\xi)\bigr).
\]
For each integer $n\ge1$, we put
\[
\mathcal B_n=\{\xi\in\R:\beta^{n-1}\le|\xi|<\beta^n\},\qquad
W_n(x)=\prod_{j=0}^{n-1}\bigl(1-t\sin^2(\pi\beta^j x)\bigr)
\quad(x\in\R).
\]
For $\xi\in\mathcal B_n$, let $x=\beta^{1-n}\xi$. Then
\[
1\le|x|<\beta,\qquad
\lambda^{n-1-j}\xi=\beta^j x,\qquad 0\le j<n.
\]
Since each factor in the infinite product belongs to $[0,1]$,
retaining the first $n$ factors and reversing their order gives
\[
|\widehat\mu(\xi)|^2\le W_n(x).
\]

\stage{Paths and errors}

For an integer $N\ge1$ and $x\in\R$, we consider the path of length
$N$ with phases $(\beta^j x)_{j=0}^N$.
Under ordinary rounding, $[u]=\lfloor u+1/2\rfloor$ for $u\in\R$.
We define the rounded integers and residuals by
\[
a_j(x)=[\beta^j x],\qquad z_j(x)=\beta^j x-a_j(x),
\qquad 0\le j\le N.
\]
We call $a_0(x)$ and $a_N(x)$ the starting and terminal integers,
respectively. Define the error at step $j$ by
\[
e_j(x)=Pa_{j+1}(x)-Qa_j(x)=Qz_j(x)-Pz_{j+1}(x),
\qquad 0\le j<N.
\]
The second equality follows from $P\beta^{j+1}=Q\beta^j$.
A step is exact if $e_j(x)=0$.

For $I\subseteq\{0,\ldots,N-1\}$ we put
\[
k_x(I)=\sum_{j\in I}\ind_{\{e_j(x)\ne0\}},\qquad
k_N(x)=k_x([0,N)).
\]
Intervals of steps are understood to contain only integer indices.
For a fixed path we write $a_j,z_j,e_j,k(I)$ and $k$ in place of
$a_j(x),z_j(x),e_j(x),k_x(I)$ and $k_N(x)$, respectively.

The product $W_N(x)$ depends on the first $N$ residuals
$z_0,\ldots,z_{N-1}$. We include $a_N$ to define the last
error $e_{N-1}$. When $N=n$ and $x=\beta^{1-n}\xi$, the terminal
integer $a_n(x)=[\beta\xi]$ also determines a frequency interval
of length $\beta^{-1}$.

We fix $B$ such that
\[
\frac12<B<\frac{Q}{P+Q}.
\]
For shifted rounding we use one threshold $\vartheta\in[1/2,B]$
throughout the path and put
\[
[u]_\vartheta=\lfloor u+1-\vartheta\rfloor\quad(u\in\R),
\qquad a'_j(x)=[\beta^j x]_\vartheta\quad(0\le j\le N).
\]
We define $z'_j,e'_j,k'_x(I)$ and $k'_N(x)$ by the same formulas
with $a'_j$ in place of $a_j$, and write $k'=k'_N(x)$.
A fractional part equal to $\vartheta$ rounds up.
The two rounding rules differ precisely for fractional parts
in $[1/2,\vartheta)$.
In Section~\ref{sec:det} we shall choose a common threshold
for all paths in the support of a given probability law.

\begin{example}
Let $\lambda=2/3$, $x=4$, $N=4$ and $\vartheta=11/20$,
where $11/20\le B<3/5$. At $j=3$ the phase is $27/2$.
Ordinary rounding gives $a_3=14$, whereas $a'_3=13$.
All other rounded integers agree. In particular,
\[
e_2=2\cdot14-3\cdot9=1,\qquad
e'_2=2\cdot13-3\cdot9=-1.
\]
The two paths and their error sequences are given by
\[
\begin{array}{c|rrrrr|rrrr}
&a_0&a_1&a_2&a_3&a_4&e_0&e_1&e_2&e_3\\ \hline
\text{ordinary}&4&6&9&14&20&0&0&1&-2\\
\text{shifted}&4&6&9&13&20&0&0&-1&1
\end{array}
\]
Thus changing the rounded integer at $j=3$ affects the errors
at both adjacent steps.
\end{example}

\stage{Estimates for the residuals}

\begin{lemma}
Let $N\ge1$ be an integer and let $x\in\R$.
For integers $0\le i\le u\le N$,
\begin{equation}\label{eq:res}
|z_i|\le\sum_{j=i}^{u-1}\lambda^{j-i}\ind_{\{e_j\ne0\}}
+\lambda^{u-i}|z_u|,\qquad |z_u|\le B.
\end{equation}
For integers $0\le s\le u\le N$ and $a\in\{1/2,1\}$,
\[
\sum_{i=s}^u |z_i|^a
\le\frac{k([s,u))+|z_u|^a}{1-\lambda^a}
\le\frac{k([s,u))+1}{1-\lambda^a}.
\]
Both estimates hold also with primes.
Moreover, for every $\vartheta\in[1/2,B]$,
\[
|z'_i|\le\frac{B}{1-B}|z_i|\quad(0\le i\le N),\qquad
k'\le\frac{(P+Q)B}{(1-B)(1-\lambda)}(k+1).
\]
\end{lemma}

\begin{proof}
For $0\le j\le N$ we have
\[
z_j\in[-1/2,1/2),\qquad
z'_j\in[\vartheta-1,\vartheta).
\]
Thus both residuals have modulus at most $B$. In particular,
\[
\max\{|e_j|,|e'_j|\}\le(P+Q)B<Q,\qquad 0\le j<N.
\]
Iterating the identity $z_j=e_j/Q+\lambda z_{j+1}$ gives
\[
z_i=\frac1Q\sum_{j=i}^{u-1}\lambda^{j-i}e_j+\lambda^{u-i}z_u,
\qquad 0\le i\le u\le N.
\]
Since $|e_j|/Q\le\ind_{\{e_j\ne0\}}$, this proves \eqref{eq:res}.
Here and below an empty sum is zero.

For $a\in\{1/2,1\}$, subadditivity of the $a$th power and
a change in the order of summation give
\[
\sum_{i=s}^u |z_i|^a
\le\sum_{j=s}^{u-1}\ind_{\{e_j\ne0\}}
\sum_{i=s}^j\lambda^{a(j-i)}
+|z_u|^a\sum_{i=s}^u\lambda^{a(u-i)}.
\]
Each geometric sum is at most $(1-\lambda^a)^{-1}$.
This proves the second estimate. The same argument applies
to the shifted path.

If $a'_i\ne a_i$, then the fractional part of $\beta^i x$
belongs to $[1/2,\vartheta)$. Hence $|z_i|\ge1-B$ and
$|z'_i|\le B$. Otherwise $z'_i=z_i$.
Since $B>1/2$, in both cases
\[
|z'_i|\le\frac{B}{1-B}|z_i|,\qquad 0\le i\le N.
\]
Each nonzero $e'_j$ is an integer of modulus at least one.
Consequently,
\[
k'\le\sum_{j=0}^{N-1}|e'_j|
\le(P+Q)\sum_{i=0}^N|z'_i|
\le\frac{(P+Q)B}{1-B}\sum_{i=0}^N|z_i|.
\]
Applying the second estimate with $a=1$, $s=0$ and $u=N$
gives the asserted bound for $k'$.
\end{proof}

For $y=(y_0,\ldots,y_{N-1})\in\R^N$ we put
\[
\Phi_N(y)=\sum_{j=0}^{N-1}\dist(y_j,\Z)^2.
\]
Under ordinary rounding, $|z_j|=\dist(\beta^j x,\Z)$.
The following estimate relates the number of nonzero errors
to the sum of the squared distances of the phases to the integers.

\begin{lemma}
Let $N\ge1$ be an integer, $x\in\R$ and $k=k_N(x)$.
Under ordinary rounding,
\begin{equation}\label{eq:phase}
\Phi_N\bigl((\beta^j x)_{j=0}^{N-1}\bigr)
=\sum_{j=0}^{N-1}|z_j|^2\ge\frac{k-1}{2(P+Q)^2}.
\end{equation}
\end{lemma}

\begin{proof}
Since $e_j=Qz_j-Pz_{j+1}$ is an integer,
\[
1\le|e_j|\le(P+Q)\max\{|z_j|,|z_{j+1}|\}
\qquad(0\le j<N,\ e_j\ne0).
\]
The same inequality holds with primes.

Under ordinary rounding, each nonzero error at a step
$0\le j<N-1$ therefore gives an index $i\in\{j,j+1\}$
such that $|z_i|\ge1/(P+Q)$. Each index can occur for at most
two such steps. Since only the last step involves $z_N$,
which is absent from $\Phi_N$, we obtain
\[
k-1\le2\sum_{i=0}^{N-1}\ind_{\{|z_i|\ge1/(P+Q)\}}
\le2(P+Q)^2\sum_{i=0}^{N-1}|z_i|^2.
\]
This proves \eqref{eq:phase}.
\end{proof}

Since $\sin^2(\pi y)\ge4\dist(y,\Z)^2$ for every $y\in\R$
and $1-u\le e^{-u}$ for $u\ge0$, it follows from
\eqref{eq:phase} that
\[
W_N(x)\le\exp\left(-4t\sum_{j=0}^{N-1}|z_j|^2\right)
\le\exp\left(-\frac{2t(k_N(x)-1)}{(P+Q)^2}\right).
\]
For a related Fourier estimate in terms of sums of squared
distances to the integers in a more general self-similar setting,
see Varj\'u and Yu \cite[Theorem~1.5]{VY}.

\stage{The sum over terminal integers}

For the Erd\H os--Kahane argument at a fixed ratio see
\cite[Proposition~2.3]{MS}. In the present setting, estimating
separately the contribution from each choice of $k$ error
positions among $n$ steps would introduce a factor $\binom nk$.
When $k/n$ is small, this factor can outweigh the decay in the preceding pointwise estimate.

We use ordinary rounding. For integers $n\ge1$, $0\le k\le n$
and $h\in\Z$, we put
\[
M_n(h,k)=\sup_{\mathcal X}\sum_{x\in\mathcal X}W_n(x),
\]
where the supremum is taken over all finite sets
$\mathcal X\subset\R$ satisfying the following conditions.
\begin{enumerate}
\item[(i)] $a_0(x)=h$ for every $x\in\mathcal X$.

\item[(ii)] $k_n(x)=k$ for every $x\in\mathcal X$.

\item[(iii)] The map $x\mapsto a_n(x)$ is injective on
$\mathcal X$.
\end{enumerate}
We allow $\mathcal X=\varnothing$ and impose no restriction
on $|x|$. Since $a_0(x)=h$ implies $h-1/2\le x<h+1/2$,
only finitely many terminal integers are possible for fixed
$n$ and $h$.

For the frequency band $\mathcal B_n$, we put
\[
\mathcal A=\{[x]:x\in\R,\ 1\le|x|<\beta\},\qquad
k_{\min}(n)=\min_{1\le|x|\le\beta}k_n(x).
\]
Since $1<\beta<2$, we have
$\mathcal A\subseteq\{-2,-1,1,2\}$.
In particular, the number of possible starting integers is
bounded independently of $n$.

\begin{lemma}\label{lem:band}
For every integer $n\ge1$,
\[
\int_{\mathcal B_n}|\widehat\mu(\xi)|^2\,d\xi
\le\frac1\beta\sum_{h\in\mathcal A}\sum_{k=k_{\min}(n)}^n M_n(h,k).
\]
\end{lemma}

\begin{proof}
For $h\in\mathcal A$, $k\in\{k_{\min}(n),\ldots,n\}$ and
$l\in\Z$, we put
\[
\mathcal X_{h,k,l}
=\{x\in\R:1\le|x|<\beta,\ a_0(x)=h,\ k_n(x)=k,\ a_n(x)=l\}.
\]
Let
\[
\mathcal L_{h,k}=\{l\in\Z:\mathcal X_{h,k,l}\ne\varnothing\}.
\]
For $\xi\in\mathcal B_n$ and $x=\beta^{1-n}\xi$, we have
$a_n(x)=[\beta\xi]$. Thus
\[
a_n(x)=l\quad\Longleftrightarrow\quad
\xi\in\left[\frac{l-1/2}{\beta},\frac{l+1/2}{\beta}\right).
\]
The sets $\beta^{n-1}\mathcal X_{h,k,l}$ are measurable and
partition $\mathcal B_n$ as $h,k,l$ vary. Each has length at
most $\beta^{-1}$. Since $|\widehat\mu(\xi)|^2\le W_n(x)$,
\[
\int_{\mathcal B_n}|\widehat\mu(\xi)|^2\,d\xi
\le\frac1\beta\sum_{h\in\mathcal A}\sum_{k=k_{\min}(n)}^n
\sum_{l\in\mathcal L_{h,k}}\sup_{x\in\mathcal X_{h,k,l}}W_n(x).
\]

We fix $h\in\mathcal A$ and $k\in\{k_{\min}(n),\ldots,n\}$.
The set $\mathcal L_{h,k}$ is finite.
If it is empty, the corresponding sum is zero.
Otherwise, let $\epsilon>0$ and choose
$x_l\in\mathcal X_{h,k,l}$ for each $l\in\mathcal L_{h,k}$
such that
\[
W_n(x_l)\ge\sup_{x\in\mathcal X_{h,k,l}}W_n(x)
-\frac{\epsilon}{\#\mathcal L_{h,k}}.
\]
The set $\{x_l:l\in\mathcal L_{h,k}\}$ satisfies
conditions (i)--(iii) in the definition of $M_n(h,k)$.
Consequently,
\[
\sum_{l\in\mathcal L_{h,k}}\sup_{x\in\mathcal X_{h,k,l}}W_n(x)
\le\sum_{l\in\mathcal L_{h,k}}W_n(x_l)+\epsilon
\le M_n(h,k)+\epsilon.
\]
Letting $\epsilon\downarrow0$ and summing over $h$ and $k$
proves the assertion. In particular, we do not need to assume that $W_n$ attains
its supremum on any of the nonempty sets $\mathcal X_{h,k,l}$.
\end{proof}

Suppose that $C_2=v^2+(1-v)^2<\lambda$.
For each $\epsilon>0$, the row estimate in
Section~\ref{sec:generalrows} for an auxiliary product has a
factor $e^{\epsilon n}$. For paths with $k$ nonzero errors,
Lemma~\ref{lem:tilt} replaces this factor by $e^{\epsilon k}$
using the entropy estimates of Sections~\ref{sec:tree}
and~\ref{sec:det}. Combining this estimate with
\eqref{eq:reserve}, we obtain in Proposition~\ref{prop:square}
of Section~\ref{sec:square}
\[
M_n(h,k)\le Ce^{-ck}\qquad(n\ge1,\ h\in\Z,\ 0\le k\le n),
\]
where $C,c>0$ depend only on $\lambda$ and $v$.

The arithmetic estimate in Section~\ref{sec:ar} gives
\[
\lim_{n\to\infty}\frac{k_{\min}(n)}{\log n}=\infty.
\]
Together with Lemma~\ref{lem:band}, these two estimates give
\[
\int_{\mathcal B_n}|\widehat\mu(\xi)|^2\,d\xi
\le\frac{C\#\mathcal A}{\beta}
\sum_{k=k_{\min}(n)}^n e^{-ck}
\le\frac{C\#\mathcal A}{\beta(1-e^{-c})}e^{-ck_{\min}(n)}.
\]
The right-hand side is $O_{\lambda,v}(n^{-2})$ as
$n\to\infty$. Corollary~\ref{cor:square} completes the summation
over the frequency bands and applies Plancherel's theorem.
Testing against functions in $C_c^\infty(\R)$ identifies the
$L^2(\R)$ inverse Fourier transform of $\widehat\mu$ with
$\mu$ as a distribution.

\clearpage

\section{A first bound in terms of length}\label{sec:generalrows}

Let $\lambda=P/Q\in(1/2,1)$ be in lowest terms and put
$\beta=Q/P$. We first estimate the sum over terminal integers
without prescribing the number of nonzero errors. When
$C_2<\lambda$, we apply this estimate to an auxiliary weight
to bound $M_n(h,k)$ in Section~\ref{sec:path}. The bound
contains a factor $e^{\xi n}$ for each fixed $\xi>0$.
For the application in Section~\ref{sec:rows}, we allow the
distribution of the digits to vary from one block to the next.

\stage{Row sums}

For $h\in\Z$ and $|\Delta|\le1/2$, we put
\[
I_h^\Delta=[h-1/2+\Delta,h+1/2+\Delta),\qquad I_h=I_h^0.
\]
For an integer $N\ge1$, we define
\[
a_j^\Delta(x)=\lfloor\beta^j x+1/2-\Delta\rfloor,
\qquad 0\le j\le N,\quad x\in\R.
\]
Thus $a_j^\Delta(x)=h$ if and only if $\beta^j x\in I_h^\Delta$.
Ordinary rounding corresponds to $\Delta=0$, and rounding
at threshold $\vartheta$ in Section~\ref{sec:path} corresponds
to $\Delta=\vartheta-1/2$.

For a positive weight $w$ on paths of length $N$, we define the
row sum by
\begin{equation}\label{eq:row}
Z_\Delta(w)=\sup_{h\in\Z}\sum_{l\in\Z}
\sup_{\substack{x\in I_h^\Delta\\ \beta^N x\in I_l^\Delta}}w(x).
\end{equation}
An empty intersection contributes zero. For each $h$, only
finitely many intervals $I_l^\Delta$ meet $\beta^N I_h^\Delta$.
In particular, if $\mathcal X\subset I_h^\Delta$ contains at
most one point for each terminal integer $a_N^\Delta(x)$, then
\[
\sum_{x\in\mathcal X}w(x)\le Z_\Delta(w).
\]

Following Banthia's construction for $\lambda=2/3$
\cite[Section~2, (1)--(3)]{Banthia}, we use a sum of suprema
with single factors at both endpoints of the product.
His five-step transfer argument also uses estimates for
noncentral rows to establish the central row bound
\cite[Proposition~2 and Sections~3--5]{Banthia}.
Here we require a bound uniform in both the starting integer
and the common shift \(\Delta\) of the intervals.

\stage{A Gaussian estimate for a fixed word}

Let $b,n\ge1$ be integers and put $N=bn$. Let $\mathcal I$ be
a finite alphabet. For each $i\in\mathcal I$, let $p_i$ be a
probability distribution on $\{-1,0,1\}^b$ with characteristic
function
\[
g_i(z)=\sum_{d\in\{-1,0,1\}^b}p_i(d)\,
\ee\left(\sum_{r=0}^{b-1}d_r z_r\right),
\qquad z\in\T^b,\quad \T=\R/\Z.
\]
The coordinates within a block may be dependent.
Suppose that $g_i(z)>0$ for every $i\in\mathcal I$ and
$z\in\T^b$. We fix $0\le D<\infty$ such that
\[
|\partial_r\log g_i(z)|\le D
\qquad(i\in\mathcal I,\ 0\le r<b,\ z\in\T^b).
\]
Such a bound exists since the $g_i$ are strictly positive
trigonometric polynomials and $\mathcal I$ is finite.

For $x\in\R$ and an integer $u\ge0$, we put
\[
z(u,x)=(\beta^{u+b-1}x,\ldots,\beta^u x)\pmod 1.
\]
For a word $\omega=(\omega_0,\ldots,\omega_{n-1})\in\mathcal I^n$, we 
define
\[
w_\omega(x)=\prod_{j=0}^{n-1}g_{\omega_j}(z(bj,x)),
\qquad \cost_\omega(x)=-\log w_\omega(x).
\]
We write $Z_\Delta(\omega)=Z_\Delta(w_\omega)$ and
$Z(\omega)=Z_0(\omega)$. The supremum over the starting integer
in \eqref{eq:row} is taken separately for each word.

\begin{lemma}
Fix $\omega\in\mathcal I^n$. Let the blocks
$(D_{bq},\ldots,D_{bq+b-1})$, $0\le q<n$, be independent,
with the $q$th block distributed according to $p_{\omega_{n-1-q}}$.
We put
\[
S_\omega=\sum_{j=0}^{N-1}\lambda^jD_j.
\]
Then for every $|\Delta|\le1/2$,
\begin{equation}\label{eq:gauss}
Z_\Delta(\omega)\le C\beta^N
\E\exp\bigl(-\pi\lambda^2\beta^{2N}S_\omega^2\bigr),
\end{equation}
where $C$ depends only on $\lambda$ and $D$.
The expectation is taken with respect to the signed blocks
for the fixed word $\omega$.
\end{lemma}

\begin{proof}
We put $y=\beta^N x$ and $f(y)=w_\omega(\beta^{-N}y)$.
For $0\le q<n$ and $0\le r<b$, the $r$th coordinate of
$z(b(n-1-q),\beta^{-N}y)$ is $\lambda^{bq+r+1}y$ modulo one.
By independence of the blocks,
\[
f(y)=\prod_{q=0}^{n-1}
g_{\omega_{n-1-q}}\bigl((\lambda^{bq+r+1}y)_{r=0}^{b-1}\bigr)
=\E\ee(\lambda y S_\omega).
\]
The bound on the partial derivatives gives
\[
|(\log f)'(y)|\le D\sum_{j=1}^N\lambda^j
\le\frac{D\lambda}{1-\lambda},\qquad y\in\R.
\]
Since each $I_l^\Delta$ has length one, it follows that
\[
\sup_{y\in I_l^\Delta}f(y)
\le\exp\left(\frac{D\lambda}{1-\lambda}\right)
\int_{I_l^\Delta}f(y)\,dy,\qquad l\in\Z.
\]

We fix $h\in\Z$ and put
\[
J_h=\{l\in\Z:I_l^\Delta\cap\beta^N I_h^\Delta\ne\varnothing\},
\qquad G_h(y)=\exp\left(-\pi\left(\frac{y-\beta^Nh}{\beta^N}\right)^2\right).
\]
For $l\in J_h$ and $y\in I_l^\Delta$ we have
$|y-\beta^Nh|\le\beta^N+1\le2\beta^N$, since
$|\Delta|\le1/2$. Thus $G_h(y)\ge e^{-4\pi}$ throughout
each such interval. Applying the preceding estimate on the full
cells and using the positivity of $f$, we obtain
\[
\sum_{l\in J_h}\sup_{\substack{x\in I_h^\Delta\\
\beta^N x\in I_l^\Delta}}w_\omega(x)
\le C\sum_{l\in J_h}\int_{I_l^\Delta}G_h(y)f(y)\,dy
\le C\int_{\R}G_h(y)f(y)\,dy,
\]
where $C=\exp(4\pi+D\lambda/(1-\lambda))$.

For $s\in\R$, the Fourier transform of the Gaussian gives
\[
\int_{\R}G_h(y)\ee(\lambda ys)\,dy
=\beta^N\exp(-\pi\lambda^2\beta^{2N}s^2)\ee(\lambda\beta^Nhs).
\]
Since $G_h$ is integrable, we may substitute $s=S_\omega$
and interchange expectation and integration. The last factor
has modulus one. Taking absolute values gives
\[
\int_{\R}G_h(y)f(y)\,dy
\le\beta^N\E\exp\bigl(-\pi\lambda^2\beta^{2N}S_\omega^2\bigr).
\]
The right-hand side is independent of $h$. Taking the supremum
over $h\in\Z$ proves \eqref{eq:gauss}.
\end{proof}

\stage{An interval estimate for repeated blocks}

We next estimate the Gaussian expectation when the blocks
are independent and have a common distribution.
The following estimates do not require positivity of the
characteristic function.

We fix an integer $L\ge1$ and a probability distribution $p$
on $\{-1,0,1\}^L$. Let $\mathcal U$ be its support and we put
\[
T(d)=\sum_{j=0}^{L-1}\lambda^j d_j\quad(d\in\mathcal U),
\qquad \rho=\lambda^L,\qquad M_0=\max_{d\in\mathcal U}p(d).
\]
Let $(Y_q)_{q\ge0}$ be independent blocks with common law $p$.
For every integer $m\ge1$, we write
\[
S^{(m)}=\sum_{q=0}^{m-1}\rho^q T(Y_q),\qquad
S^{(\infty)}=\sum_{q=0}^{\infty}\rho^q T(Y_q),\qquad
\nu=\Law(S^{(\infty)}).
\]

\begin{lemma}
For every $\epsilon>0$ there exists a constant $C_\epsilon>0$
such that for every integer $m\ge1$,
\begin{equation}\label{eq:blockmass}
\sup_{|I|=\rho^m}\nu(I)
\le C_\epsilon e^{\epsilon m}\max\{\rho,M_0\}^m
\end{equation}
and
\begin{equation}\label{eq:prefix}
\beta^{Lm}\E\exp\bigl(-\pi\lambda^2\beta^{2Lm}(S^{(m)})^2\bigr)
\le C_\epsilon e^{\epsilon m}\max\{1,M_0/\rho\}^m.
\end{equation}
The supremum in \eqref{eq:blockmass} is over intervals $I\subset\R$.
The constant depends only on $\epsilon,\lambda,L$ and $p$.
\end{lemma}

\begin{proof}
\emph{Exponential separation.}
Let $a\ge1$ be an integer. For distinct
$d,\tilde d\in\{-1,0,1\}^a$, the nonzero polynomial
\[
\sum_{j=0}^{a-1}(d_j-\tilde d_j)X^j
\]
has leading coefficient of modulus at most $2<Q$.
By the rational root test it does not vanish at $P/Q$.
Clearing denominators gives
\[
\left|\sum_{j=0}^{a-1}\lambda^j(d_j-\tilde d_j)\right|
\ge Q^{1-a}.
\]
In particular, distinct blocks give distinct translations.

Let $E=\{T(d):d\in\mathcal U\}$.
For an integer $n\ge1$, let $F(X)=\sum_{j=0}^n c_jX^j$
be a nonzero polynomial with coefficients in $E-E$.
We write each $c_j$ as the difference of two block translations.
Since $\rho=\lambda^L$, expanding $F(\rho)$ gives the difference
of the sums associated with two distinct signed strings of
length $L(n+1)$. It follows that
\[
|F(\rho)|\ge Q^{1-L(n+1)}\ge\rho^{Rn},
\qquad R=\frac{2\log Q}{\log\beta}.
\]
This proves exponential separation for the self-similar system
with contraction ratio $\rho$ and translations in $E$.

\emph{The interval estimate.}
If $\#\mathcal U=1$, then $M_0=1$ and both estimates hold
with $C_\epsilon=1$. Suppose that $\#\mathcal U\ge2$.
In this case \eqref{eq:blockmass} also follows from the ball
estimate at the end of \cite[Theorem~6.2]{Shmerkin}, with an
exponent just below $\min\{1,\log M_0/\log\rho\}$.
We derive the estimate from the finite-order dimension formula. We use the same formula in Section~\ref{sec:length}.

For integers $j\ge0$, let $\mathcal D_j$ be the partition of
$\R$ into the half-open intervals $2^{-j}[l,l+1)$, $l\in\Z$.
For $1<s<\infty$ we put
\[
D_s(\nu)=\liminf_{j\to\infty}
\frac{-\log\sum_{J\in\mathcal D_j}\nu(J)^s}{(s-1)j\log 2}.
\]
By exponential separation and Shmerkin's dimension formula
\cite[Definitions~1.6, 6.1 and Theorem~6.2]{Shmerkin},
\[
D_s(\nu)=\min\left\{1,
\frac{-\log\sum_{d\in\mathcal U}p(d)^s}{(s-1)\log(1/\rho)}\right\}.
\]
Since $\sum_{d\in\mathcal U}p(d)^s\le M_0^{s-1}$, we have
\[
D_s(\nu)\ge\min\left\{1,\frac{\log M_0}{\log\rho}\right\}.
\]

We put $A=\max\{\rho,M_0\}$ and $j_m=\lfloor m\log_2(1/\rho)\rfloor$.
Then $\rho^m\le2^{-j_m}<2\rho^m$. An interval of length $\rho^m$
meets at most two dyadic intervals in $\mathcal D_{j_m}$. Hence
\[
\nu(I)\le 2\max_{J\in\mathcal D_{j_m}}\nu(J)
\le 2\left(\sum_{J\in\mathcal D_{j_m}}\nu(J)^s\right)^{1/s}
\qquad(|I|=\rho^m).
\]
Since $j_m\log 2/m\to\log(1/\rho)$, the definition of $D_s(\nu)$
gives
\[
\limsup_{m\to\infty}
\left(\sum_{J\in\mathcal D_{j_m}}\nu(J)^s\right)^{1/(ms)}
\le\rho^{(1-1/s)D_s(\nu)}\le A^{1-1/s}.
\]
Given $\epsilon>0$, we choose a finite $s>1$ such that
$A^{1-1/s}<e^\epsilon A$. With $p$ and $s$ fixed, this proves
\eqref{eq:blockmass} for all sufficiently large $m$.
Enlarging $C_\epsilon$ covers the remaining values of $m$.

\emph{The finite prefix.}
For $j\in\Z$ put $J_{m,j}=\rho^m[j,j+1)$.
Since the signed digits have modulus at most one,
\[
|S^{(\infty)}-S^{(m)}|
\le\sum_{i=Lm}^{\infty}\lambda^i=\frac{\rho^m}{1-\lambda}.
\]
Let $K=\lceil(1-\lambda)^{-1}\rceil$.
If $S^{(m)}\in J_{m,j}$, then $S^{(\infty)}$ belongs to
one of the intervals $J_{m,l}$ with $j-K\le l\le j+K$.
By \eqref{eq:blockmass},
\[
\Prob(S^{(m)}\in J_{m,j})
\le\sum_{l=j-K}^{j+K}\nu(J_{m,l})
\le(2K+1)C_\epsilon e^{\epsilon m}A^m.
\]
For $j\in\Z$ we put $b_j=\sup_{y\in[j,j+1)}e^{-\pi\lambda^2 y^2}$.
Then
\[
\sum_{j\in\Z}b_j=2\sum_{j=0}^{\infty}e^{-\pi\lambda^2j^2}<\infty.
\]
Since $\beta^{Lm}\rho^m=1$, we obtain
\[
\beta^{Lm}\E\exp\bigl(-\pi\lambda^2\beta^{2Lm}(S^{(m)})^2\bigr)
\le \rho^{-m}\sum_{j\in\Z}b_j\Prob(S^{(m)}\in J_{m,j}).
\]
Substitution of the preceding bound proves \eqref{eq:prefix},
after increasing $C_\epsilon$, since $A/\rho=\max\{1,M_0/\rho\}$.
\end{proof}

If the characteristic function of $p$ is strictly positive,
take $b=L$, $n=m$ and let all letters of $\omega$ correspond
to $p$. Then $S_\omega$ has the same law as $S^{(m)}$.
Combining \eqref{eq:gauss} and \eqref{eq:prefix} gives
\[
Z_\Delta(\omega)\le C_\epsilon e^{\epsilon m}
\max\{1,M_0/\rho\}^m,\qquad m\ge1,\quad |\Delta|\le1/2.
\]
Here $C_\epsilon$ depends only on $\epsilon,\lambda,L$ and $p$.
In particular, if $M_0\le\rho$, the bound is $C_\epsilon e^{\epsilon m}$
for every $\epsilon>0$.

\stage{The estimate for a fixed number of errors}

Let $0<v<1$ and put $t=4v(1-v)$. Suppose that
$C_2=1-t/2<\lambda$ and fix $2(1-\lambda)<t_0<t$.
For $y\in\R$ we put
\[
g(y)=1-t_0\sin^2(\pi y)
=1-\frac{t_0}{2}+\frac{t_0}{4}\bigl(\ee(y)+\ee(-y)\bigr).
\]
Then $g\ge1-t_0>0$, and the corresponding digit law has
its largest atom at zero, of mass $M_0=1-t_0/2<\lambda$.
For each integer $n\ge1$, we put
\[
w(x)=\prod_{j=0}^{n-1}g(\beta^j x),\qquad x\in\R.
\]
The preceding estimate with $L=1$ gives, for every $\xi>0$,
\[
Z_\Delta(w)\le C_\xi e^{\xi n},\qquad n\ge1,\quad |\Delta|\le1/2,
\]
where $C_\xi$ depends only on $\xi,\lambda$ and $t_0$.

\begin{lemma}
Let $n\ge1$ be an integer. For $x\in\R$ let $k=k_n(x)$
be the number of nonzero errors under ordinary rounding.
Then
\begin{equation}\label{eq:reserve}
W_n(x)\le e^{-c_*(k-1)}\prod_{j=0}^{n-1}g(\beta^j x),
\qquad c_*=\frac{2(t-t_0)}{(P+Q)^2}>0.
\end{equation}
Consequently, for every $\xi>0$, every $h\in\Z$ and every
integer $0\le k\le n$,
\[
M_n(h,k)\le C_\xi\exp\bigl(\xi n-c_*(k-1)\bigr),
\]
with the same constant $C_\xi$ as in the row estimate for $w$.
\end{lemma}

\begin{proof}
For $0\le u\le1$ we have
\[
\frac{1-tu}{1-t_0u}
=1-\frac{(t-t_0)u}{1-t_0u}
\le1-(t-t_0)u\le e^{-(t-t_0)u}.
\]
Applying this inequality to each factor of $W_n(x)$ gives
\[
W_n(x)\le w(x)\exp\left(-(t-t_0)
\sum_{j=0}^{n-1}\sin^2(\pi\beta^j x)\right).
\]
Since $\sin^2(\pi y)\ge4\dist(y,\Z)^2$ for $y\in\R$,
\eqref{eq:phase} gives
\[
\sum_{j=0}^{n-1}\sin^2(\pi\beta^j x)
\ge4\sum_{j=0}^{n-1}|z_j(x)|^2
\ge\frac{2(k-1)}{(P+Q)^2}.
\]
This proves \eqref{eq:reserve}.

For any family $\mathcal X$ in the definition of $M_n(h,k)$,
all points lie in $I_h$ and their terminal integers are distinct.
By \eqref{eq:reserve} and \eqref{eq:row},
\[
\sum_{x\in\mathcal X}W_n(x)
\le e^{-c_*(k-1)}\sum_{x\in\mathcal X}w(x)
\le e^{-c_*(k-1)}Z_0(w).
\]
Taking the supremum over $\mathcal X$ and applying the row
estimate with $\Delta=0$ proves the assertion.
\end{proof}

\begin{remark}
For fixed $0<\alpha\le1$ and $k\ge\alpha n$, taking
$\xi=c_*\alpha/2$ gives
\[
M_n(h,k)\le C_\xi e^{c_*}e^{-c_*k/2}.
\]
If $k=o(n)$, then $\xi n-c_*(k-1)\to\infty$ for every
fixed $\xi>0$, and the row estimate gives no control of
$C_\xi$ as $\xi\downarrow0$.
\end{remark}

\stage{Row sums and entropy}

For a probability distribution $p=(p_i)_{i\in\mathcal J}$
on a finite set $\mathcal J$, we write
\[
\HH(p)=-\sum_{i\in\mathcal J}p_i\log p_i,
\qquad 0\log0=0.
\]
We use natural logarithms. For finite-valued random variables $U,V$,
$\HH(U)$ denotes the entropy of the law of $U$, and
\[
\HH(U\mid V)=\sum_{v\in\supp\Law(V)}\Prob(V=v)\,
\HH(\Law(U\mid V=v)).
\]
We shall use the chain rule
$\HH(U,V)=\HH(V)+\HH(U\mid V)$.

For real numbers $(t_i)_{i\in\mathcal J}$ we have
\[
\HH(p)\le\sum_{i\in\mathcal J}p_i t_i
+\log\sum_{i\in\mathcal J}e^{-t_i}.
\]
Indeed, let $\mathcal J_+=\{i\in\mathcal J:p_i>0\}$.
By Jensen's inequality,
\[
\HH(p)-\sum_{i\in\mathcal J}p_i t_i
=\sum_{i\in\mathcal J_+}p_i\log\frac{e^{-t_i}}{p_i}
\le\log\sum_{i\in\mathcal J_+}e^{-t_i}
\le\log\sum_{i\in\mathcal J}e^{-t_i}.
\]
Equality holds when $p_i=e^{-t_i}/\sum_{j\in\mathcal J}e^{-t_j}$
for every $i\in\mathcal J$.

We fix an integer $N\ge1$, a shift $|\Delta|\le1/2$ and $h\in\Z$.
We write $a_j=a_j^\Delta(x)$ for $0\le j\le N$ and put
\[
e_j=Pa_{j+1}-Qa_j,\qquad 0\le j<N.
\]
For $x\in I_h^\Delta$ the initial integer is $a_0=h$.
Thus the error sequence determines all the rounded integers
by the recurrence
\[
a_{j+1}=\frac{Qa_j+e_j}{P},\qquad 0\le j<N.
\]

Let $\mathcal X\subset I_h^\Delta$ be a nonempty finite set
with distinct terminal integers. For a positive weight $w$,
we put $\cost(x)=-\log w(x)$ and give $x$ the distribution
\[
\Prob(x=y)=\frac{w(y)}{\sum_{z\in\mathcal X}w(z)},
\qquad y\in\mathcal X.
\]
The error sequence determines the terminal integer and hence
the point of $\mathcal X$. The equality case above gives
\[
\log\sum_{y\in\mathcal X}w(y)
=\HH(e_0,\ldots,e_{N-1})-\E\cost(x).
\]
If we drop the assumption of distinct terminal integers,
two points $x_1,x_2\in I_h^\Delta$ may have
$a_N^\Delta(x_1)=a_N^\Delta(x_2)$
but different error sequences.
We next bound the number of distinct error sequences
for each terminal integer.

\begin{note}\label{note:entropy}
For each $l\in\Z$, at most $N+1$ distinct error sequences
occur on $I_h^\Delta\cap\beta^{-N}I_l^\Delta$.
Indeed, both endpoint integers are fixed, and for $1\le j<N$
the function $a_j^\Delta(x)$ is nondecreasing and changes
at most once, since the range of $\beta^j x$ has length
at most $\beta^{j-N}<1$.

Let $x$ have finite support in $I_h^\Delta$ and let
$\mathcal U$ be the set of error sequences on its support.
For $u\in\mathcal U$, let $p_u$ be its probability and
$w_u$ the maximum weight among the points of the support
with error sequence $u$. Since $a_0=h$ is fixed, each $u$
determines its terminal integer. Hence
\[
\sum_{u\in\mathcal U}w_u
\le(N+1)\sum_{l\in\Z}
\sup_{\substack{y\in I_h^\Delta\\
\beta^N y\in I_l^\Delta}}w(y)
\le(N+1)Z_\Delta(w).
\]
Applying the preceding entropy inequality with $t_u=-\log w_u$
and using $\sum_{u\in\mathcal U}p_u t_u\le\E\cost(x)$ gives
\begin{equation}\label{eq:word}
\HH(e_0,\ldots,e_{N-1})
\le\E\cost(x)+\log Z_\Delta(w)+\log(N+1).
\end{equation}
\end{note}

Lemma~\ref{lem:det} bounds
$\HH(e_0,\ldots,e_{N-1})-\E\cost(x)$ in terms of the number of
nonzero errors for the weights and path distributions considered
there. Its proof uses the arithmetic estimates of
Sections~\ref{sec:ar} and~\ref{sec:tree}.

\clearpage

\section{Lower bounds for the number of nonzero errors}\label{sec:ar}

Let $\lambda=P/Q\in(1/2,1)$, where $P$ and $Q$ are relatively
prime positive integers, and put $\beta=Q/P$. In particular,
$2\le P<Q<2P$. We fix $B$ as in Section~\ref{sec:path} and an
integer $H$ such that
\[
\frac12<B<\frac{Q}{P+Q},\qquad H>1+2\log_P\beta.
\]
Here $H$ denotes a scale factor, distinct from the digit entropy
$H(v)$. We keep $H$ fixed throughout this section and
Section~\ref{sec:tree}.

We use both rounding conventions of Section~\ref{sec:path}.
For $x\in\R$ and $\vartheta\in[1/2,B]$, we put
$\Delta=\vartheta-1/2$ and write
\[
a_j=a_j^\Delta(x)=[\beta^j x]_\vartheta
=\lfloor\beta^j x+1-\vartheta\rfloor,\qquad j\ge0.
\]
The threshold is fixed along each path. We omit the primes and put
\[
z_j=\beta^j x-a_j,\qquad
e_j=e_j(x,\vartheta)=Pa_{j+1}-Qa_j=Qz_j-Pz_{j+1},
\qquad j\ge0.
\]
In particular, $|z_j|\le B$ and $|e_j|\le(P+Q)B<Q$ for every
integer $j\ge0$.

If all steps in $[m,m+N)$ are exact, where $m\ge0$ and $N\ge1$
are integers, then
\[
P^N a_{m+N}=Q^N a_m,\qquad P^N\mid a_m.
\]
The divisibility follows from $\gcd(P,Q)=1$.
For related congruences in rational base expansions, see
Akiyama, Frougny and Sakarovitch \cite[Lemmas~5--6]{AFS}.
Gao and Yip \cite{GY}
use the same divisibility argument for the nearest-integer
recurrence. For the shifted intervals of Section~\ref{sec:generalrows}, we 
take $\xi=-x$, $\alpha=\beta$ and $\eta=1/2-\vartheta$
in their notation. With this choice, their rounded integer
is $-a_j$ even when $\beta^j x\in\vartheta+\Z$.
Their hypothesis $(p-q)|\eta|<1$ becomes
$(Q-P)(\vartheta-1/2)<1$.
We did not need this condition in the divisibility
argument above. The exact recurrence was enough.

The following lemma can be deduced from Evertse's estimate
for sums with no vanishing subsum \cite[Theorem~2]{Evertse},
in the form given by Bugeaud and Evertse
\cite[Proposition~2.1]{BE}.
We give a direct proof using the Subspace Theorem to
explain how the positions of the nonzero errors enter
the argument.
For a similar use of gaps between exponents in sparse
integer-base expansions, see Bugeaud
\cite[proof of Theorem~1.1, pp.~319--320]{BugeaudDigits}.

\begin{lemma}\label{lem:annuli}
Let $P,Q,\beta,B$ and $H$ be as above.
For every $0<c_1<c_2<\infty$ and every integer $K\ge1$,
there exists an integer $m_0\ge1$ such that
\[
\sum_{j=m}^{Hm-1}\ind_{\{e_j(x,\vartheta)\ne0\}}\ge K
\]
for every integer $m\ge m_0$, every $x\in\R$ with
$c_1\le|x|\le c_2$ and every $\vartheta\in[1/2,B]$.
The integer $m_0$ depends only on $P,Q,B,H,c_1,c_2$ and $K$.
\end{lemma}

\begin{proof}
We suppose that the conclusion fails for some fixed $c_1,c_2$ and
$K$. Then for a sequence of integers $m\to\infty$ there are
$x\in\R$ and $\vartheta\in[1/2,B]$ such that $c_1\le|x|\le c_2$
and fewer than $K$ nonzero errors occur on $[m,Hm)$.
Both $x$ and $\vartheta$ may depend on $m$.

\emph{The integer relation.}
We put
\[
N=(H-1)m,\qquad A=a_m,\qquad f_j=e_{m+j}\quad(0\le j<N).
\]
Iterating $Pa_{m+j+1}=Qa_{m+j}+f_j$ gives
\begin{equation}\label{eq:arith}
P^N a_{Hm}=Q^N A+\sum_{j=0}^{N-1}f_jP^jQ^{N-1-j}.
\end{equation}
Since $|A-\beta^m x|\le B$, we have
\[
c_1\beta^m-B\le |A|\le c_2\beta^m+B.
\]
In particular, $|A|\to\infty$. By the choice of $H$,
\[
\beta^m=P^{N\log_P\beta/(H-1)},\qquad
\frac{\log_P\beta}{H-1}<\frac12.
\]
Thus $1\le |A|\le P^{N/2}$ for all sufficiently large $m$.
The $f_j$ cannot all vanish, since otherwise
\eqref{eq:arith} would imply $P^N\mid A$. This already gives a contradiction when $K=1$.

\emph{Grouping the nonzero errors.}
Let $0\le j_1<\cdots<j_r<N$ be the indices of the nonzero
$f_j$. Since $1\le r<K$ and $f_j\in\Z\cap(-Q,Q)$,
we may pass to a subsequence on which $r$ and
$(f_{j_s})_{s=1}^r$ are fixed. Passing to a further
subsequence, we may assume that each gap $j_{s+1}-j_s$,
$1\le s<r$, is constant or tends to infinity.

We divide the ordered list into groups at the gaps tending
to infinity. Let $u_i$ and $v_i$ be the first and last
indices of the $i$th group, $1\le i\le\ell$.
Within each group, the relative positions of the nonzero
errors are fixed, and $u_{i+1}-v_i\to\infty$ for
$1\le i<\ell$.
The contribution of the $i$th group to \eqref{eq:arith} is
\[
U_i=\sum_{j=u_i}^{v_i}f_jP^jQ^{N-1-j}
=\gamma_i P^{u_i}Q^{N-1-v_i},
\qquad \gamma_i=\sum_{j=u_i}^{v_i}f_jP^{j-u_i}Q^{v_i-j}.
\]
The integer $\gamma_i$ is independent of $m$ along the subsequence.
Moreover,
\[
\gamma_i\equiv f_{v_i}P^{v_i-u_i}\pmod Q.
\]
Since $0<|f_{v_i}|<Q$ and $P$ is relatively prime to $Q$,
we have $\gamma_i\ne0$.

We put $Z=Q^N A$ and $\mathbf y=(Z,U_1,\ldots,U_\ell)$.
Then \eqref{eq:arith} becomes
\[
Z+\sum_{i=1}^{\ell}U_i=P^N a_{Hm}.
\]
We shall also use the identities
\[
\frac{U_i}{Q^N}=b_i\lambda^{u_i},\qquad
b_i=\gamma_i Q^{-1-(v_i-u_i)},\qquad 1\le i\le\ell,
\]
where the $b_i$ are fixed nonzero rational numbers.

\emph{Application of the Subspace Theorem.}
Let $\mathcal S$ consist of the infinite place of $\mathbb Q$
and the primes dividing $PQ$. At a prime $p$ we normalize
the absolute value by $|p|_p=p^{-1}$.
For $\mathbf X=(X_0,\ldots,X_\ell)$, take
\[
L_{w,i}(\mathbf X)=X_i
\qquad(w\in\mathcal S,\ 1\le i\le\ell)
\]
and
\[
L_{w,0}(\mathbf X)=
\begin{cases}
X_0,& w=\infty\ \text{or}\ w=p\ \text{with}\ p\mid Q,\\
\displaystyle\sum_{i=0}^{\ell}X_i,
& w=p\ \text{with}\ p\mid P.
\end{cases}
\]
At each place the $\ell+1$ forms are linearly independent
over $\mathbb Q$.

By Schlickewei's Subspace Theorem
\cite[Theorem~2.3]{Bilu}, for every fixed $\epsilon>0$,
the nonzero vectors $\mathbf X\in\Z^{\ell+1}$ satisfying
\[
\prod_{w\in\mathcal S}\prod_{i=0}^{\ell}
|L_{w,i}(\mathbf X)|_w<\|\mathbf X\|_\infty^{-\epsilon},
\qquad \|\mathbf X\|_\infty=\max_{0\le i\le\ell}|X_i|,
\]
lie in finitely many proper rational subspaces of
$\mathbb Q^{\ell+1}$.

For $i=0$, \eqref{eq:arith} gives
\[
\prod_{w\in\mathcal S}|L_{w,0}(\mathbf y)|_w
=Q^N|A|\prod_{p\mid Q}|Q^N A|_p
\prod_{p\mid P}|P^N a_{Hm}|_p
\le |A|P^{-N}\le P^{-N/2}.
\]
The products indexed by $p$ run over prime divisors of the
indicated integers.
For $1\le i\le\ell$, the powers of $P$ and $Q$ in $U_i$
cancel in the product over $\mathcal S$, so
\[
\prod_{w\in\mathcal S}|L_{w,i}(\mathbf y)|_w
=|\gamma_i|\prod_{p\mid PQ}|\gamma_i|_p\le |\gamma_i|.
\]
Since $|U_i|/Q^N\le |b_i|$ and $|A|\to\infty$, for all
sufficiently large $m$ we have
\[
\|\mathbf y\|_\infty=Q^N|A|\le Q^NP^{N/2}\le(PQ)^N.
\]
Taking $\epsilon=\log P/(4\log(PQ))$, we obtain for all
sufficiently large $m$
\[
\prod_{w\in\mathcal S}\prod_{i=0}^{\ell}|L_{w,i}(\mathbf y)|_w
\le P^{-N/2}\prod_{i=1}^{\ell}|\gamma_i|
<P^{-N/4}\le\|\mathbf y\|_\infty^{-\epsilon}.
\]

It follows that one proper rational subspace contains
$\mathbf y$ for infinitely many $m$. Hence there exist fixed
rational numbers $d_0,\ldots,d_\ell$, not all zero, such that
\[
d_0Z+\sum_{i=1}^{\ell}d_iU_i=0
\]
along a further subsequence. Dividing by $Q^N$ gives
\[
d_0A+\sum_{i=1}^{\ell}d_i b_i\lambda^{u_i}=0.
\]
The sum has modulus at most $\sum_{i=1}^{\ell}|d_i b_i|$.
Since $|A|\to\infty$, we have $d_0=0$.
Let $i_0$ be the least index with $d_{i_0}\ne0$.
Dividing by $\lambda^{u_{i_0}}$ gives
\[
d_{i_0}b_{i_0}
+\sum_{i=i_0+1}^{\ell}d_i b_i\lambda^{u_i-u_{i_0}}=0.
\]
For every $i>i_0$ we have $u_i-u_{i_0}\to\infty$.
Letting $m\to\infty$ gives $d_{i_0}b_{i_0}=0$, a contradiction.
\end{proof}

\stage{The minimum number of errors}

For $0<c_1<c_2<\infty$ and an integer $n\ge1$, we put
\[
\kappa_n(c_1,c_2)=
\min_{\substack{c_1\le|x|\le c_2\\1/2\le\vartheta\le B}}
\sum_{j=0}^{n-1}\ind_{\{e_j(x,\vartheta)\ne0\}}.
\]
The threshold may vary between paths but is fixed along each path.

\begin{corollary}
For every $0<c_1<c_2<\infty$,
\[
\lim_{n\to\infty}\frac{\kappa_n(c_1,c_2)}{\log n}=\infty.
\]
\end{corollary}

\begin{proof}
We fix an integer $K\ge1$. Let $m_0$ be given by
Lemma~\ref{lem:annuli} and put $j_0=\lceil\log_H m_0\rceil$.
For each integer $j_0\le j<\lfloor\log_H n\rfloor$,
the interval $[H^j,H^{j+1})$ is contained in $[0,n)$ and
contains at least $K$ nonzero errors on every admissible path.
These intervals are disjoint. Hence
\[
\kappa_n(c_1,c_2)\ge K\max\{0,\lfloor\log_H n\rfloor-j_0\}.
\]
Dividing by $\log n$ and taking the lower limit gives
\[
\liminf_{n\to\infty}\frac{\kappa_n(c_1,c_2)}{\log n}
\ge\frac{K}{\log H}.
\]
Since $H$ is fixed and $K$ is arbitrary, the assertion follows.
\end{proof}

For ordinary rounding, the minimum in Section~\ref{sec:path}
therefore satisfies
\[
k_{\min}(n)=\min_{1\le|x|\le\beta}k_n(x)
\ge\kappa_n(1,\beta),\qquad
\lim_{n\to\infty}\frac{k_{\min}(n)}{\log n}=\infty.
\]
This is the estimate used in Corollary~\ref{cor:square}.
The same conclusion holds for the minimum over
$1\le x\le\beta^{N_0}$ for each fixed integer $N_0\ge1$,
as required in Section~\ref{sec:counts}.
\begin{remark}
Let $0<v<1$ and $\mu=\mu_{\lambda,v}$. For every $A>0$,
\[
|\widehat\mu(\xi)|=o\bigl((\log|\xi|)^{-A}\bigr)
\qquad(|\xi|\to\infty).
\]
Indeed, for $\xi\in\mathcal B_n$, the Fourier product in
Section~\ref{sec:path} and \eqref{eq:phase} give
\[
(\log|\xi|)^A|\widehat\mu(\xi)|
\le(n\log\beta)^A
\exp\left(-\frac{4v(1-v)(k_{\min}(n)-1)}{(P+Q)^2}\right).
\]
The right-hand side tends to zero since
$k_{\min}(n)/\log n\to\infty$.

For $v=1/2$, this gives the decay asked for by Sahlsten
\cite[Problem~2]{Sahlsten} for rational $\lambda\in(1/2,1)$.
For the earlier logarithmic decay estimates of Kershner
and Dai, see \cite[Theorem~3]{Sahlsten}.
Dai's argument \cite[Proposition~2.5 and Lemma~2.10]{Dai}
also uses divisibility to identify factors whose moduli
are bounded away from one.

Our bound for $\widehat\mu$ does not by itself establish
positive Fourier dimension for $\mu$.
\end{remark}

\begin{remark}[Fourier decay of a convolution factor]
Shmerkin \cite[proof of Theorem~9.1]{Shmerkin} uses power
decay of the Fourier transform of a suitable convolution factor.
To see how this applies to $\mu=\mu_{\lambda,v}$, we fix
$v\in(0,1)$ and $1<r<\infty$ with $H_r>\log(1/\lambda)$.
For each integer $m\ge2$, separating the digits whose indices
are multiples of $m$ gives
\[
\mu=\mu_{\lambda^m,v}*\nu_m,\qquad
\nu_m=\Law\left(\sum_{q=0}^{\infty}\lambda^{mq}
\sum_{j=1}^{m-1}\lambda^j X_{mq+j}\right).
\]
The measure $\nu_m$ is self-similar with contraction ratio
$\lambda^m$. Its blocks have the form $(0,u)$ with
$u\in\{0,1\}^{m-1}$, so the exponential separation argument
in Section~\ref{sec:generalrows} applies with $L=m$.
Since the initial zero is fixed, the block probabilities satisfy
\[
\sum_{u\in\{0,1\}^{m-1}}p_u^r
=\bigl(v^r+(1-v)^r\bigr)^{m-1}=C_r^{m-1}.
\]
Shmerkin's dimension formula \cite[Theorem~6.2]{Shmerkin} gives
\[
D_r(\nu_m)=\min\left\{1,\frac{m-1}{m}
\frac{H_r}{\log(1/\lambda)}\right\}.
\]
Thus $D_r(\nu_m)=1$ for all sufficiently large $m$.

By Shmerkin and Solomyak \cite[Theorem~4.4]{SS}, if
$\mu_{\lambda^m,v}$ has positive Fourier dimension for one
such $m$, then $\mu$ has an $L^r(\R)$ density.
We prove Theorem~\ref{thm:main} without this additional hypothesis.
\end{remark}

In Section~\ref{sec:tree} we apply Lemma~\ref{lem:annuli}
to paths starting at residuals $z_i$ with
$(1-B)/\beta\le |z_i|\le B$. In Sections~\ref{sec:cover}
and~\ref{sec:mask} we apply the same lemma to differences
of phases.

\clearpage

\section{Arithmetic and entropy bounds for error sequences}\label{sec:tree}
We fix an integer $n\ge1$ and a threshold $\vartheta\in[1/2,B]$.
With the notation of Section~\ref{sec:ar}, we put
\[
J=\{0\le i<n:e_i\ne0\},\qquad k=\#J.
\]
For $a\in\Z\setminus\{0\}$ we define
\[
\nu_P(a)=\max\{d\in\Z_{\ge0}:P^d\mid a\},
\qquad \nu_P(0)=\infty.
\]
We also define the depth at step $i$ by
\[
d_i=\min\{\nu_P(a_i),n-i\},\qquad 0\le i<n,
\]
and write $D_i=d_i$ for $i\in J$.

Given $n$ and $a_0$, the list of pairs $(D_i,e_i)$,
ordered by increasing $i\in J$, uniquely determines the
rounded path $(a_j)_{j=0}^n$ without recording the indices
in $J$.

Indeed, suppose that $a_u$ is known and that $i$ is the
least index in $J$ with $i\ge u$. Since all steps in
$[u,i)$ are exact,
\[
P^{i-u}a_i=Q^{i-u}a_u.
\]
By coprimality and the definition of the depths,
\[
\nu_P(a_u)=i-u+\nu_P(a_i),\qquad d_u=i-u+D_i.
\]
These identities also hold when $a_u=0$.
Thus the next pair $(D_i,e_i)$ determines
\[
i=u+d_u-D_i,\qquad a_i=\beta^{i-u}a_u,\qquad
a_{i+1}=\frac{Qa_i+e_i}{P}.
\]
Starting with $u=0$, we apply these identities successively,
taking $u=i+1$ after each nonzero error. Once the list is
exhausted, all remaining steps are exact.

\stage{Error counts and separation}
\begin{lemma}\label{lem:early}
For every integer $K\ge1$ there exists an integer
$m_0\ge1$ such that, for every $i\in J$ and every
integer $m\ge m_0$ with $Hm\le D_i$, the interval
$[i+m,i+Hm)$ contains at least $K$ nonzero errors.
The integer $m_0$ depends only on $P,Q,B,H$ and $K$.
\end{lemma}
\begin{proof}
For any admissible $m$, we have $D_i\ge Hm\ge1$.
The numbers $\beta^u a_i$ are integers for every
integer $0\le u\le D_i$.
Since $e_i\ne0$ and $\beta a_i$ is an integer,
$[\beta z_i]_\vartheta\ne0$, so $(1-B)/\beta\le |z_i|\le B$.
The path starting at $z_i$ has rounded integers $a_{i+u}-\beta^u a_i$ through time $D_i$, with the same
errors as the original path on these steps. Then we apply Lemma~\ref{lem:annuli}.
\end{proof}

The next lemma gives a lower bound for the distance between
two indices in $J$ in terms of their depths.

\begin{lemma}\label{lem:separate}
Let $0\le i<j<n$ be integers such that
$e_i\ne0$ and $e_j\ne0$.
Then
\[
j-i\ge c_4\min\{D_i,D_j\},
\qquad c_4=\frac{\log P}{\log(2Q)},
\]
where
\[
D_k=\min\{\nu_P(a_k),n-k\},\qquad k\in\{i,j\}.
\]
\end{lemma}

\begin{proof}
We put $r=\min\{D_i,D_j\}$. If $r=0$, the conclusion is
immediate. Assume that $r\ge1$.
With $h=j-i$ we have
\[
U=P^h a_j-Q^h a_i=\sum_{u=0}^{h-1} e_{i+u} P^u Q^{h-1-u}.
\]
Both $a_i$ and $a_j$ are divisible by $P^r$, so $P^r\mid U$.
If $v$ is the last index $u$ with nonzero coefficient, then
$U/Q^{h-1-v}\equiv e_{i+v}P^v\pmod Q$, which is nonzero.
Since $U=Q^h z_i-P^h z_j$, we have
$P^r\le |U|\le 2B Q^h$.
Since $h\ge1$ and $B<1$, we have $2BQ^h\le(2Q)^h$. Taking logarithms gives the desired bound with
$c_4=\log P/\log(2Q)$. All divisibilities use powers
of the entire base $P$.
\end{proof}

\stage{A tail estimate for the depths}

To estimate the entropy of the list $(D_i,e_i)_{i\in J}$,
we first bound the contribution of large depths to the
average of $\log(2+D_i)$ over $i\in J$.

The proof combines Lemmas~\ref{lem:early} and~\ref{lem:separate}
with a randomly translated dyadic grid.
For a related use of such grids, see Nazarov, Treil and
Volberg \cite[Section~9.1]{NTV}.

\begin{proposition}\label{prop:tight}
Let $\lambda=P/Q\in(1/2,1)$, where $P$ and $Q$ are
coprime positive integers, and put $\beta=Q/P$.
Fix $1/2<B<Q/(P+Q)$.

For $x\in\R$, $n\ge1$ an integer and
$\vartheta\in[1/2,B]$, we put
\[
a_j=\lfloor\beta^j x+1-\vartheta\rfloor
\quad (0\le j\le n),
\qquad
e_j=P a_{j+1}-Q a_j
\quad (0\le j<n).
\]
Let
\[
J=\{0\le j<n:e_j\ne0\},
\qquad k=\#J,
\]
and put
\[
D_i=\min\{\nu_P(a_i),n-i\},
\qquad i\in J.
\]
Then
\[
\lim_{R\to\infty}
\sup_{\substack{x\in\R,\ n\in\mathbb N\\
1/2\le\vartheta\le B,\ k\ge1}}
\frac{1}{k}
\sum_{\substack{i\in J\\D_i\ge R}}
\log(2+D_i)=0.
\]
\end{proposition}

\begin{proof}
We fix an integer $K\ge1$ and let $m_0=m_0(P,Q,B,H,K)$ be as in
Lemma~\ref{lem:early}. For each integer $r\ge1$, we put
\[
f_r(a)=\min\{K,\#(J\cap[a,a+r))\}\quad(a\in\Z),\qquad
S_r=\frac1r\sum_{a\in\Z}f_r(a)\le k.
\]
Grouping the terms by residue class modulo $r$ gives the average
over the $r$ integer translates of the grid of mesh $r$.
Splitting $[a-r,a+r)$ at $a$ gives
\[
2r(S_r-S_{2r})
=\sum_{a\in\Z}\bigl(f_r(a-r)+f_r(a)-f_{2r}(a-r)\bigr).
\]
Each summand is nonnegative and equals $K$ if both halves
contain at least $K$ points of $J$.

For an integer $m\ge m_0$, we put $r=2H^2m$ and
$J_r=\{i\in J:D_i\ge r\}$. If $i\in J_r$ and
$a\in[i+Hm,i+2Hm)\cap\Z$, then
\[
[i+m,i+Hm)\subseteq[a-r,a),\qquad
[i+2Hm,i+r)\subseteq[a,a+r).
\]
By Lemma~\ref{lem:early} applied at $m$ and $2Hm$, the summand
at $a$ equals $K$. Each $i\in J_r$ gives $Hm$ choices of $a$.
For fixed $a$, the possible $i$ lie in $(a-2Hm,a-Hm]$ and are
at least $c_4r$ apart by Lemma~\ref{lem:separate}. Hence
\[
\#J_r\le\frac{2r}{KHm}\left(1+\frac{Hm}{c_4r}\right)(S_r-S_{2r})
=\frac{4H+2/c_4}{K}(S_r-S_{2r}).
\]

We put $r_0=2H^2m_0$. If $D_i\ge R\ge r_0^2$, then
$i$ belongs to at least $\log_2(D_i/r_0)\ge\frac14\log_2(2+D_i)$
of the sets $J_{2^u r_0}$, $u\ge0$. Summing the preceding bound
over these scales and telescoping, we obtain
\[
\frac{1}{4\log 2}\sum_{\substack{i\in J\\D_i\ge R}}\log(2+D_i)
\le\sum_{u=0}^\infty\#J_{2^u r_0}
\le\frac{4H+2/c_4}{K}S_{r_0}
\le\frac{4H+2/c_4}{K}k.
\]
The bound is uniform in $x,n,\vartheta$. Letting $R\to\infty$
and then $K\to\infty$ proves the claim.
\end{proof}
\stage{Counting lists with blanks}

We write $V=(V_s)_{s=1}^k$ for the list $(D_i,e_i)_{i\in J}$ in
increasing order of $i$. For an integer $R\ge1$, we form $U_R$ by
replacing each pair with $D_i\le R$ by a blank, retaining all $k$
positions. For shifted rounding we write $U'_R$.

Let $T_R$ be the supremum of
$k^{-1}\sum_{i\in J:D_i>R}\log(2+D_i)$ over the paths in
Proposition~\ref{prop:tight} with $k\ge1$. By that proposition,
$T_R\to0$ as $R\to\infty$. Each $T_R$ is finite since
$T_R\le\log(2+M)+T_M$ for integers $M>R$.

We write $\ast$ for a blank and put $w(\ast)=1$ and
$w(d,e)=(2+d)^{-2}$ for $d,e\in\Z$ with $d>R$ and
$0<|e|<Q$. The sum of the weights of the possible entries
is at most
\[
1+2(Q-1)\sum_{d=R+1}^\infty(2+d)^{-2}
\le 1+\frac{2(Q-1)}{R+2}=:W_R.
\]
Let $\mathcal U_R(k)$ be the set of all lists $U_R$ of length $k$,
allowing $x,n,\vartheta$ to vary. Each list has product weight at
least $e^{-2kT_R}$ by the definition of $T_R$. Hence
\[
\#\mathcal U_R(k)\le e^{2kT_R}
\sum_{u\in\mathcal U_R(k)}\prod_{s=1}^k w(u_s)
\le e^{2kT_R}W_R^k=e^{k\sigma(R)},
\]
where $\sigma(R)=2T_R+\log W_R\to0$ as $R\to\infty$.
Thus $\HH(U_R)\le k\sigma(R)$ for any random path with fixed $k$.

\stage{Entropy of the full list}

For the entropy inequalities used here and below, see Cover and
Thomas \cite[Chapter~2]{CT}. For fixed $k\ge1$, we choose $S$ uniformly
from $\{1,\ldots,k\}$ independently of the path. We put $(D,e)=V_S$
and $Y_R=(U_R)_S$. By the entropy inequality of
Section~\ref{sec:generalrows} with the weights $w$,
\[
\HH(Y_R)\le\log W_R+2\E[\ind_{\{D>R\}}\log(2+D)]\le\sigma(R),
\]
where the last inequality follows by averaging over $S$ for each
path. Since the pairs with $D>R$ retain their probabilities in
$Y_R$, their contribution to $\HH(D,e)$ is at most $\sigma(R)$.

A blank in $Y_1$ represents at most $4(Q-1)$ pairs, since
$D\in\{0,1\}$ and $0<|e|<Q$. Thus the chain rule gives
$\HH(D,e)\le\sigma(1)+\log(4(Q-1))=:C$.
For fixed $a_0,n,k$, the list $V$ determines the error sequence.
By subadditivity and concavity of entropy,
\begin{equation}\label{eq:linear}
\HH(e_0,\ldots,e_{n-1})\le\HH(V)
\le\sum_{s=1}^k\HH(V_s)\le k\HH(D,e)\le Ck.
\end{equation}
Here $C$ depends only on $P,Q,B$. For $k=0$ both lists are empty
and the error sequence has entropy zero.

\subsection{Decomposition of path entropy}\label{sec:predict}

Let $x$ be a random variable with finite support. Suppose that
$a_0$, $n$ and $k$ are fixed, with $k\ge0$.
For each $j<n$ let $h_j$ be the entropy of $e_j$ under the conditional
law given the realized past $e_0,\ldots,e_{j-1}$. Thus $h_j$ is a
function of that past and
\[
\HH_n:=\HH(e_0,\ldots,e_{n-1})=\sum_{j<n}\E h_j.
\]
The initial integer and the preceding errors determine $a_j$, and hence $d_j$, before $e_j$ is revealed. For an integer $R\ge1$, we estimate the number of indices
$j$ with $d_j\le R$ and the contribution to the entropy
from the indices with $d_j>R$.

\begin{lemma}\label{lem:eligible}
Let $x$ be a random variable with finite support.
Suppose that $a_0$, $n$ and
\[
k=\#\{0\le j<n:e_j\ne0\}
\]
are fixed. For $0\le j<n$, we put
\[
d_j=\min\{\nu_P(a_j),n-j\},
\]
and let $h_j$ denote the entropy of the conditional
distribution of $e_j$ given the observed values of
$e_0,\ldots,e_{j-1}$.

For every integer $R\ge1$, the following assertions hold.
\begin{itemize}
\item[(i)] For every realization of $x$,
\[
\#\{0\le j<n:d_j\le R\}\le (R+1)(k+1).
\]

\item[(ii)] With $\sigma(R)=2T_R+\log W_R$, we have
\begin{equation}\label{eq:rareent}
\sum_{j=0}^{n-1}
\E\bigl[\ind_{\{d_j>R\}}h_j\bigr]
\le \sigma(R)k,
\qquad
\lim_{R\to\infty}\sigma(R)=0.
\end{equation}
\end{itemize}
\end{lemma}

\begin{proof}
If $e_j=0$, then $d_{j+1}=d_j-1$, where we set $d_n=0$.
Thus each interval of consecutive indices with $e_j=0$
contains at most $R$ indices $j$ satisfying $d_j\le R$.

There are at most $k+1$ maximal such intervals and
$k$ nonzero steps, so the count in (i) is at most
$R(k+1)+k\le(R+1)(k+1)$.

For $k=0$ the entropy assertion is immediate. 
For $k>0$, we use the list $U_R$ just constructed, including all blank
entries.

Suppose $d_j>R$ and let
\[
r=\#\{0\le i<j:e_i\ne0\}.
\]
Since $d_{i+1}<d_i$ whenever $e_i=0$, we have
\begin{equation}\label{eq:recover-error}
e_j=
\begin{cases}
e, & \text{if } U_R \text{ has } (d_j,e)
\text{ in position } r+1,\\
0, & \text{otherwise}.
\end{cases}
\end{equation}

Thus, conditioning on $U_R$ eliminates the conditional entropy
of $e_j$ whenever $d_j>R$ and cannot increase it on average
for any fixed past. By the chain rule,
\[
\sum_{j=0}^{n-1}\E\bigl[\ind_{\{d_j>R\}}h_j\bigr]
\le \HH_n-\HH(e_0,\ldots,e_{n-1}\mid U_R)
\le \HH(U_R)
\le \sigma(R)k.
\]
This proves \eqref{eq:rareent}.
\end{proof}

\begin{corollary}\label{cor:code}
We fix $a_0\in\Z$, integers $n\ge1$ and $0\le k\le n$,
and $\vartheta\in[1/2,B]$.
For $0\le j<n$, put
\[
e_j(x)=P[\beta^{j+1}x]_\vartheta
-Q[\beta^j x]_\vartheta.
\]
Let
\[
\mathcal X=
\left\{x\in\R:
[x]_\vartheta=a_0,\quad
\#\{0\le j<n:e_j(x)\ne0\}=k
\right\}.
\]
We write $U_R(x)$ for the list associated with $x$
and the fixed threshold $\vartheta$.
Then the following assertions hold.
\begin{itemize}
\item There exists a constant $C>0$, independent of
$a_0$, $n$, $k$ and $\vartheta$, such that
\[
\#\{(e_0(x),\ldots,e_{n-1}(x)):x\in\mathcal X\}
\le e^{Ck}.
\]

\item For every integer $R\ge1$,
\[
\#\{U_R(x):x\in\mathcal X\}
\le e^{\sigma(R)k},
\]
where
\[
\sigma(R)=2T_R+\log W_R,
\qquad
\lim_{R\to\infty}\sigma(R)=0.
\]
\end{itemize}
\end{corollary}

\begin{proof}
Let
\[
M=\#\{(e_0(x),\ldots,e_{n-1}(x)):x\in\mathcal X\}.
\]
If $M=0$, both assertions are immediate.
Otherwise, we choose one $x\in\mathcal X$ for each distinct
error sequence and assign probability $1/M$ to each
of the chosen points. By \eqref{eq:linear},
\[
\log M=\HH(e_0,\ldots,e_{n-1})\le Ck.
\]
Hence $M\le e^{Ck}$.

The second assertion follows from the preceding estimate
for the number of distinct lists of length $k$.
\end{proof}

\stage{Reading the list in the tie example}
Return to the ordinary path $4,6,9,14,20$ in Section~\ref{sec:path}.
We first use the full list $(0,1),(1,-2)$. We start at $4$ with
four steps available and depth two. The first recorded depth is
zero, so we take two exact steps to $6$ and then $9$. The error
$1$ takes us to $14$. The depth at $14$ is one, so error
$-2$ follows immediately and takes us to $20$.

Now we take $R=1$ and start again with $U_1$, which consists of two blanks. At $4$ the depth
is two, so the first blank tells us that $e_0=0$. We keep that
blank. 
At $6$ we have $d_1=1\le R$, so \eqref{eq:recover-error}
does not apply.
On this path
we observe $e_1=0$, so the first blank is still in place at $9$.
Only when we observe $e_2=1$ do we move to the second blank.
For the last step, starting at $14$, we have $d_3=1\le R$.

\newpage

\section{Replacing the length by the number of errors}\label{sec:det}

When the number $k$ of nonzero errors is small compared
with the length $N$ of the path, the factor $e^{\xi N}$
in the row estimate is too large for our purposes.
The decay obtained earlier depends on $k-1$.
We therefore seek an entropy estimate with an error term
of the form
\[
\epsilon k+C_{\epsilon,L}
\]
in place of a term proportional to $N$.
We shall use this estimate both for $r=2$ and for $1<r<2$.

For a related problem concerning sums of random variables,
OpenAI \cite[Definition~3.1 and Lemma~3.2]{OAEntropy}
estimates the loss of entropy when a finitely supported
probability measure is discretized. The estimate involves the size of a sumset and the amount
of mass that can be paired at each scale. The choice of
pairs is based on an argument of Varj\'u
\cite[Proposition~21]{Varju}.

For independent finitely supported random variables $X$ and $Y$,
we use the entropy inequality of \cite[(1.9) and Lemma~2.1]{Tao}
\[
\HH(X+Y)\ge\max\{\HH(X),\HH(Y)\}.
\]
We shall determine at which steps this inequality allows
us to recover most of the entropy of the individual paths.

We fix a positive integer $L$ and let
\[
F_L\colon\T^L\to[0,\infty)
\]
be a $C^2$ function with $F_L(0)=0$.
For every positive integer $N$ divisible by $L$, we put
\[
S_L(x)=
\sum_{\ell=0}^{N/L-1}
F_L\bigl(
\beta^{\ell L}x,\,
\beta^{\ell L+1}x,\,
\ldots,\,
\beta^{(\ell+1)L-1}x
\bigr),
\]
where each argument of $F_L$ is taken modulo one.
If the phases are to be read in reverse order within
each group, we reverse the order of the arguments
in the definition of $F_L$.

For $r=2$ we take $L=1$.
For $1<r<2$ we shall verify the hypothesis of the
following lemma for larger values of $L$.

\begin{lemma}
\label{lem:det}
Let $L$ and $F_L$ be as above. Suppose that
\begin{enumerate}
\item[(i)] For every $\xi>0$, there exists a constant
$C_{\xi,L}>0$ such that
\[
Z_\Delta(e^{-S_L})\le C_{\xi,L}e^{\xi N}
\]
for every positive integer $N$ divisible by $L$ and
every $\Delta\in[0,B-1/2]$.

\item[(ii)] $N$ is a positive integer divisible by $L$,
and $x$ is a real random variable with finite support.
Under ordinary rounding, we put
\[
a_j=\lfloor\beta^j x+1/2\rfloor
\quad (0\le j\le N),
\qquad
e_j=P a_{j+1}-Q a_j
\quad (0\le j<N).
\]

\item[(iii)] Both $a_0$ and
\[
k=\#\{0\le j<N:e_j\ne0\}
\]
are constant on the support of $x$.
\end{enumerate}
Then for every $\epsilon>0$,
\begin{equation}\label{eq:det}
\HH(e_0,\ldots,e_{N-1})
\le \E S_L(x)+\epsilon k+C_{\epsilon,L},
\end{equation}
where $C_{\epsilon,L}$ may depend on $F_L$ but is
independent of $N$, $a_0$, $k$ and the distribution of $x$.
\end{lemma}

\begin{proof}
We write $e=(e_0,\ldots,e_{N-1})$. All indices of steps,
rows and groups are integers. Let $\mu$ be the law of $x$ and
let $\mathcal X$ be its finite support. Thus, for example,
\[
\E S_L(x)
=\int_{\R}S_L(t)\,d\mu(t)
=\sum_{t\in\mathcal X}\mu(\{t\})
\sum_{\ell=0}^{N/L-1}
F_L\bigl((\beta^{\ell L+q}t)_{q=0}^{L-1}\bigr).
\]
By (iii) and \eqref{eq:linear},
\[
\HH(e)\le Ck.
\]
Since $S_L\ge0$, this suffices when $k$ is bounded.

Suppose that $k\to\infty$ and $k/N\ge c$ for some $c>0$.
By (ii) and (iii), we may apply \eqref{eq:word} with ordinary
rounding and weight $e^{-S_L}$. By (i) with $\Delta=0$,
\[
\HH(e)\le \E S_L(x)+\xi N+\log C_{\xi,L}+\log(N+1).
\]
For each fixed $\xi>0$, it follows that
\[
\limsup\frac{\HH(e)-\E S_L(x)}{k}\le\frac{\xi}{c}.
\]
Letting $\xi\downarrow0$ gives an upper bound of zero.

It remains to consider sequences for which
\[
k\to\infty,\qquad k/N\to0.
\]
For each fixed $\xi>0$ we now have $\xi N/k\to\infty$,
and (i) gives no control of $C_{\xi,L}$ as $\xi\downarrow0$.

\stage{The sparse case in three steps}
We add many paths so that the term $\xi N$ occurs only once.
How much entropy can we retain when we add their errors?

Next we fix a large integer $R$ and mark the steps of depth at most $R$.
The starting integer and the past errors tell us whether to mark
the next step. Under ordinary rounding, Lemma~\ref{lem:eligible}
gives at most $(R+1)(k+1)$ marks, and the unmarked steps contribute
at most $\sigma(R)k$ to the entropy of $e$. 
After changing the
threshold we mark the steps anew, using the shifted depths $d'_j$.

Now we take $m$ independent rows. Each starts at a random position in
a path and continues with a fresh copy if needed. We choose $m$
so that $mk/N\to\delta$ for a small fixed $\delta>0$. Then a mark
in one row seldom coincides with a mark in another. When just
one row is marked, conditional independence lets us retain that
row's contribution to the entropy of the sum.

Between restarts, the sum of the unrounded progressions is itself
a geometric progression. We can therefore apply (i) on intervals
of total length $N$. After division by $mk$, the term $\xi N$
tends to $\xi/\delta$. Figure~\ref{fig:det-outline} summarizes
the argument.

Kittle and Kogler \cite[Theorem 1.3, p.~4]{KKentropy}
bound entropy loss under addition by variance across scales. They explain
how this strengthens the pair estimate of \cite[Lemma 3.2]{OAEntropy},
with improved dependence on the number of summands. Here the number $m$ of rows grows as $k/N\to0$.

\par\medskip
\noindent\begin{minipage}{\linewidth}
\centering
\begin{tikzpicture}[
font=\small, >=stealth,
box/.style={draw,align=center,inner sep=5pt},
flow/.style={->,semithick}]
\node[box] (start) at (0,0)
{Choose a common threshold $\vartheta$ and independent offsets.\\[2pt]
$m=\lfloor\delta N/k\rfloor,\qquad
mk/N\to\delta,\qquad \HH(e)\le H'+O(\log(k+2))$};
\node[box] (sum) at (0,-1.65)
{$\mathcal E$ is the sum of the conditional entropies of the retained\\
error sums on the intervals, averaged over the offsets.};
\node[box,text width=6.35cm,minimum height=1.85cm] (lo) at (-3.65,-3.85)
{\textbf{Lower bound}\\[3pt]
Condition on the past of each row.\\
Count times when exactly one row\\
has depth at most $R$.};
\node[box,text width=6.35cm,minimum height=1.85cm] (hi) at (3.65,-3.85)
{\textbf{Upper bound}\\[3pt]
Apply (i) on each interval.\\
Estimate the sum of the costs\\
and the entropy of the carries.};
\node[box] (compare) at (0,-6.25)
{Combine the bounds and divide by $mk$. Let $k\to\infty$ with $k/N\to0$.\\[5pt]
$\displaystyle
\limsup\frac{\HH(e)-\E S_L(x)}{k}
\le C\bigl(\sigma(R)+L(R+1)\delta\bigr)
+C_L\delta\log^3(1/\delta)+\frac{\xi}{\delta}.$};
\node[box] (endp) at (0,-8.32)
{Let $\xi\downarrow0$, then $\delta\downarrow0$, and finally $R\to\infty$.\\[4pt]
$\displaystyle\limsup\frac{\HH(e)-\E S_L(x)}{k}\le0.$};
\draw[flow] (start)--(sum);
\draw[flow] (sum.south) -- ++(0,-.32) -| (lo.north);
\draw[flow] (sum.south) -- ++(0,-.32) -| (hi.north);
\draw[flow] (lo.south)--(lo.south |- compare.north);
\draw[flow] (hi.south)--(hi.south |- compare.north);
\draw[flow] (compare)--(endp);
\end{tikzpicture}

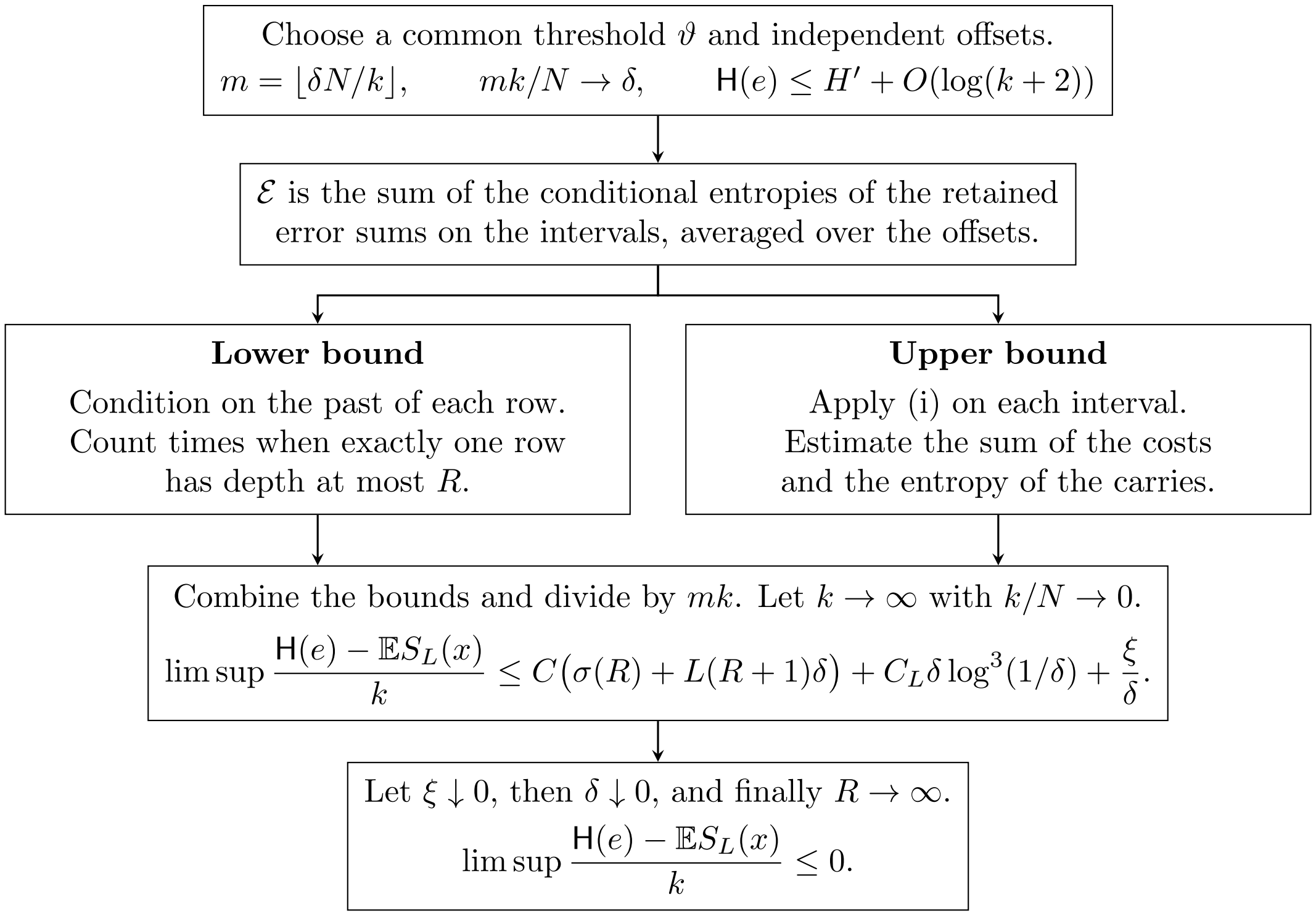
\captionof{figure}{The sparse case of Lemma~\ref{lem:det}.
Here $H'=\HH(e'\mid a'_0,k')$ for rounding with threshold
$\vartheta$.}
\label{fig:det-outline}
\end{minipage}
\par\medskip

\stage{A common rounding threshold}
We use the same threshold $\vartheta\in[1/2,B]$ for every
copy and for the sum. Changing the threshold leaves $S_L(x)$
unchanged.

We fix $l\in\Z$ with $\mathcal X\cap\beta^{-N}I_l\ne\varnothing$
and choose a reference point $x_*$ in this intersection.
We choose an integer $d_*\ge1$ with $\beta^{-d_*}<1/4$.
For $j\le N-d_*$, if $a_j$ varies on $\beta^{-N}I_l$,
then $|z_j(x_*)|\ge1/4$.
By \eqref{eq:res}, only $O(k+1)$ indices can change, including
the last $d_*$ indices. Each $a_j$ changes at most once as $x$
increases across this interval, giving $O(k+1)$ error sequences.

For $x\in\mathcal X$ and $\vartheta\in[1/2,B]$, we put
\[
a'_j=[\beta^j x]_\vartheta,\qquad
z'_j=\beta^j x-a'_j,\qquad
e'_j=Pa'_{j+1}-Qa'_j,\qquad
k'=\#\{0\le j<N:e'_j\ne0\}.
\]
We fix $\delta>0$ small enough that $\delta^2<1-B-\lambda/2$.
This is possible since $B<1/(1+\lambda)$.
If $e_j=0$, then $|z_j|\le\lambda/2$. Hence, for every
$\vartheta\in[1/2,B]$,
$\dist(\beta^j x,\vartheta+\Z)>\delta^2$ and $a'_j=a_j$.
Thus the sets
$\{0\le j\le N:\dist(\beta^j x,\vartheta+\Z)\le\delta^2\}$
and $\{0\le j\le N:a'_j\ne a_j\}$ are both contained in
$\{0\le j<N:e_j\ne0\}\cup\{N\}$.
For each fixed path and index $j$, the set of thresholds
$\vartheta\in[1/2,B]$ satisfying
$\dist(\beta^j x,\vartheta+\Z)\le\delta^2$
has length at most $2\delta^2$.
Averaging over $\vartheta\in[1/2,B]$ and the law of $x$,
choose one threshold $\vartheta$ such that
\[
\E\sum_{j=0}^{N}
\ind_{\{\dist(\beta^j x,\vartheta+\Z)\le\delta^2\}}
\le C\delta^2(k+1).
\]
If $e_j=0$ but $e'_j\ne0$, then $a'_{j+1}\ne a_{j+1}$.
Since at most $k+1$ rounded integers can change, we obtain
$k'\le k+(k+1)=2k+1$.

We put $e'=(e'_0,\ldots,e'_{N-1})$, $J'=(a'_0,k')$ and
$H'=\HH(e'\mid J')$. The chain rule gives
\[
\HH(e)\le\HH(J')+H'+\HH(e\mid J',e').
\]
There are at most two choices for $a'_0$, hence at most $2(2k+2)$
for $J'$. Given $J'$ and $e'$ we know the primed terminal, leaving at
most two ordinary terminals with $O(k+1)$ strings each. Thus each of
the two extra terms costs $O(\log(k+2))$. For the upper bound apply
\eqref{eq:linear} conditionally at each $J'$. We obtain
\[
\HH(e)-O(\log(k+2))\le H'\le C(k+1).
\]

\stage{The experiment and the information at a cut}
We put $m=\lfloor\delta N/k\rfloor$, which is positive for
all sufficiently large $N$ in the case under consideration.
For $1\le i\le m$, let $x_i^{(1)},x_i^{(2)}$ have law $\mu$,
and let $U_i$ be uniform on
\[
\mathcal U=\{qL:0\le q<N/L,\ q\in\Z\}.
\]
All $3m$ variables are independent. We write $U=(U_1,\ldots,U_m)$.
For $0\le u<N$ define
\[
j_i(u)=(u+U_i)\bmod N,\qquad
x_i(u)=
\begin{cases}
x_i^{(1)},&0\le u<N-U_i,\\
x_i^{(2)},&N-U_i\le u<N.
\end{cases}
\]
For fixed offsets $U=v=(v_1,\ldots,v_m)\in\mathcal U^m$,
list the distinct cut times in increasing order:
\[
\{t_0,\ldots,t_{p(v)}\}
=\{0,N\}\cup\{N-v_i:1\le i\le m\},
\qquad 0=t_0<\cdots<t_{p(v)}=N.
\]
There are $p(v)\le m+1$ intervals $[t_\nu,t_{\nu+1})$,
$0\le\nu<p(v)$, each of length divisible by $L$.

For example, take $N=12$, $L=2$ and two rows with offsets $4,8$.
Here $A,B,C,D$ denote four independent copies.

\par\medskip
\noindent\begin{minipage}{\linewidth}
\centering
\begin{tikzpicture}[x=.97cm,y=.83cm,font=\small,>=stealth]
\node[anchor=east] at (-.18,3.4) {Global time $u$};
\node[anchor=east] at (-.18,2.4) {Row 1 ($U_1=4$)};
\node[anchor=east] at (-.18,1.2) {Row 2 ($U_2=8$)};
\node[anchor=east] at (-.18,0) {Error sum};
\foreach \u in {0,...,11}{
\node at (\u+.5,3.4) {$\u$};
\pgfmathtruncatemacro{\ja}{mod(\u+4,12)}
\pgfmathtruncatemacro{\jb}{mod(\u+8,12)}
\ifnum\u<8
\node at (\u+.5,2.4) {$A_{\ja}$};
\else
\node at (\u+.5,2.4) {$B_{\ja}$};
\fi
\ifnum\u<4
\node at (\u+.5,1.2) {$C_{\jb}$};
\else
\node at (\u+.5,1.2) {$D_{\jb}$};
\fi
}
\foreach \y in {1.2,2.4}{
\draw (0,\y-.45) rectangle (12,\y+.45);
\foreach \t in {2,6,10}
\draw[thin,black!45] (\t,\y-.45)--(\t,\y+.45);
}
\foreach \t in {4,8}
\draw[densely dashed] (\t,-.38)--(\t,3.8);
\draw[very thick] (8,1.95)--(8,2.85);
\draw[very thick] (4,.75)--(4,1.65);
\foreach \u in {0,1,2,4,5,6,8,9,10}
\fill (\u+.5,0) circle[radius=1.65pt];
\foreach \u in {3,7,11}
\node at (\u+.5,0) {$\times$};
\end{tikzpicture}
\captionof{figure}{Two rows with $N=12$ and $L=2$.
The subscript gives the local index in the indicated copy.
Row 2 restarts at $u=4$ and row 1 at $u=8$.
A dot marks a retained sum and a cross an omitted sum.}
\label{fig:det-offsets}
\end{minipage}
\par\medskip

At $u=4$ in Figure~\ref{fig:det-offsets}, we condition on
$J'_A,J'_D$ and $(e'_{A,j})_{j=0}^{7}$. This includes $e'_{A,7}$
even though the sum at $u=3$ was omitted. Copy $D$ has no past.

Fix $U=v$. For $1\le i\le m$ and $a\le u<b$ in the
interval $[a,b)=[t_\nu,t_{\nu+1})$, we use the subscript $i$
for quantities evaluated at $x_i(a)=x_i(u)$. We put
\[
\mathcal P_a=
\bigl(J'_i,(e'_{i,j})_{0\le j<j_i(a)}\bigr)_{i=1}^{m},
\qquad
W_u=\sum_{i=1}^{m}e'_{i,j_i(u)}.
\]
We write $\HH_v$ for entropy under the conditional law given $U=v$.
We estimate
\[
\mathcal E=
\frac{1}{(N/L)^m}
\sum_{v\in\mathcal U^m}
\sum_{\nu=0}^{p(v)-1}
\HH_v\bigl((W_u)_{t_\nu\le u<t_{\nu+1}-1}
\mid\mathcal P_{t_\nu}\bigr).
\]
In particular, $W_{b-1}$ is omitted on each interval $[a,b)$.
An empty sequence has entropy zero. For fixed $v$ the chain rule gives
\[
\HH_v\bigl((W_u)_{a\le u<b-1}\mid\mathcal P_a\bigr)
=\sum_{u=a}^{b-2}
\HH_v\bigl(W_u\mid\mathcal P_a,(W_t)_{a\le t<u}\bigr),
\]
where an empty sum is zero.

\stage{A lower bound from the individual pasts}
For $a\le u<b-1$, condition further on the past errors of
each active copy. These determine $(W_t)_{a\le t<u}$, so the
conditional entropy of $W_u$ cannot increase on average.

For the active copy in row $i$, we write
\[
d'_{i,j}=\min\{\nu_P(a'_{i,j}),N-j\}.
\]
The past of each copy, together with its $J'$, determines
$d'_{i,j_i(u)}$. Since we condition on each row separately,
the current errors are conditionally independent. If exactly
one row $i$ satisfies $d'_{i,j_i(u)}\le R$, conditioning further
on all the other current errors makes the sum a translate
of the error in row $i$. Thus the conditional entropy of the
sum is at least that of the error in row $i$.

We first sum over all times $u$, including the last time
in each interval. For fixed $u$,
the offset in row $i$ makes $j_i(u)$ uniform on one residue
class modulo $L$. The two copies have the same law and are
independent of the offset. Applying Lemma~\ref{lem:eligible}
conditionally on $J'$ and using $k'\le2k+1$, we obtain
\[
\Prob\{d'_{i,j_i(u)}\le R\}
\le \frac{L(R+1)(2k+2)}{N}.
\]
By the union bound, the probability that some other row has
depth at most $R$ is at most $CL(R+1)\delta$. By independence,
we lose at most this fraction of row $i$'s expected contribution
at indices of depth at most $R$.

For each fixed offset, the suffix of the first copy and the
prefix of the second cover all local indices exactly once.
At each index we condition on the full past of the corresponding
copy and its $J'$. The chain rule therefore gives a total
expected contribution of $H'$ per row before any omissions.
By \eqref{eq:rareent} applied conditionally on $J'$, the indices
of depth greater than $R$ contribute at most
$\sigma(R)\E k'\le C\sigma(R)(k+1)$ per row.
Finally, we omit at most $m+1$ times. At each such time we
counted at most one row, whose error has entropy at most
$\log(2Q+1)$. Since $H'\le C(k+1)$, we conclude that
\[
\mathcal E\ge mH'-Cm(k+1)\big(\sigma(R)+L(R+1)\delta\big)-C(m+1).
\]

\stage{An upper bound from one path on each interval}
For $0\le u<N$, we put
\[
y_u=\sum_{i=1}^{m}\beta^{j_i(u)}x_i(u),\qquad
b_u=[y_u]_\vartheta,\qquad
c_u=\left[\sum_{i=1}^{m}z'_{i,j_i(u)}\right]_\vartheta.
\]
Then $b_u=\sum_{i=1}^{m}a'_{i,j_i(u)}+c_u$.
For $[a,b)=[t_\nu,t_{\nu+1})$, $0\le\nu<p(v)$, and
$a\le u<b-1$, we have
\[
P b_{u+1}-Q b_u
=\sum_{i=1}^{m}e'_{i,j_i(u)}+P c_{u+1}-Q c_u.
\]
Condition also on $(c_u)_{u=a}^{b-1}$. Together with
$\mathcal P_a$, these carries determine $b_a$. The identity above
then recovers $(W_u)_{a\le u<b-1}$ from the rounded path.

No row restarts inside $[a,b)$. For $s=b-a$, extend the path
to $\beta^s y_a$ using the same copies, even if a row restarts
at $b$. Recovering $W_{b-1}$ would require the carry at this
extra endpoint, which explains the omission.
For $t\in\R$ put
\[
S_L(t;[0,s))=
\sum_{\ell=0}^{s/L-1}
F_L\bigl((\beta^{\ell L+q}t)_{q=0}^{L-1}\bigr).
\]
Since $L\mid s$ and $\Delta=\vartheta-1/2\in[0,B-1/2]$,
(i) with parameter $\xi/2$ gives
\[
\log Z_\Delta\bigl(e^{-S_L(\cdot;[0,s))}\bigr)+\log(s+1)
\le \tfrac12\xi s+\log C_{\xi/2,L}+\log(s+1)
\le \xi s+C'_{\xi,L}.
\]
Apply \eqref{eq:word} conditionally on $\mathcal P_a$ and the carries.
The starting integer $b_a$ is then fixed, and no fixed error count
is required. Writing $W^*=(W_u)_{a\le u<b-1}$ and
$c^*=(c_u)_{a\le u<b}$, we obtain by the chain rule
\[
\begin{aligned}
\HH_v(W^*\mid\mathcal P_a)
&\le \HH_v(c^*\mid\mathcal P_a)
+\HH_v(W^*\mid\mathcal P_a,c^*)\\
&\le \HH_v(c^*\mid\mathcal P_a)
+\E[S_L(y_a;[0,s))\mid U=v]+\xi s+C'_{\xi,L}.
\end{aligned}
\]

For the sequence $y=(y_u)_{u=0}^{N-1}$, we put
\[
S_L(y;[0,N))=
\sum_{\ell=0}^{N/L-1}F_L\bigl((y_{\ell L+q})_{q=0}^{L-1}\bigr).
\]
For $U=v$ all cuts are multiples of $L$. Hence
\[
\sum_{\nu=0}^{p(v)-1}
\sum_{\ell=t_\nu/L}^{t_{\nu+1}/L-1}
F_L\bigl((y_{\ell L+q})_{q=0}^{L-1}\bigr)
=S_L(y;[0,N)).
\]
By subadditivity,
\[
\sum_{\nu=0}^{p(v)-1}
\HH_v\bigl((c_u)_{t_\nu\le u<t_{\nu+1}}
\mid\mathcal P_{t_\nu}\bigr)
\le \sum_{\nu=0}^{p(v)-1}\sum_{u=t_\nu}^{t_{\nu+1}-1}\HH_v(c_u)
=\sum_{u=0}^{N-1}\HH_v(c_u).
\]
Average over $v\in\mathcal U^m$ and use
$\HH(c_u\mid U)\le\HH(c_u)$. Since
$\sum_{\nu=0}^{p(v)-1}(t_{\nu+1}-t_\nu)=N$, we obtain
\[
\mathcal E\le\sum_{u=0}^{N-1}\HH(c_u)+\E S_L(y;[0,N))
+\xi N+C'_{\xi,L}(m+1).
\]
Conditioning on the carries may destroy independence between rows. We estimate the cost and the entropy of the carries under the original law, in which the rows are independent.

\stage{Adding the costs}
We regard $F_L$ as a periodic function on $\R^L$.
For $v,w\in\R^L$, we apply the fundamental theorem of calculus
twice to $(s,t)\mapsto F_L(sv+tw)$ on $[0,1]^2$.
Since $F_L(0)=0$,
\[
\begin{aligned}
&F_L(v+w)-F_L(v)-F_L(w)\\
&\qquad=\int_0^1\!\int_0^1
\sum_{p=1}^{L}\sum_{q=1}^{L}
v_p w_q\,\partial_p\partial_q F_L(sv+tw)\,dt\,ds .
\end{aligned}
\]
Thus, with $\|v\|_1=\sum_{p=1}^{L}|v_p|$,
\[
|F_L(v+w)-F_L(v)-F_L(w)|\le C_L\|v\|_1\|w\|_1.
\]
For $1\le i\le m$ and $0\le\ell<N/L$, we put
\[
v_{i,\ell}=\bigl(z'_{i,j_i(\ell L+q)}\bigr)_{q=0}^{L-1}.
\]
No copy changes within a group. By periodicity and the preceding
inequality applied successively to the rows,
\[
\begin{aligned}
S_L(y;[0,N))
&\le \sum_{\ell=0}^{N/L-1}\sum_{i=1}^{m}F_L(v_{i,\ell})\\
&\quad+C_L\sum_{\ell=0}^{N/L-1}
\sum_{1\le i<i'\le m}\|v_{i,\ell}\|_1\|v_{i',\ell}\|_1 .
\end{aligned}
\]
For each fixed $\ell$, each row samples a uniform local group.
By \eqref{eq:res} and $k'\le2k+1$,
\[
\E\|v_{i,\ell}\|_1
=\frac{L}{N}\sum_{j=0}^{N-1}\E|z'_j|
\le \frac{CL(k+1)}{N}.
\]
Note that different rows are independent. Thus the expectation of the
second term is at most
\[
C_L\frac NL\binom{m}{2}
\left(\frac{L(k+1)}{N}\right)^2\le C'_L\delta^2 N.
\]
Since both copies in each row have law $\mu$ and the offsets
preserve whole groups,
\[
\sum_{\ell=0}^{N/L-1}\sum_{i=1}^{m}\E F_L(v_{i,\ell})
=m\E S_L(x).
\]
Consequently,
\[
\E S_L(y;[0,N))\le m\E S_L(x)+C'_L\delta^2 N.
\]

\stage{Bounds for the carries}
Each residual lies in $[\vartheta-1,\vartheta)$. We put
$w=\lceil4\log(1/\delta)/\log\beta\rceil$.

Fix $0\le u<N$. Let $A_u$ consist of the rows $1\le i\le m$
for which $j_i(u)+w\ge N$ or $e'_{i,j}\ne0$ for some
$j_i(u)\le j<\min\{j_i(u)+w,N\}$.
We put
\[
J=\# A_u,\qquad
T=\sum_{\substack{1\le i\le m\\ i\notin A_u}}|z'_{i,j_i(u)}|,
\qquad
V=\sum_{i=1}^{m}
\ind_{\{\dist(z'_{i,j_i(u)},\vartheta+\Z)\le\delta^2\}}.
\]
Averaging over the paths and offsets gives
\[
\E[J(J-1)]\le C_L\delta^2 w^2,\qquad
\E T\le C_L\delta\lambda^w,\qquad \E V\le C_L\delta^3.
\]
Each row samples a uniform index in one residue class modulo
$L$. This costs at most a factor $L$ compared with sampling
all indices. 
For each path, the number of indices $0\le j<N$ such that
$j+w\ge N$ or $e'_\ell\ne0$ for some
$j\le\ell<\min\{j+w,N\}$ is at most
$w(k'+1)\le 2w(k+1)$.
Indeed, the first condition holds for at most $w$ indices,
and each nonzero shifted error contributes at most $w$
indices to the second condition.
Independence gives the bound on $\E[J(J-1)]$.
For the other indices, $z'_j=\lambda^w z'_{j+w}$, so the
residual sum gives the extra factor $\lambda^w$.
For $V$, we use the bound above on the expected number of indices
whose phase has distance at most $\delta^2$ from
$\vartheta+\Z$.
The bound per row is $CL\delta^2(k+1)/N$, and there are
at most $\delta N/k$ rows.

Suppose $J\le1$, $T<\delta^2$ and $V=0$.
If $J=0$, then
$|\sum_{\ell=1}^{m}z'_{\ell,j_\ell(u)}|
\le T<\delta^2<1-B$,
so $\sum_{i=1}^m z'_{i,j_i(u)}\in[\vartheta-1,\vartheta)$.
If $J=1$, write $A_u=\{i\}$.
Since $V=0$, we have
\[
\vartheta-1+\delta^2<z'_{i,j_i(u)}<\vartheta-\delta^2,
\]
while $|\sum_{\ell\ne i}z'_{\ell,j_\ell(u)}|\le T<\delta^2$.
Hence $\sum_{\ell=1}^m z'_{\ell,j_\ell(u)}
\in[\vartheta-1,\vartheta)$.
Thus $c_u=0$ in both cases. In general
$|[z]_\vartheta|\le |z|/(1-B)$, so
\[
(1-B)|c_u|\le J\ind_{\{J\ge2\}}+T+V+\ind_{\{T\ge\delta^2\}}.
\]
Since $\lambda^w\le\delta^4$, Markov's inequality bounds the last
event by $C_L\delta^3$. Also $J\ind_{\{J\ge2\}}\le J(J-1)$.
Hence $\E|c_u|=O_L(\delta^2w^2)$ uniformly in $u$.
To turn this first moment into an entropy bound, compare the
carry law with $q(i)=(1-\delta^2)\delta^{2|i|}/(1+\delta^2)$ on $\Z$.
The log-sum inequality yields
\[
\HH(c_u)\le
\sum_{i\in\Z}\Prob(c_u=i)\bigl(-\log q(i)\bigr)
=O_L(\delta^2\log^3(1/\delta)).
\]

\stage{Order of the limits}
We combine the bounds for $\mathcal E$ and $H'$ and divide by $mk$.
Let $k\to\infty$ with $k/N\to0$ and $L,R,\delta,\xi$ fixed.
Since $mk/N\to\delta$ and $(m+1)/(mk)\to0$, the interaction
term is $O_L(\delta)$ and is absorbed by the carry term. Thus
\[
\limsup\frac{\HH(e)-\E S_L(x)}{k}
\le C\big(\sigma(R)+L(R+1)\delta\big)
+C_L\delta\log^3(1/\delta)+\xi/\delta .
\]
Let $\xi\downarrow0$ with $\delta$ and $R$ fixed, then
$\delta\downarrow0$ with $R$ fixed, and finally $R\to\infty$.
Since $\sigma(R)\to0$, the right-hand side tends to zero.

Suppose now that for some $\epsilon>0$ no uniform constant
$C_{\epsilon,L}$ in \eqref{eq:det} exists. Keeping $L$ and
$F_L$ fixed, we choose a sequence satisfying (ii) and (iii)
along which
\[
\HH(e)-\E S_L(x)-\epsilon k\to\infty.
\]
By \eqref{eq:linear} and $S_L\ge0$, we have $k\to\infty$.
We pass to a subsequence with $k/N\to c\in[0,1]$.
For $c>0$ we eventually have $k/N\ge c/2$, so the initial estimate
applies. For $c=0$ the sparse case applies. Both give
\[
\limsup\frac{\HH(e)-\E S_L(x)}{k}\le0,
\]
contradicting the choice of the sequence.
\end{proof}

For $1<r<2$ continue with Section~\ref{sec:counts}. For $2\le r<\infty$, we begin by applying Lemma~\ref{lem:det}
with $L=1$.

\newpage

\section{The square estimate and its consequence}\label{sec:square}

We return to the estimate of $W_n$ in
Section~\ref{sec:path}. Recall that
\[
t=4v(1-v),\qquad C_2=1-\frac{t}{2}.
\]
Suppose that $C_2<\lambda$. As in
Section~\ref{sec:generalrows}, we fix
\[
2(1-\lambda)<t_0<t
\]
and put
\[
g(y)=1-t_0\sin^2(\pi y),\qquad
w(x)=\prod_{j=0}^{n-1}g(\beta^j x).
\]
By \eqref{eq:reserve}, if a path has exactly $k$
nonzero errors, then
\[
W_n(x)\le e^{-c_*(k-1)}w(x),
\qquad
c_*=\frac{2(t-t_0)}{(P+Q)^2}>0.
\]
To estimate the sum of $W_n(x)$ over paths with a
fixed number of nonzero errors, we first estimate
the corresponding sum of $w(x)$.
Lemma~\ref{lem:det} allows us to replace the factor
$e^{\xi n}$ in the row estimate by $e^{\epsilon k}$.

\begin{lemma}\label{lem:tilt}
Suppose that $C_2<\lambda$.
Let $n\ge1$ and $0\le k\le n$ be integers,
and let $a_0\in\Z$.
For $x\in\R$, we put
\[
a_j(x)=\lfloor\beta^j x+1/2\rfloor,
\qquad 0\le j\le n,
\]
and
\[
e_j(x)=P a_{j+1}(x)-Q a_j(x),
\qquad 0\le j<n.
\]
Let $\mathcal X\subset\R$ satisfy the following
conditions.
\begin{enumerate}
\item[(i)] For every $x\in\mathcal X$,
\[
a_0(x)=a_0.
\]

\item[(ii)] For every $x\in\mathcal X$,
\[
\#\{0\le j<n:e_j(x)\ne0\}=k.
\]

\item[(iii)] For all $x,y\in\mathcal X$,
\[
a_n(x)=a_n(y)\quad\Longrightarrow\quad x=y.
\]
\end{enumerate}
Then for every $\epsilon>0$,
\[
\sum_{x\in\mathcal X}w(x)
=
\sum_{x\in\mathcal X}
\prod_{j=0}^{n-1}g(\beta^j x)
\le C_\epsilon e^{\epsilon k},
\]
where $C_\epsilon$ is independent of $n$, $a_0$,
$k$ and $\mathcal X$.
\end{lemma}

\begin{proof}
We apply Lemma~\ref{lem:det} with $L=1$ and
\[
F_1(y)=-\log g(y)
=-\log\bigl(1-t_0\sin^2(\pi y)\bigr).
\]
Since $0<t_0<1$, we have
\[
1-t_0\le g(y)\le1,\qquad y\in\T.
\]
Thus $F_1$ is smooth and nonnegative on $\T$,
with $F_1(0)=0$. Moreover,
\[
S_1(x)=\sum_{j=0}^{n-1}F_1(\beta^j x)
=-\log w(x).
\]
Since $1-t_0/2<\lambda$, it follows from
\eqref{eq:gauss} and \eqref{eq:prefix} that
for every $\xi>0$,
\[
Z_\Delta(e^{-S_1})
=Z_\Delta(w)
\le C_\xi e^{\xi n},
\qquad 0\le\Delta\le B-\frac12.
\]
Hence condition (i) of Lemma~\ref{lem:det} holds.

By (i),
\[
\mathcal X\subset
\left[a_0-\frac12,a_0+\frac12\right).
\]
Thus $a_n(x)$ takes only finitely many values on
$\mathcal X$. By (iii), $\mathcal X$ is finite.

If $\mathcal X=\varnothing$, the assertion is immediate.
Otherwise, we put
\[
Z_*=\sum_{x\in\mathcal X}w(x),
\qquad
p(x)=\frac{w(x)}{Z_*},
\quad x\in\mathcal X.
\]
Since $w(x)>0$, the function $p$ defines a probability
distribution on $\mathcal X$.

By (i) and the recurrence
\[
a_{j+1}(x)=\frac{Q a_j(x)+e_j(x)}{P},
\qquad 0\le j<n,
\]
the error sequence
\[
(e_0(x),\ldots,e_{n-1}(x))
\]
determines $a_n(x)$. By (iii), it therefore determines
$x$. Consequently,
\[
\HH(e_0,\ldots,e_{n-1})
=\HH(p)
=-\sum_{x\in\mathcal X}p(x)\log p(x).
\]

Since
\[
\log p(x)=-S_1(x)-\log Z_*,
\qquad x\in\mathcal X,
\]
we obtain
$$
\HH(p)
=-\sum_{x\in\mathcal X}p(x)\log p(x)
=\sum_{x\in\mathcal X}p(x)S_1(x)+\log Z_*
=\sum_{x\in\mathcal X}p(x)
\sum_{j=0}^{n-1}F_1(\beta^j x)+\log Z_*.
$$
On the other hand, by (i), (ii) and
Lemma~\ref{lem:det},
\[
\HH(e_0,\ldots,e_{n-1})
\le
\sum_{x\in\mathcal X}p(x)
\sum_{j=0}^{n-1}F_1(\beta^j x)
+\epsilon k+C_{\epsilon,1}.
\]
Combining these two estimates gives
\[
\log Z_*\le\epsilon k+C_{\epsilon,1}.
\]
Therefore
\[
\sum_{x\in\mathcal X}w(x)
\le e^{C_{\epsilon,1}}e^{\epsilon k}.
\]
This proves the assertion with
$C_\epsilon=e^{C_{\epsilon,1}}$.
\end{proof}

We now combine Lemma~\ref{lem:tilt} with \eqref{eq:reserve}
to obtain exponential decay in the number of nonzero errors.

\begin{proposition}\label{prop:square}
Suppose that $C_2<\lambda$.
Let $\mathcal X$ satisfy conditions (i)--(iii)
of Lemma~\ref{lem:tilt}.
Then there exist constants $C,c>0$, independent of
$n$, $a_0$, $k$ and $\mathcal X$, such that
\begin{equation}\label{eq:square}
\sum_{x\in\mathcal X}W_n(x)
=
\sum_{x\in\mathcal X}
\prod_{j=0}^{n-1}
\bigl|1-v+v\ee(\beta^j x)\bigr|^2
\le Ce^{-ck}.
\end{equation}
\end{proposition}

\begin{proof}
By \eqref{eq:reserve}, for every $x\in\mathcal X$,
\[
W_n(x)\le e^{-c_*(k-1)}w(x),
\qquad
c_*=\frac{2(t-t_0)}{(P+Q)^2}>0.
\]
We choose $0<\epsilon<c_*$. By Lemma~\ref{lem:tilt},
$$
\sum_{x\in\mathcal X}W_n(x)
\le e^{-c_*(k-1)}
\sum_{x\in\mathcal X}w(x)
\le C_\epsilon e^{-c_*(k-1)+\epsilon k}
=C_\epsilon e^{c_*}e^{-(c_*-\epsilon)k}.
$$
This proves \eqref{eq:square} with
\[
c=c_*-\epsilon,\qquad C=C_\epsilon e^{c_*}.
\]
\end{proof}

Proposition~\ref{prop:square} shows that exponential decay in $k$
survives the sum over $\mathcal X$, uniformly in $n$.
For each $n\ge1$, we sum over $k$ to bound
\[
\int_{\mathcal B_n}|\widehat\mu(\xi)|^2\,d\xi.
\]
We then sum these bounds over $n$.

\begin{corollary}\label{cor:square}
Let $\lambda\in(1/2,1)$ be rational and fix $0<v<1$.
Suppose that
\[
C_2=v^2+(1-v)^2<\lambda.
\]
Then
\[
\int_{\R}|\widehat\mu(\xi)|^2\,d\xi<\infty.
\]
In particular, $\mu$ has a density in $L^2(\R)$.
\end{corollary}

\begin{proof}
For each integer $n\ge1$, let
\[
k_{\min}(n)=
\min_{1\le|x|\le\beta}
\#\{0\le j<n:e_j(x)\ne0\}.
\]
By Section~\ref{sec:ar},
\[
\lim_{n\to\infty}\frac{k_{\min}(n)}{\log n}
=\infty.
\]

For $\beta^{n-1}\le|\xi|<\beta^n$, we put
$x=\beta^{1-n}\xi$. Then
\[
1\le|x|<\beta,\qquad
|\widehat\mu(\xi)|^2\le W_n(x).
\]
Moreover,
\[
a_n(x)=\lfloor\beta\xi+1/2\rfloor.
\]
Thus each terminal integer $a_n(x)=l$, $l\in\Z$,
corresponds to the interval
\[
\left[\frac{l-1/2}{\beta},
\frac{l+1/2}{\beta}\right)
\]
of length $\beta^{-1}$.

Since $1\le|x|<\beta$, there are only finitely many
possible values of $a_0(x)$, independently of $n$.
Applying Proposition~\ref{prop:square} as in
Section~\ref{sec:path}, we obtain
$$
\int_{\{\xi\in\R:\,
\beta^{n-1}\le|\xi|<\beta^n\}}
|\widehat\mu(\xi)|^2\,d\xi
\le C'\sum_{k=k_{\min}(n)}^n e^{-ck}
\le \frac{C'e^{-ck_{\min}(n)}}{1-e^{-c}}.
$$
For all sufficiently large $n$,
\[
ck_{\min}(n)\ge2\log n.
\]
Consequently,
\[
\int_{\{\xi\in\R:\,
\beta^{n-1}\le|\xi|<\beta^n\}}
|\widehat\mu(\xi)|^2\,d\xi
\le \frac{C'}{1-e^{-c}}\,n^{-2}.
\]

Since $|\widehat\mu(\xi)|\le1$ for every $\xi\in\R$,
we conclude that
$$
\int_{\R}|\widehat\mu(\xi)|^2\,d\xi
=
\int_{-1}^{1}|\widehat\mu(\xi)|^2\,d\xi
\quad+
\sum_{n=1}^{\infty}
\int_{\{\xi\in\R:\,
\beta^{n-1}\le|\xi|<\beta^n\}}
|\widehat\mu(\xi)|^2\,d\xi
<\infty.
$$
By Plancherel's theorem there is an $f\in L^2(\R)$ with
$\widehat f=\widehat\mu$ almost everywhere.
For every $\phi\in C_c^\infty(\R)$, Fourier inversion
and Plancherel's theorem give
\[
\int_\R\phi\,d\mu
=\int_\R\widehat\phi(-\xi)\widehat\mu(\xi)\,d\xi
=\int_\R\phi(x)f(x)\,dx.
\]
Thus $\mu=f\,dx$.
\end{proof}

\begin{remark}
The choice of $t_0$ requires
\[
2(1-\lambda)<t_0<4v(1-v).
\]
This interval is nonempty if and only if
$C_2<\lambda$.

For $\lambda=4/7$ and $v=1/3$ in
Example~\ref{ex:high}, we may take $t_0=7/8$, since
\[
\frac67<\frac78<\frac89.
\]
The largest atom of the corresponding discrete measure
has mass
\[
1-\frac{t_0}{2}=\frac9{16}<\frac47.
\]
For $\lambda=4/7$ and $v=3/10$ in
Example~\ref{ex:low}, we have
\[
C_2=\frac{29}{50}>\frac47,
\]
so no such $t_0$ exists.
If $C_2=\lambda$, the interval is also empty.
In this case, Section~\ref{sec:easy} shows that
$\mu$ has no $L^2$ density.
\end{remark}

For $r>2$, we shall use both \eqref{eq:square}
and Corollary~\ref{cor:square}.
For $1<r<2$, we shall apply the preceding estimates
with a different weight.

\newpage

\section{Which finite estimate would suffice?}\label{sec:counts}
At $\lambda=4/7$ and $v=3/10$ we seek a density in $L^{3/2}$.
How can Plancherel's theorem help when the square integral of the density
must diverge? We shall apply it separately to smoothed conditional
laws. Let $\nu_\omega$ be the law of the refreshed series
given the original block counts $\omega$, as described below.
Averaging these laws gives $\mu$. In this example,
it suffices to prove that
\[
\E_\omega\left[
\left(\int_\R |\widehat\nu_\omega(\xi)|^2\,d\xi\right)^{1/3}
\right]<\infty.
\]

Peres and Solomyak \cite[proof of Theorem~4.1(a)]{PS} raise
the lower density to the power $r-1$ and integrate first against
the measure and then over the ratios. Here we fix $\lambda$,
raise each conditional Fourier square integral to the power
$1-1/r$ and average over the block counts.

The supplement \cite[Sections~3--5]{KKsup} to \cite{KK} uses labels for
finite sums at comparable distances, shifts of digit blocks and
localized Fourier inversion. Here we condition on counts within
blocks and sum the contributions from all terminal intervals before
taking the fractional power.
For the proof of sufficiency in the range $1<r<2$
in Sections~\ref{sec:counts}--\ref{sec:assemble}, we fix
\[
1<r<2,\qquad C_r<\lambda^{r-1},\qquad
\theta=1-1/r\in(0,1/2),\qquad a=1/\theta .
\]
For a mixture $\mu=\E_\omega\nu_\omega$ of probability measures,
an $L^r$ density follows from the condition
\begin{equation}\label{eq:target}
\E_\omega\left[\left(\int_\R|\widehat\nu_\omega(\xi)|^2\,d\xi
\right)^\theta\right]<\infty .
\end{equation}
To see this, convolve every $\nu_\omega$ with the same centered
Gaussian density of standard deviation $\delta>0$.
We write $f_{\omega,\delta}$ for
the resulting density. Its $L^1$ norm is one. To see where
the exponent comes from, we write
\[
1/r=(1-2\theta)+2\theta/2.
\]
Interpolation puts the power $2\theta$ on the $L^2$ norm, hence
$\theta$ on its square. Using Minkowski's inequality first and
Plancherel's theorem last, we get
\[
\|\E_\omega f_{\omega,\delta}\|_r
\le \E_\omega\|f_{\omega,\delta}\|_r
\le \E_\omega\left[\|f_{\omega,\delta}\|_2^{2\theta}\right]
\le \E_\omega\left[\left(\int_\R|\widehat\nu_\omega|^2\right)^\theta\right].
\]
The Gaussian multiplier has modulus at most one. Thus the
averaged densities $\E_\omega f_{\omega,\delta}$ are uniformly
bounded in $L^r$. By reflexivity, they converge weakly in $L^r$
along some sequence $\delta\downarrow0$. Testing against
smooth compactly supported functions identifies the limit with
$\mu$ as a distribution. In particular we need no prior choice
of densities for the conditional laws.

\stage{What the fractional power changes}
For a simple example, we choose disjoint intervals in $[0,1]$ of
lengths $4^{-j}$, $j\ge1$. With probability $2^{-j}$ take the
uniform probability measure on the $j$th interval. Its density
has square integral $4^j$. The mean of these integrals diverges,
but their moment of order $\theta$ is $\sum_{j\ge1}2^{(2\theta-1)j}<\infty$.
The mixture has density $2^j$ on that interval. Its $r$th power
therefore has integral $\sum_{j\ge1}2^{(r-2)j}$ over the line.

At $r=3/2$ this last series converges, whereas at $r=2$ each
interval contributes one to the square integral of the mixture.
In our problem we have to choose what to reveal about the digits
so that the conditional laws still have enough Fourier decay.

\stage{Observe counts before changing any digits}
We use the disintegration by symbol counts of Galicer, Saglietti,
Shmerkin and Yavicoli \cite[Lemma 6.6 and (55)]{GSSY} in the binary
form of Saglietti, Shmerkin and Solomyak \cite[Section~1.2]{SSS}.
The letters $p,q$ here denote auxiliary probabilities.
Divide the digits into successive words of length $b$. Before
modifying any digit, observe the number $i$ of ones in each word.
The counts are independent with common law
\[
\pi_i=M_i v^i(1-v)^{b-i},\qquad M_i=\binom bi,\qquad 0\le i\le b .
\]
Given the counts, the original words are independent. A word
with $i$ ones has probability $v^i(1-v)^{b-i}$ before conditioning,
so given $i$ all $M_i$ arrangements are equally likely. Two
independent draws given the same $i$ agree with probability
$1/M_i$. We compare this probability with the contraction
$\rho=\lambda^b$ of one word. H\"older's inequality gives
\begin{equation}\label{eq:margin}
\sum_i\pi_i(\rho M_i)^{-\theta}
\le (b+1)^\theta\big(C_r/\lambda^{r-1}\big)^{b/r}.
\end{equation}
Indeed, the summands after removing $\rho^{-\theta}$ are the $r$th
roots of $M_i v^{ri}(1-v)^{r(b-i)}$. We choose $b$ so that the right-hand side of \eqref{eq:margin} is less than one. In Example~\ref{ex:low}, $b=512$ works since the cube of
the bound is less than $513(63/64)^{512}<1$.

\stage{Keeping some uniform Fourier decay}
When $i=0$ or $i=b$, the count determines the entire word.
Its conditional Fourier transform has modulus one everywhere.
To get decay even for these counts, we use the product noise coupling
described by O'Donnell \cite[Definition 8.26]{OD}. Independently at each
position, keep the digit with probability $1-p$ and otherwise
draw a fresh Bernoulli digit of parameter $v$, where $0<p<1$.

We write $\omega=(\omega_0,\omega_1,\ldots)$ for the original counts.
A refreshed word may have a different number of ones. Given $\omega$, the
refreshed words are independent, though digits within a word need
not be. Let $\nu_\omega$ be the conditional law of the refreshed
series. Before conditioning, the probability of a one at each
position is $(1-p)v+pv=v$, and different positions use independent
inputs. Thus $\E_\omega\nu_\omega=\mu$.

For a refreshed word $U$ given the original count $i$ define
on $\T^b$, with $\T=\R/\Z$,
\[
G_i(z)=\big|\E[\ee(U\cdot z)\mid i]\big|^2,\qquad
g_i(z)=q+(1-q)G_i(z),\qquad 0<q<1 .
\]
Given $i$, draw two independent copies of $U$. Then $G_i$ is
the transform of their difference on $\{-1,0,1\}^b$. We mix this difference law and the point mass at zero
with respective weights $1-q$ and $q$.
The majorant $g_i$ is the Fourier transform of this mixture. The parameter $q$ affects only this majorant. We write $m_i$
for the resulting mass at zero. At $p=q=0$ this is the agreement
probability $1/M_i$ above. The difference stays unchanged unless
one of the $2b$ digits is refreshed or the mixture selects zero.
Thus $m_i\le 1/M_i+2bp+q$. By continuity we can fix $p,q>0$
small enough that
\begin{equation}\label{eq:c}
A_i=m_i/\rho,\qquad c=\sum_i\pi_i A_i^\theta<1 .
\end{equation}
For $\Phi(z)=\sum_j\dist(z_j,\Z)^2$ there are $d,C>0$ such that
\begin{equation}\label{eq:smooth}
G_i(z)\le g_i(z)e^{-d\Phi(z)},\qquad
0\le-\log g_i(z)\le C\Phi(z).
\end{equation}
Condition first on the entire original word. The refreshed
digits are now independent. The probability $u$ of a one is $pv$
at an original zero and $1-p(1-v)$ at an original one. Both values
lie in $(0,1)$. Each Fourier factor has squared modulus
$1-4u(1-u)\sin^2(\pi z_j)$. By Jensen's inequality, $G_i$ is at
most the average of the products of these squared moduli over
the original words of count $i$. Thus $G_i\le e^{-d_0\Phi}$
for some $d_0>0$. Since
$g_i\ge G_i^{1-q}$ we can take $d=qd_0$. The other bound follows from the smoothness of $g_i$, the lower bound
$g_i\ge q>0$ and the fact that $g_i$ attains its maximum at zero.

\begin{example}[Explicit room in the block construction]
For the test in Example~\ref{ex:low}, set $p=q=2^{-526}$ with
$b=512$. Coupling the difference block to the original one gives
$m_i\le M_i^{-1}+2bp+q$. Since $M_i\le 2^b$, the cube of $c$ in
\eqref{eq:c} is at most
\[
(1+1025/2^{14})\,513(63/64)^{512}<1/5 .
\]
This fixes the two small probabilities. The ensuing arithmetic and
dimension arguments give no effective upper bound on the final norm.
\end{example}

\stage{The finite family}
Let $N=bn$. At frequency $\xi=\beta^{N-1}x$ read the first $n$
counts in reverse order. Then $\Omega=(\omega_{n-1},\ldots,\omega_0)$
has product law $\Pi=\pi^n$. With the reversed phase vector
$z(u,x)$ of Section~\ref{sec:generalrows}, we put
\[
w_\Omega(x)=\prod_{j<n}g_{\Omega_j}(z(bj,x)),
\qquad \cost_\Omega(x)=-\log w_\Omega(x).
\]
We use ordinary rounding. We prescribe a start $a_0$, a total of $k$
nonzero errors and a nonempty finite family $\mathcal X$ of real
points with these data. Take at most one point per terminal
integer $a_N$. We choose the family independently of $\Omega$.
The full error string determines the representative. Starting
from $a_0$, we recover $a_N$ by following the errors in order.

\stage{The estimate we shall prove}

Let $N=bn$ and let $\mathcal X\subset\R$ be a nonempty
finite set satisfying conditions (i)--(iii) of
Lemma~\ref{lem:tilt} with $n$ replaced by $N$.
We use only the three conditions on the paths here.
We do not assume $C_2<\lambda$.
Suppose that $\mathcal X$ is chosen independently
of $\Omega$. Define
\[
\mathcal M(\mathcal X)
=
\E_\Pi\left[
\left(\sum_{x\in\mathcal X}w_\Omega(x)\right)^\theta
\right].
\]
Since $\Pi=\pi^n$, we have
\[
\mathcal M(\mathcal X)
=
\sum_{\Omega\in\{0,\ldots,b\}^n}
\left(\prod_{j=0}^{n-1}\pi_{\Omega_j}\right)
\left(\sum_{x\in\mathcal X}w_\Omega(x)\right)^\theta.
\]
In particular, the sum over $\mathcal X$ is taken
before raising it to the power $\theta$.

We shall prove that for every $\zeta>0$ there exist
a positive integer $N_0$ divisible by $b$ and a constant
$C_\zeta>0$ such that
\begin{equation*}\tag{F}\label{eq:finite}
a\log\mathcal M(\mathcal X)
\le \zeta(k+1)+C_\zeta\log(N+2)
\end{equation*}
for every positive integer $N$ divisible by $N_0$,
every $a_0\in\Z$, every integer $0\le k\le N$,
and every nonempty finite set $\mathcal X$ satisfying
the conditions above.

If $k=0$, the starting integer $a_0$ determines
the entire sequence $a_0,\ldots,a_N$.
Hence $\mathcal X$ contains at most one point and
$\mathcal M(\mathcal X)\le1$.

On each frequency interval, we shall apply
\eqref{eq:finite} separately for each starting integer
and each number of nonzero errors.
Figure~\ref{fig:lower} shows how we prove
\eqref{eq:finite} for a fixed set $\mathcal X$.

\begin{lemma}\label{lem:finitebands}
Let $\lambda=P/Q\in(1/2,1)$ be in lowest terms and fix $0<v<1$.
Let $1<r<2$ and suppose that
\[
C_r=v^r+(1-v)^r<\lambda^{r-1}.
\]
We put
\[
\theta=1-\frac1r,\qquad a=\frac1\theta.
\]
Let $\nu_\omega$ be the conditional distribution of
the refreshed series given the sequence of counts
$\omega=(\omega_j)_{j\ge0}$.
If \eqref{eq:finite} holds for every $\zeta>0$,
then
\[
\E_\omega\left[
\left(
\int_{\R}|\widehat\nu_\omega(\xi)|^2\,d\xi
\right)^\theta
\right]<\infty.
\]
\end{lemma}

\begin{proof}
Let $d>0$ be as in \eqref{eq:smooth} and put
\[
g=\frac{d}{2(P+Q)^2}.
\]
We fix $0<\zeta<g/2$ and choose $N_0$ and $C_\zeta$
as in \eqref{eq:finite}.

For $N=mN_0$, $m=1,2,\ldots$, we put
\[
B_N=[\beta^{N-1},\beta^{N+N_0-1})
\]
and
\[
I_N(\omega)=
\int_{\beta^{N-1}}^{\beta^{N+N_0-1}}
|\widehat\nu_\omega(\xi)|^2\,d\xi.
\]
The intervals $B_N$ are pairwise disjoint and
\[
[1,\infty)
=
[1,\beta^{N_0-1})
\cup
\bigcup_{m=1}^{\infty}B_{mN_0}.
\]

For $\xi\in B_N$, we put
\[
x=\beta^{1-N}\xi,
\qquad 1\le x<\beta^{N_0}.
\]
Under ordinary rounding, we write
\[
a_j(x)=\lfloor\beta^j x+1/2\rfloor,
\qquad 0\le j\le N,
\]
and
\[
e_j(x)=P a_{j+1}(x)-Q a_j(x),
\qquad 0\le j<N.
\]
Let
\[
k(x)=\#\{0\le j<N:e_j(x)\ne0\}
\]
and
\[
k_{\min}(N)=
\min_{1\le x\le\beta^{N_0}}k(x).
\]
By Section~\ref{sec:ar},
\[
\lim_{N\to\infty}
\frac{k_{\min}(N)}{\log N}=\infty.
\]

The set of possible starting integers is
\[
\mathcal A=
\{\lfloor x+1/2\rfloor:1\le x<\beta^{N_0}\}.
\]
In particular, $\#\mathcal A$ is bounded independently
of $N$.

We put $n=N/b$ and
\[
\Omega=(\omega_{n-1},\ldots,\omega_0).
\]
Since the counts are independent with common
distribution $\pi$, the distribution of $\Omega$
is $\Pi=\pi^n$.

Keeping the first $n$ conditional Fourier factors
and reversing their order, we obtain
\begin{align*}
|\widehat\nu_\omega(\xi)|^2
&\le
\prod_{j=0}^{n-1}G_{\Omega_j}(z(bj,x))\\
&\le
\exp\left(
-d\sum_{j=0}^{n-1}\Phi(z(bj,x))
\right)
\prod_{j=0}^{n-1}g_{\Omega_j}(z(bj,x))\\
&\le e^{-g(k(x)-1)}w_\Omega(x),
\end{align*}
where the last two inequalities follow from
\eqref{eq:smooth} and \eqref{eq:phase}, respectively.

For $h\in\mathcal A$, $k_{\min}(N)\le k\le N$
and $l\in\Z$, we define
\[
\mathcal X_{h,k,l}=
\left\{
x\in[1,\beta^{N_0}):
a_0(x)=h,\ k(x)=k,\ a_N(x)=l
\right\}.
\]
Let
\[
\mathcal L_{h,k}
=\{l\in\Z:\mathcal X_{h,k,l}\ne\varnothing\}.
\]
For each $l\in\mathcal L_{h,k}$, we choose
\[
x_{h,k,l}\in\mathcal X_{h,k,l}
\]
independently of $\Omega$, and put
\[
\mathcal X_{h,k}
=\{x_{h,k,l}:l\in\mathcal L_{h,k}\}.
\]
Each nonempty set $\mathcal X_{h,k}$ satisfies the
conditions of \eqref{eq:finite}.

If $x,y\in\mathcal X_{h,k,l}$, then
\[
|x-y|\le\beta^{-N}.
\]
Since the first derivatives of $-\log g_i$ are
bounded uniformly for $0\le i\le b$, we have
$$
|\cost_\Omega(x)-\cost_\Omega(y)|
\le C|x-y|\sum_{j=0}^{N-1}\beta^j
\le C\sum_{j=0}^{N-1}\beta^{j-N}
\le \frac{C}{\beta-1}.
$$
Consequently, for every $x\in\mathcal X_{h,k,l}$,
\[
w_\Omega(x)\le C'w_\Omega(x_{h,k,l}),
\]
where $C'$ is independent of $N,h,k,l$ and $\Omega$.

For $l\in\mathcal L_{h,k}$, let
\[
E_{h,k,l}=
\{\xi\in B_N:
\beta^{1-N}\xi\in\mathcal X_{h,k,l}\}.
\]
Since
\[
a_N(x)=\lfloor\beta\xi+1/2\rfloor,
\]
we have
\[
E_{h,k,l}\subset
\left[\frac{l-1/2}{\beta},
\frac{l+1/2}{\beta}\right).
\]
Hence
\[
|E_{h,k,l}|\le\beta^{-1}.
\]
It follows that
\[
\int_{E_{h,k,l}}
|\widehat\nu_\omega(\xi)|^2\,d\xi
\le
\frac{C'}{\beta}
e^{-g(k-1)}w_\Omega(x_{h,k,l}).
\]

Summing over the terminal integers, the error counts
and the starting integers, we obtain
\begin{align*}
I_N(\omega)
&=
\sum_{h\in\mathcal A}
\sum_{k=k_{\min}(N)}^{N}
\sum_{l\in\mathcal L_{h,k}}
\int_{E_{h,k,l}}
|\widehat\nu_\omega(\xi)|^2\,d\xi\\
&\le
C\sum_{h\in\mathcal A}
\sum_{k=k_{\min}(N)}^{N}
e^{-g(k-1)}
\sum_{x\in\mathcal X_{h,k}}w_\Omega(x).
\end{align*}

Since $0<\theta<1$, subadditivity gives
\begin{align*}
\E_\omega[I_N(\omega)^\theta]
&\le C^\theta
\sum_{h\in\mathcal A}
\sum_{k=k_{\min}(N)}^{N}
e^{-\theta g(k-1)}
\E_\Pi\left[
\left(
\sum_{x\in\mathcal X_{h,k}}w_\Omega(x)
\right)^\theta
\right]\\
&=C^\theta
\sum_{h\in\mathcal A}
\sum_{k=k_{\min}(N)}^{N}
e^{-\theta g(k-1)}
\mathcal M(\mathcal X_{h,k}),
\end{align*}
where we set $\mathcal M(\varnothing)=0$.

By \eqref{eq:finite} and $1/a=\theta$,
\[
\mathcal M(\mathcal X_{h,k})
\le
e^{\theta\zeta(k+1)}
(N+2)^{\theta C_\zeta}.
\]
Thus
\begin{align*}
\E_\omega[I_N(\omega)^\theta]
&\le
C_{N_0}(N+2)^{\theta C_\zeta}
\sum_{k=k_{\min}(N)}^{N}
e^{-\theta(g-\zeta)k}\\
&\le
\frac{C_{N_0}(N+2)^{\theta C_\zeta}}
{1-e^{-\theta(g-\zeta)}}
e^{-\theta(g-\zeta)k_{\min}(N)}.
\end{align*}

Since $g-\zeta>0$ and
$k_{\min}(N)/\log N\to\infty$, we have
\[
\theta(g-\zeta)k_{\min}(N)
\ge (\theta C_\zeta+2)\log(N+2)
\]
for all sufficiently large $N$.
Consequently,
\[
\E_\omega[I_N(\omega)^\theta]
\le C(N+2)^{-2},
\]
and hence
\[
\sum_{m=1}^{\infty}
\E_\omega[I_{mN_0}(\omega)^\theta]<\infty.
\]

Finally, since $\nu_\omega$ is a probability measure,
\[
|\widehat\nu_\omega(-\xi)|
=|\widehat\nu_\omega(\xi)|\le1,
\qquad \xi\in\R.
\]
Therefore
\[
\int_{\R}|\widehat\nu_\omega(\xi)|^2\,d\xi
=
2\int_0^{\beta^{N_0-1}}
|\widehat\nu_\omega(\xi)|^2\,d\xi
+2\sum_{m=1}^{\infty}I_{mN_0}(\omega).
\]
By subadditivity and the monotone convergence theorem,
$$
\E_\omega\left[
\left(
\int_{\R}|\widehat\nu_\omega(\xi)|^2\,d\xi
\right)^\theta
\right]
\qquad\le
2^\theta\beta^{\theta(N_0-1)}
+2^\theta\sum_{m=1}^{\infty}
\E_\omega[I_{mN_0}(\omega)^\theta]
\qquad<\infty.
$$
This proves \eqref{eq:target}.
\end{proof}

\stage{What remains to be summed}
It remains to prove \eqref{eq:finite}. Lemma~\ref{lem:finitebands} will then give
the fractional moment \eqref{eq:target}, and the smoothing
argument above will give an $L^r$ density for $\mu$.

To control the terminal sum when $k$ is small relative to $N$, we retain the random counts on some blocks and average over the remaining counts. We need to know how many records can occur
and how much weight the paths sharing one record can carry.
\begin{center}
\small
\begin{tabular}{@{}ll@{}}
\toprule
Section & What becomes available\\\midrule
\ref{sec:rows} & One row bound for each treatment of the counts\\
\ref{sec:sumrules} & Two rules for summing over paths\\
\ref{sec:cover} & A record with few possible values\\
\ref{sec:stop} & A sum for any one record at fixed lengths\\
\ref{sec:assemble} & A choice of lengths and the return to \eqref{eq:finite}\\
\bottomrule
\end{tabular}
\end{center}

\newpage

\section{Two row bounds for observed counts}\label{sec:rows}
On the blocks selected as in Section~\ref{sec:cover}, we first
compute the row sum for each count word, then raise that sum to the
power $\theta$, and finally average over the counts.
The loss in
the logarithm can grow with the length. We can afford this on
blocks whose total length is at most a constant times $k$.
On the sparse intervals defined in Section~\ref{sec:cover}
we need a single smooth cost for Lemma~\ref{lem:det}.
We shall obtain it by averaging the weights
over a suitable set of count words in each group of fixed length.

\stage{When the count word is kept}

We fix $b,p,q$ as in Section~\ref{sec:counts}. We put
\[
\mathcal A=\{0,\ldots,b\},\qquad
\rho=\lambda^b,\qquad A_i=m_i/\rho,\qquad
c=\sum_{i=0}^{b}\pi_i A_i^\theta<1.
\]
Here $m_i$ is the mass at zero of the distribution with
Fourier transform $g_i$, and $0<\theta=1-1/r<1/2$.
For $N=bn$ and $\xi=\beta^{N-1}x$, we read the first $n$
counts in reverse order. The resulting word $\Omega$ has
law $\pi^n$. For a word $w=(w_0,\ldots,w_{s-1})\in\mathcal A^s$,
write
\[
\pi_w=\prod_{j=0}^{s-1}\pi_{w_j},
\qquad A_w=\prod_{j=0}^{s-1}A_{w_j}.
\]

For a fixed value $\omega\in\mathcal A^n$ of $\Omega$, we put
\[
z(u,x)=(\beta^{u+b-1}x,\ldots,\beta^u x)\pmod 1,\qquad
w_\omega(x)=\prod_{j=0}^{n-1}g_{\omega_j}(z(bj,x)).
\]
Thus $\cost_\omega(x)=-\log w_\omega(x)$. For $h\in\Z$ and
$|\Delta|\le1/2$, let
$I_h^\Delta=[h-1/2+\Delta,h+1/2+\Delta)$.
By \eqref{eq:row},
\[
Z_\Delta(\omega)=
\sup_{h\in\Z}\sum_{l\in\Z}
\sup_{\substack{x\in I_h^\Delta\\
\beta^{bn}x\in I_l^\Delta}}w_\omega(x).
\]
An empty intersection contributes zero. The same shift $\Delta$
is used for both intervals. The supremum over $h$ is taken
separately for each $\omega$. Ordinary rounding corresponds
to $\Delta=0$.

For related arguments in disordered systems, see Toninelli \cite[(3.9)--(3.15), (3.23)]{Ton} and Berger and
Lacoin \cite[(3.6)--(3.9), (4.1)]{BL}.
Two ideas are relevant here. H\"older's inequality bounds the
cost of changing the measure on blocks. Paths can also be grouped
according to the blocks they visit before applying subadditivity
to a fractional power.
Here we also need to control the number of possible error sequences.

A direct estimate of the first moment involves
$\sum_{i=0}^{b}\pi_i A_i$, whereas \eqref{eq:c} bounds
$\sum_{i=0}^{b}\pi_i A_i^\theta$. We therefore change the
distribution of groups of counts when estimating the first
moment. The fractional moment below is taken under the
original law $\pi^n$.

\begin{lemma}\label{lem:row}
Suppose that $c=\sum_{i=0}^{b}\pi_i A_i^\theta<1$.
For every $\epsilon>0$ there exists a constant $C_\epsilon$
such that for every integer $n\ge1$ and every
$\Delta\in[-1/2,1/2]$,
\[
\log\E_{\pi^n}\bigl[Z_\Delta(\Omega)^\theta\bigr]
=\log\left(\sum_{\omega\in\mathcal A^n}
\pi_\omega Z_\Delta(\omega)^\theta\right)
\le\epsilon N+C_\epsilon,\qquad N=bn.
\]
The constant $C_\epsilon$ is independent of $n$ and $\Delta$.
\end{lemma}

\begin{proof}
We fix an integer $\ell\ge1$ and first suppose that $n=\ell m$,
where $m\ge1$. We write $\omega=w_1\cdots w_m$ with
$w_j\in\mathcal A^\ell$ for $1\le j\le m$.
Let the groups be independent with a common distribution
$\sigma$ on $\mathcal A^\ell$.

For each $\omega$, we apply \eqref{eq:gauss} and then average
over the groups. Let $\mu_\omega$ be the law of $S_\omega$
for fixed $\omega$, and put
\[
\mu_{\sigma,m}
=\sum_{(w_1,\ldots,w_m)\in(\mathcal A^\ell)^m}
\left(\prod_{j=1}^{m}\sigma(w_j)\right)\mu_{w_1\cdots w_m}.
\]
Then
\[
\E_{\sigma^m}Z_\Delta(\Omega)
\le C\beta^N\int_{\R}
e^{-\pi\lambda^2\beta^{2N}t^2}\,d\mu_{\sigma,m}(t).
\]
Indeed, $g_i\ge q>0$ and the first derivatives of $\log g_i$
are uniformly bounded for $0\le i\le b$, so the constant in
\eqref{eq:gauss} is independent of $\omega$ and $\Delta$.

After reversing the order of the groups and the order of the letters within each group, the resulting groups are still independent and identically distributed.
Thus $\mu_{\sigma,m}$ is the distribution of the $m$-term
partial sum of a self-similar series with contraction ratio
$\lambda^{b\ell}=\rho^\ell$.

By Cauchy--Schwarz, the difference of two independent copies
of a discrete random variable has its largest atom at zero.
Mixing with a point mass at zero preserves this property,
as do independent products and mixtures of the resulting laws.
Distinct signed strings give distinct translations by
Section~\ref{sec:generalrows}. Hence the largest atom of the
distribution of one group has mass
\[
m_{\rm grp}
=\sum_{w\in\mathcal A^\ell}\sigma(w)
\prod_{j=0}^{\ell-1}m_{w_j}
=\rho^\ell\sum_{w\in\mathcal A^\ell}\sigma(w)A_w.
\]
Applying \eqref{eq:prefix} with $L=b\ell$ gives, for every
$\eta>0$,
\begin{equation}\label{eq:ann}
\E_{\sigma^m}Z_\Delta(\Omega)
\le C_{\eta,\ell,\sigma}e^{\eta m}
\max\left\{1,\sum_{w\in\mathcal A^\ell}\sigma(w)A_w\right\}^{m}.
\end{equation}

For $w\in\mathcal A^\ell$, we put
\[
R_w=\max\{1,A_w\},\qquad q_w=\pi_w R_w^{\theta-1}.
\]
Define
\[
U=\sum_{w\in\mathcal A^\ell}q_w,\qquad
V=\sum_{w\in\mathcal A^\ell}q_w A_w,\qquad
T=\sum_{w\in\mathcal A^\ell}\pi_w R_w^\theta.
\]
Since $1\le R_w$ and $A_w\le R_w$, both $q_w$ and $q_w A_w$
are at most $\pi_w R_w^\theta$. Hence
\[
\max\{U,V\}\le T
\le 1+\sum_{w\in\mathcal A^\ell}\pi_w A_w^\theta
=1+\left(\sum_{i=0}^{b}\pi_i A_i^\theta\right)^\ell
=1+c^\ell.
\]

Take $\sigma(w)=q_w/U$. For each $w\in\mathcal A^\ell$,
\[
\pi_w=q_w^\theta(\pi_w R_w^\theta)^{1-\theta}.
\]
Multiplying this identity over the $m$ groups and applying
H\"older's inequality with exponents $1/\theta$ and
$1/(1-\theta)$ gives
\[
\E_{\pi^{\ell m}}\bigl[Z_\Delta(\Omega)^\theta\bigr]
\le \bigl(U^m\E_{\sigma^m}Z_\Delta(\Omega)\bigr)^\theta
T^{m(1-\theta)}.
\]
Since $\sum_{w\in\mathcal A^\ell}\sigma(w)A_w=V/U$,
\eqref{eq:ann} yields
\[
U^m\E_{\sigma^m}Z_\Delta(\Omega)
\le C_{\eta,\ell,\sigma}e^{\eta m}\max\{U,V\}^m.
\]
It follows that
\[
\E_{\pi^{\ell m}}\bigl[Z_\Delta(\Omega)^\theta\bigr]
\le C_{\eta,\ell,\sigma}^{\theta}
e^{\theta\eta m}(1+c^\ell)^m.
\]

For general $n$, we write $n=\ell m+s$ with $m\ge0$ and
$0\le s<\ell$. For a word $\tau$ of length $d$, we define
\[
K_\tau(h,l)=
\sup_{\substack{x\in I_h^\Delta\\
\beta^{bd}x\in I_l^\Delta}}w_\tau(x),
\qquad h,l\in\Z.
\]
For the empty word take $w_\tau=1$ and $Z_\Delta(\tau)=1$.
We write $\omega=\omega'\omega''$, where $\omega'$ has length
$\ell m$ and $\omega''$ has length $s$. Splitting according
to the interval $I_j^\Delta$ containing $\beta^{b\ell m}x$ gives
\[
K_\omega(h,l)\le
\sum_{j\in\Z}K_{\omega'}(h,j)K_{\omega''}(j,l).
\]
Summing over $l\in\Z$ and taking the supremum over $h\in\Z$,
we obtain
\[
Z_\Delta(\omega)\le Z_\Delta(\omega')Z_\Delta(\omega'').
\]
Since $w_{\omega''}\le1$, and an interval of length $\beta^{bs}$
meets at most $\lceil\beta^{bs}\rceil+1$ intervals $I_l^\Delta$,
\[
Z_\Delta(\omega'')\le\lceil\beta^{bs}\rceil+1
\le \lceil\beta^{b\ell}\rceil+1=:D_\ell.
\]
Enlarging $C_{\eta,\ell,\sigma}$ to at least one to include
$m=0$, we conclude that
\[
\log\E_{\pi^n}\bigl[Z_\Delta(\Omega)^\theta\bigr]
\le m\bigl(\theta\eta+\log(1+c^\ell)\bigr)
+\theta\log(D_\ell C_{\eta,\ell,\sigma}).
\]
Given $\epsilon>0$, first choose $\ell$ and then $\eta>0$ so that
\[
\log(1+c^\ell)\le\tfrac12\epsilon b\ell,\qquad
\theta\eta\le\tfrac12\epsilon b\ell.
\]
Since $b\ell m\le N$, the result follows with
$C_\epsilon=\theta\log(D_\ell C_{\eta,\ell,\sigma})$.
\end{proof}

\stage{When the counts are averaged out}
For a union $V$ of whole $b$-blocks, we write $\cost_{\Omega_V}(x)$
for the sum of the corresponding terms of the cost. Define
\[
\overline{\cost}_V(x)=-\log\E_{\Pi_V}
\big[\exp(-\cost_{\Omega_V}(x))\big],
\]
where $\Pi_V$ gives the original counts on these blocks their
independent binomial laws. At each fixed $x$ we average the weight
and then take its negative logarithm. Independence makes this
nonnegative cost additive over disjoint sets. The empty set has
cost zero.

The averaged weight $e^{-\overline{\cost}_V(x)}$
no longer depends on the realized count word.
Even rare words can contribute appreciably to the mass at zero
of the mixture.
To apply Lemma~\ref{lem:det}, we first restrict the average
by imposing an upper bound on $A_w$.
We then compare the conditional and unconditional means.

We choose $\gamma>0$ so small that
$\kappa=-b^{-1}\log c-\theta\gamma>0$.
We fix a positive multiple $L$ of $b$ and let $w$ have law
$\pi^{L/b}$. We shall condition on $A_w\le e^{-\gamma L}$.
Since $\E_{\pi^{L/b}}[A_w^\theta]=c^{L/b}$,
Markov's inequality gives
\[
\pi^{L/b}\{w:A_w>e^{-\gamma L}\}
\le e^{\theta\gamma L}c^{L/b}=e^{-\kappa L}.
\]
For $z=(z_0,\ldots,z_{L-1})\in\T^L$, we put
\[
z^{(j)}=(z_{bj+b-1},\ldots,z_{bj})\in\T^b,
\qquad 0\le j<L/b.
\]
Thus we reverse the coordinates within each block,
as in Section~\ref{sec:generalrows}.
We write $w=(w_j)_{j<L/b}$ for the count word, where
$w_j$ is the count in the corresponding original block.
Define
\[
\begin{aligned}
e^{-F_L(z)}
&=\E_{\pi^{L/b}}\left[
\prod_{j<L/b}g_{w_j}(z^{(j)})
\,\middle|\, A_w\le e^{-\gamma L}
\right],\\
e^{-\overline F_L(z)}
&=\E_{\pi^{L/b}}\left[
\prod_{j<L/b}g_{w_j}(z^{(j)})
\right].
\end{aligned}
\]
Under the conditional law, the counts within a group
may be dependent.
For a vector $z$ let $\Phi_L(z)$ be the sum
of squared distances to the integers. We have
\begin{equation}\label{eq:diff}
0\le F_L,\overline F_L\le C\Phi_L,\qquad
F_L-\overline F_L\le e^{-\kappa L}\big(e^{C\Phi_L}-1\big).
\end{equation}
Indeed all products lie between $e^{-C\Phi_L}$ and one, so
\[
e^{F_L}\prod_{j<L/b}g_{w_j}(z^{(j)})
\le e^{C\Phi_L}.
\]
By the definition of $F_L$, the left-hand side has conditional
mean one given $A_w\le e^{-\gamma L}$.
Splitting the unconditional mean according to whether
$A_w\le e^{-\gamma L}$ gives
\[
\begin{aligned}
e^{F_L-\overline F_L}
&\le 1+\pi^{L/b}\{w:A_w>e^{-\gamma L}\}
\big(e^{C\Phi_L}-1\big)\\
&\le 1+e^{-\kappa L}\big(e^{C\Phi_L}-1\big).
\end{aligned}
\]
Taking logarithms and using $\log(1+y)\le y$ gives the
second bound in \eqref{eq:diff}.
The constant $C$ is independent
of $L$.

The weight $e^{-F_L}$ is the transform of a mixture of grouped
difference laws with maximum atom at most $\lambda^L e^{-\gamma L}$.
Let $\ell=L/b$, $N=mL$ and
$\sigma=\pi^\ell(\cdot\mid A_w\le e^{-\gamma L})$.
Since the $m$ groups are independent, we have
\[
e^{-S_L(x)}=\E_{\sigma^m}w_\Omega(x).
\]
The supremum of an average is at most the average of
the suprema. Applying this to each term in the definition
of $Z_\Delta$, we obtain
\[
Z_\Delta(e^{-S_L})\le\E_{\sigma^m}Z_\Delta(\Omega).
\]
By the definition of $\sigma$, we have
$\E_\sigma A_w\le e^{-\gamma L}<1$.
We can therefore apply \eqref{eq:ann} with
$\eta=\epsilon L$ to get
\[
\E_{\sigma^m}Z_\Delta(\Omega)
\le C_{\epsilon,L}e^{\epsilon N},
\]
where $C_{\epsilon,L}$ is independent of $m$ and $\Delta$.

The conditional mean $e^{-F_L}$ is smooth and strictly positive,
at most one and equal to one at the origin.
Hence $F_L$ is smooth and nonnegative, with $F_L(0)=0$.
Together with the preceding row estimate, this verifies
the assumptions on $F_L$ in Lemma~\ref{lem:det}
for intervals $[s,s+h)$ with $L\mid s$ and $L\mid h$.

For an aligned $L$-group $I$ we write $F_L(I,x)$ for this cost
on its phases, and $\overline F_L(I,x)=\overline{\cost}_I(x)$.
To bound $e^{-\overline F_L(I,x)}$ in terms of $e^{-F_L(I,x)}$,
we need only an upper bound on $F_L(I,x)-\overline F_L(I,x)$.
We sum this one-sided estimate in Section~\ref{sec:assemble}.

\newpage

\section{Two rules for summing over paths}\label{sec:sumrules}
Before sampling $\Omega$, we partition the points $x$ and choose a common set of blocks for each class. The first rule lets us average
out the counts outside this set. The second bounds the sum over
paths while the remaining counts are fixed.

\stage{Average on a fixed class}
Let $\mathcal C$ be a fixed nonempty subset of $\mathcal X$.
Keep counts on a common set $S$ of whole blocks, and denote the
words on $S$ and its complement by $E$ and $T$. They are independent
with laws $\Pi_S$ and $\Pi_{S^c}$. For fixed $E$, concavity gives
\begin{equation}\label{eq:classavg}
\E_T\left[\left(\sum_{x\in\mathcal C}
e^{-\cost_E(x)-\cost_T(x)}\right)^\theta\right]
\le\left(\sum_{x\in\mathcal C}
e^{-\cost_E(x)-\overline{\cost}_{S^c}(x)}\right)^\theta .
\end{equation}
On the right we first take the mean of the whole class sum over
$T$, using linearity, and then raise it to $\theta$. Both the class
and $S$ were fixed before we saw any counts. We can now bound the
cost on $S^c$ separately at each point.

For any deterministic partition, pointwise subadditivity also gives
\begin{equation}\label{eq:classsum}
\mathcal M(\mathcal X)\le\sum_{\mathcal C}\mathcal M(\mathcal C).
\end{equation}
Thus a bound on the number of classes controls the loss from using different sets $S$.

\stage{Sum over successive choices}

For fixed $E$, the possible choices at each step depend
on the preceding choices. We represent these successive
choices by a finite rooted tree. The following lemma
bounds the sum of the products of edge weights over
all paths from the root to a leaf.

\begin{lemma}\label{lem:sumtree}
Let $\mathcal T$ be a finite rooted tree with root $o$,
edge set $\mathcal E$ and leaf set $\mathcal L$.
Orient every edge away from the root.
For each internal vertex $u$, let $\mathcal E(u)$
denote the set of edges leaving $u$.

Assign a weight $w_e\ge0$ to each edge $e\in\mathcal E$.
Suppose that for every internal vertex $u$ there exists
a constant $B_u>0$ such that
\[
\sum_{e\in\mathcal E(u)}w_e\le B_u.
\]
For each $\ell\in\mathcal L$, let $p_\ell$ be the set
of edges on the unique path from $o$ to $\ell$, and let
$p_\ell^\circ$ be the set of internal vertices on this path.
Then
\begin{equation*}\tag{T}\label{eq:sumtree}
\sum_{\ell\in\mathcal L}\prod_{e\in p_\ell}w_e
\le
\max_{\ell\in\mathcal L}
\prod_{u\in p_\ell^\circ}B_u.
\end{equation*}
\end{lemma}

\begin{proof}
For each edge $e=(u,v)\in\mathcal E$, we put
\[
q_e=\frac{w_e}{B_u}.
\]
Then, for every internal vertex $u$,
\[
\sum_{e\in\mathcal E(u)}q_e\le1.
\]
Define $m(o)=1$ and, for each edge $e=(u,v)$, set
\[
m(v)=m(u)q_e.
\]
Thus
\[
\sum_{v:(u,v)\in\mathcal E}m(v)
=m(u)\sum_{e\in\mathcal E(u)}q_e
\le m(u).
\]
Applying this inequality successively from the leaves
to the root gives
\[
\sum_{\ell\in\mathcal L}
\prod_{e\in p_\ell}q_e
=\sum_{\ell\in\mathcal L}m(\ell)
\le m(o)=1.
\]
Consequently,
$$
\sum_{\ell\in\mathcal L}\prod_{e\in p_\ell}w_e
=
\sum_{\ell\in\mathcal L}
\left(\prod_{u\in p_\ell^\circ}B_u\right)
\left(\prod_{e\in p_\ell}q_e\right)
\le
\left(\max_{\ell\in\mathcal L}
\prod_{u\in p_\ell^\circ}B_u\right)
\sum_{\ell\in\mathcal L}\prod_{e\in p_\ell}q_e
\le
\max_{\ell\in\mathcal L}
\prod_{u\in p_\ell^\circ}B_u.
$$
\end{proof}

In our application, several points may give the same
choice at a vertex. We take the maximum of the corresponding
factor over these points and retain all possible
continuations. The product of these maxima bounds the
product for each point, even when the maxima are attained
at different points.

In Lemma~\ref{lem:oneclass}, we first average over $T$.
With $E$ fixed, we apply \eqref{eq:sumtree} in
Proposition~\ref{prop:fixedclass}.
We then raise the resulting bound to the power $\theta$
and average over $E$.

\newpage

\section{Selection of dense blocks}\label{sec:cover}

We shall keep the digit counts on some of the blocks with
many errors. On other blocks, we can specify the error sequence
by its index in a short list. The next lemma bounds the length
of this list when the starting integer is known and a later
interval contains few errors.

We fix $N,a_0,k$ as in Section~\ref{sec:counts}, a number
$0<\alpha<1$ and positive integers $K,R$. As in
Section~\ref{sec:ar}, we fix an integer $H>1+2\log_P\beta$.
We use ordinary rounding and count errors at individual steps.
For $x\in\R$, we write
\[
a_j(x)=\lfloor\beta^j x+1/2\rfloor,\qquad
z_j(x)=\beta^j x-a_j(x),\qquad 0\le j\le N.
\]
For integers $0\le s<t\le N$, we put
\[
e_j(x)=Pa_{j+1}(x)-Qa_j(x)\quad(0\le j<N),\qquad
k_x([s,t))=\sum_{j=s}^{t-1}\ind_{\{e_j(x)\ne0\}}.
\]

\begin{lemma}\label{lem:compare}
Let $D=2H+3$. For every integer $K\ge1$ there exists
an integer $m_0(K)\ge1$ with the following property.
Let $u,m$ be integers such that
\[
u\ge0,\qquad m\ge m_0(K),\qquad u+Dm\le N.
\]
For each $h\in\Z$, let
\[
\mathcal X_{u,m,h}
=\{x\in\R:a_u(x)=h,\ k_x([u+2m,u+Dm))<K\}.
\]
Then
\[
\#\bigl\{(e_j(x))_{j=u}^{u+m-1}:x\in\mathcal X_{u,m,h}\bigr\}
\le m+2.
\]
For fixed $P,Q,H$, the choice of $m_0(K)$ is independent
of $N,u$ and $h$.
\end{lemma}

\begin{proof}
Let $x,\tilde x\in\mathcal X_{u,m,h}$ and put
$y=\beta^u(x-\tilde x)$. Since $a_u(x)=a_u(\tilde x)=h$,
we have $|y|<1$. We first bound the number of errors for $y$
on $[2m,Dm)$.

For $t\in\{x,\tilde x\}$, summing \eqref{eq:res} up to and
including the endpoint $u+Dm$ gives
\[
\sum_{j=2m}^{Dm}|z_{u+j}(t)|
\le\frac{k_t([u+2m,u+Dm))+1}{1-\lambda}
\le\frac{K}{1-\lambda}.
\]
For $2m\le j\le Dm$,
\[
|z_j(y)|=\dist(\beta^j y,\Z)
\le |z_{u+j}(x)|+|z_{u+j}(\tilde x)|.
\]
Since $e_j(y)=Qz_j(y)-Pz_{j+1}(y)$ is an integer,
\[
k_y([2m,Dm))
\le\sum_{j=2m}^{Dm-1}|e_j(y)|
\le(P+Q)\sum_{j=2m}^{Dm}|z_j(y)|
\le\frac{2(P+Q)K}{1-\lambda}.
\]

We choose an integer $K'>2(P+Q)K/(1-\lambda)$.
Take $m_0(K)$ large enough that
Lemma~\ref{lem:annuli} applies with $c_1=1$, $c_2=\beta$,
$K'$ errors and initial index $2m$ whenever $m\ge m_0(K)$.

Suppose that $\beta^m|y|\ge1$ and put
\[
s=\min\{j\in\{0,\ldots,m\}:\beta^j|y|\ge1\}.
\]
Then $1\le s\le m$ and $1\le\beta^s|y|<\beta$.
Applying Lemma~\ref{lem:annuli} to $\beta^s y$ gives
\[
K'\le k_{\beta^s y}([2m,2Hm))
=k_y([s+2m,s+2Hm))
\le k_y([2m,Dm)),
\]
since $s+2Hm\le(2H+1)m\le Dm$. This contradicts the
upper bound above. Hence
\[
|\beta^u x-\beta^u\tilde x|<\beta^{-m}.
\]

For $1\le j\le m$ and $x,\tilde x\in\mathcal X_{u,m,h}$,
\[
|\beta^{u+j}x-\beta^{u+j}\tilde x|<\beta^{j-m}\le1.
\]
Thus each $a_{u+j}(x)$ takes at most two consecutive integer
values and is nondecreasing in $x$. Since $a_u(x)=h$ is fixed,
the vector $(a_{u+j}(x))_{j=0}^{m}$ changes at most $m$ times.
It determines $(e_j(x))_{j=u}^{u+m-1}$, so there are at most
$m+1$ distinct error sequences. In particular, the stated
bound holds.
\end{proof}

The errors of the two paths on $[u+2m,u+Dm)$ need not occur
at the same indices.

\stage{Selecting dense blocks}
Let $D=2H+3$. Suppose that $W$ is a positive integer satisfying
\[
b\mid W,\qquad W\mid N,\qquad W\ge m_0(K),\qquad \alpha W\ge K.
\]
For a fixed path, we write $k(I)$ for the number of nonzero errors
in an interval $I$ of steps. For integers $0\le i<N/W$, we put
\[
B_i=[iW,(i+1)W),\qquad
k(B_i)=\sum_{t=iW}^{(i+1)W-1}\ind_{\{e_t\ne0\}}.
\]
We call $B_i$ dense if $k(B_i)\ge\alpha W$,
and nondense otherwise.
Let $d_*$ be the number of dense blocks.
Since these blocks are disjoint, $d_*\alpha W\le k$.

We use a dyadic tree to decide on which dense blocks to keep
the digit counts. We put $h_*=\lceil\log_2(N/W)\rceil$. At height
$j$ the nodes are the intervals
\[
[pm,(p+1)m),\qquad m=2^jW,\qquad
0\le p<2^{h_*-j},\qquad 0\le j\le h_*,
\]
where $p$ and $j$ are integers. The tree extends to $2^{h_*}W$
only to specify the nodes. We add no steps to the path.

For a node $I=[u,u+m)$ with $u+Dm\le N$,
consider the inequality
\begin{equation}\label{eq:lowtest}
k([u+2m,u+Dm))=\sum_{t=u+2m}^{u+Dm-1}\ind_{\{e_t\ne0\}}\ge K.
\end{equation}
If $k([u+2m,u+Dm))<K$, Lemma~\ref{lem:compare}
gives at most $m+2$ possible error sequences on $I$
for each fixed $a_u$.

For each dense block, start at the block itself. At a node $I=[u,u+m)$, stop without marking it if $u+Dm>N$. If $u+Dm\leq N$ and \eqref{eq:lowtest} holds, move to the parent. If $u+Dm\leq N$ and $k([u+2m,u+Dm))<K$, mark $I$ and stop.
Since $u+Dm$ increases along the path to the root,
once it exceeds $N$, it remains greater than $N$.

Let $S$ be the set of dense blocks for which no node was marked
on this search. We call the blocks in $S$ selected.
Let $\mathcal B$ consist of the marked nodes that are maximal
under inclusion. Dyadic intervals are disjoint or nested,
so the intervals in $\mathcal B$ are disjoint and cover
every dense block not in $S$.
When restricting a word, we identify a set of blocks with its union.

We list all dense blocks in increasing order as
$[\ell_j,r_j)$, $1\le j\le d_*$. We put $r_0=0$ and
$\ell_{d_*+1}=N$. Define the sparse intervals and their error counts by
\[
J_j=[r_j,\ell_{j+1}),\qquad
t_j=k(J_j)=\sum_{i=r_j}^{\ell_{j+1}-1}\ind_{\{e_i\ne0\}},
\qquad 0\le j\le d_*.
\]
We include empty intervals, with $t_j=0$. If $d_*=0$, then
$J_0=[0,N)$ and $t_0=k$.

For a marked node $I=[u,u+m)$, the inequality
$k([u+2m,u+Dm))<K$ concerns a later interval.
To recover the errors on a dense block outside $S$ in time order,
we must identify any required list before reaching the later
interval $[u+2m,u+Dm)$.

\begin{lemma}\label{lem:record}
Fix $0<\alpha<1$ and positive integers $K,R,W,N$ with
$b\mid W\mid N$, $W\ge m_0(K)$ and $\alpha W\ge K$.
Let $\mathcal X$ be a nonempty family of paths of length $N$
with the same starting integer $a_0$ and the same number $k$
of nonzero errors under ordinary rounding.
There is a map $x\mapsto Y(x)$, defined by the same rule for
all such paths, with the following properties.
\begin{enumerate}
\item[(i)] The record $Y(x)$ determines $S$, $d_*$,
$(t_j)_{j=0}^{d_*}$ and the list $U_R$ of Section~\ref{sec:tree}.

\item[(ii)] If step $i$ is known to lie in a dense block outside $S$,
then $Y(x)$ and $(e_j(x))_{0\le j<i}$ determine $e_i(x)$.

\item[(iii)] With $Y(\mathcal X)=\{Y(x):x\in\mathcal X\}$, we have
\end{enumerate}
\begin{equation*}\tag{R}\label{eq:record}
\log\#Y(\mathcal X)\le M_W:=
\sigma(R)k+C_0\frac{k}{K}
+C_{\alpha,R}\left(\frac{(k+1)\log(W+2)}{W}+\log(N+2)\right).
\end{equation*}
Here $\sigma(R)\to0$ as $R\to\infty$, and $C_0$ depends only
on the fixed arithmetic data. Neither $C_0$ nor
$C_{\alpha,R}$ depends on $N,a_0,k,K,W$ or $\mathcal X$.
The same map restricts to every subfamily of $\mathcal X$.
\end{lemma}

\begin{proof}
\stage{Counting nodes at all heights}
We first bound the number of nodes $I=[u,u+m)$
that contain a dense block and satisfy $u+Dm\le N$
and \eqref{eq:lowtest}.
Let $\mathcal S_j$ be the set of such nodes at height $j$.
We list the indices of every $K$th nonzero error in time order as
\[
s_1<\cdots<s_M,\qquad M=\lfloor k/K\rfloor.
\]
Every interval containing at least $K$ errors contains at least
one of the indices $s_p$.

We fix $I=[u,u+m)\in\mathcal S_j$, where $m=2^jW$.
Since $\alpha W\ge K$, we can choose $s_p\in I$ and
$s_q\in[u+2m,u+Dm)$. In particular, $p<q$.
We put $g_t=s_{t+1}-s_t$ for $1\le t<M$. Then
\[
m\le s_q-s_p=\sum_{t=p}^{q-1}g_t\le Dm.
\]
Since $0<g_t\le Dm$ for $p\le t<q$, we have
\[
\sum_{t=p}^{q-1}\min\{g_t/m,m/g_t\}
\ge\frac{1}{D^2m}\sum_{t=p}^{q-1}g_t\ge D^{-2}.
\]
At a fixed height the left endpoints $u$ are multiples of $m$.
Thus each gap lies in at most $D+1$ of the intervals $[u,u+Dm)$.
For $g>0$, we have
\[
\sum_{2^jW\le g}\frac{2^jW}{g}
\le \sum_{\ell=0}^{\infty}2^{-\ell}=2
\]
and
\[
\sum_{2^jW>g}\frac{g}{2^jW}
\le \sum_{\ell=0}^{\infty}2^{-\ell}=2.
\] 
Hence
\[
\sum_{j=0}^{h_*}\min\left\{\frac{g}{2^jW},\frac{2^jW}{g}\right\}
\le4.
\]
Summing first over nodes at each height and then over heights gives
\[
\sum_{j=0}^{h_*}\#\mathcal S_j
\le D^2(D+1)\sum_{1\le t<M}\sum_{j=0}^{h_*}
\min\left\{\frac{g_t}{2^jW},\frac{2^jW}{g_t}\right\}
\le A_*:=4D^2(D+1)\frac{k}{K}.
\]
If $M<2$, no node can contain both required indices and the
sum over gaps is empty.

For each $I\in\mathcal B$, we put $j(I)=\log_2(|I|/W)$.
We choose a dense block whose upward path stops at $I$
and marks it.
All $j(I)$ nodes $[u,u+m)$ below $I$ on this path
satisfy $u+Dm\le N$ and \eqref{eq:lowtest}.
These paths are disjoint for distinct $I\in\mathcal B$.
Consequently,
\begin{equation}\label{eq:height}
\#\mathcal B\le d_*\le\frac{k}{\alpha W},\qquad
\sum_{I\in\mathcal B}j(I)\le A_*.
\end{equation}

\stage{What to record}
For $0\le i<N$, we use the depth
$d_i=\min\{\nu_P(a_i),N-i\}$ of the original path.
Keep all $k$ entries of $U_R$ in order. At a nonzero error
$e_i$, the entry is $(d_i,e_i)$ if $d_i>R$ and is blank otherwise.

Number the indices with $d_i\le R$ in increasing order.
By Lemma~\ref{lem:eligible}, the rank of each such index satisfies
\[
r(i)=\sum_{t=0}^{i}\ind_{\{d_t\le R\}}
\le M_*:=(R+1)(k+1).
\]
For $I=[u,u+m)\in\mathcal B$ containing at least one such
index, let $i_I$ be the first one. For each of these intervals
record the triple
\[
\bigl(r(i_I),j(I),p_I\bigr).
\]
Here $p_I$ is the position of
$(e_t)_{t=u}^{u+m-1}$ in the lexicographically ordered list
of sequences on $I$ arising from paths with starting integer
$a_u$ at time $u$ and fewer than $K$ errors on $[u+2m,u+Dm)$.
By Lemma~\ref{lem:compare}, $1\le p_I\le m+2$.
We form the list using all paths satisfying these two conditions,
regardless of the family $\mathcal X$.

We list the triples in increasing order of their first component. Together with
$U_R$, the tree consisting of the selected blocks and their
ancestors, $d_*$ and $(t_j)_{j=0}^{d_*}$, they form $Y$.
The leaves of this tree give $S$. The empty tree represents
$S=\varnothing$. This proves (i).

\stage{Decoding from the past}
Suppose that $i$ lies in a dense block outside $S$. From $a_0$
and the errors before $i$, we recover the integers through $a_i$
by the recurrence
\[
a_{t+1}=(Qa_t+e_t)/P,\qquad 0\le t<i.
\]
Thus we know all depths through $d_i$ and the number of entries
of $U_R$ already used, namely $\sum_{t=0}^{i-1}\ind_{\{e_t\ne0\}}$.

If $d_i>R$, then $e_i\ne0$ exactly when the next unused entry
of $U_R$ exists and has the form $(d_i,e)$, in which case $e_i=e$.
Indeed, suppose $e_i=0$. If $j>i$ is the next index with
$e_j\ne0$, then $d_{u+1}=d_u-1$ for $i\le u<j$. Hence
\[
d_j=d_i-(j-i)<d_i.
\]

If $d_i\le R$, let $I$ be the unique interval in $\mathcal B$
containing $i$. The first component of the triple for $I$ is $r(i_I)$,
which is at most $r(i)$.
From $d_0,\ldots,d_i$ we can list in increasing order all
indices $0\le t\le i$ with $d_t\le R$.
For each recorded triple whose first component is $q\le r(i)$,
the corresponding time $t$ is the $q$th index in this list.
At the recorded height $j$, the unique interval
containing the recovered time $t$ is
\[
[u,u+m),\qquad m=2^jW,\qquad u=m\lfloor t/m\rfloor.
\]
Exactly one of these intervals contains $i$. We know its
starting integer $a_u$, so the recorded position $p_I$ gives
the entire error sequence on $I$, including $e_i$.
We can still recover $e_i$ even when $i_I$ lies in a sparse
interval preceding the dense block containing $i$.
No triple is needed for an interval $I\in\mathcal B$ if
$d_t>R$ for every $t\in I$.
This proves (ii).

\stage{Counting possible values}
Let $s$ be the number of recorded triples and put
$d_{\max}=\lfloor k/(\alpha W)\rfloor$.
By \eqref{eq:height},
$0\le s,d_*\le d_{\max}$. The pair $(s,d_*)$ therefore has
at most $(d_{\max}+1)^2$ possible values. For fixed $s,d_*$,
the remaining choices are bounded as follows.
\begin{center}
\small
\begin{tabular}{@{}ll@{}}
\toprule
Part of the record & Upper bound on the number of possible values\\
\midrule
List $U_R$ & $e^{\sigma(R)k}$\\[2pt]
Tree of selected blocks & $2^{1+2A_*+2(D+2)(h_*+1)}$\\[2pt]
Counts $(t_j)_{j=0}^{d_*}$ & $\binom{k+d_*+1}{d_*+1}$\\[3pt]
Recorded ranks & $\binom{M_*}{s}$\\[3pt]
Heights and list positions & $2^{2A_*+s}(W+2)^s$\\
\bottomrule
\end{tabular}
\end{center}

The first bound follows from Corollary~\ref{cor:code}.
For the second bound, let $I=[u,u+m)$ be an ancestor of a
selected block. If $I$ has height $j$ and $u+Dm\le N$, then
$I\in\mathcal S_j$.
At height $j$, a node meeting $[0,N)$ with $u+Dm>N$
satisfies $N-Dm<u<N$, where $m=2^jW$.
There are at most $D+2$ such multiples of $m$. Thus the tree has
at most $A_*+(D+2)(h_*+1)$ internal vertices.
Use one binary digit to indicate whether the tree is empty.
For a nonempty tree, visit the root first and then the left and
right subtrees in that order. At each internal vertex use two
binary digits to indicate which children are present. Since the
leaves all have height zero, this determines the tree. Padding
with zeros to the maximum integer length gives the stated bound.

The counts are nonnegative integers with $\sum_{j=0}^{d_*}t_j\le k$.
Adding the remaining number of errors as one more coordinate gives
the third bound. The $s$ ranks are distinct and belong to
$\{1,\ldots,M_*\}$, which gives the fourth bound.

For the last bound, let $I_1,\ldots,I_s$ be the intervals for which
triples were recorded, in increasing order of the recorded ranks.
Their heights are nonnegative integers
with sum at most $\lfloor A_*\rfloor$. Thus there are at most
$\binom{\lfloor A_*\rfloor+s}{s}\le2^{A_*+s}$ possible height
sequences. For fixed heights the number of choices of the
list positions is at most
\[
\prod_{i=1}^{s}\bigl(2^{j(I_i)}W+2\bigr)
\le 2^{\sum_{i=1}^{s}j(I_i)}(W+2)^s
\le 2^{A_*}(W+2)^s.
\]
The empty product is one.

If $d_{\max}=0$, there are no dense blocks and no recorded triples.
The tree is empty and $t_0=k$.
Only $U_R$ can vary. Otherwise
\[
1\le d_{\max}\le k,\qquad k/d_{\max}<2\alpha W,\qquad
d_{\max}+1\le2d_{\max}.
\]
For $1\le j\le n$, we use $\log\binom nj\le j\log(en/j)$.
Since $t\log(en/t)$ is increasing for $0<t\le n$, we obtain
\[
\log\binom{k+d_*+1}{d_*+1}+\log\binom{M_*}{s}
\le C_{\alpha,R}d_{\max}\log(W+2).
\]
Here the second logarithm is zero if $s=0$.
Taking natural logarithms of the bounds in the table and
including the choices of $(s,d_*)$, we get
\[
\log\#Y(\mathcal X)
\le \sigma(R)k+4A_*\log 2
+C_{\alpha,R}\bigl(d_{\max}\log(W+2)+h_*+1\bigr).
\]
Now $h_*+1\le C\log(N+2)$ and $d_{\max}\le k/(\alpha W)$.
Substituting the value of $A_*$ proves \eqref{eq:record}
with $C_0=16D^2(D+1)\log 2$. The construction does not depend
on $\mathcal X$, so restricting the family requires no change
in the record.
\end{proof}

\newpage

\section{A weight bound for each record}\label{sec:stop}

We first count the possible lengths of a sparse interval.
The record $Y$ gives the number $t$ of nonzero errors in the
interval, but the interval may continue after its last error.
If a dense block follows, the $(t+1)$st nonzero error from
the start of the interval lies in that block. Its position
therefore determines the length of the interval.

Counting all multiples of $W$ up to $N$ gives $N/W+1$ possible
lengths. We need an estimate independent of $N$.

\begin{lemma}\label{lem:stop}
Let $\mathcal X$ be as in Lemma~\ref{lem:record}, with
$N,a_0,k$ fixed. Let $\varnothing\ne\mathcal C\subseteq\mathcal X$
and suppose that $Y$ is constant on $\mathcal C$.
Fix $j\in\{0,\ldots,d_*\}$.
Suppose that the sparse interval $J_j(x)$ starts at the same
step $s$ for every $x\in\mathcal C$ and that the errors
$(e_u(x))_{0\le u<s}$ are the same for all $x\in\mathcal C$.
We write
\[
J_j(x)=[s,s+h(x)),\qquad
t=t_j=\sum_{u=s}^{s+h(x)-1}\ind_{\{e_u(x)\ne0\}}.
\]
Then for every $\epsilon>0$,
\begin{equation}\label{eq:stop}
\log\#\{h(x):x\in\mathcal C\}\le\epsilon t+C_{\epsilon,R}.
\end{equation}
For fixed $P,Q$, the constant depends only on $\epsilon$ and $R$.
If $j=d_*$, then $h(x)=N-s$ for every $x\in\mathcal C$.
\end{lemma}

\begin{proof}
The last interval ends at $N$, so suppose that $j<d_*$.
All paths have the same $a_s$, since $a_0$ and the preceding
errors are fixed. For $x\in\mathcal C$, let
\[
i(x)=\min\left\{v\in\{s,\ldots,N-1\}:
\sum_{u=s}^{v}\ind_{\{e_u(x)\ne0\}}=t+1\right\}.
\]
This is the index of the first nonzero error in the next dense
block. Hence
\[
s+h(x)=W\lfloor i(x)/W\rfloor.
\]
It suffices to count the possible values of $i(x)$.
Let $i_*=\max_{x\in\mathcal C}i(x)$.
We choose $x_*\in\mathcal C$ such that $i(x_*)=i_*$.
Use a star for the quantities associated with $x_*$.

\stage{Comparing the paths up to the first error in the next block}
We fix $x\in\mathcal C$ and put $i=i(x)$ and $y=x-x_*$.
Since $i\le i_*$, each path has at most $t+1$ nonzero
errors on $[s,i+1)$. For $v\in\{x,x_*\}$, \eqref{eq:res} gives
\[
\sum_{u=s}^{i+1}|z_u(v)|
\le\frac{1+\sum_{u=s}^{i}\ind_{\{e_u(v)\ne0\}}}{1-\lambda}
\le\frac{t+2}{1-\lambda}.
\]
Since $|z_u(y)|\le |z_u(x)|+|z_u(x_*)|$ and
$e_u(y)=Qz_u(y)-Pz_{u+1}(y)$ is an integer,
\[
\sum_{u=s}^{i}\ind_{\{e_u(y)\ne0\}}
\le(P+Q)\sum_{u=s}^{i+1}|z_u(y)|
\le C_{\mathrm{diff}}(t+2),\qquad
C_{\mathrm{diff}}=\frac{2(P+Q)}{1-\lambda}.
\]

We claim that there is an integer $M=M(t)\ge1$ with
$\log M=o(t)$ as $t\to\infty$ such that
\begin{equation}\label{eq:near}
|\beta^{i-M}(x-x_*)|<1/8\qquad\text{whenever }i-s\ge M.
\end{equation}
For every integer $m\ge1$, we put
\[
\kappa(m)=\min_{1/8\le |v|\le1}
\sum_{u=0}^{m-1}\ind_{\{e_u(v)\ne0\}}.
\]
Applying Lemma~\ref{lem:annuli} on $1/8\le|v|\le1$ to the
intervals $[H^p,H^{p+1})$ with $p\ge0$ and $H^{p+1}\le m$,
as in Section~\ref{sec:ar}, gives $\kappa(m)/\log m\to\infty$.
We choose $M$ to be the least positive integer with
$\kappa(M)>C_{\mathrm{diff}}(t+2)$. For each $\eta>0$,
$\kappa(\lceil e^{\eta t}\rceil)>C_{\mathrm{diff}}(t+2)$ for all sufficiently
large $t$. Thus $M\le\lceil e^{\eta t}\rceil$ eventually,
which proves $\log M=o(t)$.

Suppose that $i-s\ge M$ and \eqref{eq:near} fails.
Let $v$ be the least integer in $[s,i-M]$ with
$|\beta^v y|\ge1/8$. If $v=s$, then $|\beta^s y|<1$
because the two starting integers agree at $s$.
If $v>s$, then $|\beta^v y|<\beta/8<1$.
In either case $1/8\le|\beta^v y|\le1$, so
\[
C_{\mathrm{diff}}(t+2)<\kappa(M)
\le\sum_{u=0}^{M-1}\ind_{\{e_u(\beta^v y)\ne0\}}
=\sum_{u=v}^{v+M-1}\ind_{\{e_u(y)\ne0\}}
\le C_{\mathrm{diff}}(t+2).
\]
This contradiction proves \eqref{eq:near}.

\stage{Counting the possible positions}
There are at most $M$ choices for $i$ with $i-s<M$.
For the remaining choices put $\ell=i-M$.
We distinguish three cases.

\begin{enumerate}
\item[(i)] \emph{$|z_\ell^*|\ge1/4$.}
Each $\ell$ determines $i=\ell+M$. By \eqref{eq:res},
the number of such indices is at most
\[
4\sum_{u=s}^{i_*}|z_u^*|\le\frac{4(t+2)}{1-\lambda}.
\]

\item[(ii)] \emph{$|z_\ell^*|<1/4$ and $e_u^*\ne0$ for some
$\ell\le u\le i$.}
For each such $u$, we have $u\le i\le u+M$.
Since
\[
\#\{s\le u\le i_*:e_u^*\ne0\}=t+1,
\]
there are at most $(M+1)(t+1)$ choices for $i$.

\item[(iii)] \emph{$|z_\ell^*|<1/4$ and $e_u^*=0$ for
$\ell\le u\le i$.}
By \eqref{eq:near}, $|\beta^\ell x-a_\ell^*|<1/8+1/4<1/2$,
so $a_\ell(x)=a_\ell^*$.
Removing the $t+1$ indices $u$ with $e_u^*\ne0$ from
$\{s,\ldots,i_*\}$ leaves at most $t+2$ maximal intervals
of consecutive integers. One of these intervals contains
$\{\ell,\ldots,i\}$.

On each such interval, $d_{u+1}^*=d_u^*-1$, so $u+d_u^*$
has a constant value $A$. Here we use
$d_u^*=\min\{\nu_P(a_u^*),N-u\}$.
Let $q$ be the first index in $[\ell,i]$ with $e_q(x)\ne0$.
Such an index exists since $e_i(x)\ne0$. Both paths have
zero errors from $\ell$ to $q-1$, so $a_q(x)=a_q^*$ and
\[
D_q(x)=d_q(x)=d_q^*,\qquad q=A-D_q(x).
\]
The number of nonzero errors before $s$ is fixed. Thus the
entry for $q$ is one of the next $t+1$ entries of the common
list $U_R$.
Each such entry allows at most $R+1$ possible values of $D_q(x)$.
For each $A$ there are therefore at most $(t+1)(R+1)$
possible values of $q$. Since $q\le i\le q+M$, this gives
at most $(t+2)(t+1)(R+1)(M+1)$ choices for $i$.
\end{enumerate}

Combining the bounds gives
\[
\#\{h(x):x\in\mathcal C\}\le\#\{i(x):x\in\mathcal C\}
\le C(R+1)(t+2)^2(M+1).
\]
Since $\log(M(t)+1)=o(t)$, taking logarithms gives
\eqref{eq:stop} for all sufficiently large $t$.
Enlarge $C_{\epsilon,R}$ to cover the remaining values,
including $t=0$.
\end{proof}

\begin{note}\label{note:horizon}
If $s+h<N$, the next dense block is $[s+h,s+h+W)$.
Once $h$ is fixed, we can therefore check whether this block
belongs to $S$.
Lemma~\ref{lem:stop} uses the original list $U_R$ and the
depths $\min\{\nu_P(a_u),N-u\}$. For $h>0$, we apply
Lemma~\ref{lem:det} to the path starting at $\beta^s x$
with length $h$. The depths on this interval are then
$\min\{\nu_P(a_u),s+h-u\}$ for $s\le u<s+h$.
No additional list is included in $Y$.
\end{note}

\stage{A deterministic sum at fixed lengths}

Let $b$ be the digit block length in
Section~\ref{sec:counts}, and let $F_L$ be the function
defined in Section~\ref{sec:rows}.
For a path of length $N$, consider blocks of length $W$
as in Section~\ref{sec:cover}.
Assume that
\[
b\mid L,\qquad L\mid W,\qquad W\mid N,\qquad
W\ge m_0(K),\qquad \alpha W\ge K,
\]
where $0<\alpha<1$, $K\ge1$ is an integer and
$m_0(K)$ is given by Lemma~\ref{lem:compare}.
We use the family $\mathcal X$ of Section~\ref{sec:counts}
with fixed $N,a_0,k$. On each nonempty subset
$\mathcal C\subseteq\mathcal X$ with a common record $Y$,
the set $S$ of selected blocks, the number $d_*$ of dense blocks
and the counts $(t_j)_{j=0}^{d_*}$ are fixed.
The sparse intervals $J_j(x)$ may still depend on $x$.

For $x\in\mathcal C$, we put $A(x)=\bigcup_{j=0}^{d_*}J_j(x)$.
For $A\subseteq[0,N)$, let
\[
\mathcal I_L(A)=
\{[qL,(q+1)L):q\in\Z,\ 0\le q<N/L,\ [qL,(q+1)L)\subseteq A\}.
\]
For each $B\in S$, let $E_B$ be a word of $W/b$ counts.
Write $E=(E_B)_{B\in S}$. For $B=[s,s+W)\in S$, its weight is
\[
e^{-\cost_{E_B}(x)}
=w_{E_B}(\beta^s x)
=\prod_{q=0}^{W/b-1}g_{(E_B)_q}\bigl(z(s+bq,x)\bigr).
\]
We assign weight one to every dense block outside $S$.
With $\cost_E(x)=\sum_{B\in S}\cost_{E_B}(x)$, the sum to be
estimated is
\begin{equation*}\tag{U}\label{eq:classweight}
U_{\mathcal C}(E)=\sum_{x\in\mathcal C}
\exp\left(-\cost_E(x)-\sum_{I\in\mathcal I_L(A(x))}F_L(I,x)\right).
\end{equation*}
Empty sums are zero and empty products are one.

For a word $\tau\in\{0,\ldots,b\}^{W/b}$, we write $Z_0(\tau)$
for the row sum in \eqref{eq:row} at length $W$ with ordinary
rounding. With $I_h=[h-1/2,h+1/2)$, this is
\[
Z_0(\tau)=\sup_{h\in\Z}\sum_{l\in\Z}
\sup_{\substack{y\in I_h\\ \beta^W y\in I_l}} w_\tau(y).
\]
A term with no admissible $y$ is zero.

\begin{proposition}\label{prop:fixedclass}
Let $b,L,W,N$ be positive integers satisfying
\[
b\mid L,\qquad L\mid W,\qquad W\mid N,\qquad
W\ge m_0(K),\qquad \alpha W\ge K.
\]
Suppose that $\varnothing\ne\mathcal C\subseteq\mathcal X$
and that $Y(x)$ is constant on $\mathcal C$.
Let $S$ be the common set of selected blocks.
Then for every $\epsilon>0$ and every choice of
$E_B\in\{0,\ldots,b\}^{W/b}$ for $B\in S$,
\begin{equation}\label{eq:treecost}
U_{\mathcal C}(E)
\le e^{T_{L,W}}(W+1)^{\#S}\prod_{B\in S}Z_0(E_B),
\end{equation}
where
\[
T_{L,W}=2\epsilon k+(C_{\epsilon,R}+C_{\epsilon,L})
\left(1+\frac{k}{\alpha W}\right).
\]
The nonnegative constants $C_{\epsilon,R}$ and $C_{\epsilon,L}$
are those in Lemmas~\ref{lem:stop} and~\ref{lem:det}, respectively.
They are independent of $N,W,a_0,k,\mathcal C$ and $E$.
\end{proposition}

\begin{proof}
For each sparse interval we first sum over its possible lengths
and then, for each length, over its possible error sequences.
Each of these two estimates contributes $\epsilon t_j$ to the
exponent. We use \eqref{eq:sumtree} because the possible lengths
and sequences depend on the preceding errors.

\emph{The tree of choices.}
Start with $\mathcal C$ at the root. For $j=0,\ldots,d_*$,
partition the current set of points successively according to
\begin{enumerate}
\item[(a)] the length of $J_j(x)$,
\item[(b)] the error sequence on $J_j(x)$,
\item[(c)] the error sequence on the next dense block, if $j<d_*$.
\end{enumerate}
Each nonempty part gives one child. We include the last length,
even though it is determined by the preceding choices. An empty
interval has length zero and one empty error sequence.

At each vertex the preceding lengths and errors determine
the current time $s$ and the integer $a_s$. At the start of a
dense block its position determines whether it belongs to $S$.
At a leaf all $N$ errors are known. Together with $a_0$ they
determine $a_N$, which identifies a unique point of $\mathcal X$.
Thus the leaves correspond bijectively to the points of $\mathcal C$.

For each edge we take the maximum of the corresponding factor
over the points in the child.
We now bound the sum of the weights of the edges leaving
each vertex. We write $\mathcal D$ for the set of points at that vertex.

\emph{(i) Length of a sparse interval.}
Each possible length has weight one. The points of $\mathcal D$
have the same errors before $s$ and the interval contains
$t_j$ nonzero errors. By Lemma~\ref{lem:stop},
\[
\#\{|J_j(x)|:x\in\mathcal D\}\le e^{\epsilon t_j+C_{\epsilon,R}}.
\]

\emph{(ii) Error sequence on a sparse interval.}
We fix the length $h$ of $J_j(x)=[s,s+h)$. If $h=0$, the
only edge has weight one. Suppose that $h>0$. For this interval
write
\[
u(x)=(e_i(x))_{i=s}^{s+h-1},\qquad
\mathcal U=\{u(x):x\in\mathcal D\},\qquad
\mathcal D_u=\{x\in\mathcal D:u(x)=u\}.
\]
Both $s$ and $h$ are multiples of $W$, hence of $L$. For
$u\in\mathcal U$ the edge weight is
\[
w_u=\max_{x\in\mathcal D_u}
\exp\left(-\sum_{q=s/L}^{(s+h)/L-1}F_L([qL,(q+1)L),x)\right).
\]
We choose $x_u\in\mathcal D_u$ attaining this maximum and put
\[
Z_*=\sum_{u\in\mathcal U}w_u,\qquad p_u=w_u/Z_*.
\]
Give $\beta^s x_u$ probability $p_u$ for each $u\in\mathcal U$.
The resulting paths of length $h$ have the same starting integer
$a_s$ and exactly $t_j$ nonzero errors. Their error sequences
are distinct, even if some terminal integers coincide. Thus
the entropy of the error sequence is
$\HH(p)=-\sum_{u\in\mathcal U}p_u\log p_u$.

By Section~\ref{sec:rows}, $F_L$ satisfies the hypothesis of
Lemma~\ref{lem:det}. The cost of the path starting at
$\beta^s x_u$ is $-\log w_u$. Applying that lemma at length $h$
gives
\[
\HH(p)\le-\sum_{u\in\mathcal U}p_u\log w_u
+\epsilon t_j+C_{\epsilon,L}.
\]
Substituting $p_u=w_u/Z_*$ yields
\[
\log Z_*=\HH(p)+\sum_{u\in\mathcal U}p_u\log w_u
\le\epsilon t_j+C_{\epsilon,L}.
\]
The points $x_u$ are used only for this estimate.
The child corresponding to $u$ still contains all of $\mathcal D_u$.

\emph{(iii) Error sequence on a dense block outside $S$.}
By Lemma~\ref{lem:record}(ii), the record and the preceding
errors determine each successive error on this block.
There is only one edge, of weight one.

\emph{(iv) Error sequence on a dense block in $S$.}
Let $B=[s,s+W)\in S$ and write $h_0=a_s$.
For each $l\in\Z$, let
\[
\mathcal U_l=\{(e_i(x))_{i=s}^{s+W-1}:
x\in\mathcal D,\ a_{s+W}(x)=l\}.
\]
Each sequence determines its terminal integer because $h_0$
is fixed. By Note~\ref{note:entropy}, $\#\mathcal U_l\le W+1$.
For $u\in\mathcal U_l$, let $w_u$ be the maximum of
$w_{E_B}(\beta^s x)$ over the points of $\mathcal D$ with
error sequence $u$ on $B$. Since $\beta^s x\in I_{h_0}$ and
$\beta^{s+W}x\in I_l$ for every such point,
\[
\sum_{l\in\Z}\sum_{u\in\mathcal U_l}w_u
\le (W+1)\sum_{l\in\Z}
\sup_{\substack{y\in I_{h_0}\\ \beta^W y\in I_l}}w_{E_B}(y)
\le (W+1)Z_0(E_B).
\]

\emph{Combining the estimates.}
Each path from the root to a leaf contains one choice of length
and one choice of error sequence for each of the $d_*+1$ sparse
intervals. Each block in $S$ occurs exactly once. The product
of the edge weights bounds the corresponding summand in
\eqref{eq:classweight}. Hence \eqref{eq:sumtree} gives
\[
U_{\mathcal C}(E)\le
\exp\left(2\epsilon\sum_{j=0}^{d_*}t_j
+(d_*+1)(C_{\epsilon,R}+C_{\epsilon,L})\right)
(W+1)^{\#S}\prod_{B\in S}Z_0(E_B).
\]
Since $\sum_{j=0}^{d_*}t_j\le k$ and $d_*\alpha W\le k$,
this proves \eqref{eq:treecost}.
\end{proof}

\begin{example}[Different error sequences for the same $a_0$ and $a_4$]
Let $\lambda=2/3$, $N=8$, $x_1=24/25$ and $x_2=1$.
Under ordinary rounding, we have
\[
\begin{array}{c|rrrrr|rrrr}
j&0&1&2&3&4&5&6&7&8\\ \hline
a_j(x_1)&1&1&2&3&5&7&11&16&25\\
a_j(x_2)&1&2&2&3&5&8&11&17&26
\end{array}
\]
Although $a_0(x_1)=a_0(x_2)=1$ and
$a_4(x_1)=a_4(x_2)=5$, the error sequences on
$[0,4)$ are different:
\[
(e_j(x_1))_{j=0}^{3}=(-1,1,0,1),
\qquad
(e_j(x_2))_{j=0}^{3}=(1,-2,0,1).
\]
For $W=4$, $K=1$, $R=3$ and $\alpha=7/8$, both paths
have three nonzero errors on $[0,4)$ and four on $[4,8)$.
The only dense block is $[4,8)$, which is selected.
All seven entries of $U_R$ are blank in both cases.
Thus
\[
Y(x_1)=Y(x_2),\qquad a_8(x_1)=25\ne26=a_8(x_2).
\]
This explains why the proof of
Proposition~\ref{prop:fixedclass} distinguishes error
sequences even when their terminal integers coincide.
The example illustrates only the construction of the
record and does not require the length assumptions
of the proposition.
\end{example}

\newpage

\section{Choosing the lengths and proving Theorem A}\label{sec:assemble}

In \eqref{eq:classavg} we average over the counts outside the
selected blocks. On the sparse intervals this gives the weight
$e^{-\overline F_L(I,x)}$ for each group $I$ of length $L$.
To apply Proposition~\ref{prop:fixedclass}, we compare the product
of these weights with the corresponding product of
$e^{-F_L(I,x)}$ in \eqref{eq:classweight}.

Let $b$ be the length of the digit blocks in
Section~\ref{sec:counts}. Let $L,W,N$ be positive integers with
\[
b\mid L,\qquad L\mid W,\qquad W\mid N.
\]
As in Section~\ref{sec:rows}, $F_L$ and $\overline F_L$ are
the negative logarithms of the conditional and unconditional
means, respectively. For $F_L$ we condition on
$A_w\le e^{-\gamma L}$ for the word $w$ of $L/b$ counts.
Let $C$ and $\kappa>0$ be the constants in \eqref{eq:diff}.
We put $B_0=(1-\lambda)^{-1}$ and choose the parameter $\alpha$
of Section~\ref{sec:cover} so that
\[
0<\alpha<1/2,\qquad 2CB_0\alpha<\kappa/2.
\]

For a path of length $N$ starting at $x$, we use the ordinary
rounding convention of Section~\ref{sec:path}. Thus
\[
a_i=\lfloor\beta^i x+1/2\rfloor,\qquad
z_i=\beta^i x-a_i\quad(0\le i\le N),\qquad
e_i=Pa_{i+1}-Qa_i\quad(0\le i<N).
\]
For integers $0\le s<t\le N$, we write
\[
k([s,t))=\sum_{i=s}^{t-1}\ind_{\{e_i\ne0\}},
\qquad k=k([0,N)).
\]
As in Section~\ref{sec:stop}, $A(x)$ is the union of the
blocks $B=[pW,(p+1)W)$ with $0\le p<N/W$, $p\in\Z$,
and $k(B)<\alpha W$. We use the notation
\[
\mathcal I_L(A(x))=
\{[qL,(q+1)L):q\in\Z,\ 0\le q<N/L,\ [qL,(q+1)L)\subseteq A(x)\}.
\]

Although $k(B)/W<\alpha$, a subinterval $I$ of length $L$
may have $k(I)/L\ge2\alpha$. We call such an interval
$I\in\mathcal I_L(A(x))$ exceptional. Let $B_{L,W}(x)$
denote the total length of the exceptional intervals, so that
\[
B_{L,W}(x)=L\,\#\{I\in\mathcal I_L(A(x)):k(I)\ge2\alpha L\}.
\]

\begin{lemma}\label{lem:costcompare}
Suppose that $b\mid L$, $L\mid W$, $W\mid N$,
$0<\alpha<1/2$ and $2CB_0\alpha<\kappa/2$.
For every path of length $N$ with $k$ nonzero errors,
\begin{equation}\label{eq:lowcompare}
\sum_{I\in\mathcal I_L(A(x))}F_L(I,x)
\le \overline{\cost}_{A(x)}(x)
+B_2e^{-\kappa L/2}(k+1)+B_3B_{L,W}(x),
\end{equation}
where $B_2=CB_0e^{CB_0}$ and $B_3=C/4$.
In particular, these constants are independent of $L,W,N$ and $x$.
\end{lemma}

\begin{proof}
For $I=[qL,(q+1)L)\in\mathcal I_L(A(x))$, we put
\[
\Phi_I=\sum_{i=qL}^{(q+1)L-1}|z_i|^2.
\]
Since $|z_i|\le1/2$, summing \eqref{eq:res} on $I$ gives
\[
\Phi_I\le\sum_{i=qL}^{(q+1)L-1}|z_i|
\le B_0\bigl(k(I)+1\bigr).
\]

If $k(I)<2\alpha L$, then
$C\Phi_I\le CB_0+2CB_0\alpha L\le CB_0+\kappa L/2$.
By \eqref{eq:diff} and $e^t-1\le te^t$ for $t\ge0$,
\[
F_L(I,x)-\overline F_L(I,x)
\le e^{-\kappa L}\bigl(e^{C\Phi_I}-1\bigr)
\le Ce^{CB_0}e^{-\kappa L/2}\Phi_I.
\]
If $k(I)\ge2\alpha L$, we use $\overline F_L(I,x)\ge0$
and $|z_i|\le1/2$ to obtain
\[
F_L(I,x)-\overline F_L(I,x)\le F_L(I,x)\le C\Phi_I\le CL/4.
\]

For the first estimate we sum $\Phi_I$ over the disjoint
intervals before applying \eqref{eq:res} to the whole path.
This gives
\[
\sum_{\substack{I\in\mathcal I_L(A(x))\\ k(I)<2\alpha L}}\Phi_I
\le\sum_{i=0}^{N-1}|z_i|^2\le B_0(k+1).
\]
For the exceptional intervals the second estimate gives
\[
\sum_{\substack{I\in\mathcal I_L(A(x))\\ k(I)\ge2\alpha L}}
\bigl(F_L(I,x)-\overline F_L(I,x)\bigr)
\le \frac C4 B_{L,W}(x).
\]
Finally, the counts on disjoint groups of digit blocks are
independent under the original law. Hence, by the definition
in Section~\ref{sec:rows},
\[
\overline{\cost}_{A(x)}(x)
=\sum_{I\in\mathcal I_L(A(x))}\overline F_L(I,x).
\]
Combining the two estimates proves \eqref{eq:lowcompare}.
\end{proof}

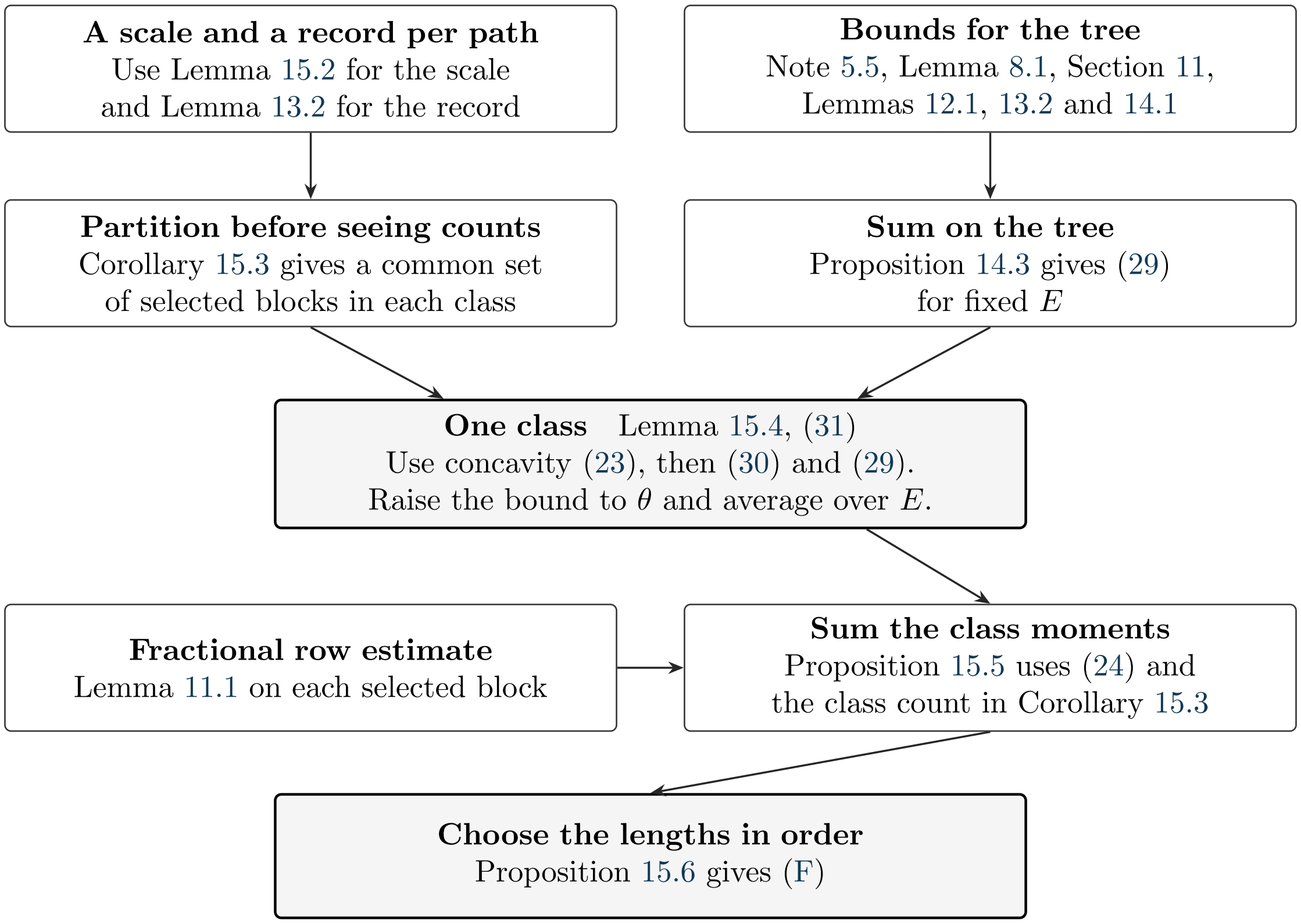
\begin{figure}[!ht]
\centering
\begin{tikzpicture}[chart]
\node[big] (l1) at (0,0) {\nodehead{A scale and a record per path}\\
Use Lemma~\ref{lem:scalelist} for the scale\\
and Lemma~\ref{lem:record} for the record};
\node[big] (r1) at (220,0) {\nodehead{Bounds for the tree}\\
Note~\ref{note:entropy}, Lemma~\ref{lem:det}, Section~\ref{sec:rows},\\
Lemmas~\ref{lem:sumtree}, \ref{lem:record} and~\ref{lem:stop}};
\node[big] (l2) at (0,63) {\nodehead{Partition before seeing counts}\\
Corollary~\ref{cor:partition} gives a common set\\
of selected blocks in each class};
\node[big] (r2) at (220,63) {\nodehead{Sum on the tree}\\
Proposition~\ref{prop:fixedclass} gives \eqref{eq:treecost}\\
for fixed $E$};
\node[final] (cl) at (110,128) {\nodehead{One class}\quad Lemma~\ref{lem:oneclass}, \eqref{eq:oneclass}\\
Use concavity \eqref{eq:classavg}, then \eqref{eq:lowcompare} and \eqref{eq:treecost}.\\
Raise the bound to $\theta$ and average over $E$.};
\node[big] (l3) at (0,194) {\nodehead{Fractional row estimate}\\
Lemma~\ref{lem:row} on each selected block};
\node[big] (r3) at (220,194) {\nodehead{Sum the class moments}\\
Proposition~\ref{prop:classcost} uses \eqref{eq:classsum} and\\
the class count in Corollary~\ref{cor:partition}};
\node[final] (fl) at (110,255) {\nodehead{Choose the lengths in order}\\
Proposition~\ref{prop:finite} gives \eqref{eq:finite}};
\draw[flow] (l1)--(l2);
\draw[flow] (r1)--(r2);
\draw[flow] (l2.south)--([xshift=-67pt]cl.north);
\draw[flow] (r2.south)--([xshift=67pt]cl.north);
\draw[flow] ([xshift=70pt]cl.south)--(r3.north);
\draw[flow] (l3)--(r3);
\draw[flow] (r3.south)--(fl.north);
\end{tikzpicture}
\caption{The proof of \eqref{eq:finite}. In each class we first average over the
counts outside the selected blocks, keeping $E$ fixed. The power $\theta$
applies to the whole sum over terminals in the class.}
\label{fig:lower}
\end{figure}

Figure~\ref{fig:lower} summarizes the proof of \eqref{eq:finite}.
The comparison in Lemma~\ref{lem:costcompare} is used to estimate
the moment of each class in Lemma~\ref{lem:oneclass}.

\stage{Selection of the scale before sampling the counts}

We now choose a pair of lengths $L,W$ for each path so that
the last term in \eqref{eq:lowcompare} is small. We fix positive
integers $J,K,R$. With $b$ and $\alpha$ as in
Lemma~\ref{lem:costcompare}, we choose positive integers
$L_0,\ldots,L_J$ satisfying
\[
b\mid L_0,\qquad L_j\mid L_{j+1}\quad(0\le j<J),\qquad L_J\mid N.
\]
For each $j\in\{0,\ldots,J-1\}$ we require
\[
L_{j+1}\ge m_0(K),\qquad \alpha L_{j+1}\ge K,
\]
where $m_0(K)$ is given by Lemma~\ref{lem:compare}.
The lengths are the same for all paths. Only the choice of
the index $j$ may depend on $x$.

For $0\le j\le J$, let $\mathcal P_j$ be the partition of
$[0,N)$ into the intervals
\[
I_{j,q}=[qL_j,(q+1)L_j),\qquad q=0,\ldots,N/L_j-1.
\]
Since $L_j\mid L_{j+1}$, each $I\in\mathcal P_j$ with $j<J$
lies in a unique $B\in\mathcal P_{j+1}$. By the definition
preceding Lemma~\ref{lem:costcompare}, $I$ is exceptional if
\[
\frac{k(I)}{L_j}\ge2\alpha,\qquad
\frac{k(B)}{L_{j+1}}<\alpha.
\]
The total length of these intervals is $B_{L_j,L_{j+1}}(x)$.

\begin{lemma}\label{lem:scalelist}
Let $L_0,\ldots,L_J$ be positive integers with
$L_j\mid L_{j+1}$ for $0\le j<J$ and $L_J\mid N$.
For every path $x$ of length $N$ with
$k=\sum_{i=0}^{N-1}\ind_{\{e_i(x)\ne0\}}$ nonzero errors,
\[
\alpha^2\sum_{j=0}^{J-1}B_{L_j,L_{j+1}}(x)\le k.
\]
\end{lemma}

\begin{proof}
We fix $x$ and let $f(i)=\ind_{\{e_i(x)\ne0\}}$ for $0\le i<N$.
For $0\le j\le J$, let $p_j$ be the average of $f$ on each
interval of $\mathcal P_j$. Thus, for $0\le q<N/L_j$,
\[
p_j(i)=\frac{1}{L_j}\sum_{t=qL_j}^{(q+1)L_j-1}f(t),
\qquad i\in I_{j,q}\cap\Z.
\]
We use counting measure on $\{0,\ldots,N-1\}$, so that
$\|p_j\|_2^2=\sum_{i=0}^{N-1}|p_j(i)|^2$.

Fix $0\le j<J$. On each exceptional interval $I\in\mathcal P_j$,
we have $p_j(i)\ge2\alpha$ and $p_{j+1}(i)<\alpha$ for
every $i\in I\cap\Z$. Hence
\[
\alpha^2 B_{L_j,L_{j+1}}(x)
\le\sum_{i=0}^{N-1}|p_j(i)-p_{j+1}(i)|^2
=\|p_j-p_{j+1}\|_2^2.
\]
Each interval of $\mathcal P_{j+1}$ is a union of intervals
of $\mathcal P_j$. Thus $p_{j+1}$ is the average of $p_j$
on each such interval, and
\[
\sum_{i=qL_{j+1}}^{(q+1)L_{j+1}-1}
\bigl(p_j(i)-p_{j+1}(i)\bigr)=0,\qquad 0\le q<N/L_{j+1}.
\]
Since $p_{j+1}$ is constant on each of these intervals,
$p_j-p_{j+1}$ is orthogonal to $p_{j+1}$. It follows that
\[
\|p_j-p_{j+1}\|_2^2=\|p_j\|_2^2-\|p_{j+1}\|_2^2.
\]
Summing over $j$ and using $0\le p_0(i)\le1$, we obtain
\[
\alpha^2\sum_{j=0}^{J-1}B_{L_j,L_{j+1}}(x)
\le\|p_0\|_2^2-\|p_J\|_2^2
\le\sum_{i=0}^{N-1}p_0(i)=\sum_{i=0}^{N-1}f(i)=k.
\]
\end{proof}

We apply Lemma~\ref{lem:record} at each block length $W=L_{j+1}$.
We write $Y_{L_{j+1}}(x)$ for the resulting record and
$M_{L_{j+1}}$ for the bound in \eqref{eq:record}.

\begin{corollary}\label{cor:partition}
Let $\mathcal X$ be the family of Section~\ref{sec:counts}
with fixed $N,a_0,k$. For each $x\in\mathcal X$, the index
\[
j(x)=\min\left\{j\in\{0,\ldots,J-1\}:
B_{L_j,L_{j+1}}(x)\le\frac{k}{\alpha^2J}\right\}
\]
is well defined. For $0\le j<J$ and each possible value $y$
of $Y_{L_{j+1}}$, we put
\[
\mathcal C_{j,y}=
\{x\in\mathcal X:j(x)=j,\ Y_{L_{j+1}}(x)=y\}.
\]
The nonempty sets $\mathcal C_{j,y}$ form a partition of
$\mathcal X$ independent of the random word $\Omega$.
For each $j\in\{0,\ldots,J-1\}$,
\[
\#\{y:\mathcal C_{j,y}\ne\varnothing\}\le e^{M_{L_{j+1}}}.
\]
\end{corollary}

\begin{proof}
By Lemma~\ref{lem:scalelist},
\[
\min_{0\le j<J}B_{L_j,L_{j+1}}(x)
\le\frac1J\sum_{j=0}^{J-1}B_{L_j,L_{j+1}}(x)
\le\frac{k}{\alpha^2J}.
\]
Thus at least one index satisfies the required inequality.
Choose the least such index to assign each $x$ to exactly one class. Both the index and the record depend only on the path and are fixed before sampling the counts. For fixed $j$, \eqref{eq:record}
bounds the number of distinct records on
$\{x\in\mathcal X:j(x)=j\}$ by $e^{M_{L_{j+1}}}$.
\end{proof}

For a fixed nonempty class $\mathcal C=\mathcal C_{j,y}$,
we shall write $L=L_j$ and $W=L_{j+1}$. Then
$B_{L,W}(x)\le k/(\alpha^2J)$ for every $x\in\mathcal C$.

\stage{Two averages, in order}

Let $\mathcal C=\mathcal C_{j,y}$ be a nonempty class
in Corollary~\ref{cor:partition}, and put
\[
L=L_j,\qquad W=L_{j+1},\qquad 0\le j<J.
\]
All paths in $\mathcal C$ have the same set $S$ of
selected dense blocks, whereas the union $A(x)$ of
the nondense blocks may depend on $x$.

Recall from Section~\ref{sec:sumrules} that $E$ and $T$
denote the count words on $S$ and $S^c$, respectively.
They are independent, with distributions $\Pi_S$ and
$\Pi_{S^c}$. The partition in Corollary~\ref{cor:partition}
is independent of the random word $\Omega$.

By Corollary~\ref{cor:partition},
\[
B_{L,W}(x)\le\frac{k}{\alpha^2J},
\qquad x\in\mathcal C.
\]
With $B_2,B_3$ and $\kappa$ as in
Lemma~\ref{lem:costcompare}, we put
\[
\Delta_L=B_2e^{-\kappa L/2}(k+1)
+\frac{B_3k}{\alpha^2J}.
\]
We first average over $T$ with $E$ fixed and then
average over $E$.

\begin{lemma}
\label{lem:oneclass}
Let $\mathcal C=\mathcal C_{j,y}$ be a nonempty class
in Corollary~\ref{cor:partition}.
We put $L=L_j$ and $W=L_{j+1}$, and let $S$ be the common
set of selected blocks.
Then, for every $\epsilon>0$,
\begin{equation}\label{eq:oneclass}
\mathcal M(\mathcal C)
\le e^{\theta(\Delta_L+T_{L,W})}
(W+1)^{\theta\#S}
\left(\E_{\pi^{W/b}}[Z_0^\theta]\right)^{\#S},
\end{equation}
where $T_{L,W}$ is given in
Proposition~\ref{prop:fixedclass} and
\[
\E_{\pi^{W/b}}[Z_0^\theta]
=
\sum_{\omega\in\{0,\ldots,b\}^{W/b}}
\left(\prod_{i=0}^{W/b-1}\pi_{\omega_i}\right)
Z_0(\omega)^\theta.
\]
If $S=\varnothing$, the right-hand side of
\eqref{eq:oneclass} reduces to $e^{\theta(\Delta_L+T_{L,W})}$.
\end{lemma}

\begin{proof}
Fix $E$.
Since $0<\theta<1$, the concavity of
$u\mapsto u^\theta$ and \eqref{eq:classavg} give
\[
\E_T\left[
\left(\sum_{x\in\mathcal C}
e^{-\cost_E(x)-\cost_T(x)}\right)^\theta
\right]
\le
\left(\sum_{x\in\mathcal C}
e^{-\cost_E(x)-\overline{\cost}_{S^c}(x)}
\right)^\theta.
\]

For each $x\in\mathcal C$, $S^c$ is the disjoint union of $A(x)$
and the dense blocks outside $S$.
Since the cost is nonnegative and additive over disjoint
sets of blocks,
\[
\overline{\cost}_{S^c}(x)
\ge \overline{\cost}_{A(x)}(x).
\]
By Lemma~\ref{lem:costcompare} and the bound on
$B_{L,W}(x)$,
\[
\overline{\cost}_{A(x)}(x)
\ge \sum_{I\in\mathcal I_L(A(x))}F_L(I,x)-\Delta_L.
\]
Consequently, by \eqref{eq:classweight},
\[
\sum_{x\in\mathcal C}
e^{-\cost_E(x)-\overline{\cost}_{S^c}(x)}
\le e^{\Delta_L}U_{\mathcal C}(E).
\]

Applying Proposition~\ref{prop:fixedclass} with $E$ fixed,
we obtain
\[
U_{\mathcal C}(E)
\le e^{T_{L,W}}(W+1)^{\#S}
\prod_{B\in S}Z_0(E_B).
\]
Raising both sides to the power $\theta$ and averaging
over $E$ gives
\[
\mathcal M(\mathcal C)
\le e^{\theta(\Delta_L+T_{L,W})}(W+1)^{\theta\#S}
\E_E\left[\prod_{B\in S}Z_0(E_B)^\theta\right].
\]
The words $E_B$, $B\in S$, are independent and have
the common distribution $\pi^{W/b}$. Hence
\[
\E_E\left[\prod_{B\in S}Z_0(E_B)^\theta\right]
=
\prod_{B\in S}\E_{\pi^{W/b}}[Z_0^\theta]
=
\left(\E_{\pi^{W/b}}[Z_0^\theta]\right)^{\#S}.
\]
This proves \eqref{eq:oneclass}.
The same argument applies when $S$ or $S^c$ is empty,
with the convention that an empty product equals one.
\end{proof}

We now sum the fractional moments over the classes
in Corollary~\ref{cor:partition}.
For each $j\in\{0,\ldots,J-1\}$, let
\[
\mathcal Y_j=\{y:\mathcal C_{j,y}\ne\varnothing\}.
\]
By Corollary~\ref{cor:partition} and
Section~\ref{sec:cover},
\[
\#\mathcal Y_j\le e^{M_{L_{j+1}}},
\qquad
\#S\le\frac{k}{\alpha L_{j+1}}
\quad\text{on each class }\mathcal C_{j,y}.
\]

\begin{proposition}
\label{prop:classcost}
Let $\mathcal X$ be a nonempty finite family as in
Section~\ref{sec:counts}, with fixed $N,a_0,k$.
Let $J,K,R$ be positive integers and suppose that
\[
b\mid L_0,\qquad L_j\mid L_{j+1}\ (0\le j<J),
\qquad L_J\mid N.
\]
Assume also that
\[
L_{j+1}\ge m_0(K),\qquad
\alpha L_{j+1}\ge K,\qquad 0\le j<J.
\]
Then for every $\epsilon,\xi>0$,
\begin{equation}\label{eq:directcost}
\begin{aligned}
a\log\mathcal M(\mathcal X)
\le a\log J+\max_{0\le j<J}\Bigg\{
&aM_{L_{j+1}}+\Delta_{L_j}+T_{L_j,L_{j+1}}\\
&+\frac{k}{\alpha L_{j+1}}
\bigl(\log(L_{j+1}+1)+a\xi L_{j+1}+aC_\xi\bigr)
\Bigg\}.
\end{aligned}
\end{equation}
Here $a=1/\theta$, $M_W$ is given by \eqref{eq:record},
$T_{L,W}$ by Proposition~\ref{prop:fixedclass},
and $C_\xi$ by Lemma~\ref{lem:row}.
\end{proposition}

\begin{proof}
We fix $j\in\{0,\ldots,J-1\}$ and put
$L=L_j$ and $W=L_{j+1}$.
By Lemma~\ref{lem:row},
\[
\log\E_{\pi^{W/b}}[Z_0^\theta]\le\xi W+C_\xi.
\]
We may take $C_\xi\ge0$.
For each $y\in\mathcal Y_j$, we apply Lemma~\ref{lem:oneclass}.
Using $a\theta=1$, we obtain
\[
a\log\mathcal M(\mathcal C_{j,y})
\le\Delta_L+T_{L,W}
+\#S\bigl(\log(W+1)+a\xi W+aC_\xi\bigr).
\]
Since $\#S\le k/(\alpha W)$, it follows that
\[
a\log\mathcal M(\mathcal C_{j,y})
\le\Delta_L+T_{L,W}
+\frac{k}{\alpha W}
\bigl(\log(W+1)+a\xi W+aC_\xi\bigr).
\]

For $0\le j<J$, we write
\[
Q_j=\Delta_{L_j}+T_{L_j,L_{j+1}}
+\frac{k}{\alpha L_{j+1}}
\bigl(\log(L_{j+1}+1)+a\xi L_{j+1}+aC_\xi\bigr).
\]
By \eqref{eq:classsum} and the bound on $\#\mathcal Y_j$,
$$
\mathcal M(\mathcal X)
\le\sum_{j=0}^{J-1}
\sum_{y\in\mathcal Y_j}
\mathcal M(\mathcal C_{j,y})
\le\sum_{j=0}^{J-1}
\#\mathcal Y_j\,e^{Q_j/a}
\le\sum_{j=0}^{J-1}
e^{M_{L_{j+1}}+Q_j/a}
\le J\exp\left(
\max_{0\le j<J}\{M_{L_{j+1}}+Q_j/a\}
\right).
$$
Taking logarithms and multiplying by $a$ gives
\eqref{eq:directcost}.
\end{proof}

\stage{Successive choice of lengths}

Recall from Proposition~\ref{prop:fixedclass} that
\[
T_{L,W}=2\epsilon k+
(C_{\epsilon,R}+C_{\epsilon,L})
\left(1+\frac{k}{\alpha W}\right).
\]
For fixed $L$, the constant $C_{\epsilon,L}$ is
independent of $W$. In particular,
\[
\lim_{\substack{W\to\infty\\L\mid W}}
\frac{C_{\epsilon,R}+C_{\epsilon,L}}{\alpha W}=0.
\]
We therefore choose $L_0,\ldots,L_J$ successively.
Once $L_j$ is fixed, we choose $L_{j+1}$ sufficiently
large in terms of $C_{\epsilon,L_j}$.

\begin{proposition}
\label{prop:finite}
Let $\lambda\in(1/2,1)$ be rational and fix $0<v<1$.
Suppose $1<r<2$ and
\[
C_r=v^r+(1-v)^r<\lambda^{r-1}.
\]
We put $\theta=1-1/r$ and $a=1/\theta$.
We fix the parameters $b,p,q$ as in
Section~\ref{sec:counts}.

For every $\zeta>0$, there exist a positive integer
$N_0$ divisible by $b$ and a constant $C_\zeta>0$
such that
\[
a\log\mathcal M(\mathcal X)
\le\zeta(k+1)+C_\zeta\log(N+2)
\]
for every positive integer $N$ divisible by $N_0$,
every $a_0\in\Z$, every integer $0\le k\le N$,
and every nonempty finite set $\mathcal X$ satisfying
the following conditions:
\begin{enumerate}
\item[(i)] For every $x\in\mathcal X$,
\[
a_0(x)=a_0,\qquad
\sum_{i=0}^{N-1}\ind_{\{e_i(x)\ne0\}}=k.
\]

\item[(ii)] For all $x,y\in\mathcal X$,
\[
a_N(x)=a_N(y)\quad\Longrightarrow\quad x=y.
\]

\item[(iii)] The set $\mathcal X$ is chosen independently
of the count word $\Omega$.
\end{enumerate}
Here
\[
\mathcal M(\mathcal X)
=
\E_{\pi^{N/b}}\left[
\left(\sum_{x\in\mathcal X}w_\Omega(x)\right)^\theta
\right].
\]
The constants $N_0$ and $C_\zeta$ are independent of
$N,a_0,k$ and $\mathcal X$.
\end{proposition}

\begin{proof}
We fix $\zeta>0$.
We may take all additive constants to be nonnegative.
We choose $\alpha$ as in Lemma~\ref{lem:costcompare}.

\emph{Choice of $\epsilon,\xi,R,K$ and $J$.}
First choose $\epsilon,\xi>0$ sufficiently small
and then positive integers $R,K,J$ sufficiently large
that
\begin{equation}\label{eq:firstbudget}
2\epsilon+\frac{a\xi}{\alpha}+a\sigma(R)
+\frac{aC_0}{K}+\frac{B_3}{\alpha^2J}
<\frac{\zeta}{2}.
\end{equation}
This is possible since $\sigma(R)\to0$ as $R\to\infty$
and $C_0$ in \eqref{eq:record} is independent of
$R,K,W$.

\emph{Choice of $L_0,\ldots,L_J$.}
We choose a positive integer $L_0$ divisible by $b$
such that
\[
B_2e^{-\kappa L_0/2}<\frac{\zeta}{4}.
\]
Suppose that $L_j$ has been chosen for some
$0\le j<J$. Let $C_{\epsilon,L_j}$ be the constant
in Lemma~\ref{lem:det} for this value of $L_j$.
We choose $W=L_{j+1}>L_j$ such that
\[
L_j\mid W,\qquad W\ge m_0(K),\qquad \alpha W\ge K
\]
and
\begin{equation}\label{eq:nextbudget}
aC_{\alpha,R}\frac{\log(W+2)}{W}
+\frac{C_{\epsilon,R}+C_{\epsilon,L_j}
+\log(W+1)+aC_\xi}{\alpha W}
<\frac{\zeta}{4}.
\end{equation}
For fixed $L_j$, the left-hand side tends to zero
as $W\to\infty$ through multiples of $L_j$.
This defines $L_0,\ldots,L_J$ successively.

We put $N_0=L_J$. Let $N$ be any positive multiple of
$N_0$, and let $\mathcal X$ satisfy (i)--(iii).

\emph{Estimate of the fractional moment.}
We fix $0\le j<J$ and put $L=L_j$, $W=L_{j+1}$.
By \eqref{eq:record},
\[
aM_W=a\sigma(R)k+\frac{aC_0k}{K}
+aC_{\alpha,R}\left(
\frac{(k+1)\log(W+2)}{W}+\log(N+2)\right).
\]
Moreover,
\[
\Delta_L=B_2e^{-\kappa L/2}(k+1)
+\frac{B_3k}{\alpha^2J},
\]
and
\[
T_{L,W}=2\epsilon k+
(C_{\epsilon,R}+C_{\epsilon,L})
\left(1+\frac{k}{\alpha W}\right).
\]

Substituting these expressions into
\eqref{eq:directcost} and using $k\le k+1$,
we obtain
\begin{align*}
a\log\mathcal M(\mathcal X)
\le{}&
a\log J+aC_{\alpha,R}\log(N+2)\\
&+\max_{0\le j<J}
\bigl(C_{\epsilon,R}+C_{\epsilon,L_j}\bigr)\\
&+(k+1)\left(
2\epsilon+\frac{a\xi}{\alpha}
+a\sigma(R)+\frac{aC_0}{K}
+\frac{B_3}{\alpha^2J}\right)\\
&+(k+1)B_2e^{-\kappa L_0/2}\\
&+(k+1)\max_{0\le j<J}\left\{
aC_{\alpha,R}\frac{\log(L_{j+1}+2)}{L_{j+1}}
\right.\\
&\hspace{42mm}\left.
+\frac{C_{\epsilon,R}+C_{\epsilon,L_j}
+\log(L_{j+1}+1)+aC_\xi}{\alpha L_{j+1}}
\right\}.
\end{align*}

By \eqref{eq:firstbudget}, the choice of $L_0$
and \eqref{eq:nextbudget}, the three terms containing
the factor $k+1$ have sum at most
\[
(k+1)\left(
\frac{\zeta}{2}+\frac{\zeta}{4}+\frac{\zeta}{4}
\right)=\zeta(k+1).
\]
Since $\log(N+2)\ge\log2$, the remaining terms are
bounded by $C_\zeta\log(N+2)$, where
\[
C_\zeta=aC_{\alpha,R}
+\frac{a\log J+
\max_{0\le j<J}(C_{\epsilon,R}+C_{\epsilon,L_j})}
{\log2}.
\]
All the parameters defining $C_\zeta$ were chosen
before $N,a_0,k$ and $\mathcal X$.
Consequently,
\[
a\log\mathcal M(\mathcal X)
\le\zeta(k+1)+C_\zeta\log(N+2).
\]
This proves \eqref{eq:finite}.
\end{proof}

Proposition~\ref{prop:finite} gives \eqref{eq:finite} for every
$\zeta>0$. Hence Lemma~\ref{lem:finitebands} yields
\[
\E_\omega\left[
\left(
\int_{\R}|\widehat\nu_\omega(\xi)|^2\,d\xi
\right)^\theta
\right]<\infty.
\]

\subsection{Returning to the original measure}\label{sec:concl}
Recall why we used the same Gaussian for every sequence of counts.
Averaging the smoothed conditional densities gives the density
of the smoothed $\mu$, since averaging over the original counts
recovers the law of the series. The fractional moment bounds the
$L^r$ norm of this average uniformly in the Gaussian width.
As the width tends to zero, reflexivity gives a subsequence
converging weakly in $L^r$ to some $f$. For every smooth compactly
supported test function, the integrals against these densities
also converge to its integral against $\mu$. Thus $\mu=f\,dx$.

\begin{theorem}[Sufficiency below two]\label{thm:lower}
Let $\lambda\in(1/2,1)$ be rational and fix $0<v<1$.
If $1<r<2$ and $v^r+(1-v)^r<\lambda^{r-1}$, then
$\mu_{\lambda,v}$ has a density in $L^r(\R)$.
\end{theorem}

\begin{proof}
Proposition~\ref{prop:finite} gives \eqref{eq:finite} for every
$\zeta>0$. Lemma~\ref{lem:finitebands} gives the
fractional moment \eqref{eq:target}. The Gaussian argument in
Section~\ref{sec:counts} therefore gives an $L^r$ density for
$\E_\omega\nu_\omega$. Refreshing preserves the independent digit
law, so this measure is exactly $\mu$.
\end{proof}

Together with strict necessity in Section~\ref{sec:easy} this
settles Theorem~\ref{thm:main} for $1<r<2$, including failure
at equality. For $\lambda=4/7$ and $v=3/10$, we thus have
$f\in L^{3/2}(\R)\setminus L^2(\R)$, as in Example~\ref{ex:low}.
For $v=(1-1/\sqrt7)/2$, the corresponding density belongs
to $L^r(\R)$ for every $1<r<2$ but does not belong to $L^2(\R)$.

We now turn to the entropy threshold $h=\log(1/\lambda)$.
For an alternative proof at equality, suppose that
$H(v)=h$ and $\mu\ll dx$.
Since $\mu$ is self-similar, Kittle and Kogler
\cite[Theorem~1.1]{KK} give
\[
\mu=f\,dx,\qquad f\in L^p(\R)
\quad\text{for some }p>1.
\]
By Proposition~\ref{prop:overlap}, we have $H_p>h$.
However, $H(v)=h<\log 2$ implies $v\ne1/2$.
Hence, by Section~\ref{sec:spectrum},
\[
H_p<H(v)=h,
\]
a contradiction. Thus $\mu$ has a nonzero singular part.
By the invariance argument at the end of the proof of
Proposition~\ref{prop:singularity}, it follows that $\mu\perp dx$.

The direct proof of Proposition~\ref{prop:singularity}
does not use the theorem of Kittle and Kogler.

\stage{Absolute continuity and singularity}

\begin{proof}[Proof of Theorem~\ref{thm:ac}]
Put $h=\log(1/\lambda)$. Suppose that $H(v)>h$. By
Section~\ref{sec:spectrum},
\[
\lim_{r\downarrow1}H_r=H(v)>h.
\]
Hence there exists $r\in(1,2)$ with $H_r>h$, or equivalently
$C_r<\lambda^{r-1}$. By Theorem~\ref{thm:lower}, $\mu$ has a
density in $L^r(\R)$ and is therefore absolutely continuous.

If $H(v)\le h$, singularity follows from
Proposition~\ref{prop:singularity} in Section~\ref{sub:sing}.
\end{proof}

We next consider the case $r>2$, beginning with
Example~\ref{ex:high}.

\newpage

\section{Estimates for \texorpdfstring{$r>2$}{r > 2}}
\label{sec:upper}

For $\lambda=4/7$ and $v=1/3$, Corollary~\ref{cor:square} gives
an $L^2$ density, and Section~\ref{sec:easy} rules out an $L^3$
density. The inequality $C_{5/2}<\lambda^{3/2}$ holds, but
$\widehat\mu\notin L^{5/3}(\R)$ by Example~\ref{ex:high}.
Thus a direct application of the inverse Hausdorff--Young inequality
does not give an $L^{5/2}$ density.

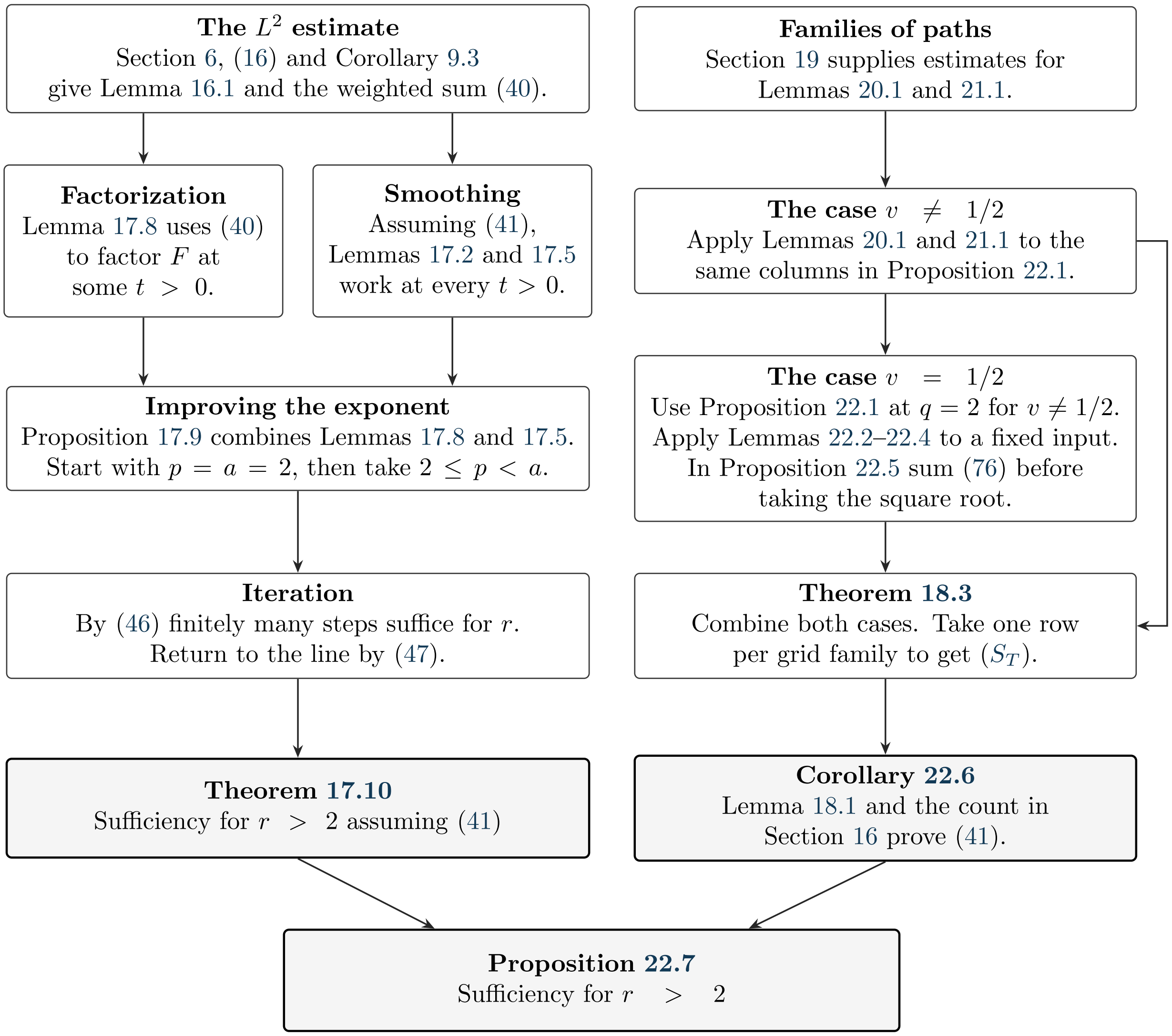
\begin{figure}[htbp]
\centering
\begin{tikzpicture}[chart]
\node[big,text width=222pt] (sq) at (0,0)
{\nodehead{The $L^2$ estimate}\\
Section~\ref{sec:ar}, \eqref{eq:square} and Corollary~\ref{cor:square}\\
give Lemma~\ref{lem:restrict} and the weighted sum \eqref{eq:weighted}.};

\node[panel,text width=102pt,minimum height=60pt] (factor) at (-61,72)
{\nodehead{Factorization}\\
Lemma~\ref{lem:factor} uses \eqref{eq:weighted}\\
to factor $F$ at\\
some $t>0$.};
\node[panel,text width=102pt,minimum height=60pt] (smooth) at (61,72)
{\nodehead{Smoothing}\\
Assuming \eqref{eq:rest},\\
Lemmas~\ref{lem:shells} and~\ref{lem:heat}\\
work at every $t>0$.};

\node[big,text width=222pt] (gain) at (0,150)
{\nodehead{Improving the exponent}\\
Proposition~\ref{prop:gain} combines Lemmas~\ref{lem:factor} and~\ref{lem:heat}.\\
Start with $p=a=2$, then take $2\le p<a$.};
\node[big,text width=222pt] (steps) at (0,224)
{\nodehead{Iteration}\\
By \eqref{eq:ceilings} finitely many steps suffice for $r$.\\
Return to the line by \eqref{eq:linegain}.};
\node[result,text width=222pt] (cond) at (0,296)
{\nodehead{Theorem~\ref{thm:conditional}}\\
Sufficiency for $r>2$ assuming \eqref{eq:rest}};

\node[big] (paths) at (232,0)
{\nodehead{Families of paths}\\
Section~\ref{sec:length} supplies estimates for\\
Lemmas~\ref{lem:loc} and~\ref{lem:add}.};
\node[big] (away) at (232,72)
{\nodehead{The case $v\ne 1/2$}\\
Apply Lemmas~\ref{lem:loc} and~\ref{lem:add} to the\\
same columns in Proposition~\ref{prop:away}.};
\node[big] (fair) at (232,150)
{\nodehead{The case $v=1/2$}\\
Use Proposition~\ref{prop:away} at $q=2$ for $v\ne1/2$.\\
Apply Lemmas~\ref{lem:gram}--\ref{lem:fairrow} to a fixed input.\\
In Proposition~\ref{prop:fair} sum \eqref{eq:rowenergies} before\\
taking the square root.};
\node[big] (vec) at (232,224)
{\nodehead{Theorem~\ref{thm:vec}}\\
Combine both cases. Take one row\\
per grid family to get \eqref{eq:gridfamily}.};
\node[result,text width=190pt] (scalar) at (232,296)
{\nodehead{Corollary~\ref{cor:scalar}}\\
Lemma~\ref{lem:gridfamily} and the count in\\
Section~\ref{sec:upper} prove \eqref{eq:rest}.};

\node[final] (upper) at (116,364)
{\nodehead{Proposition~\ref{prop:upper}}\\Sufficiency for $r>2$};

\draw[flow] ([xshift=-61pt]sq.south) -- (factor.north);
\draw[flow] ([xshift=61pt]sq.south) -- (smooth.north);
\draw[flow] (factor.south) -- ([xshift=-61pt]gain.north);
\draw[flow] (smooth.south) -- ([xshift=61pt]gain.north);
\draw[flow] (gain.south) -- (steps.north);
\draw[flow] (steps.south) -- (cond.north);
\draw[flow] (paths.south) -- (away.north);
\draw[flow] (away.south) -- (fair.north);
\draw[flow] (away.east) -- ++(12pt,0) |- (vec.east);
\draw[flow] (fair.south) -- (vec.north);
\draw[flow] (vec.south) -- (scalar.north);
\draw[flow] (cond.south) -- ([xshift=-62pt]upper.north);
\draw[flow] (scalar.south) -- ([xshift=62pt]upper.north);
\end{tikzpicture}
\caption{The proof for $r>2$. The left column shows what scalar
restriction would give. The right column proves it for the same
finite order $s>r$ and period $T$. In the left column we use smoothing
at the time supplied by factorization. In the right column the auxiliary
choice $s=\infty$ at $q=2$ concerns the vector estimate alone.}
\label{fig:upper}
\end{figure}

For general $r>2$ we use two estimates. The first controls the sum
of the squared Fourier coefficients of $\mu$ over frequencies at
which the digit factors give substantial decay. The second controls
the $L^q(\mu)$ norm of any trigonometric polynomial supported in
frequency on the complementary set. Figure~\ref{fig:upper} shows
how the two estimates enter the proof.

\stage{Choice of exponents}
As in Section~\ref{sec:main}, let $\lambda=P/Q\in(1/2,1)$ with
$P,Q$ relatively prime positive integers, and put $\beta=Q/P$.
Let $0<v<1$ and let $\mu=\mu_{\lambda,v}$ be the law of
$\sum_{j=0}^{\infty}\lambda^j X_j$, where the $X_j$ are independent
Bernoulli variables with $\Prob(X_j=1)=v$. For $u\ge1$ write
\[
C_u=v^u+(1-v)^u,\qquad \Psi(u)=\log C_u-(u-1)\log\lambda.
\]
We fix $2<r<\infty$ such that $C_r<\lambda^{r-1}$.
By H\"older's inequality, $\Psi$ is convex. Since $\Psi(1)=0$,
\[
\Psi(2)\le\frac{\Psi(r)}{r-1}<0.
\]
In particular, $C_2<\lambda$. By continuity, we can fix a finite
$s>r$ such that $C_s<\lambda^{s-1}$. Set
\begin{equation}\label{eq:q}
d=1-\frac1s,\qquad q=2d,\qquad 1<q<2.
\end{equation}
The identity $qs/(s-1)=2$ explains the choice of $q$ in the
restriction estimate below. The strict inequality $s>r$ allows
us to reach $r$ in finitely many steps in Section~\ref{sec:iterate}.

\stage{The measure on the line and on the circle}
In this section $L=(1-\lambda)^{-1}$ is the length of the interval
$[0,L]$ containing the support of $\mu$. We fix $T>L$ and identify
$\R/T\Z$ with $[0,T)$. Reduction modulo $T$ is injective on $[0,L]$.
We use $\mu$ also for the induced probability measure on the circle
and write $d\mH(x)=dx/T$ for normalized Haar measure there.

By Corollary~\ref{cor:square}, $d\mu=f\,dx$ on $\R$ for some
nonnegative $f\in L^2(\R)$. On the circle we have
\[
d\mu=F\,d\mH,\qquad F(x)=T f(x)\quad(0\le x<T).
\]
Since $f$ vanishes almost everywhere outside $[0,L]$, for every
$1\le u<\infty$ we have
\begin{equation}\label{eq:period}
\int_{[0,T)} F(x)^u\,d\mH(x)=T^{u-1}\int_{\R} f(x)^u\,dx.
\end{equation}
This identity holds also when both integrals are infinite.
Thus $F\in L^2(\mH)$, and it suffices to prove $F\in L^r(\mH)$.

\stage{Fourier coefficients and the frequency cost}
In this section, $h$ denotes an integer Fourier index. For $y\in\R$
write $\ee(y)=\exp(2\pi i y)$ and set $\chi_h(x)=\ee(hx/T)$.
With the convention $\widehat\mu(\xi)=\int_{\R}\ee(\xi x)\,d\mu(x)$
of Section~\ref{sec:path}, we have
\[
b_h:=\widehat F(h)=\int_{[0,T)}\overline{\chi_h(x)}\,d\mu(x)
=\widehat\mu(-h/T).
\]
Independence of the digits gives
\[
|b_h|^2=\prod_{j=0}^{\infty}
\bigl(1-4v(1-v)\sin^2(\pi\lambda^j h/T)\bigr).
\]
For $h\in\Z$ and real $K\ge0$ define
\begin{equation}\label{eq:freqcost}
\maths(h)=\sum_{j=0}^{\infty}\sin^2(\pi\lambda^j h/T),
\qquad E_K=\{h\in\Z:\maths(h)\le K\}.
\end{equation}
We call $\maths(h)$ the cost of the frequency $h$. It is finite
since the $j$th summand is at most $\pi^2(h/T)^2\lambda^{2j}$.
For $h\in E_K$ and $0<\delta\le1/2$,
\[
\#\{j\in\Z:j\ge0,\ \dist(\lambda^j h/T,\Z)\ge\delta\}
\le \frac{K}{\sin^2(\pi\delta)}.
\]
Here $\dist(y,\Z)$ denotes the distance from $y$ to the nearest integer.

Parseval's identity implies that the sum of $|b_h|^2$ over
$h\in\Z\setminus E_K$ tends to zero as $K\to\infty$.
To obtain an exponential rate, we compare $\maths(h)$ with the
number of nonzero errors in Section~\ref{sec:path}.

\begin{lemma}\label{lem:restrict}
Let $\lambda=P/Q\in(1/2,1)$ be in lowest terms, $0<v<1$,
$C_2<\lambda$ and $T>(1-\lambda)^{-1}$. For every real $K\ge0$,
the set $E_K$ in \eqref{eq:freqcost} is finite. There are constants
$C,c>0$, depending only on $\lambda,v,T$, such that
\begin{equation}\label{eq:tails}
\sum_{h\in\Z\setminus E_K}|b_h|^2\le C e^{-cK}
\qquad(K\ge0).
\end{equation}
\end{lemma}

\begin{proof}
\emph{Comparison with the error count.}
For each integer $n\ge1$ put
\[
\mathcal H_n=\{h\in\Z:\beta^{n-1}\le |h|/T<\beta^n\}.
\]
These sets partition $\{h\in\Z:|h|\ge T\}$. For $h\in\mathcal H_n$
put $x_h=\beta^{1-n}h/T$. Then $1\le |x_h|<\beta$ and
$\lambda^{n-1-i}h/T=\beta^i x_h$ for $0\le i<n$.
Using ordinary rounding, we define
\[
a_i=\lfloor\beta^i x_h+1/2\rfloor,\qquad
z_i=\beta^i x_h-a_i\qquad(0\le i\le n).
\]
We write $e_i=Pa_{i+1}-Qa_i$ for $0\le i<n$ and let
$k=k(h)=\#\{0\le i<n:e_i\ne0\}$.

For $|z|\le1/2$ we have $4z^2\le\sin^2(\pi z)\le\pi^2|z|$.
By \eqref{eq:phase} and the sum of \eqref{eq:res} with $u=n$,
\[
\sum_{i=0}^{n-1}z_i^2\ge\frac{k-1}{2(P+Q)^2},\qquad
\sum_{i=0}^{n-1}|z_i|\le\frac{k+1}{1-\lambda}.
\]
The last error may involve $z_n$, which does not occur in the first sum. This is why the bound involves $k-1$ rather than $k$. Since $\lambda^n|h|/T<1$,
\[
\sum_{j=n}^{\infty}\sin^2(\pi\lambda^j h/T)
\le \pi^2(h/T)^2\sum_{j=n}^{\infty}\lambda^{2j}
\le \frac{\pi^2}{1-\lambda^2}.
\]
With $\kappa_0=2/(P+Q)^2$ and
$C_0=\pi^2((1-\lambda)^{-1}+(1-\lambda^2)^{-1})$, we obtain
\begin{equation}\label{eq:costcount}
\kappa_0(k(h)-1)\le\maths(h)\le C_0(k(h)+1)
\qquad(h\in\mathcal H_n).
\end{equation}

\emph{Number of bands for a fixed error count.}
For each integer $k\ge0$ let
\[
\mathcal H_{n,k}=\{h\in\mathcal H_n:k(h)=k\},\qquad
\mathcal N_k=\{n\in\Z:n\ge1,\ \mathcal H_{n,k}\ne\varnothing\}.
\]
By Section~\ref{sec:ar}, the minimum number of nonzero errors in
$n$ steps over $1\le |x|\le\beta$, divided by $\log n$, tends to
infinity. Thus for every $\eta>0$ there is $n_\eta$ such that
$n\le e^{\eta k}$ whenever $n\in\mathcal N_k$ and $n\ge n_\eta$.
It follows that $\#\mathcal N_k\le C_\eta e^{\eta k}$ for all $k\ge0$.
For $h\in E_K$ with $|h|\ge T$, \eqref{eq:costcount} gives
$k(h)\le1+K/\kappa_0$. Only finitely many bands can therefore meet
$E_K$. Each band is finite, as is $\{h\in\Z:|h|<T\}$.

\emph{The square sum in one band.}
We fix $k\ge0$ and $n\in\mathcal N_k$. The starting integer $a_0$
belongs to $\{-2,-1,1,2\}$ since $1\le |x_h|<\beta<2$.
For each terminal integer $m\in\Z$ we have
\[
a_n=m\quad\Longleftrightarrow\quad
\frac{T}{\beta}(m-1/2)\le h<\frac{T}{\beta}(m+1/2).
\]
This interval contains at most $\lceil T/\beta\rceil$ integers.
For each fixed $a_0$ and $m$, order the corresponding indices
$h\in\mathcal H_{n,k}$ increasingly. Group indices with the same
$a_0$ and the same rank in their respective lists. This gives at
most $4\lceil T/\beta\rceil$ families, each with at most one index
per terminal integer.

For each such family $\mathcal F$, keeping the first $n$ digit
factors and applying Proposition~\ref{prop:square} gives
\[
\sum_{h\in\mathcal F}|b_h|^2
\le\sum_{h\in\mathcal F}\prod_{i=0}^{n-1}
|1-v+v\ee(\beta^i x_h)|^2
\le C_*e^{-c_{\rm sq}k},
\]
where $C_*,c_{\rm sq}>0$ are the constants in \eqref{eq:square}.

\emph{Summation over the bands.}
If $\maths(h)>K$ and $|h|\ge T$, then $k(h)>K/C_0-1$ by
\eqref{eq:costcount}. We put $k_0=\lfloor K/C_0\rfloor$.
Summing over the families and using the bound for $\#\mathcal N_k$
with $\eta=c_{\rm sq}/2$, we obtain
\[
\sum_{\substack{h\in\Z\setminus E_K\\ |h|\ge T}}|b_h|^2
\le\sum_{k=k_0}^{\infty}\sum_{n\in\mathcal N_k}
\sum_{h\in\mathcal H_{n,k}}|b_h|^2
\le C'\sum_{k=k_0}^{\infty}e^{-c_{\rm sq}k/2}.
\]
The last sum is bounded by a constant times
$e^{-c_{\rm sq}K/(2C_0)}$. The finitely many indices $|h|<T$
have bounded costs, so increasing the constant gives \eqref{eq:tails}.
\end{proof}

\stage{An exponentially weighted square sum}
Let $C,c$ be as in Lemma~\ref{lem:restrict} and fix $0<\sigma<c/2$.
For each integer $j\ge0$, the set $E_{j+1}\setminus E_j$ consists
of the indices $h$ with $j<\maths(h)\le j+1$. On this set the weight
$e^{2\sigma\maths(h)}$ is at most $e^{2\sigma(j+1)}$.
Bounding the contribution of $E_0$ by Parseval's identity and
applying \eqref{eq:tails} to each of the other sets gives
\begin{equation}\label{eq:weighted}
M_\sigma^2:=\sum_{h\in\Z}e^{2\sigma\maths(h)}|b_h|^2
\le \|F\|_{L^2(\mH)}^2+
Ce^{2\sigma}\sum_{j=0}^{\infty}e^{-(c-2\sigma)j}<\infty.
\end{equation}
Thus for every $0<t\le\sigma$ the sequence
$(e^{t\maths(h)}b_h)_{h\in\Z}$ is the sequence of Fourier
coefficients of a function in $L^2(\mH)$.

\stage{The restriction estimate on $E_K$}
We now consider trigonometric polynomials with arbitrary complex
coefficients $(c_h)_{h\in E_K}$,
\[
G(x)=\sum_{h\in E_K}c_h\chi_h(x)\qquad(0\le x<T).
\]
If we knew that $F\in L^s(\mH)$, then H\"older's inequality and
$qs/(s-1)=2$ would give
\[
\int_{[0,T)}|G(x)|^q\,d\mu(x)
=\int_{[0,T)}|G(x)|^q F(x)\,d\mH(x)
\le \|F\|_{L^s(\mH)}\|G\|_{L^2(\mH)}^q.
\]
To prove $L^r$ integrability, it suffices to allow a $K$-dependent factor in the norm estimate.

\medskip
\noindent\textbf{Scalar restriction hypothesis.}
Let $\lambda=P/Q\in(1/2,1)$ be rational, $0<v<1$ and
$T>(1-\lambda)^{-1}$. We fix $2<s<\infty$ with $C_s<\lambda^{s-1}$
and put
$q=2(1-1/s)$. For every $\epsilon>0$ there is a constant
$A_\epsilon<\infty$, depending only on $\epsilon,\lambda,v,s,T$,
such that for every real $K\ge1$ and every choice of
$(c_h)_{h\in E_K}$ in $\mathbb C$,
\begin{equation}\label{eq:rest}
\left(\int_{[0,T)}|G(x)|^q\,d\mu(x)\right)^{1/q}
\le A_\epsilon e^{\epsilon K}
\left(\sum_{h\in E_K}|c_h|^2\right)^{1/2}.
\end{equation}
By Parseval's identity the last square root equals
$\|G\|_{L^2(\mH)}$. In Section~\ref{sec:iterate} we assume
\eqref{eq:rest} and apply it in Lemma~\ref{lem:shells}.
Sections~\ref{sec:families}--\ref{sec:fair} establish
\eqref{eq:rest} for the same $s$ and $T$.

\stage{Improving the exponent using the two estimates}
For $t>0$ define $T_t$ on $L^2(\mH)$ by
\[
\widehat{T_t H}(h)=e^{-t\maths(h)}\widehat H(h)
\qquad(h\in\Z).
\]
Suppose $F\in L^a(\mH)$ for some $2\le a<\infty$.
We choose $2\le p<a$ if $a>2$, and take $p=2$ if $a=2$.
The next section proves the following two assertions.

\begin{enumerate}
\item By \eqref{eq:weighted} and Lemma~\ref{lem:factor}, there
exist $0<t<\sigma$ and $H_t\in L^p(\mH)$ such that $F=T_tH_t$.
\item Under \eqref{eq:rest}, Lemma~\ref{lem:heat} gives a bounded
operator $T_t:L^p(\mH)\to L^{pd}(\mu)$ for every $t>0$.
\end{enumerate}

Apply the second assertion at the time given by the first.
Since $d\mu=F\,d\mH$ and $F\ge0$, we obtain
\[
\int_{[0,T)}F(x)^{1+pd}\,d\mH(x)
=\int_{[0,T)}|T_tH_t(x)|^{pd}\,d\mu(x)<\infty.
\]
Starting with $a=p=2$ gives $1+2d>2$. Whenever $2<a<s$,
we have $1+ad-a=1-a/s>0$, so taking $p<a$ sufficiently close
to $a$ gives $1+pd>a$.

For comparison, Hare \cite[Theorem 2.1]{Hare} proves an
$L^p$-improving estimate for convolution with a self-similar measure.
In that estimate, both norms are taken with respect to Haar measure.
Here the norm of $T_tH_t$ is taken with respect to $\mu$, which
accounts for the additional power of $F$ in the integral above.

\newpage

\section{Smoothing and improving the exponent}\label{sec:iterate}

We prove the two assertions at the end of Section~\ref{sec:upper}
and use them to improve the integrability of the density.
The restriction estimate \eqref{eq:rest} gives a bound for $T_t$
at every $t>0$. The weighted square sum \eqref{eq:weighted} allows
us to choose $t>0$ so that $F=T_tH_t$ with $H_t$ in a suitable
$L^p$ space. The choice of $t$ may change at each step.

Keep $\lambda=P/Q\in(1/2,1)$, $0<v<1$ and $2<r<s<\infty$ as in
Section~\ref{sec:upper}, with $C_s=v^s+(1-v)^s<\lambda^{s-1}$.
Recall from \eqref{eq:q} that $d=1-1/s$ and $q=2d$.
We identify $\R/T\Z$ with
$[0,T)$, where $T>L=(1-\lambda)^{-1}$. On this circle,
$d\mH(x)=dx/T$ and $d\mu=F\,d\mH$, with $F\ge0$ and
$F\in L^2(\mH)$. We write $\|H\|_p=\|H\|_{L^p(\mH)}$ and
indicate $\mu$ explicitly in norms taken with respect to $\mu$.

For $H\in L^1(\mH)$ and $h\in\Z$ write
\[
\widehat H(h)=\int_{[0,T)}H(x)\overline{\chi_h(x)}\,d\mH(x),
\qquad \chi_h(x)=\exp(2\pi i hx/T).
\]
Recall the cost $\maths(h)$ from \eqref{eq:freqcost} and put
$b_h=\widehat F(h)$. We fix $\sigma>0$ as in \eqref{eq:weighted}, so that
\[
M_\sigma^2=\sum_{h\in\Z}e^{2\sigma\maths(h)}|b_h|^2<\infty.
\]

\stage{Smoothing by convolution}
The Fourier multiplier defining $T_t$ in Section~\ref{sec:upper}
is the Fourier transform of a probability measure. This will allow
us to apply Jensen's inequality to $T_t$.

\begin{lemma}\label{lem:positive}
For every $t\ge0$ there is a unique probability measure $\nu_t$
on $\R/T\Z$ such that
\[
\int_{[0,T)}\overline{\chi_h(y)}\,d\nu_t(y)=e^{-t\maths(h)}
\qquad(h\in\Z).
\]
The operators
\[
T_tH(x)=\int_{[0,T)}H(x-y)\,d\nu_t(y),
\qquad x-y\ \text{taken modulo }T,
\]
satisfy $T_0H=H$ and $T_tT_uH=T_{t+u}H$ for $t,u\ge0$.
They preserve nonnegativity and constants, and
$\|T_tH\|_p\le\|H\|_p$ for every $1\le p\le\infty$ and
$H\in L^p(\mH)$.
\end{lemma}
\begin{proof}
Fix $t\ge0$. Let $(N_j)_{j\ge0}$ be independent Poisson variables
of mean $t/2$. Independently of these variables, take independent
signs $\varepsilon_{j,\ell}$, $j\ge0$, $\ell\ge1$, each equal to
$1$ or $-1$ with probability $1/2$. Set
\[
Y_t=\sum_{j=0}^{\infty}\lambda^j\sum_{\ell=1}^{N_j}\varepsilon_{j,\ell},
\qquad
\E\left[\sum_{j=0}^{\infty}\lambda^j N_j\right]
=\frac{t}{2(1-\lambda)}.
\]
An empty sum is zero. The series converges absolutely almost surely.
Let $\nu_t$ be the law of $Y_t$ modulo $T$.
For fixed $h\in\Z$, conditioning on $N_j$ and averaging the signs
gives the factor
\[
\E\big[\cos(2\pi\lambda^j h/T)^{N_j}\big]
=\exp\bigl(-t\sin^2(\pi\lambda^j h/T)\bigr).
\]
Independence and dominated convergence give the asserted Fourier
coefficient on multiplying these factors over $j=0,1,\ldots$.
A finite measure on the circle is uniquely determined by
its Fourier coefficients. Hence $\nu_0=\delta_0$ and
$\nu_t*\nu_u=\nu_{t+u}$.
The convolution formula agrees with the multiplier on $L^2(\mH)$.
The remaining assertions follow by averaging translates, since
$\mH$ is translation invariant.
\end{proof}

\stage{From restriction to an estimate for $T_t$}
We apply \eqref{eq:rest} directly only in the next lemma.
On frequencies with $j\le\maths(h)<j+1$, the multiplier is at most
$e^{-tj}$. Taking $\epsilon=t/2$ in \eqref{eq:rest} leaves a
summable bound.

\begin{lemma}\label{lem:shells}
Assume \eqref{eq:rest} for the fixed $\lambda,v,s,T$, and let
$A_\epsilon$ be the constant in that estimate. For every $t>0$
and $H\in L^2(\mH)$, the function $T_tH$ belongs to $L^q(\mu)$ and
\[
\|T_tH\|_{L^q(\mu)}\le B(t)\|H\|_2,\qquad
B(t)=\frac{A_{t/2}e^{t/2}}{\sqrt{1-e^{-t}}}.
\]
\end{lemma}
\begin{proof}
For each integer $j\ge0$ set
\[
\Lambda_j=\{h\in\Z:j\le\maths(h)<j+1\},\qquad
H_j(x)=\sum_{h\in\Lambda_j}\widehat H(h)\chi_h(x).
\]
Since $\Lambda_j\subseteq E_{j+1}$, Lemma~\ref{lem:restrict}
shows that $H_j$ is a trigonometric polynomial. By Parseval's
identity, $\|T_tH_j\|_2\le e^{-tj}\|H_j\|_2$. Applying
\eqref{eq:rest} with $K=j+1$ and $\epsilon=t/2$ gives
\[
\|T_tH_j\|_{L^q(\mu)}
\le A_{t/2}e^{t(j+1)/2}\|T_tH_j\|_2
\le A_{t/2}e^{t/2}e^{-tj/2}\|H_j\|_2.
\]
The sets $\Lambda_j$ partition $\Z$, so
$\sum_{j=0}^{\infty}\|H_j\|_2^2=\|H\|_2^2$.
By Cauchy--Schwarz,
\[
\sum_{j=0}^{\infty}\|T_tH_j\|_{L^q(\mu)}
\le A_{t/2}e^{t/2}\left(\sum_{j=0}^{\infty}e^{-tj}\right)^{1/2}
\|H\|_2=B(t)\|H\|_2.
\]
Thus $\sum_{j=0}^{\infty}T_tH_j$ converges in $L^q(\mu)$.
It also converges to $T_tH$ in $L^2(\mH)$.
Both limits agree in $L^1(\mu)$, since $\mu$ is a probability
measure and
\[
\|U\|_{L^1(\mu)}=\int_{[0,T)}|U(x)|F(x)\,d\mH(x)
\le\|U\|_2\|F\|_2\qquad(U\in L^2(\mH)).
\]
\end{proof}

\stage{The first improvement in integrability}
To apply Lemma~\ref{lem:shells} to the density, we first solve
$T_tH_t=F$ in $L^2(\mH)$.

\begin{lemma}\label{lem:inverse}
Suppose \eqref{eq:weighted} holds for some $\sigma>0$.
For every $0<t\le\sigma$ there is a unique $H_t\in L^2(\mH)$
with $T_tH_t=F$ in $L^2(\mH)$. It satisfies
\[
\widehat H_t(h)=e^{t\maths(h)}b_h\quad(h\in\Z),\qquad
\|H_t\|_2\le M_\sigma.
\]
\end{lemma}
\begin{proof}
The prescribed coefficients satisfy
\[
\sum_{h\in\Z}|e^{t\maths(h)}b_h|^2
\le\sum_{h\in\Z}e^{2\sigma\maths(h)}|b_h|^2=M_\sigma^2.
\]
The Fourier basis of $L^2(\mH)$ therefore gives $H_t$ with the
stated bound. Each multiplier $e^{-t\maths(h)}$ is positive, so
the equation determines every coefficient uniquely.
Since $\mu\ll\mH$, the equality also holds $\mu$-almost everywhere.
\end{proof}

\begin{corollary}\label{cor:firstgain}
Assume \eqref{eq:rest} and \eqref{eq:weighted} for some $\sigma>0$.
Then $F\in L^{1+q}(\mH)$, where $1+q=3-2/s>2$.
More precisely, for every $0<t\le\sigma$,
\[
\int_{[0,T)} F(x)^{1+q}\,d\mH(x)\le B(t)^q M_\sigma^q.
\]
\end{corollary}
\begin{proof}
Take $H_t$ from Lemma~\ref{lem:inverse}. Since $d\mu=F\,d\mH$,
\[
\int_{[0,T)}F(x)^{1+q}\,d\mH(x)
=\int_{[0,T)}|T_tH_t(x)|^q\,d\mu(x)
=\|T_tH_t\|_{L^q(\mu)}^q.
\]
Apply Lemma~\ref{lem:shells} and use $\|H_t\|_2\le M_\sigma$.
\end{proof}

For example, if $\lambda=2/3$ and $v=1/2$, we may take $s=4$
since $C_4=1/8<(2/3)^3$. Under \eqref{eq:rest} the first step
then gives $1+q=5/2$. For $\lambda=4/7$, $v=1/3$ and $s=8/3$,
the same argument gives $1+q=9/4$. To reach $5/2$ in this case,
we use the additional integrability of $F$ to obtain an $L^p$
solution of $T_tH_t=F$ for some $p>2$.

\stage{Smoothing of $L^p$ functions}
\begin{lemma}\label{lem:heat}
Assume \eqref{eq:rest} and let $B(t)$ be as in
Lemma~\ref{lem:shells}. For every $t>0$, $2\le p<\infty$ and
$H\in L^p(\mH)$, we have $T_tH\in L^{pd}(\mu)$, where $d=q/2$,
and
\begin{equation}\label{eq:heat}
\|T_tH\|_{L^{pd}(\mu)}\le B(t)^{2/p}\|H\|_p.
\end{equation}
\end{lemma}
\begin{proof}
By Lemma~\ref{lem:positive} and Jensen's inequality,
\[
|T_tH(x)|^{p/2}\le
\int_{[0,T)}|H(x-y)|^{p/2}\,d\nu_t(y)=T_t(|H|^{p/2})(x)
\]
for $\mH$-almost every $x$, hence also for $\mu$-almost every $x$.
Since $|H|^{p/2}\in L^2(\mH)$ and $pd=pq/2$,
Lemma~\ref{lem:shells} gives
\[
\|T_tH\|_{L^{pd}(\mu)}^{p/2}
\le\|T_t(|H|^{p/2})\|_{L^q(\mu)}
\le B(t)\|H\|_p^{p/2}.
\]
Taking the power $2/p$ proves \eqref{eq:heat}.
\end{proof}

\stage{Approximation of $H_t$ by convolutions of $F$}
Suppose $F\in L^a(\mH)$ with $2<a<\infty$. We seek a time
$0<t<\sigma$ for which the function $H_t$ of Lemma~\ref{lem:inverse}
belongs to $L^p(\mH)$, where $2<p<a$. We approximate $H_t$ by
finite linear combinations of $T_uF$ with $0\le u\le t$.
The approximations $J_m$ defined in Lemma~\ref{lem:approx}
satisfy
\[
\|J_m\|_a\le 9^m\|F\|_a,\qquad m\ge1.
\]
We will use the decay of the $L^2$ errors to obtain convergence
in $L^p(\mH)$.

For each integer $m\ge1$ define the polynomial $B_m$ and its
coefficients $c_{m,j}$ by
\[
B_m(z)=\sum_{j=m}^{2m}\binom{2m}{j}z^j(1-z)^{2m-j}
=\sum_{j=m}^{2m}c_{m,j}z^j.
\]
For $0\le z\le1$, $B_m(z)$ is the probability of at least $m$
successes in $2m$ independent Bernoulli trials of success probability
$z$. Thus
\[
0\le1-B_m(z)=\sum_{j=0}^{m-1}\binom{2m}{j}z^j(1-z)^{2m-j}
\le4^m(1-z)^m.
\]
Expanding each power of $1-z$ also gives
\[
\sum_{j=m}^{2m}|c_{m,j}|
\le\sum_{j=m}^{2m}\binom{2m}{j}2^{2m-j}\le9^m.
\]
The lowest power of $z$ in $B_m$ is $m$. Consequently every
term of $B_m(T_{t/m})$ contains $T_t$ as a factor.

\begin{lemma}\label{lem:approx}
Let $2\le a<\infty$ and $F\in L^a(\mH)$. For $t>0$ and an integer
$m\ge1$, we define
\[
J_m=\sum_{j=m}^{2m}c_{m,j}T_{(j-m)t/m}F.
\]
Then $J_m\in L^a(\mH)$ and
\begin{equation}\label{eq:rough}
T_tJ_m=B_m(T_{t/m})F,\qquad \|J_m\|_a\le9^m\|F\|_a.
\end{equation}
\end{lemma}
\begin{proof}
Lemma~\ref{lem:positive} gives
$T_tT_{(j-m)t/m}=T_{jt/m}=(T_{t/m})^j$ for $m\le j\le2m$.
This proves the identity. Since $(j-m)t/m\ge0$, the contraction
property yields
\[
\|J_m\|_a\le\sum_{j=m}^{2m}|c_{m,j}|\,\|F\|_a\le9^m\|F\|_a.
\]
\end{proof}

\begin{lemma}\label{lem:accuracy}
Assume \eqref{eq:weighted} for some $\sigma>0$ and fix $0<t<\sigma$.
Let $H_t$ be the solution in Lemma~\ref{lem:inverse} and $J_m$
the approximation in Lemma~\ref{lem:approx} at this same $t$.
For every integer $m\ge1$,
\begin{equation}\label{eq:small}
\|H_t-J_m\|_2\le M_\sigma\rho^m,\qquad
\rho=\frac{4t}{\sigma-t}.
\end{equation}
In particular, $J_m\to H_t$ in $L^2(\mH)$ if $0<t<\sigma/5$.
\end{lemma}
\begin{proof}
We fix $h\in\Z$ and put $u=\maths(h)$. Taking Fourier coefficients
in \eqref{eq:rough} and using Lemma~\ref{lem:inverse}, we obtain
\[
|\widehat H_t(h)-\widehat J_m(h)|
=e^{tu}|b_h|\bigl(1-B_m(e^{-tu/m})\bigr).
\]
Set $y=(\sigma-t)u/m$. The estimate for $1-B_m$ and the inequality
$1-e^{-x}\le x$ for $x\ge0$ give
\[
e^{-(\sigma-t)u}\bigl(1-B_m(e^{-tu/m})\bigr)
\le e^{-(\sigma-t)u}(4tu/m)^m
=(\rho y e^{-y})^m\le\rho^m.
\]
Thus Parseval's identity gives
\[
\|H_t-J_m\|_2^2
\le \rho^{2m}\sum_{h\in\Z}e^{2\sigma\maths(h)}|b_h|^2
=\rho^{2m}M_\sigma^2.
\]
\end{proof}

\stage{An $L^p$ solution of $T_tH_t=F$}
The preceding bounds apply to $J_m$ and $H_t-J_m$ respectively.
To interpolate between them, we estimate $J_{m+1}-J_m$ in both norms.

\begin{lemma}\label{lem:factor}
Suppose $F\in L^a(\mH)$ for some $2\le a<\infty$ and
\eqref{eq:weighted} holds for some $\sigma>0$. Let $2\le p<a$
or $p=a=2$. There exists $0<t<\sigma$ such that the function
$H_t$ in Lemma~\ref{lem:inverse} satisfies
\[
H_t\in L^p(\mH),\qquad F=T_tH_t\quad\mH\text{-almost everywhere}.
\]
\end{lemma}
\begin{proof}
For $p=2$, any $0<t<\sigma$ works by Lemma~\ref{lem:inverse}.
Suppose $2<p<a$ and choose $\gamma\in(0,1)$ by
\[
\frac1p=\frac{\gamma}{2}+\frac{1-\gamma}{a},
\qquad \gamma=\frac{2(a-p)}{p(a-2)}.
\]
Since $\rho=4t/(\sigma-t)\to0$ as $t\downarrow0$, we can fix
$0<t<\sigma/5$ such that $\theta=\rho^\gamma9^{1-\gamma}<1$.
Use this $t$ for every $m$.

For $D_m=J_{m+1}-J_m$, $m\ge1$, the triangle inequality and
\eqref{eq:rough}--\eqref{eq:small} give
\[
\|D_m\|_a\le10\|F\|_a\,9^m,\qquad
\|D_m\|_2\le M_\sigma(1+\rho)\rho^m.
\]
By H\"older's inequality,
\[
\|D_m\|_p\le\|D_m\|_2^\gamma\|D_m\|_a^{1-\gamma}
\le C\theta^m,
\]
where $C$ is independent of $m$. Since $J_1\in L^a(\mH)$,
the series $J_1+\sum_{m=1}^{\infty}D_m$ converges in $L^p(\mH)$.
Its partial sums are $J_{m+1}$. As $\mH$ is a probability measure,
they converge to the same limit in $L^2(\mH)$. By \eqref{eq:small}
this limit is $H_t$, and Lemma~\ref{lem:inverse} gives $F=T_tH_t$.
\end{proof}

\stage{Improving the exponent}
\begin{proposition}\label{prop:gain}
Assume \eqref{eq:rest} and \eqref{eq:weighted}. If
$F\in L^a(\mH)$ for some $2\le a<\infty$, then
\[
F\in L^{g(p)}(\mH),\qquad g(p)=1+dp,
\]
for every $p$ satisfying $2\le p<a$ or $p=a=2$.
In particular, if $2<a<s$, then $g(p)>a$ for every
$\max\{2,(a-1)/d\}<p<a$.
\end{proposition}
\begin{proof}
For the given $p$, we choose $t$ and $H_t$ by Lemma~\ref{lem:factor}.
Lemma~\ref{lem:heat} applies at this $t$. Since $F\ge0$,
$d\mu=F\,d\mH$ and $2d=q$, we obtain
\begin{equation}\label{eq:gain}
\int_{[0,T)}F(x)^{1+pd}\,d\mH(x)
=\int_{[0,T)}|T_tH_t(x)|^{pd}\,d\mu(x)
\le B(t)^q\|H_t\|_p^{pd}<\infty.
\end{equation}
For $2<a<s$ we have $g(a)-a=1-a/s>0$, so $(a-1)/d<a$.
The last assertion follows from $g(p)>a$ whenever $p>(a-1)/d$.
\end{proof}

\stage{Iteration up to the prescribed exponent}
Define the sequence $(u_n)_{n\ge0}$ by
\begin{equation}\label{eq:ceilings}
u_0=2,\qquad u_{n+1}=1+du_n,\qquad
u_n=s-(s-2)d^n\quad(n\ge0).
\end{equation}
The explicit formula follows from $s=1+ds$. Thus $u_n$ increases
to $s$. The first step allows $p=a=2$, whereas each step from
$a>2$ requires $p<a$. We account for this strict inequality in
the induction below.

\begin{theorem}[Conditional sufficiency above two]\label{thm:conditional}
Let $\lambda=P/Q\in(1/2,1)$ be rational and $0<v<1$.
We fix $2<r<\infty$ with $C_r<\lambda^{r-1}$, where
$C_u=v^u+(1-v)^u$. We choose $r<s<\infty$ with $C_s<\lambda^{s-1}$
and $T>(1-\lambda)^{-1}$. If \eqref{eq:rest} holds for these
$\lambda,v,s,T$ with $q=2(1-1/s)$, then $\mu_{\lambda,v}$ has
a density $f\in L^r(\R)$ with respect to Lebesgue measure.
\end{theorem}
\begin{proof}
By Section~\ref{sec:upper}, $C_2<\lambda$, so
Corollary~\ref{cor:square} gives a density $f\in L^2(\R)$.
The density $F$ on the circle satisfies \eqref{eq:weighted}
by Lemma~\ref{lem:restrict} and the argument following it.

We claim that $F\in L^w(\mH)$ for $2\le w\le u_1$ and, for
each integer $n\ge2$, for all $2\le w<u_n$.
Indeed, $u_1=1+q$, so the first assertion follows from
Corollary~\ref{cor:firstgain} and the inclusion of $L^{u_1}(\mH)$
in $L^w(\mH)$ for $w\le u_1$.

Suppose the claim holds at $n-1$ and let $u_1<w<u_n$. Set
\[
p=\frac{w-1}{d},\qquad a=\frac{p+u_{n-1}}2.
\]
Since $u_1=1+2d$ and $u_n=1+du_{n-1}$, we have
$2<p<a<u_{n-1}$. The induction hypothesis gives $F\in L^a(\mH)$.
By \eqref{eq:gain} in the proof of
Proposition~\ref{prop:gain}, we obtain $F\in L^w(\mH)$
since $g(p)=w$. This proves the claim.

We choose an integer $N\ge1$ with $(s-2)d^N<s-r$. Then $r<u_N$
and hence $F\in L^r(\mH)$. Returning to the line by \eqref{eq:period},
we obtain
\begin{equation}\label{eq:linegain}
\|f\|_{L^r(\R)}
=T^{1/r-1}\left(\int_{[0,T)}F(x)^r\,d\mH(x)\right)^{1/r}
<\infty.
\end{equation}
\end{proof}

\begin{example}[Three steps for $\lambda=4/7$]\label{ex:test}
Take $v=1/3$, $r=5/2$ and $s=8/3$. We have
$C_{8/3}<(4/7)^{5/3}$ since $2^{8/3}<127/20$ and
$(1+127/20)^3\,7^5<3^8\,4^5$. Here $d=5/8$ and
\[
u_1=9/4,\qquad u_2=77/32,\qquad u_3=641/256=5/2+1/256.
\]
To obtain $g(p)=5/2$ in the last step we need $p=12/5$.
The exponent after two steps must therefore lie strictly between
$12/5$ and $u_2$. Taking the midpoint $769/320$ determines the
choice $p=449/200$ in the second step. Under \eqref{eq:rest},
Proposition~\ref{prop:gain} gives the following exponents.
\begin{center}
\renewcommand{\arraystretch}{1.16}
\begin{tabular}{@{}cccc@{}}
\toprule
Known exponent $a$ & Choice of $p$ & $a-p$ & New exponent $1+5p/8$\\
\midrule
$2$ & $2$ & $0$ & $9/4$\\
$9/4$ & $449/200$ & $1/200$ & $769/320$\\
$769/320$ & $12/5$ & $1/320$ & $5/2$\\
\bottomrule
\end{tabular}
\end{center}
Only the first step uses $p=a$. Thus \eqref{eq:linegain} gives
$f\in L^{5/2}(\R)$ under \eqref{eq:rest}. For comparison,
$C_3=1/3>(4/7)^2$, so Section~\ref{sec:easy} rules out
$f\in L^3(\R)$.
\end{example}

\newpage

\section{From families of paths to scalar restriction}\label{sec:families}

By Theorem~\ref{thm:conditional}, it remains to prove the restriction
estimate \eqref{eq:rest} for the parameters of Section~\ref{sec:upper}.
We first reduce it to an estimate for a finite sum of random phases
in a single frequency band. When we average over only some of the
digits, several such sums may depend on the same remaining digits.
This leads to the vector estimate in Theorem~\ref{thm:vec}.

\stage{Paths in one frequency band}
Let $\lambda=P/Q\in(1/2,1)$ be in lowest terms, $\beta=Q/P$ and
$0<v<1$. For the scalar estimate, keep the finite exponent $s>2$
and the period $T$ of Section~\ref{sec:upper}, so that
\[
C_s=v^s+(1-v)^s<\lambda^{s-1},\qquad
q=2(1-1/s),\qquad T>(1-\lambda)^{-1}.
\]
We write $\mu=\mu_{\lambda,v}$ for the law of
$S=\sum_{i=0}^{\infty}\lambda^i X_i$, where the $X_i$ are independent
Bernoulli variables with $\Prob(X_i=1)=v$. We identify the circle
$\R/T\Z$ with $[0,T)$ and use $\ee(y)=\exp(2\pi i y)$ and
$\chi_h(x)=\ee(hx/T)$ for $h\in\Z$.

For $x\in\R$ and an integer $n\ge1$, recall the ordinary rounding
rule of Section~\ref{sec:path},
\[
a_j(x)=\lfloor\beta^jx+1/2\rfloor\quad(0\le j\le n),\qquad
e_j(x)=Pa_{j+1}(x)-Qa_j(x)\quad(0\le j<n).
\]
We write $k_n(x)=\#\{0\le j<n:e_j(x)\ne0\}$. A finite set
$\mathcal X\subset\R$ forms a family of paths of length $n$ and
error count $k$ if $k_n(x)=k$ throughout $\mathcal X$, the initial
integer $a_0(x)$ is constant on $\mathcal X$, and $x\mapsto a_n(x)$
is injective on $\mathcal X$.

As in the proof of Lemma~\ref{lem:restrict}, we put
\[
\mathcal H_n=\{h\in\Z:\beta^{n-1}\le |h|/T<\beta^n\},\qquad
x_h=\beta^{1-n}h/T\quad(h\in\mathcal H_n).
\]
We call $H\subseteq\mathcal H_n$ a \emph{grid family} with error
count $k$ if $\{x_h:h\in H\}$ forms such a family of paths.
In particular, indices with the same terminal integer belong to
different families in any partition of the band into grid families.

Let $D=(D_0,\ldots,D_{n-1})$ have independent Bernoulli coordinates
with $\Prob(D_j=1)=v$. We write $\E_v$ for expectation under this
product law on $\{0,1\}^n$ and set
\[
\Phi_D(x)=\sum_{j=0}^{n-1}D_j\beta^jx\qquad(x\in\R).
\]
Throughout this part of the paper $D_j$ denotes a digit.
The identity $\beta^jx_h=\lambda^{n-1-j}h/T$ relates this phase
to the first $n$ digits of $S$ in reverse order.

\stage{Restriction on a single family}
For every $\delta>0$ we seek a constant $A_\delta$ such that
for every integer $n\ge1$, every grid family $H\subseteq\mathcal H_n$
with error count $k$ and all complex coefficients $(c_h)_{h\in H}$,
\begin{equation*}\tag{$S_T$}\label{eq:gridfamily}
\left(\E_v\left|\sum_{h\in H}c_h\ee(\Phi_D(x_h))\right|^q\right)^{1/q}
\le A_\delta e^{\delta k}\left(\sum_{h\in H}|c_h|^2\right)^{1/2}.
\end{equation*}
The constant may depend only on $\lambda,v,s,T,\delta$.
Since $k$ can be of order $K$ on $E_K$, we need arbitrarily
small $\delta$ to obtain \eqref{eq:rest} for every
$\epsilon>0$.

\begin{lemma}\label{lem:gridfamily}
Let $\lambda=P/Q\in(1/2,1)$, $0<v<1$, $2<s<\infty$,
$C_s<\lambda^{s-1}$, $q=2(1-1/s)$ and $T>(1-\lambda)^{-1}$.
Suppose \eqref{eq:gridfamily} holds for every $\delta>0$ uniformly
over all lengths, grid families and coefficients.
For every $\epsilon>0$ there exists $A_\epsilon<\infty$, depending
only on $\lambda,v,s,T,\epsilon$, such that for every real $K\ge1$
and every polynomial $G(x)=\sum_{h\in E_K}c_h\chi_h(x)$ with
complex coefficients,
\[
\left(\int_{[0,T)}|G(x)|^q\,d\mu(x)\right)^{1/q}
\le A_\epsilon e^{\epsilon K}\left(\sum_{h\in E_K}|c_h|^2\right)^{1/2}.
\]
Here $E_K=\{h\in\Z:\maths(h)\le K\}$ is defined in \eqref{eq:freqcost}.
\end{lemma}
\begin{proof}
\emph{Conditioning on the tail.}
We fix a grid family $H\subseteq\mathcal H_n$ with error count $k$.
We write $G_H(x)=\sum_{h\in H}c_h\chi_h(x)$ and set
\[
\mathcal R_n=\sum_{i=n}^{\infty}\lambda^i X_i,\qquad
D_j=X_{n-1-j}\quad(0\le j<n).
\]
Given $(X_i)_{i\ge n}$, the $D_j$ remain independent
Bernoulli variables with parameter $v$. Moreover,
\[
G_H(S)=\sum_{h\in H}\widetilde c_h\ee(\Phi_D(x_h)),\qquad
\widetilde c_h=c_h\ee(h\mathcal R_n/T).
\]
Since $|\widetilde c_h|=|c_h|$, applying \eqref{eq:gridfamily}
conditionally and then averaging over the tail gives
\[
\int_{[0,T)}|G_H(x)|^q\,d\mu(x)=\E|G_H(S)|^q
\le A_\delta^q e^{q\delta k}\left(\sum_{h\in H}|c_h|^2\right)^{q/2}.
\]
This estimate holds separately for each $n$, so we can now combine
families from different bands.

\emph{Counting the families.}
Set $\kappa_0=2/(P+Q)^2$ as in \eqref{eq:costcount} and put
$b_K=\lfloor1+K/\kappa_0\rfloor$. If $h\in E_K\cap\mathcal H_n$,
then $k_n(x_h)\le b_K$. For $0\le k\le b_K$, partition all indices
in $E_K$ with $|h|\ge T$ and error count $k$ into disjoint grid
families $H_{k,\ell}$, $1\le\ell\le m_k$, as in the proof of
Lemma~\ref{lem:restrict}. For each $\eta>0$ there are at most
$C_\eta e^{\eta k}$ possible lengths and at most
$4\lceil T/\beta\rceil$ families per length. Hence
\[
m_k\le4\lceil T/\beta\rceil C_\eta e^{\eta k}
\qquad(0\le k\le b_K).
\]
The remaining set $H_0'=\{h\in E_K:|h|<T\}$ has at most
$N_0=2\lceil T\rceil-1$ elements.

\emph{Summing the estimates.}
Since $|\chi_h|=1$, the triangle inequality gives
\[
\|G\|_{L^q(\mu)}
\le\sum_{h\in H_0'}|c_h|+
A_\delta\sum_{k=0}^{b_K}e^{\delta k}
\sum_{\ell=1}^{m_k}\left(\sum_{h\in H_{k,\ell}}|c_h|^2\right)^{1/2}.
\]
Cauchy--Schwarz and disjointness of the sets of indices yield
\[
\|G\|_{L^q(\mu)}^2\le
\left(N_0+A_\delta^2\sum_{k=0}^{b_K}m_k e^{2\delta k}\right)
\sum_{h\in E_K}|c_h|^2.
\]
Given $\epsilon>0$, take $\delta=\epsilon \kappa_0/2$ and
$\eta=\epsilon \kappa_0$. Since $b_K\le1+K/\kappa_0$,
\[
\sum_{k=0}^{b_K}e^{(2\delta+\eta)k}
\le\frac{e^{2\epsilon \kappa_0 b_K}}{1-e^{-2\epsilon \kappa_0}}
\le\frac{e^{2\epsilon \kappa_0}}{1-e^{-2\epsilon \kappa_0}}e^{2\epsilon K}.
\]
Substituting the bound for $m_k$ and taking square roots proves
\eqref{eq:rest}.
\end{proof}

\stage{Averaging over one block of digits}
Let $U$ and $W$ be independent blocks of digits. Suppose that
for a finite index set $\mathcal I$ and functions $\phi_i$ of $U$
we have
\[
\left(\E_U\left|\sum_{i\in\mathcal I}b_i\phi_i(U)\right|^q\right)^{1/q}
\le A\left(\sum_{i\in\mathcal I}|b_i|^2\right)^{1/2}
\qquad(b_i\in\mathbb C).
\]
Here $\E_U$ denotes expectation over $U$ alone, and we use the same
convention for $W$. Replacing $b_i$ by $g_i(W)$, first conditioning
on $W$ and then averaging over $W$, gives
\[
\left(\E_{U,W}\left|\sum_{i\in\mathcal I}\phi_i(U)g_i(W)\right|^q
\right)^{1/q}\le A J,
\qquad
J=\left(\E_W\left(\sum_{i\in\mathcal I}|g_i(W)|^2\right)^{q/2}\right)^{1/q}.
\]
Thus we need the $L^q(\ell^2(\mathcal I))$ norm of the vector
$(g_i(W))_{i\in\mathcal I}$. Separate estimates for its coordinates
control the smaller quantity
\[
J_{\rm sep}=\left(\sum_{i\in\mathcal I}
\bigl(\E_W|g_i(W)|^q\bigr)^{2/q}\right)^{1/2}.
\]
Indeed, the triangle inequality in $\ell^{2/q}(\mathcal I)$ gives
\[
J_{\rm sep}^q
=\left\|\E_W\bigl(|g_i(W)|^q\bigr)_{i\in\mathcal I}\right\|_{\ell^{2/q}}
\le\E_W\left\|\bigl(|g_i(W)|^q\bigr)_{i\in\mathcal I}\right\|_{\ell^{2/q}}
=J^q.
\]
If $W$ is uniform on $\{1,\ldots,m\}$ and
$g_i(W)=\ind_{\{W=i\}}$ for $1\le i\le m$, then $J=1$ and
$J_{\rm sep}=m^{1/2-1/q}$. For $q<2$ the ratio $J/J_{\rm sep}$
can therefore be arbitrarily large.

\stage{Two sums depending on the same digits}
The next example shows how two such sums arise from a single
grid family. Two paths $x$ and $y$ with $a_n(x)\ne a_n(y)$ may still
satisfy $a_{n-1}(x)=a_{n-1}(y)$.

\begin{example}[Two rows from four frequencies]\label{ex:fourpaths}
As in Example~\ref{ex:test}, take $\lambda=4/7$, $v=1/3$ and
$s=8/3$, so that $\beta=7/4$ and $q=5/4$. Set $T=4$.
The four indices $h\in\{39,41,43,45\}$ belong to $\mathcal H_5$.
We have $x_h=64h/2401$ and $\beta^4x_h=h/4$.
Rounding each $\beta^jx_h$ separately gives the following integers.
\begin{center}
\begin{tabular}{@{}crrrrrrc@{}}
\toprule
$h$ & $a_0$ & $a_1$ & $a_2$ & $a_3$ & $a_4$ & $a_5$ & $\rho\equiv h\pmod 4$\\
\midrule
39&1&2&3&6&10&17&$-1$\\
41&1&2&3&6&10&18&$+1$\\
43&1&2&4&6&11&19&$-1$\\
45&1&2&4&6&11&20&$+1$\\
\bottomrule
\end{tabular}
\end{center}
Every step has a nonzero error. At length five the four terminal
integers are distinct. At length four each terminal integer occurs
twice. Splitting the indices into $H_-=\{39,43\}$ and
$H_+=\{41,45\}$ gives two families of paths of length four,
each with distinct terminal integers.

We fix $(X_i)_{i\ge5}$ and set $\widetilde c_h=c_h\ee(h\mathcal R_5/4)$.
We write $U=X_0$, $W=(X_1,\ldots,X_4)$ and define
\[
z(W)=\sum_{j=1}^4\lambda^jX_j,\qquad
g_\pm(W)=\sum_{h\in H_\pm}\widetilde c_h\,\ee(hz(W)/4).
\]
Since $h\equiv\pm1\pmod4$ on $H_\pm$, we have
\[
Z:=\sum_{h\in H_-\cup H_+}c_h\chi_h(S)
=\ee(-U/4)g_-(W)+\ee(U/4)g_+(W).
\]
For fixed $W$, abbreviate $g_\pm(W)$ to $g_\pm$.
The two possible values of $U$ have probabilities $2/3$ and $1/3$.
Since $q<2$,
\[
(\E_U|Z|^q)^{2/q}\le\E_U|Z|^2
=\tfrac23|g_-+g_+|^2+\tfrac13|g_--g_+|^2
\le\tfrac43(|g_-|^2+|g_+|^2).
\]
Thus
\[
\E_{U,W}|Z|^q\le(4/3)^{q/2}J^q.
\]
Taking $q$th roots gives
\[
(\E_{U,W}|Z|^q)^{1/q}\le\sqrt{4/3}\,J,
\]
where $J$ is as above with coordinates $g_-$ and $g_+$.
\end{example}

The distinction between $J$ and $J_{\rm sep}$ already occurs for
one Bernoulli digit. Take $\lambda=2/3$, $v=1/2$ and $s=4$, so
$q=3/2$. Use the same family $\{3/4,5/4\}$ in two rows of length
one. Both paths start at $1$, have one nonzero error and end at
$1$ and $2$, respectively. We choose coefficients $(1/2,1/2)$ in the
first row and $(1/2,-1/2)$ in the second. For $D_0=1$ the phases
give the factors $-i$ and $i$. The two absolute values are
$(1,0)$ for $D_0=0$ and $(0,1)$ for $D_0=1$.
Thus $J=1$ and $J_{\rm sep}=2^{-1/6}$.

\stage{The vector estimate}
We now allow arbitrary real starting points for the paths.
Let $\Comp$ be a finite index set, and fix integers $n\ge1$ and
$0\le k\le n$. For each $\alpha\in\Comp$, let
$\mathcal X_\alpha\subset\R$ be a finite family of paths of length
$n$ and error count $k$. We refer to $\mathcal X_\alpha$ as row
$\alpha$ and to the corresponding coordinate of the output as
a component. The initial integer may vary between rows.
The same point may occur in several rows, with a separate
coefficient in each row.

For an array of complex coefficients $c=(c_{\alpha,x})$ put
\[
\|c\|_2^2=\sum_{\alpha\in\Comp}\sum_{x\in\mathcal X_\alpha}
|c_{\alpha,x}|^2,\qquad
(Vc)_\alpha(D)=\sum_{x\in\mathcal X_\alpha}
c_{\alpha,x}\ee(\Phi_D(x)).
\]
All rows use the same word $D\in\{0,1\}^n$.
For $1<q\le2$ define the operator norm by
\begin{equation}\label{eq:map}
\|V\|_{\op}=\sup_{\|c\|_2=1}
\left(\E_v\left[\left(\sum_{\alpha\in\Comp}
|(Vc)_\alpha(D)|^2\right)^{q/2}\right]\right)^{1/q}.
\end{equation}
If there are no coefficients, set $\|V\|_{\op}=0$.
The order of the sum and expectation in \eqref{eq:map} is precisely
the one in $J$. For fixed $n,k,v$, extending each row operator by
zero on the unused coordinates of a common $\ell^2$ space gives
the formulation of an $\ell^2$-bound in Kwapie\'n, Veraar and Weis
\cite[Definition 4.1 and Remark 4.2]{KVW}.

\begin{theorem}\label{thm:vec}
Let $\lambda=P/Q\in(1/2,1)$ be in lowest terms, $\beta=Q/P$ and
$0<v<1$. Suppose that $s$ and $q$ satisfy one of the following
two conditions.
\begin{enumerate}
\item $2<s<\infty$, $C_s=v^s+(1-v)^s\le\lambda^{s-1}$ and
$q=2(1-1/s)$.
\item $s=\infty$, $M=\max\{v,1-v\}\le\lambda$ and $q=2$.
\end{enumerate}
For every $\epsilon>0$ there exists a constant $C_\epsilon<\infty$,
depending only on $\lambda,v,s,\epsilon$, with the following property.
Let $n\ge1$ and $0\le k\le n$ be integers, let $\Comp$ be finite,
and let $(\mathcal X_\alpha)_{\alpha\in\Comp}$ be finite subsets
of $\R$ such that in each row $\mathcal X_\alpha$ the initial
integer $a_0(x)$ is constant, $k_n(x)=k$ for every $x$ in the row,
and the terminal integers $a_n(x)$ are pairwise distinct.
Then the operator $V$ defined in \eqref{eq:map}, with the same
Bernoulli word of bias $v$ in every row, satisfies
\begin{equation}\label{eq:vec}
\|V\|_{\op}\le C_\epsilon e^{\epsilon k}.
\end{equation}
The bound is uniform in $n,k$, the number of rows, the initial
integers and the choice of representatives in each row.
\end{theorem}

Both digit conditions allow equality. The case $s=\infty$ will
be used in the proof for $v=1/2$. At $q=2$, linearity gives
\[
\E_v\left[\sum_{\alpha\in\Comp}|(Vc)_\alpha(D)|^2\right]
=\sum_{\alpha\in\Comp}\E_v\left[|(Vc)_\alpha(D)|^2\right].
\]
Hence a uniform estimate for a single row of real paths suffices
at $q=2$, even when the rows depend on the same digits.

\stage{Deduction of scalar restriction}
We \hyperlink{vectorproof}{prove Theorem~\ref*{thm:vec}} in
Section~\ref{sec:fair}, after Proposition~\ref{prop:fair}.
To see how it implies \eqref{eq:rest}, return to the finite $s$
of Section~\ref{sec:upper}. The strict inequality
$C_s<\lambda^{s-1}$ implies the first condition in the theorem.

For a grid family $H\subseteq\mathcal H_n$ of error count $k$,
take one row $\mathcal X_1=\{x_h:h\in H\}$ with
$c_{1,x_h}=c_h$. Since $h\mapsto x_h$ is injective on $\mathcal H_n$,
\[
(Vc)_1(D)=\sum_{h\in H}c_h\ee(\Phi_D(x_h)),\qquad
\|c\|_2^2=\sum_{h\in H}|c_h|^2.
\]
Taking $\epsilon=\delta$ in \eqref{eq:vec} gives
\eqref{eq:gridfamily} for every $\delta>0$.
Lemma~\ref{lem:gridfamily} then gives \eqref{eq:rest} at the
same $q$ and $T$, as required in Theorem~\ref{thm:conditional}.

The next section first bounds $\|V\|_{\op}$ in terms of the
length $n$. The subsequent sections replace $n$ by the number
$k$ of nonzero errors in the exponent.

\newpage

\section{The vector norm and the estimate in terms of length}\label{sec:length}

We first bound the norm in \eqref{eq:map} by
$C_{\epsilon,J}e^{\epsilon n}$ for every $\epsilon>0$.
Rounding the terminal value $\beta^n x$ to the nearest integer
turns each row into a trigonometric polynomial. All rows are then
evaluated at the same random point. We estimate the distribution
of this point, prove a sampling inequality for the polynomials,
and finally estimate the effect of rounding.

As in Section~\ref{sec:families}, let $\lambda=P/Q\in(1/2,1)$ be
in lowest terms and put $\beta=Q/P$. We fix a nonempty compact set
$J\subset(0,1)$ of digit probabilities. We call $J$ admissible
for $s$ if one of the following conditions holds.
\begin{itemize}
\item $2<s<\infty$ and $C_s(v)=v^s+(1-v)^s\le\lambda^{s-1}$
for every $v\in J$.
\item $s=\infty$ and $M(v)=\max\{v,1-v\}\le\lambda$
for every $v\in J$.
\end{itemize}
Throughout this section, assume that $J$ is admissible for $s$.
We put $d=1-1/s$ and $q=2d$, with $1/\infty=0$.
Constants may depend on $\lambda$ and $s$. All estimates are
uniform in $v\in J$. Here $J$ may contain $1/2$.
Sections~\ref{sec:mask} and~\ref{sec:add} and
Proposition~\ref{prop:away} will require $1/2\notin J$.
We treat $v=1/2$ in Lemmas~\ref{lem:gram}--\ref{lem:fairrow}.

\stage{Masses of intervals for a finite sum}
Under $\Prob_v$, let $(X_j)_{j\ge1}$ be independent Bernoulli
variables with $\Prob_v(X_j=1)=v$. For an integer $\ell\ge0$ put
\[
Y_\ell=\sum_{j=1}^{\ell}\lambda^jX_j,\qquad h=\lambda^\ell,
\qquad I_i=[ih,(i+1)h)\quad(i\in\Z).
\]
Here $h$ denotes the mesh size, and $Y_0=0$. The first weight
is $\lambda$ because the terminal time is one step after the
last digit. We write $m_i(v)=\Prob_v(Y_\ell\in I_i)$ and
$m(v)=(m_i(v))_{i\in\Z}$. Only finitely many terms are nonzero,
since $0\le Y_\ell\le\lambda/(1-\lambda)$.

\medskip
\noindent\textbf{Interval mass estimate.}
For every $\eta>0$ there exists $C_{\eta,J}<\infty$ such that
for every integer $\ell\ge0$ and every $v\in J$,
\begin{equation}\label{eq:mass}
\|m(v)\|_{\ell^s(\Z)}\le C_{\eta,J}e^{\eta\ell}h^d.
\end{equation}
For finite $s$ the norm is $(\sum_{i\in\Z}m_i(v)^s)^{1/s}$,
and for $s=\infty$ it is $\max_{i\in\Z}m_i(v)$.
The power $h^d$ will cancel the factor $h^{-d}$ in the sampling
estimate below.

\begin{proof}
\emph{A fixed bias and a finite exponent.}
We fix $v\in J$ and $2<t<\infty$ with $C_t(v)\le\lambda^{t-1}$.
Let $\mu_v$ be the law on $\R$ of $Y_\infty/\lambda$, where
$Y_\infty=\sum_{j=1}^{\infty}\lambda^jX_j$.
As in Section~\ref{sec:generalrows}, any nonzero polynomial of
degree at most $n$ with coefficients in $\{-1,0,1\}$ has absolute
value at least $Q^{-n}$ at $\lambda$. Indeed, the rational root
test excludes a zero, and multiplication by $Q^n$ gives an integer.
Thus the binary system has exponential separation.
Shmerkin's dimension formula
\cite[Definition 6.1 and Theorem 6.2]{Shmerkin} gives
\[
D_t(\mu_v)=\min\left\{1,\frac{\log C_t(v)}{(t-1)\log\lambda}\right\}=1.
\]
For $j\ge0$ let $\mathcal D_j$ consist of the intervals
$[au,(a+1)u)$, $a\in\Z$, with $u=2^{-j}$. Put $p_D=\mu_v(D)$.
For every $\theta>0$ we have
\[
\left(\sum_{D\in\mathcal D_j}p_D^t\right)^{1/t}
\le C_{v,t,\theta}\,u^{1-1/t-\theta}.
\]
Indeed, the lower limit as $j\to\infty$ of
$-\log(\sum_{D\in\mathcal D_j}p_D^t)/((t-1)j\log 2)$ is one.
Use the lower bound $1-t\theta/(t-1)$ for all sufficiently large
$j$, then enlarge the constant for the remaining $j$.

\emph{Comparison with the finite sum.}
Using the same digits for both sums gives
$0\le Y_\infty-Y_\ell\le\lambda h/(1-\lambda)$. Consequently,
\[
Y_\ell\in I_i\quad\Longrightarrow\quad
Y_\infty/\lambda\in J_i:=
\left[\frac{ih}{\lambda},\frac{(i+1)h}{\lambda}+\frac{h}{1-\lambda}\right).
\]
We choose $j\ge0$ with $h\le2^{-j}<2h$. The intervals $J_i$ have
length $(1/\lambda+1/(1-\lambda))h$ and their left endpoints
are spaced $h/\lambda$ apart. Thus each $J_i$ meets at most $U$
members of $\mathcal D_j$, and each $D\in\mathcal D_j$ meets at
most $W$ of the $J_i$, with $U,W$ depending only on $\lambda$.
Since $m_i(v)\le\mu_v(J_i)$, H\"older's inequality gives
\[
\sum_{i\in\Z}m_i(v)^t
\le U^{t-1}\sum_{i\in\Z}
\sum_{\substack{D\in\mathcal D_j\\D\cap J_i\ne\varnothing}}p_D^t
\le U^{t-1}W\sum_{D\in\mathcal D_j}p_D^t.
\]
Taking $\theta=\eta/(2\log\beta)$ and using $h^{-\theta}=e^{\eta\ell/2}$
gives $\|m(v)\|_{\ell^t(\Z)}\le C_{v,t,\eta}e^{\eta\ell/2}h^{1-1/t}$.

\emph{Uniformity in the bias.}
Suppose $C_t(v)\le\lambda^{t-1}$ for all $v\in J$.
For each $v\in J$, we choose a neighborhood of $v$ in $(0,1)$
on which $\max\{w/v,(1-w)/(1-v)\}<e^{\eta/2}$.
For every $w$ in this neighborhood, the probability of any word
of length $\ell$ under $\Prob_w$ is at most $e^{\eta\ell/2}$
times its probability under $\Prob_v$. The set of words giving
$Y_\ell\in I_i$ is independent of the bias. Hence
$m_i(w)\le e^{\eta\ell/2}m_i(v)$ for every $i\in\Z$.
A finite subcover of $J$ proves \eqref{eq:mass} for $s=t$.

\emph{The case $s=\infty$.}
If $M(v)\le\lambda$ on $J$, then
$C_t(v)\le M(v)^{t-1}\le\lambda^{t-1}$ for every finite $t>2$.
We fix $t>\max\{2,2\log\beta/\eta\}$ and use the finite estimate
with rate $\eta/2$. Since $h^{-1/t}=e^{\ell(\log\beta)/t}$,
\[
\max_{i\in\Z}m_i(v)\le\|m(v)\|_{\ell^t(\Z)}
\le C e^{\eta\ell/2}h^{1-1/t}\le C e^{\eta\ell}h.
\]
This proves \eqref{eq:mass} for $d=1$.
\end{proof}

\stage{Sampling at a common random point}
We use the elementary Sobolev estimate in Gallagher's approach
to the large sieve \cite{Gallagher}. See also \cite[Theorem 1]{MV}.
Multiplying each polynomial by a character of modulus one allows
us to translate its frequencies independently of the other rows.

\begin{lemma}\label{lem:dense}
Let $J$ be admissible for $s$, let $q=2(1-1/s)$ and fix $C_0>0$.
For every $\epsilon>0$ there exists $C_{\epsilon,C_0,J}<\infty$
with the following property. Let $\ell\ge0$ be an integer,
$v\in J$ and $\Comp$ a finite index set. For each $\alpha\in\Comp$,
let $\mathcal A_\alpha\subset\Z$ be a finite set contained in an
interval of length at most $C_0\beta^\ell$. For arbitrary complex
coefficients $c_{\alpha,a}$ define
\[
P_\alpha(y)=\sum_{a\in\mathcal A_\alpha}c_{\alpha,a}\ee(ay),
\qquad R(y)=\left(\sum_{\alpha\in\Comp}|P_\alpha(y)|^2\right)^{1/2}.
\]
Evaluating all polynomials at the same $Y_\ell$ gives
\begin{equation}\label{eq:dense}
\bigl(\E_v R(Y_\ell)^q\bigr)^{1/q}
\le C_{\epsilon,C_0,J}e^{\epsilon\ell}
\left(\sum_{\alpha\in\Comp}\sum_{a\in\mathcal A_\alpha}|c_{\alpha,a}|^2\right)^{1/2}.
\end{equation}
The constant is independent of the number of rows and the locations
of the frequency intervals.
\end{lemma}
\begin{proof}
We write $\|c\|_2$ for the last square root in \eqref{eq:dense}.
We put $I=[0,\lambda/(1-\lambda)]$ and
$\mathcal K=\{i\in\Z:I_i\cap I\ne\varnothing\}$.
For $i\in\mathcal K$ let $B_i=\sup_{y\in I_i}R(y)^2$.
If $\nu$ is a probability measure supported on $I$, then $q=2d$
and H\"older's inequality give
\[
\int_I R(y)^q\,d\nu(y)\le\sum_{i\in\mathcal K}\nu(I_i) B_i^d
\le\|(\nu(I_i))_{i\in\mathcal K}\|_{\ell^s}
\left(\sum_{i\in\mathcal K}B_i\right)^d.
\]
For $s=\infty$ the last inequality follows by taking the largest
interval mass out of the sum.

Omit empty rows and put $b_\alpha=\min\mathcal A_\alpha$.
The vector $G(y)=(\ee(-b_\alpha y)P_\alpha(y))_{\alpha\in\Comp}$
has Euclidean norm $R(y)$ and all its frequencies lie in $[0,C_0/h]$.
For $y,z\in I_i$, integrate $G'$ from $z$ to $y$ and apply
Cauchy--Schwarz. Averaging over $z\in I_i$ and taking the supremum
over $y\in I_i$ gives
\[
B_i\le\frac2h\int_{I_i}\|G(z)\|_2^2\,dz+
2h\int_{I_i}\|G'(z)\|_2^2\,dz.
\]
By Parseval's identity in each row,
\[
\int_0^1\|G(y)\|_2^2\,dy=\|c\|_2^2,\qquad
\int_0^1\|G'(y)\|_2^2\,dy\le(2\pi C_0/h)^2\|c\|_2^2.
\]
The intervals $I_i$, $i\in\mathcal K$, are disjoint and contained
in $[0,\lambda/(1-\lambda)+1]$. By periodicity,
$\sum_{i\in\mathcal K}B_i\le C h^{-1}\|c\|_2^2$, where $C$ depends
only on $\lambda,C_0$. Taking $\nu=\Law(Y_\ell)$ under $\Prob_v$
and applying \eqref{eq:mass} with $\eta=q\epsilon$, we obtain
\[
\E_v R(Y_\ell)^q\le C^d h^{-d}\|m(v)\|_{\ell^s(\Z)}\|c\|_2^q
\le C^d C_{q\epsilon,J}e^{q\epsilon\ell}\|c\|_2^q.
\]
Taking the $q$th root proves \eqref{eq:dense}.
\end{proof}

\stage{Restrictions of the operator}
We record several facts about the norm in \eqref{eq:map} for use
here and in Sections~\ref{sec:mask} and~\ref{sec:add}.
Let $\mathcal L_\alpha$ be a finite set of column indices in row
$\alpha\in\Comp$. We include the row index in each column label,
so the sets $\mathcal L_\alpha$ are disjoint. We put
$\mathcal L=\bigcup_{\alpha\in\Comp}\mathcal L_\alpha$.
For a common word $D=(D_j)_{j\in\mathcal D}$ of independent
Bernoulli digits of bias $v$, indexed by a finite set $\mathcal D$,
consider the operator
\[
(Ac)_\alpha(D)=\sum_{x\in\mathcal L_\alpha}a_x(D)c_x,\qquad
\|c\|_2^2=\sum_{x\in\mathcal L}|c_x|^2.
\]
Here $x$ denotes the full column label. Distinct labels remain
distinct even when their functions $a_x$ agree. We write
\[
\|Ac\|_Y=\left(\E_v\left[\left(\sum_{\alpha\in\Comp}
|(Ac)_\alpha(D)|^2\right)^{q/2}\right]\right)^{1/q},
\qquad \|A\|_{\op}=\sup_{\|c\|_2=1}\|Ac\|_Y.
\]
An array with no columns has norm zero.

\emph{Omitting digits.}
Suppose $a_x(D)=\ee(\sum_{j\in\mathcal D}\xi_{jx}D_j)$ with
real coefficients $\xi_{jx}$. Omitting a common set
$U\subseteq\mathcal D$ of digits from all phases can only increase
the operator norm. Indeed, condition on $(D_j)_{j\in U}$ and
replace $c_x$ by $c_x\ee(\sum_{j\in U}\xi_{jx}D_j)$. This preserves
$\|c\|_2$. The remaining digits have their original product law.
Apply the bound for the phases with the digits in $U$ omitted,
then average the $q$th power over the fixed digits.

\emph{Restricting the coefficients.}
For $S\subseteq\mathcal L$ denote the restriction to columns in
$S$ by $A_S$. For every partition $\mathcal L=\bigcup_{i=1}^m S_i$
into disjoint sets, $m\ge1$, we have
\begin{equation}\label{eq:splitcols}
\max_{1\le i\le m}\|A_{S_i}\|_{\op}\le\|A\|_{\op}
\le\left(\sum_{i=1}^m\|A_{S_i}\|_{\op}^2\right)^{1/2}.
\end{equation}
The first inequality follows by extension by zero. For the second,
write $c_i=c|_{S_i}$. The triangle inequality gives
$\|Ac\|_Y\le\sum_{i=1}^m\|A_{S_i}\|_{\op}\|c_i\|_2$.
Apply Cauchy--Schwarz and use $\sum_{i=1}^m\|c_i\|_2^2=\|c\|_2^2$.
For the linear phases considered here, the argument in
\emph{Omitting digits} allows us to omit the same digits
$(D_j)_{j\in U_i}$ from every column in $S_i$ when bounding
$\|A_{S_i}\|_{\op}$ from above.
The set $U_i\subseteq\mathcal D$ may depend on $i$.

\emph{A lower bound for a restriction.}
Suppose $A\ne0$ and choose a unit vector $c$ with
$\|Ac\|_Y=N:=\|A\|_{\op}$. Such a vector exists by compactness.
For every $S\subseteq\mathcal L$ we claim that
\begin{equation}\label{eq:retain}
\|A_S\|_{\op}\ge\sqrt{\theta}\,\|A\|_{\op},
\qquad \theta=\sum_{x\in S}|c_x|^2.
\end{equation}
We choose a linear functional $\Lambda$ on $Y$ of norm one with
$\Lambda(Ac)=N$. The functional $b\mapsto\Lambda(Ab)$ has norm
at most $N$ and attains $N$ at $c$. Equality in Cauchy--Schwarz
therefore gives
\[
\Lambda(Ab)=N\sum_{x\in\mathcal L}b_x\overline{c_x}.
\]
For $\theta>0$ take $b_x=c_x/\sqrt\theta$ on $S$ and zero elsewhere.
Then $\|b\|_2=1$ and $\Lambda(Ab)=N\sqrt\theta$, proving
\eqref{eq:retain}. The case $\theta=0$ is immediate.
The same vector $c$ works for every $S$.

\stage{Successive averages over independent blocks}
Suppose that each column is specified by its row and a sequence
of $m\ge1$ indices. For $0\le i\le m$, let $\cH_i$ consist of the
row and the first $i$ indices of each column, with repetitions
removed. Thus $\cH_0$ indexes the nonempty rows and $\cH_m$ the
columns. For $h\in\cH_i$, $i\ge1$, let $p(h)\in\cH_{i-1}$ be
obtained by deleting the last index. We write $h_i(x)$ for the
element of $\cH_i$ corresponding to column $x$.

Let $D^{(1)},\ldots,D^{(m)}$ be independent blocks of digits.
Suppose the entries factor as
\[
a_x(D)=\prod_{i=1}^m z_{i,h_i(x)}(D^{(i)})\qquad(x\in\mathcal L).
\]
For each $1\le i\le m$ and $b\in\mathbb C^{\cH_i}$ define
\[
(T_i b)_u=\sum_{\substack{h\in\cH_i\\p(h)=u}}
z_{i,h}(D^{(i)})b_h\qquad(u\in\cH_{i-1}).
\]
Assume that for every deterministic $b\in\mathbb C^{\cH_i}$,
\begin{equation}\label{eq:jointstage}
\left(\E_{D^{(i)}}\left[\left(\sum_{u\in\cH_{i-1}}
|(T_i b)_u|^2\right)^{q/2}\right]\right)^{1/q}
\le A_i\left(\sum_{h\in\cH_i}|b_h|^2\right)^{1/2}.
\end{equation}
The same block $D^{(i)}$ occurs in every coordinate on the left.
As in Section~\ref{sec:families}, we first compute the
Euclidean norm $\|T_i b\|_2$ and then take its $L^q$ norm
with respect to $D^{(i)}$.

Set $S_m=c$ and define $S_{i-1}=T_iS_i$ for $i=m,\ldots,1$.
Expanding the sums gives $S_0=Ac$ since each column occurs once.
The vector $S_i$ depends only on $D^{(i+1)},\ldots,D^{(m)}$.
Conditioning on these blocks, we can apply \eqref{eq:jointstage}
to $S_i$. After averaging over the later blocks we obtain
\[
\E_v\|S_{i-1}\|_2^q\le A_i^q\E_v\|S_i\|_2^q
\qquad(1\le i\le m).
\]
Iteration from $i=1$ to $m$ and the definition of the norm give
\begin{equation}\label{eq:productstages}
\|A\|_{\op}\le\prod_{i=1}^m A_i.
\end{equation}

\stage{Two bounds for changes in the phases}
Let $\mathcal L\ne\varnothing$ and fix $U\subseteq\mathcal D$
with $N=|U|$. For fixed complex numbers $d_{jx}$, replace each
$a_x(D)$ by $a_x(D)\prod_{j\in U}(1+d_{jx}D_j)$ and denote the
resulting operator by $\widetilde A$. For $S\subseteq U$ let
$(M_Sc)_x=c_x\prod_{j\in S}d_{jx}$, with empty products equal
to one. Expanding the product gives
\[
\widetilde A c=\sum_{S\subseteq U}\left(\prod_{j\in S}D_j\right)A(M_Sc).
\]
The scalar factors have modulus at most one and each $M_Sc$
is deterministic. Thus, even if $A$ depends on all the digits in $U$,
\[
\|\widetilde A c\|_Y\le\|A\|_{\op}\sum_{S\subseteq U}\|M_Sc\|_2.
\]

\emph{A bound using the maximum at each digit.}
Since $\|M_Sc\|_2\le\|c\|_2\prod_{j\in S}\max_{x\in\mathcal L}|d_{jx}|$,
summing over all subsets gives
\begin{equation}\label{eq:pert1}
\|\widetilde A\|_{\op}\le\|A\|_{\op}
\prod_{j\in U}\left(1+\max_{x\in\mathcal L}|d_{jx}|\right).
\end{equation}

\emph{A bound using the sum of squares in each column.}
We put $E=\max_{x\in\mathcal L}\sum_{j\in U}|d_{jx}|^2$.
For $u>0$, weighted Cauchy--Schwarz and
$\sum_{S\subseteq U}u^{|S|}=(1+u)^N$ give
\[
\left(\sum_{S\subseteq U}\|M_Sc\|_2\right)^2
\le(1+u)^N\sum_{S\subseteq U}u^{-|S|}\|M_Sc\|_2^2.
\]
Expanding the squared norms and summing first over $S$, we get
\[
\sum_{S\subseteq U}u^{-|S|}\|M_Sc\|_2^2
=\sum_{x\in\mathcal L}|c_x|^2\prod_{j\in U}(1+|d_{jx}|^2/u)
\le e^{E/u}\|c\|_2^2.
\]
Since $(1+u)^N\le e^{Nu}$, it follows that
\begin{equation}\label{eq:pert2}
\|\widetilde A\|_{\op}\le\exp\bigl((Nu+E/u)/2\bigr)\|A\|_{\op}
\qquad(u>0).
\end{equation}

\emph{Repeated rows.}
We write $\|A\|_{\rm rep}$ for the supremum of the operator norms
obtained by repeating each row any positive finite number of times.
Each copy has its own coefficients and uses the same word $D$.
The squared input norm includes all copies. By Cauchy--Schwarz
in each row, followed by summation over the copies,
\[
\|A\|_{\op}\le\|A\|_{\rm rep}\le
\max_{\substack{\alpha\in\Comp\\D\in\{0,1\}^{\mathcal D}}}
\left(\sum_{x\in\mathcal L_\alpha}|a_x(D)|^2\right)^{1/2}.
\]
Giving each copy the same changes as its original row leaves the
maxima in \eqref{eq:pert1} and \eqref{eq:pert2} unchanged. Hence
both estimates hold with $\|\cdot\|_{\rm rep}$ on both sides.
They also hold with $\|\cdot\|_{\op}$ on the left and
$\|\cdot\|_{\rm rep}$ on the right.

\stage{Changing terminal values}
Consider integers $s_0<t$ with $[s_0,t)\cap\Z\subseteq\mathcal D$.
In column $x$, a path with real terminal value $T_x$ at time $t$
contributes the phase $\sum_{j=s_0}^{t-1}\lambda^{t-j}T_xD_j$.
Replace $T_x$ by a fixed $T'_x$ with $|T'_x-T_x|\le\rho$ for
all $x\in\mathcal L$. We retain all column labels. Rounding to
the nearest integer allows $\rho=1/2$, and replacing $T_x$ by
any point in the same interval $[a-1/2,a+1/2)$ allows $\rho=1$.

For $s_0\le j<t$, we put $\Delta_{jx}=\lambda^{t-j}(T'_x-T_x)$.
Since $D_j\in\{0,1\}$, the factors for the change and its inverse
are $1+d^\pm_{jx}D_j$, where $d^\pm_{jx}=\ee(\pm\Delta_{jx})-1$.
Using $|\ee(y)-1|\le2\pi|y|$, we obtain
\[
\sum_{j=s_0}^{t-1}\max_{x\in\mathcal L}|d^\pm_{jx}|
\le2\pi\rho\sum_{r=1}^{t-s_0}\lambda^r
\le C_\lambda\rho,\qquad C_\lambda=\frac{2\pi\lambda}{1-\lambda}.
\]
For instance, in Example~\ref{ex:fourpaths} the terminal value for
$h=39$ at time five is $273/16$. Rounding to $17$ changes the
coefficients of $D_4$ and $D_3$ by $-1/28$ and $-1/49$, respectively.
For $h=41$, the terminal value $287/16$ rounds to $18$ and the
two changes have the opposite signs.

Now we take $b\ge1$ disjoint intervals common to all rows. On the
$i$th interval let $\rho_i$ bound the displacement of every
terminal value. Apply \eqref{eq:pert1} in both directions and
use $1+y\le e^y$ for $y\ge0$. For $\star\in\{\op,{\rm rep}\}$,
\begin{equation}\label{eq:terminalchange}
e^{-C_\lambda\sum_{i=1}^b\rho_i}\|A\|_\star
\le\|\widetilde A\|_\star
\le e^{C_\lambda\sum_{i=1}^b\rho_i}\|A\|_\star.
\end{equation}
This comparison holds for the operator norms, since the expansion
uses a different input $M_Sc$ for each subset $S$.

\begin{samepage}
\stage{The estimate in terms of length}
\begin{proposition}\label{prop:lengthbound}
Let $\lambda=P/Q\in(1/2,1)$ be in lowest terms, $\beta=Q/P$,
and let $J\subset(0,1)$ be a nonempty compact set admissible
for $2<s\le\infty$. Put $q=2(1-1/s)$.
For every $\epsilon>0$ there exists $C_{\epsilon,J}<\infty$,
depending only on $\lambda,s,J,\epsilon$, such that
\begin{equation}\label{eq:length}
\|V\|_{\op}\le C_{\epsilon,J}e^{\epsilon n}
\end{equation}
for every $v\in J$, every integer $n\ge1$ and every operator
$V$ given by the formula in \eqref{eq:map} on a finite collection
of finite sets $\mathcal X_\alpha\subset\R$ satisfying the following
conditions.
\begin{itemize}
\item In each row $\mathcal X_\alpha$, the integer
$a_0(x)=\lfloor x+1/2\rfloor$ is constant.
\item In each row the integers $a_n(x)=\lfloor\beta^nx+1/2\rfloor$,
$x\in\mathcal X_\alpha$, are pairwise distinct.
\end{itemize}
All rows use the same word of $n$ independent Bernoulli digits
of bias $v$. The error counts may vary within and between rows.
\end{proposition}
\end{samepage}
\begin{proof}
\emph{Rounding the terminal values.}
If a row starts at the integer $m$, then
$\beta^nx\in\beta^n[m-1/2,m+1/2)$ throughout that row.
Its rounded terminal integers therefore lie in an interval of
length $\beta^n+1\le 2\beta^n$. We put
$\mathcal A_\alpha=\{a_n(x):x\in\mathcal X_\alpha\}$.
By injectivity within each row, setting
$b_{\alpha,a_n(x)}=c_{\alpha,x}$ gives $\|b\|_2=\|c\|_2$.

\emph{Evaluation at a common random point.}
Replace $\beta^nx$ by $a_n(x)$ in every column. The coefficient
of $D_j$ becomes $\lambda^{n-j}a_n(x)$ for $0\le j<n$.
The resulting operator $W$ satisfies
\[
(Wc)_\alpha(D)=\sum_{a\in\mathcal A_\alpha}b_{\alpha,a}\ee(aZ),
\qquad Z=\sum_{j=0}^{n-1}\lambda^{n-j}D_j
=\sum_{r=1}^n\lambda^rD_{n-r}.
\]
Reversing the common word preserves its product law, so $Z$ has
the law of $Y_n$ and is the same in every row. Lemma~\ref{lem:dense}
with $\ell=n$ and $C_0=2$ gives
$\|W\|_{\op}\le C_{\epsilon,2,J}e^{\epsilon n}$.

\emph{Restoring the original phases.}
Apply \eqref{eq:terminalchange} on $[0,n)$ with $\rho_1=1/2$.
We obtain
\[
\|V\|_{\op}\le e^{\pi\lambda/(1-\lambda)}\|W\|_{\op}
\le e^{\pi\lambda/(1-\lambda)}C_{\epsilon,2,J}e^{\epsilon n}.
\]
Absorbing the fixed factor into the constant proves \eqref{eq:length}.
\end{proof}

Return to the common error count $k$ in Theorem~\ref{thm:vec}.
If $k\ge\gamma n$ for a fixed $\gamma>0$, then for every
$\delta>0$ we may take $\epsilon=\gamma\delta$ in \eqref{eq:length}
to obtain $\|V\|_{\op}\le C_{\gamma\delta,J}e^{\delta k}$.
When $k/n\to0$, this choice gives no uniform constant.
In the next section we consider $1/2\notin J$ and locate the
errors that occur in families with large operator norm.

\newpage

\section{Locating the errors in a family with large norm}\label{sec:mask}
We fix $\lambda=P/Q\in(1/2,1)$ in lowest terms and put $\beta=Q/P$.
Let $2<s\le\infty$, $q=2(1-1/s)$ and let $J\subset(0,1)$ be a
nonempty compact set admissible for $s$ in the sense of
Section~\ref{sec:length}. We assume $1/2\notin J$.
Thus for every $v\in J$ we have $v^s+(1-v)^s\le\lambda^{s-1}$
if $s<\infty$, and $\max\{v,1-v\}\le\lambda$ if $s=\infty$.

By Proposition~\ref{prop:lengthbound}, the estimate in
Theorem~\ref{thm:vec} holds when $k/n$ is bounded away from zero.
We consider the remaining case, in which the errors may be sparse.
For a single path, we can simply consider its $k$ error positions. We seek a common set of $O(k)$ positions containing almost all the errors of each path in a restriction of large norm. The set must work simultaneously for every row.

Compare the inverse theorems for entropy and for discrete convolution
norms in \cite[Theorem 2.7]{Hochman} and \cite[Theorem 2.1]{Shmerkin}.
For the selection of subsets with regular branching, Shmerkin
\cite[Lemma 3.6]{Shmerkin} traces the method to Bourgain
\cite[Section~2]{Bourgain}. See also Shmerkin
\cite[Theorem 1.2 and Remark 1.4]{ShInverse} for an inverse theorem
for convolution norms. The paths and labels of the selected columns are unchanged.

\stage{The growth rate per error}
For $x\in\R$ write $a_i(x)=\lfloor\beta^ix+1/2\rfloor$ and
$z_i(x)=\beta^ix-a_i(x)$ for $0\le i\le n$. We put
$e_i(x)=Pa_{i+1}(x)-Qa_i(x)$ for $0\le i<n$. For a set $I$
of steps, we write
\[
k_x(I)=\#\{i\in I:e_i(x)\ne0\}.
\]
All intervals of steps are intersected with $\Z$. We abbreviate
$k_x(I)$ to $k(I)$ when the path is fixed.

Let $\mathcal V_{n,k}(v)$ consist of the nonempty arrays $V$ in
\eqref{eq:map} of length $n$ and bias $v$ with $k_x([0,n))=k$
in every column. Each row has a common initial integer and distinct
terminal integers. The finite row set $\Comp$, the initial integers
and the representatives may vary. For integers $k\ge0$ put
\[
F_k=\sup\{\log\|V\|_{\op}:v\in J,\ n\in\Z,\ n\ge\max\{1,k\},
\ V\in\mathcal V_{n,k}(v)\}.
\]

Every nonnegative integer occurs as an error count. For $x=1$ the integers $a_j$ are positive.
If all steps from $j$ onwards had zero error, the integrality of
$Q^m a_j/P^m$ for every $m\ge1$ would force $a_j=0$. Thus we can stop
just after the $k$th error for $k>0$. For $k=0$ take $x=0$.

By Corollary~\ref{cor:code} each row has at most $e^{Ck}$ columns.
Indeed the ordinary start and the error string determine the terminal,
and terminals in one row are distinct. For every digit word,
Cauchy--Schwarz in each row gives
\[
\sum_{\alpha\in\Comp}|(Vc)_\alpha(D)|^2
\le\sum_{\alpha\in\Comp} |\mathcal X_\alpha|
\sum_{x\in\mathcal X_\alpha}|c_{\alpha,x}|^2
\le e^{Ck}\norm c_2^2 .
\]
An input supported on one column gives the lower bound one for
the norm. Thus $F_0=0$, $0\le F_k\le Ck/2$ and
\[
p=\limsup_{k\to\infty} F_k/k
\]
is finite. We take the supremum over $v\in J$ before the limit
superior. Thus the bias, as well as the array, may change with $k$.

For each $\xi>0$ we have $F_k\le(p+\xi)k$ for all sufficiently
large $k$. Taking the maximum excess over the remaining counts,
including zero, gives $A_\xi\ge0$ with
\begin{equation}\label{eq:p}
\log\norm V_{\op}\le F_k\le(p+\xi)k+A_\xi\qquad(k\ge0).
\end{equation}
The additive constant allows us to apply this estimate to a
segment with very few errors. It suffices to prove that $p=0$. The estimate then gives
\eqref{eq:vec} uniformly for $v\in J$.

Suppose $p>0$. We choose a strictly increasing sequence of positive
error counts $k$ such that $F_k/k\to p$. For each $k$ in this
sequence, choose $v\in J$, $n\ge k$ and $V\in\mathcal V_{n,k}(v)$
with $\log\|V\|_{\op}>F_k-1$. Then $\log\|V\|_{\op}/k\to p$. Every such sequence satisfies
$k/n\to0$. Indeed, if $k\ge\rho n$ along a subsequence for a
fixed $\rho>0$, then \eqref{eq:length} with $\epsilon=p\rho/4$
would give, for all sufficiently large $k$ on that subsequence,
\[
pk/2\le\log\|V\|_{\op}\le\log C_{p\rho/4,J}+pk/4,
\]
contrary to $k\to\infty$.

\begin{lemma}\label{lem:loc}
Let $J$ and $s$ be as above. Suppose that
$p=\limsup_{k\to\infty} F_k/k>0$ and fix $0<\tau<1/2$.
There are an integer $K_\tau\ge1$ and a constant $M_\tau<\infty$,
depending only on $\lambda,s,J,p,\tau$ and the fixed rounding
bound $B$ of Section~\ref{sec:path}, with the following property.

Let $n\ge k\ge K_\tau$ be integers, $v\in J$ and
$V\in\mathcal V_{n,k}(v)$. If
$\log\|V\|_{\op}\ge(p-p\tau/16)k$, then there exist a nonempty
set $\mathcal C_0$ of original column labels and a single set
$\Gamma\subseteq\{0,\ldots,n-1\}$ such that, with $V_0=V_{\mathcal C_0}$,
\begin{equation}\label{eq:mask}
\log\|V_0\|_{\op}\ge pk/2,\qquad |\Gamma|\le M_\tau k,\qquad
k_x([0,n)\setminus \Gamma)\le\tau k
\end{equation}
for every $(\alpha,x)\in\mathcal C_0$. The restriction preserves
the phases, the digit law and the length of each path.
In particular, the conclusion holds eventually along every sequence
with $k\to\infty$ and $\log\|V\|_{\op}/k\to p$.
\end{lemma}

\begin{proof}
We partition a set of columns carrying at least half the squared
norm of a maximizing input. Columns in the same class share a
finite record. The construction has three parts.
\begin{itemize}
\item Use one rounding threshold for all rows and record the
shifted errors that may be difficult to recover.
\item Use the ordinary errors to choose $\Gamma$. In each gap of $\Gamma$,
the record and the preceding shifted integers determine the next
shifted integer.
\item On each maximal interval of $\Gamma$, leave the ordinary terminal
integer free. Summing over these integers gives a norm bound in
terms of the number of ordinary errors in $\Gamma$.
\end{itemize}
We then compare this bound with a lower bound for the largest
class norm. We choose the parameters $R,\eta,K,W$ at the end.
All logarithms are natural unless a base is indicated.

\stage{Shifted rounding and the list of depths}
Recall that $1/2<B<Q/(P+Q)$. For a common threshold
$\vartheta\in[1/2,B]$, we write
\[
a'_i=\lfloor\beta^ix+1-\vartheta\rfloor\quad(0\le i\le n),
\qquad e'_i=Pa'_{i+1}-Qa'_i\quad(0\le i<n).
\]
Let $k'=\#\{0\le i<n:e'_i\ne0\}$.
We put $b_i=a_i-a'_i\in\{0,1\}$. A change of label requires
$|z_i|\ge1-B$, whereas $e_i=0$ gives
$|z_i|=\lambda|z_{i+1}|\le\lambda/2<1-B$. Since
\[
e'_i=e_i+Qb_i-Pb_{i+1},
\]
a shifted error can occur only at an ordinary error, just before
one, or on the final step. Thus $k'\le2k+1$.

We fix an integer $R\ge1$. As in Section~\ref{sec:tree}, let
$\nu_P(a)$ be the largest integer $d\ge0$ with $P^d\mid a$
for $a\ne0$, and put $\nu_P(0)=\infty$. Record the initial correction
$-b_0=a'_0-a_0$ and the list $U'_R$ in full. The row gives $a_0$,
so $a'_0=a_0-b_0$ is known. The length of $U'_R$
gives $k'$. Let $i_1<\cdots<i_{k'}$ be the indices for which $e'_i\ne0$.
We put
\[
d'_i=\min\{\nu_P(a'_i),n-i\}.
\]
The list $U'_R$ has $k'$ entries, including the blank ones.
For $1\le j\le k'$, its $j$th entry is
\[
(U'_R)_j=
\begin{cases}
\text{blank}, & d'_{i_j}\le R,\\
(d'_{i_j},e'_{i_j}), & d'_{i_j}>R.
\end{cases}
\]
Let $\sigma(R)\to0$ be the rate for these lists in
Section~\ref{sec:tree}. The product weights there bound the
number of lists of length $t$ by $e^{t\sigma(R)}$ even when the
starting integers and lengths of the paths vary. Thus the number of
these records over the entire array is at most
\[
2\sum_{t=0}^{2k+1}e^{t\sigma(R)}
\le4(k+1)e^{(2k+1)\sigma(R)}.
\]
We write $H_R(k)=(2k+1)\sigma(R)+\log(4(k+1))$ for the logarithm of this upper bound.

For Section~\ref{sec:add}, note that $b_n\in\{0,1\}$ recovers
$a_n$ from $a'_n$. For $m$ ordered copies, the logarithm of the
number of lists and initial shifts together with these final
differences is at most $m(H_R(k)+\log 2)$.

\stage{One rounding threshold for all rows}
Let $\mathcal L=\{(\alpha,x):\alpha\in\Comp,\ x\in\mathcal X_\alpha\}$
be the set of column labels. Take a unit vector $c$ attaining
$\|V\|_{\op}$ and give $(\alpha,x)\in\mathcal L$ probability
$\pi(\alpha,x)=|c_{\alpha,x}|^2$.
We write $\ell=B-1/2$ and fix
$0<\eta\le\ell/5$. For each column define
\[
N_\vartheta(x)=\sum_{i=1}^{n}
\ind_{\{\dist(\beta^ix,\vartheta+\Z)\le\eta^2\}}.
\]
For $1\le i\le n$, we say that $x$ visits the rounding
boundary at step $i$ if
\[
\operatorname{dist}(\beta^i x,\vartheta+\mathbb Z)\le\eta^2.
\]
For every $\vartheta\in[1/2,B]$, this is possible only if
\[
i\in\{1\le j<n:e_j\ne0\}\cup\{n\}.
\]
Since
\[
\#\{1\le j<n:e_j\ne0\}+1\le k+1,
\]
there are at most $k+1$ such indices. A visit implies
$|z_i|\ge 1-B-\eta^2>\lambda/2$, since
$1-B-\lambda/2=\lambda\ell+1-(1+\lambda)B>\ell/2$.
Thus $i<n$ requires $e_i\ne0$, and $i=n$ is one further possibility.
For each candidate the set of thresholds in $[1/2,B]$
giving a visit has Lebesgue measure at most $2\eta^2$.
Consequently,
\[
\frac1\ell\int_{1/2}^{B}\sum_{(\alpha,x)\in\mathcal L}
\pi(\alpha,x)N_\vartheta(x)\,d\vartheta
\le\frac{2\eta^2(k+1)}{\ell}.
\]
We fix a threshold at which the weighted sum is at most this bound.

Keep the set $G$ of columns with at most $m_0=\lfloor\eta k\rfloor$
visits. Then
\[
\pi(G^c)\le\frac{2\eta^2(k+1)}{\ell(m_0+1)}
\le\frac{2\eta(1+\eta)}{\ell}<\frac12 .
\]
The lower bound \eqref{eq:retain} gives
$\norm{V_G}_{\op}\ge\norm V_{\op}/\sqrt2$. Some rows may now be empty. All subsequent records
are formed only for columns in $G$.

For each path put $T'_R=\{0\le j<n:d'_j\le R\}$.
For $j\in T'_R$ let $r(j)=\#(T'_R\cap[0,j])$ be its rank in
increasing order. If $j\in T'_R$ and $j+1$ is a visit to the
boundary, record $(r(j),e'_j)$, even if $e'_j=0$. The shifted integers
through $a'_j$ determine $r(j)$ before $e'_j$ is known.
The rank increases at each step $j\in T'_R$.
The position in $U'_R$ advances by one exactly when $e'_j\ne0$. These two counts
are taken from the start of the path, including all previous
intervals of $\Gamma$.

Lemma~\ref{lem:eligible} bounds the number of ranks by
$(R+1)(k'+1)\le U:=2(R+1)(k+1)$. There are at most $h_0=2Q-1$
error values, including zero. At most $m_0$ ranks are recorded, so the number of
boundary records is at most $\sum_{a=0}^{m_0}\binom Ua h_0^a$. For
$z=\eta/(4(R+1)h_0)\in(0,1)$ and $k\ge1$,
\[
z^{m_0}\sum_{a=0}^{m_0}\binom Ua h_0^a
\le(1+h_0z)^U\le e^{\eta k}.
\] Including $-b_0$ and $U'_R$, the logarithm of the number of
possible records is bounded by
\begin{equation}\label{eq:record1}
H_R(k)+k b_R(\eta),\qquad
b_R(\eta)=\eta\log\frac{4\mathrm e(R+1)(2Q-1)}{\eta}.
\end{equation}

\stage{Dyadic intervals and ordinary errors}
Take integers $W\ge K\ge2$ and consider $k\ge K$. Use $H$ from
Lemma~\ref{lem:annuli} and put
\[
L=H+2,\qquad D=(L+2)H+2,\qquad M_0=\lfloor k/K\rfloor,\qquad
A=2D(M_0-1).
\]
For each integer $a\ge0$ with $(a+1)W\le n$, let
$B_a=[aW,(a+1)W)$.
For each $B_a$ with $k(B_a)\ge K$, consider the nested dyadic
intervals $I=[u,u+m)$ containing $B_a$, where
$m=2^jW$, $j=0,1,\ldots$, and $u/m\in\Z_{\ge0}$.
The leaf at height zero is $B_a$. Start at $I=B_a$ and move to the parent of $I$ as long as
$u+Dm\le n$ and
\begin{equation}\label{eq:test}
k([u+2m,u+Dm))\ge K.
\end{equation}
For each $B_a$ with $k(B_a)\ge K$, let
$I(B_a)=[s_a,s_a+\ell_a)$ be the interval where we stop.
We put
\[
\begin{aligned}
\mathcal R   &=\{B_a:k(B_a)\ge K,\ s_a+D\ell_a>n\},\\
\mathcal B_0 &=\{I(B_a):k(B_a)\ge K,\ s_a+D\ell_a\le n\}.
\end{aligned}
\]
Let $\mathcal B$ consist of the maximal elements of
$\mathcal B_0$ under inclusion.
These maximal intervals are pairwise disjoint.
If $[u',u'+m')\subseteq[u,u+m)$
and $u+Dm\le n$, then
\[
u'+Dm'\le u+m+(D-1)m'\le u+Dm\le n.
\]
Suppose that $k(B_a)\ge K$ and $B_a\subseteq I$ for some
$I\in\mathcal B_0$. Since $I$ does not satisfy
\eqref{eq:test}, we stop either before reaching $I$
or at $I$ itself. In either case, $I(B_a)\subseteq I$.
Hence $s_a+D\ell_a\le n$ and $B_a\notin\mathcal R$.
Conversely, if $k(B_a)\ge K$ and $B_a\notin\mathcal R$,
then $I(B_a)\in\mathcal B_0$, so $B_a\subseteq I$ for a unique
$I\in\mathcal B$.
For each $I\in\mathcal B$, we choose $B_a$ with $k(B_a)\ge K$
and $I(B_a)=I$.

Let $\mathcal A$ consist of all dyadic intervals $I=[u,u+m)$
that contain some $B_a$ with $k(B_a)\ge K$ and satisfy
$u+Dm\le n$ and \eqref{eq:test}.
We count each $I\in\mathcal A$ once, even if we never reach it. For $1\le i\le M_0$, we put
\[
p_i=\min\{t\in\Z:0\le t<n,\ k([0,t+1))\ge iK\}.
\]
Every interval with at least $K$ errors contains some $p_i$.
For $I=[u,u+m)\in\mathcal A$, this holds for both $I$ and
$[u+2m,u+Dm)$. The interval $J_I=[u+m,u+2m)$ lies between
two such points. Thus the intervals $F_i=[p_i,p_{i+1})$, $1\le i<M_0$,
cover $J_I$, and each one meeting $J_I$ has length less than $Dm$.
Consequently
\[
1=\sum_{\substack{1\le i<M_0\\|F_i|<Dm}}\frac{|F_i\cap J_I|}{m}.
\]

At fixed width the intervals $J_I$ are disjoint. A particular gap
of length $g$ contributes at most $g/m$ at this width, and only
for $m>g/D$. Its total contribution is bounded by
\[
\sum_{\substack{j\ge0\\2^jW>g/D}}\frac{g}{2^jW}<2D.
\] With $M_0-1$ gaps, we obtain
\[
|\mathcal A|\le 2D(M_0-1)=A.
\]
For each $I\in\mathcal B$ and its chosen leaf $B_a$, there are
exactly $\log_2(|I|/W)$ dyadic intervals $I'$ with
$B_a\subseteq I'\subsetneq I$. All belong to $\mathcal A$.
These families are disjoint for distinct $I\in\mathcal B$. Hence
\begin{equation}\label{eq:heights}
|\mathcal B|\le M_0,\qquad
\sum_{I\in\mathcal B}\log_2(|I|/W)\le A .
\end{equation}
The first bound follows from
\[
K|\mathcal B|\le\sum_{I\in\mathcal B} k(I)\le k.
\]

\stage{Determining $\Gamma$ from $\mathcal R$}
For $B_a\in\mathcal R$, call $I(B_a)=[u,u+m)$ its root.
Then $u+Dm>n$. If the root has height $j$, the $j$ dyadic
intervals $I$ with $B_a\subseteq I\subsetneq I(B_a)$
all belong to $\mathcal A$. Hence $j\le|\mathcal A|\le A$.
At width $m=2^jW$ write $u=tm$. The possible nonnegative
integers $t$ satisfy
\[
n/m-D<t\le n/m-1\ (j=0),\qquad
n/m-D<t\le n/m-D/2\ (1\le j\le A).
\]
Indeed the leaf in the first case is full. In the second case, $s+Dm/2\le n$ for some
$s\in\{u,u+m/2\}$, so $u+Dm/2\le n$.
The lower bounds follow from $u+Dm>n$. There are at most $D-1$
candidates at height zero and $\lceil D/2\rceil$ at each other
height. These positions depend only on the grid and horizon.

Use one binary digit per candidate in order of height and position,
indicating which roots occur. Merge the routes ending at each
root, keeping each traversed edge once. Routes meeting at a vertex
agree from there upwards. Thus distinct trees share no vertices,
even if their root intervals are nested. Starting at a recorded
root, we use two binary digits at each vertex of positive height for the
children reached along these routes. Visit the indicated children
recursively, left first. At height zero output the leaf. The
known heights determine when to stop reading each tree.

For each pair of digits, we choose one of the indicated children.
The chosen child $I$ satisfies $B_a\subseteq I\subsetneq I(B_a)$
for some $B_a\in\mathcal R$. Hence $I\in\mathcal A$. Since each child has a unique
parent, distinct vertices give distinct children.
Thus the number of pairs is at most $|\mathcal A|\le A$. Pad with zeros to $A$ pairs. The logarithm of the number of possible records is at most
\[
[D-1+(\lceil D/2\rceil+2)A]\log 2
\le M_0 G_D,\qquad G_D=2D(\lceil D/2\rceil+2)\log 2 .
\]
In particular specifying absolute positions costs no factor
depending on the horizon.

We put
\[
\Gamma=[0,n)\cap\left(
[n-(L+2)W,n)\ \cup
\bigcup_{B_a\in\mathcal R}[(a-L)W,(a+1)W)
\right).
\]
The blocks in $\mathcal R$ are disjoint and each contains
at least $K$ errors, so $|\mathcal R|\le M_0$.
We call the maximal intervals of consecutive steps in $\Gamma$ its
runs and denote their number by $b$. Then
\[
1\le b\le|\mathcal R|+1\le M_0+1,\qquad
|\Gamma|\le W\big((L+1)M_0+L+2\big).
\]
The last run ends at $n$. Two columns with the same $\mathcal R$
have the same $\Gamma$ and hence the same runs, even in different rows.
We use the intervals in $\mathcal B$ to recover the shifted
steps in the gaps between runs.

\stage{Locating intervals with fewer than $K$ ordinary errors}
For every $I=[u,u+m)\in\mathcal B_0$, we have
\[
u+Dm\le n,\qquad k([u+2m,u+Dm))<K.
\]
We use the preceding shifted integers and the triples below
to locate the intervals $[u+2m,u+Dm)$ as needed.
For each $I=[u,u+m)\in\mathcal B$, we put
$I^+=[u-LW,u+m)\cap[0,n)$. These enlargements can overlap.
If $I^+\cap T'_R\ne\varnothing$, let $j=\min(I^+\cap T'_R)$
and record the triple
\[
\left(r(j),\quad
\log_2(m/W),\quad u/m-\lfloor j/m\rfloor\right).
\]
The last entry lies in $\{0,\ldots,L\}$ since
$u-Lm\le j<u+m$. Order these triples lexicographically, allowing repeated ranks.
For $t\in T'_R$, the shifted history through $a'_t$ determines
the time $j$ of every rank up to $r(t)$. For each triple with
$r(j)\le r(t)$, the second entry gives $m$, and the third entry
added to $\lfloor j/m\rfloor$ gives $u/m$. Checking which of these intervals satisfy $t\in I^+$ gives
$
\{I\in\mathcal B:t\in I^+\}.
$
Indeed, for each such $I$,
$
\min(I^+\cap T'_R)\le t.
$

There are at most $M_0$ triples. Pad their ranks on the left by zeros
to a nondecreasing list of length $M_0$ drawn from $0,\ldots,U$.
The number of positive ranks gives the number of triples.
By \eqref{eq:heights}, their heights have sum at most $A$.
Writing each height $j$ as $j$ ones followed by a zero uses at
most $A+M_0$ binary digits, including all separators. Pad the
resulting sequence with zeros to this length. There are at most
$(L+1)^{M_0}$ choices for the offsets. The logarithm of the
number of possible lists of triples is therefore bounded by
\begin{equation}\label{eq:record2}
\log\binom{U+M_0}{M_0}+(A+M_0)\log 2+M_0\log(L+1)
\le M_0 J_{R,K},
\end{equation}
where
\[
J_{R,K}=\log\big(\mathrm e(1+4(R+1)K)\big)
+(2D+1)\log 2+\log(L+1).
\]
Indeed $k+1\le(M_0+1)K\le2M_0K$, and we used
$\binom ab\le(\mathrm e a/b)^b$.

\stage{Uniqueness of the shifted errors outside $\Gamma$}
Consider two columns in the same row whose records agree
up to this stage of the construction.
Suppose $j\notin \Gamma$ and their shifted integers agree through
$a'_j$. We prove that their next shifted errors agree.
The two columns have the same $e'_i$ for $0\le i<j$.
Thus the next index to check in $U'_R$ is
\[
1+\#\{0\le i<j:e'_i\ne0\}
\]
for both columns.

If $d'_j>R$, the same argument as in the proof of
Lemma~\ref{lem:eligible} gives
\[
e'_j=
\begin{cases}
e, & \text{if } U'_R \text{ has } (d'_j,e)
\text{ at the index above},\\
0, & \text{otherwise}.
\end{cases}
\]
If $j\in T'_R$ and $r(j)$ appears in the boundary record,
that entry gives $e'_j$ on both paths.

It remains to consider $j\in T'_R$ with no boundary entry at $r(j)$.
Both phases at $j+1$ are farther than $\eta^2$ from
$\vartheta+\Z$. We first find an interval ahead of $j$ on which
both paths have few ordinary errors.

\emph{Case 1.} There is an $I\in\mathcal B$ with $j\in I^+$.
The preceding reconstruction gives the same collection of such
intervals for both paths. We choose one, say $I=[u,u+m)$, and put
$r=(L+2)m$. Since $u-LW\le j<u+m$,
\[
j+r\ge u+2m+L(m-W),\qquad
j+Hr<u+(D-1)m .
\]
Thus $[j+r,j+Hr)\subseteq[u+2m,u+Dm)$. Since the latter interval
contains fewer than $K$ ordinary errors on each path, so does
$[j+r,j+Hr)$.

\emph{Case 2.} No $I\in\mathcal B$ has $j\in I^+$.
Take $r=W$. Since $j<n-(L+2)W$, every grid block
$B_a=[u',u'+W)$ meeting $[j+W,j+HW)$ is full and satisfies
$j<u'<j+HW$.

We fix either path and suppose $k(B_a)\ge K$ for such a block.
Then either $B_a\in\mathcal R$ or $B_a\subseteq I$
for some $I\in\mathcal B$.
Since $u'-LW<j<u'+W$, the first case gives $j\in \Gamma$
and the second gives $j\in I^+$. Both are impossible.
Thus $k(B_a)\le K-1$ on each path for every such block.
At most $H$ blocks meet $[j+W,j+HW)$.

In both cases there is an $r\ge W$ with $j+Hr\le n$ such that
on each path
\[
k([j+r,j+Hr))\le J_*:=H(K-1).
\]

\emph{Comparison of the two paths.}
The nonzero ordinary errors of the two paths need not occur
at the same indices.
We now bound the errors of their difference on the same interval.
We write $[a,t)=[j+r,j+Hr)$ and let $w_i$ be the ordinary residual
of the difference $x-\widetilde x$ at site $i$. The difference
of the two rounded integers is an integer, hence
$|w_i|\le |z_i|+|\widetilde z_i|$. In \eqref{eq:res} the terminal
ordinary residual is at most $1/2$ in modulus. Summing the geometric
series through $t$ bounds each individual sum of moduli by
$(J_*+1/2)/(1-\lambda)$. Thus \eqref{eq:phase} bounds the
ordinary error count of the difference on $[a,t)$ by
\[
1+2(P+Q)^2\sum_{i=a}^{t-1}|w_i|^2
\le U_*:=1+(P+Q)^2(2J_*+1)/(1-\lambda),
\]
using $2|w_i|^2\le |w_i|$.

Now require $W$ large enough for Lemma~\ref{lem:annuli} to give
at least $\lfloor U_*\rfloor+1$ errors on $[r,Hr)$ for every
$r\ge W$ and $\eta^2/\beta\le |y|\le1$. This requirement depends
only on the fixed arithmetic, $K$ and $\eta$.
For $y=\beta^j(x-\widetilde x)$ we have $|y|<1$ by the common
shifted integer. Its ordinary errors on $[r,Hr)$ are those just
bounded. It follows that $|\beta y|<\eta^2$. The next phases
cannot round to different shifted integers, for then a cut in
$\vartheta+\Z$ between them would force a visit. Thus, for
each $j\notin \Gamma$, any two columns in the same row with
identical records so far and the same shifted integers
$a'_0,\ldots,a'_j$ have the same shifted error $e'_j$.

\stage{The shifted integers on a run of $\Gamma$}
We write the runs as $I_i=[u_i,t_i)$, $1\le i\le b$, in increasing
order. For each run let $q_i=k_x(I_i)$. We record $q_i$ and
enough information to recover the shifted integers on $I_i$
once its ordinary terminal integer $a_{t_i}$ is specified.
When estimating the operator norm, we sum over the possible
values of $a_{t_i}$.

We fix $I_i=[u,t)$ and, for now, its ordinary
start $A_0$, ordinary terminal $T$ and ordinary error count $q_i$.
We list all distinct shifted label vectors $(a'_u,\ldots,a'_t)$ of
real segments with these data, in lexicographic order. The list
is formed before any further restrictions on the segment.
The terminal phase is $T+w$ with $-1/2\le w<1/2$. The phase at
site $j$ is $\lambda^{t-j}(T+w)$. Each shifted label is monotone
in $w$ with at most one jump. The number of distinct vectors is
therefore at most one plus the number of varying coordinates,
even if the admissible values of $w$ are disconnected.

For a nonempty list choose one reference segment.
Set $\gamma=(1-B)/2$ and fix an integer $c_0\ge1$ such that
$\lambda^{c_0}\le\gamma$. When $t-j\ge c_0$, every candidate
phase differs from the reference phase by less than
$\lambda^{t-j}\le\gamma$. If the reference has $|z_j|<\gamma$,
all the phases are within $1-B$ of its ordinary integer and
give the same shifted label. Hence $a'_j$ can vary only if
\[
t-j<c_0 \quad\text{or}\quad |z_j|\ge\gamma.
\]
Using \eqref{eq:res} through the terminal gives the list bound
\[
1+c_0+\frac{q_i+1/2}{\gamma(1-\lambda)}
\le C_0(q_i+1),\qquad
C_0=\left\lceil1+c_0+\frac{2}{(1-B)(1-\lambda)}\right\rceil .
\]

For this run record $q_i$, the difference $a_u-a'_u$ and the rank in
that list. When the shifted past reaches $u$, this difference gives
$A_0=a_u$. The terminal $T=a_t$ is left as a choice. Once it
is supplied, the rank gives the entire shifted string through
$t$ and restores both counters for the next gap. The meaning
of the same rank may vary with the endpoints.

Since $\sum_{i=1}^b q_i\le k$, adjoining
$k-\sum_{i=1}^b q_i$ as a final coordinate gives at most
$\binom{k+b}{b}$ possible count vectors. The initial differences
have at most $2^b$ possible values. For fixed counts the number
of rank vectors is bounded by
\[
\prod_{i=1}^b C_0(q_i+1)\le C_0^b(1+k/b)^b.
\]
We put $U_K=2\log(2\mathrm e C_0)+4\log(1+K/2)$.
Using $\binom{k+b}{b}\le(\mathrm e(1+k/b))^b$, the logarithm
of the number of possible records for these runs is at most
\[
b\log(2\mathrm e C_0)+2b\log(1+k/b)\le(k/K)U_K.
\]
Here $b\le M_0+1\le2k/K$ and $x\log(1+k/x)$ increases for $x>0$.

\stage{The norm of one class}
The complete record consists of the following data.
\begin{itemize}
\item The initial difference $-b_0$, the list $U'_R$ and the
pairs $(r(j),e'_j)$ for $j\in T'_R$ such that $j+1$ is a visit
to the rounding boundary.
\item The family $\mathcal R$, which determines $\Gamma$, and the
triples for $I\in\mathcal B$ with $I^+\cap T'_R\ne\varnothing$.
\item For each run, the count $q_i$, the initial difference
$a_{u_i}-a'_{u_i}$ and the rank of the shifted integer vector.
\end{itemize}
The ordinary terminal integers of the runs remain free.

We fix a nonempty class $\mathcal C$ of columns sharing the complete
record. Its runs $I_i=[u_i,t_i)$ and counts $q_i$ are common
across all rows. Starting with the row label and $-b_0$, cross
the initial gap by the uniqueness just proved. At each run choose an ordinary
terminal $T_i$ among the possibilities actually realized after
the preceding choices. Read the rank to recover the shifted
history through $t_i$, then cross the next gap. By induction each
prefix $(\alpha,T_1,\ldots,T_{i-1})$ fixes the shifted past through
$u_i$ and the ordinary start at $u_i$. Denote the set of realized
prefixes with $i$ choices by $\mathcal H_i$. Since $t_b=n$, the last
terminal identifies the original column in its row. Thus complete
histories correspond bijectively to the labelled columns in
$\mathcal C$.

Delete the digits outside $\Gamma$ in every column, which gives an
upper bound on the class norm by Section~\ref{sec:length}.
Two columns with the same prefix $(\alpha,T_1,\ldots,T_i)$
may still have different real phases on $I_i$.
To sum over the next terminal integer $T$ for a fixed prefix
$h\in\mathcal H_{i-1}$, we need a single phase factor for
each pair $(h,T)$. We shall
use a segment that actually occurs and estimate the effect of
restoring the original phases afterwards.

For each $h\in\mathcal H_{i-1}$ and each realized next terminal
$T$ fix one actual continuation $x(h,T)$ before choosing the input
or sampling digits. On this run use its phases for every column
with that prefix and choice. These
representatives have the required count $q_i$. Replacing a real
terminal by its nearest integer could have changed that count.
To recover the old phases from the representatives, observe that
the two terminal phases lie in the same interval $[T-1/2,T+1/2)$, so the
displacement at $j\in I_i$ has modulus less than
$\lambda^{t_i-j}$. By \eqref{eq:terminalchange}, restoring all
the original phases on the runs costs a factor at most
$e^{C_\lambda b}$, where $C_\lambda=2\pi\lambda/(1-\lambda)$.

For $1\le i\le b$ and $h\in\mathcal H_{i-1}$, we put $y_{h,T}=\beta^{u_i}x(h,T)$ and define
\[
(B_i z)_h=\sum_{\substack{T\in\Z\\(h,T)\in\mathcal H_i}}z_{h,T}
\ee\left(\sum_{j=u_i}^{t_i-1}D_j\beta^{j-u_i}y_{h,T}\right).
\]
This is one array of count $q_i$ and length $t_i-u_i$. Each
history gives one row, with a common ordinary start within the
row and distinct ordinary terminals. All histories see the same
digits on $I_i$. Hence for deterministic $z$,
\[
\E_v\left[\left(\sum_{h\in\mathcal H_{i-1}}|(B_i z)_h|^2\right)^{q/2}\right]
\le e^{qF_{q_i}}\left(\sum_{(h,T)\in\mathcal H_i}|z_{h,T}|^2\right)^{q/2}.
\]
Here $q_i$ counts ordinary errors on the run, while $q$ is the
exponent of the moment. The Euclidean norm includes every row
and history at once.

As in \eqref{eq:jointstage}, each factor uses only the digits
$D_{u_i},\ldots,D_{t_i-1}$ and depends on the column through
$(h,T)$. These blocks are independent. Identifying the coefficients
with the complete histories, the composition $B_1\cdots B_b$
gives the operator with the chosen representative phases.
By \eqref{eq:productstages} its norm is at most
$\prod_{i=1}^b e^{F_{q_i}}$.

Restoring the phases gives
\[
\log\|V_{\mathcal C}\|_{\op}\le C_\lambda b+\sum_{i=1}^b F_{q_i}.
\]
Applying \eqref{eq:p} to each $q_i$, including zero, and using
$b\le1+k/K$, we conclude that
\begin{equation}\label{eq:class}
\log\|V_{\mathcal C}\|_{\op}
\le(p+\xi)\sum_{i=1}^b q_i+(A_\xi+C_\lambda)(1+k/K).
\end{equation}
The sum $\sum_{i=1}^b q_i$ counts precisely the ordinary errors in $\Gamma$.

\stage{Choose the parameters and select one class}
Let $\mathfrak C$ be the partition of $G$ by complete records
and let $N=|\mathfrak C|$. There are at most $e^{M_0G_D}$ possible records for $\mathcal R$.
Together with \eqref{eq:record1}, \eqref{eq:record2} and
the bound for the runs, this gives
\[
\log N\le H_R(k)+k b_R(\eta)+(k/K)(G_D+J_{R,K}+U_K).
\]
The family $\mathcal R$ determines $\Gamma$ and hence $b$ and
$I_1,\ldots,I_b$. We put $Z_R(K)=G_D+J_{R,K}+U_K+\sigma(R)+\log(4(K+1))$.
Since $k\ge K$ and $\log(4(x+1))/x$ decreases for $x\ge1$,
\[
\frac{\log N}{k}\le2\sigma(R)+b_R(\eta)+\frac{Z_R(K)}K.
\]

We can make the three terms in the bound for $\log N/k$ small
by choosing $R$, $\eta$, and $K$ in that order.
The first term depends only on $R$ once the arithmetic is fixed.
With $R$ fixed, $b_R(\eta)$ tends to zero as $\eta\downarrow0$.
We choose $K$ large enough to make $Z_R(K)/K$ small and to
keep the total additive cost over all runs in \eqref{eq:class}
small relative to $k$. To account for the restriction to $G$,
we also require $(\log 2)/K$ to be small.

We fix $\xi=p\tau/16$ and take $A_\xi$ from \eqref{eq:p}.
First take $R$ large with $2\sigma(R)\le\xi/3$, then
$0<\eta\le\ell/5$ small enough that $b_R(\eta)\le\xi/3$.
At fixed $R$, $Z_R(K)$ grows at most logarithmically. We choose
$K\ge2$ so large that
\[
\frac{Z_R(K)}K\le\frac{\xi}{3},\qquad
\frac{2(A_\xi+C_\lambda)}K\le\xi,\qquad
\frac{\log 2}K\le\xi .
\]
We choose $W\ge K$ last, large enough for the difference argument.
Increasing $W$ can enlarge the bound on $|\Gamma|$, but none of
the bounds on the number of records increases with $W$.
Set $K_\tau=K$. These choices are independent of $n,k,v$ and
the array. Only the maximizing input and the common threshold
need to be chosen anew for each array.

Suppose $k\ge K$ and $\log\norm V_{\op}\ge(p-\xi)k$. We choose $\mathcal C_0\in\mathfrak C$ maximizing
$\|V_{\mathcal C}\|_{\op}$ over $\mathcal C\in\mathfrak C$ and
set $V_0=V_{\mathcal C_0}$. The columns in $G$ carry
more than half the squared length of the maximizing input. Apply
\eqref{eq:retain} to $G$, then \eqref{eq:splitcols} to its disjoint classes.
\[
\tfrac12\norm V_{\op}^2\le\norm{V_G}_{\op}^2
\le\sum_{\mathcal C\in\mathfrak C}\norm{V_{\mathcal C}}_{\op}^2
\le N\norm{V_0}_{\op}^2 .
\]
We lose at most $\tfrac12(\log 2+\log N)$ in the logarithm of
the norm. Both $\log N$ and $\log 2$ are at most $\xi k$. Thus
$\log\norm{V_0}_{\op}\ge(p-2\xi)k>pk/2$.

Take $\Gamma$ from the chosen class. The number $r_0=k-\sum_{i=1}^b q_i$
of ordinary errors outside $\Gamma$ is the same on every column.
Since $k\ge K$, we have $1+k/K\le 2k/K$.
The additive term in \eqref{eq:class} is at most $\xi k$, so
\[
(p-2\xi)k\le(p+\xi)(k-r_0)+\xi k,\qquad
\frac{r_0}{k}\le\frac{4\xi}{p+\xi}=\frac{4\tau}{16+\tau}<\tau .
\]
Since $k\ge K$ and $M_0\le k/K$,
\[
|\Gamma|\le W\big((L+1)M_0+L+2\big)
\le \frac{(2L+3)W}{K}\,k.
\]
Thus we may take $M_\tau=(2L+3)W/K$. This proves \eqref{eq:mask}. Along any sequence in the last
assertion of the lemma, both $k\ge K_\tau$ and
$\log\|V\|_{\op}\ge(p-\xi)k$ hold eventually.
\end{proof}

For the sequence chosen at the beginning of this section,
Lemma~\ref{lem:loc} gives restrictions $V_0$ with
$\log\|V_0\|_{\op}/k\ge p/2$. Each restriction preserves the
length $n$ and error count $k$, so $k\to\infty$ and $k/n\to0$.
In Section~\ref{sec:add} we use the common set $\Gamma$ for each
restriction with the same constant $L_*=M_\tau$ throughout the
sequence. The rounding threshold and the depth cutoff there may
be chosen independently of those used here.

\newpage

\section{Adding shifted copies of the operator}\label{sec:add}
Lemma~\ref{lem:loc} gives a set $\Gamma$ of at most $M_\tau k$ steps
containing all but at most $\tau k$ ordinary errors of each retained
path. We now estimate the norm of any array with this property.
The estimate is independent of the constant $M_\tau$ in the
bound $|\Gamma|\le M_\tau k$. Thus, in the proof of
Proposition~\ref{prop:away}, we can choose $\tau$ after fixing
the depth cutoff $R$.

As in Section~\ref{sec:mask}, let $\lambda=P/Q\in(1/2,1)$ be in
lowest terms, $\beta=Q/P$ and $1/2<B<Q/(P+Q)$. For $2<s\le\infty$
put $q=2(1-1/s)$, with $1/\infty=0$. Recall that
$\mathcal V_{n,k}(v)$ denotes the nonempty arrays in \eqref{eq:map}
with bias $v$, length $n$ and exactly $k$ ordinary errors per path.
For a set $I$ of steps, $k_x(I)$ counts the nonzero ordinary errors
of $x$ in $I$. Intervals of steps are intersected with $\Z$.
We use the function $\sigma(R)$ from Section~\ref{sec:tree} for the
number of possible lists $U'_R$, with $\sigma(R)\to0$ as $R\to\infty$.

\begin{lemma}\label{lem:add}
Let $J\subset(0,1)$ be nonempty and compact, with $1/2\notin J$.
Suppose $C_s(v)\le\lambda^{s-1}$ for every $v\in J$ if $2<s<\infty$,
or $M(v)\le\lambda$ for every $v\in J$ if $s=\infty$, as in
Section~\ref{sec:length}. We fix $0<\tau<1/2$ and $0\le L_*<\infty$.
For each integer $\ell\ge1$ let $v_\ell\in J$ and
$V_\ell\in\mathcal V_{n_\ell,k_\ell}(v_\ell)$, where
$1\le k_\ell\le n_\ell$. Assume that
\begin{itemize}
\item $k_\ell\to\infty$ and $k_\ell/n_\ell\to0$ as $\ell\to\infty$,
\item for each $\ell$ there is one set
$\Gamma_\ell\subseteq\{0,\ldots,n_\ell-1\}$ with $|\Gamma_\ell|\le L_*k_\ell$
such that $k_x([0,n_\ell)\setminus \Gamma_\ell)\le\tau k_\ell$
for every column $(\alpha,x)$ of $V_\ell$.
\end{itemize}
Then for every integer $R\ge1$,
\begin{equation}\label{eq:add}
\limsup_{\ell\to\infty}\frac{\log\|V_\ell\|_{\op}}{k_\ell}
\le \sigma(R)+C_J\tau+C_R\tau\log(2/\tau).
\end{equation}
Besides the fixed $\lambda,B,s$, the constants $C_J$ and $C_R$
may depend on $J$ and $R$, respectively. Both are independent
of $\tau$, $L_*$ and the sequence.
\end{lemma}

\begin{proof}
We fix $R\ge1$ and suppress the sequence index, writing $V,n,k,v,\Gamma$
for the current array and its parameters. We place $m$ translated
copies of the paths in $[0,2n)$, with $mk/n$ tending to a small
positive number. This makes the length estimate of
Section~\ref{sec:length} effective after division by $mk$.

Figure~\ref{fig:addition} summarizes the proof. Steps~1 and~2
select a restriction of large norm. Step~3 compares the independent
words with one common word. Steps~4 and~5 recover the columns
from the rounded sums and apply Lemma~\ref{lem:dense}.

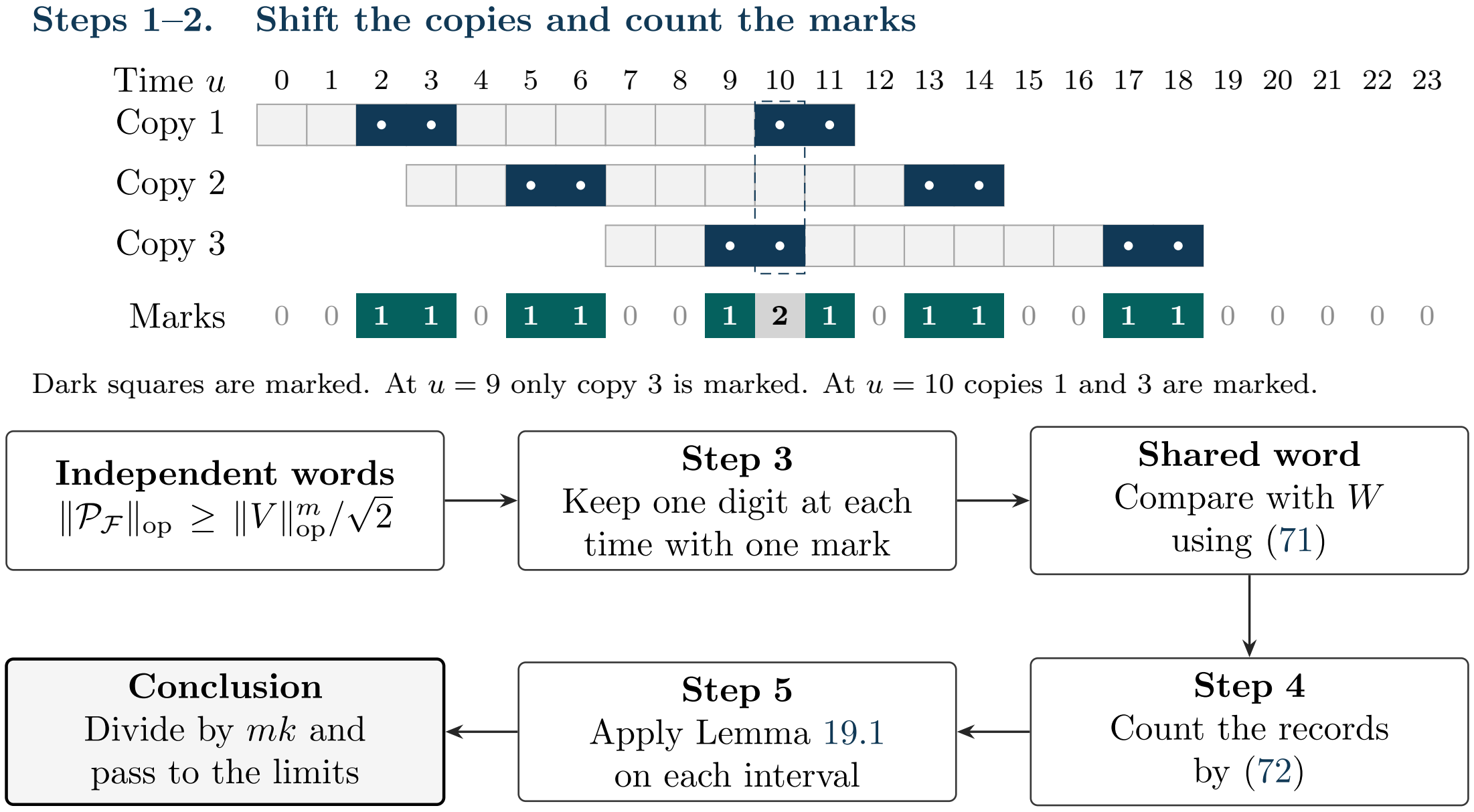
\begin{figure}[!htbp]
\centering
\begin{tikzpicture}[x=14pt,y=17pt,font=\small]
\node[anchor=west,font=\small\bfseries,text=ink] at (-4.8,1.7)
{Steps 1--2.\quad Shift the copies and count the marks};
\foreach \u in {0,...,23}
\node[font=\scriptsize] at (\u+.5,.75) {\u};
\node[anchor=east] at (-.35,.75) {Time $u$};
\foreach \i/\start/\row in {1/0/0,2/3/-1,3/7/-2}{
\node[anchor=east] at (-.35,\row) {Copy $\i$};
\foreach \j in {0,...,11}{
\draw[black!35,fill=black!5] (\start+\j,\row-.34) rectangle ++(1,.68);
}
\foreach \j in {2,3,10,11}{
\fill[ink] (\start+\j,\row-.34) rectangle ++(1,.68);
\fill[white] (\start+\j+.5,\row) circle[radius=1.25pt];
}
}
\node[anchor=east] at (-.35,-3.15) {Marks};
\foreach \u in {0,...,23}
\node[black!45,font=\scriptsize] at (\u+.5,-3.15) {0};
\foreach \u in {2,3,5,6,9,11,13,14,17,18}{
\fill[greenink] (\u,-3.52) rectangle ++(1,.74);
\node[white,font=\scriptsize\bfseries] at (\u+.5,-3.15) {1};
}
\fill[black!17] (10,-3.52) rectangle ++(1,.74);
\node[font=\scriptsize\bfseries] at (10.5,-3.15) {2};
\draw[ink,densely dashed] (10,.39) rectangle (11,-2.46);
\node[anchor=west,font=\scriptsize] at (-4.8,-4.32)
{Dark squares are marked. At $u=9$ only copy 3 is marked. At $u=10$ copies 1 and 3 are marked.};
\end{tikzpicture}

\smallskip
\begin{tikzpicture}[chart]
\node[panel,text width=115pt] (prod) at (0,0)
{\nodehead{Independent words}\\$\|\mathcal P_{\mathcal F}\|_{\op}
\ge\|V\|_{\op}^m/\sqrt2$};
\node[panel,text width=115pt] (one) at (144,0)
{\nodehead{Step 3}\\Keep one digit at each\\time with one mark};
\node[panel,text width=115pt] (word) at (288,0)
{\nodehead{Shared word}\\Compare with $W$\\using \eqref{eq:compare}};
\node[panel,text width=115pt] (rec) at (288,65)
{\nodehead{Step 4}\\Count the records\\by \eqref{eq:tuplecount}};
\node[panel,text width=115pt] (pol) at (144,65)
{\nodehead{Step 5}\\Apply Lemma~\ref{lem:dense}\\on each interval};
\node[result,text width=115pt] (end) at (0,65)
{\nodehead{Conclusion}\\Divide by $mk$ and\\pass to the limits};
\draw[flow] (prod)--(one);
\draw[flow] (one)--(word);
\draw[flow] (word)--(rec);
\draw[flow] (rec)--(pol);
\draw[flow] (pol)--(end);
\end{tikzpicture}
\caption{Proof of Lemma~\ref{lem:add}. The upper diagram illustrates
only the counting rule, with $n=12$, starts $0,3,7$ and local
marked set $A=\{2,3,10,11\}$. The times with exactly one mark
form $\mathcal O$. The lower diagram shows how the norm comparison
and the count of records enter the proof.}
\label{fig:addition}
\end{figure}

\stage{Step 1. Marked steps and independent copies}
We choose an integer $b\ge1$ with $\lambda^b\le\tau$. Since
\eqref{eq:res} bounds each residual in terms of later errors, we
include the $b$ preceding steps of each element of $\Gamma$. We put
\[
A=[0,n)\cap\left([n-b-1,n)\cup\bigcup_{t\in \Gamma}[t-b,t+1)\right).
\]
For $k\ge1$,
\[
|A|\le(b+1)(|\Gamma|+1)\le Dk,\qquad D=(b+1)(L_*+1).
\]
For $0\le j\le n$ write $z_j=\beta^jx-a_j(x)$ as in
Section~\ref{sec:mask}. For every column,
\begin{equation}\label{eq:outside}
\sum_{\substack{0\le j<n\\j\notin A}}(|z_j|+|z_{j+1}|)
\le C\tau k .
\end{equation}
Indeed, expand both terms by \eqref{eq:res} up to $n$, using
$|z_n|\le1/2$. A nonzero error at step $t$ can contribute one at $j=t$
and at most $(1+\lambda)\lambda^{t-1-j}$ at each $j<t$.
Thus each error outside $\Gamma$ contributes at most $2/(1-\lambda)$.
For an error in $\Gamma$ only $j\le t-b-1$ can contribute, so the
sum starts at exponent $b$. For the terminal residual it starts
at $b+1$. Their combined contribution is at most
$C(k+1)\lambda^b$. Since $\lambda^b\le\tau$ and at most $\tau k$ errors lie
outside $\Gamma$, we obtain \eqref{eq:outside}.

We fix
\[
0<\delta<\frac{\tau}{D+1},\qquad
m=\lfloor\delta n/k\rfloor,\qquad K=mk,\qquad a=\tau+D\delta .
\]
Thus $a<2\tau<1$. Along the sequence $m\to\infty$ and $K/n\to\delta$.
We work where $m\ge1$. Copy $i$, $1\le i\le m$, occupies
$[U_i,U_i+n)$ inside $[0,2n)$, where the starts $U_i$ will be
independent and uniform on $\{0,\ldots,n-1\}$.

Give the copies independent words
$D^{(i)}=(D^{(i)}_j)_{j=0}^{n-1}$ of bias $v$.
For $\boldsymbol\alpha\in\Comp^m$ put
$\mathcal X_{\boldsymbol\alpha}=\prod_{i=1}^m\mathcal X_{\alpha_i}$.
The product operator $\mathcal P$ is given by
\[
(\mathcal P c)_{\boldsymbol\alpha}
=\sum_{\mathbf x\in\mathcal X_{\boldsymbol\alpha}}
c_{\boldsymbol\alpha,\mathbf x}\prod_{i=1}^m\ee(\Phi_{D^{(i)}}(x_i)).
\]
Here $\Phi_{D^{(i)}}(x_i)=\sum_{j=0}^{n-1}D_j^{(i)}\beta^jx_i$.
Each word is common to all rows of its copy. We use the norm
in \eqref{eq:map} with expectation over the $m$ independent words.
The starting times translate each word together with its marks
and leave this norm unchanged.

The input may be any vector on the labelled tuples. Testing on the product
of $m$ maximizing unit inputs for $V$ gives
$\|\mathcal P\|_{\op}\ge\|V\|_{\op}^m$. Indeed the input has norm one,
the pointwise Euclidean length factors over the row indices and the
$q$th moment factors by independence.

We choose a maximizing input $h$ for the full operator $\mathcal P$
on the compact unit sphere of its finite-dimensional input space.
Let $\mathcal L$ be the set of labels
$x=(\boldsymbol\alpha,\mathbf x)$ of $\mathcal P$.
Give $x$ probability $\pi(x)=|h_{\boldsymbol\alpha,\mathbf x}|^2$,
independently of the starts. This maximizing input is used in
\eqref{eq:retain} below.

\stage{Overlaps of the shifted sets}
For $0\le u<2n$ write $j_i(u)=u-U_i$ and put
\[
\mathcal A_u=\{1\le i\le m:0\le j_i(u)<n\},\qquad
\mathcal M_u=\{1\le i\le m:j_i(u)\in A\}.
\]
These are the active and marked copies, respectively. Define
$\mathcal O=\{0\le u<2n:|\mathcal M_u|=1\}$. For $u\in\mathcal O$
write $\mathcal M_u=\{i(u)\}$. We put $\mathcal E_u=\mathcal A_u
\setminus\{i(u)\}$ for $u\in\mathcal O$ and
$\mathcal E_u=\mathcal A_u$ otherwise. Thus $|\mathcal O|\le m|A|\le DK$,
and these sets are independent of the column label.

For $0\le j\le n$ write $z_{i,j}=\beta^jx_i-a_j(x_i)$.
For $i\in\mathcal A_u$ set
$r_{i,u}=|z_{i,j_i(u)}|+|z_{i,j_i(u)+1}|$ and put
\[
l_u=\sum_{i\in\mathcal E_u}r_{i,u},\qquad
L_0=\sum_{u=0}^{2n-1}l_u,\qquad L_1=\sum_{u\in\mathcal O}l_u.
\]
Both endpoints of each step enter the recovery of the individual
errors. Only the times in $\mathcal O$ require the phase correction
in Step~3.

For a fixed tuple and a fixed local step of copy $i$, condition on
$U_i$. Each other copy has at most $|A|$ possible starts that would
put a mark there. Thus another mark occurs with probability at most
$(m-1)Dk/n\le D\delta$. A marked step contributes to $L_0$ only
if another mark occurs. To contribute to $L_1$, the step must be
unmarked and exactly one other copy must be marked.
The total weight is $O(K)$ by \eqref{eq:res},
and the unmarked weight is $O(\tau K)$ by \eqref{eq:outside}.
For the first sum we include all the unmarked weight.
For the marked weight, and for every contribution to the
second sum, we have the extra factor $D\delta$.
Averaging first over starts and then over tuples gives
\begin{equation}\label{eq:interfere}
\E_{U,\pi} L_0\le C aK,\qquad \E_{U,\pi} L_1\le C D\delta K .
\end{equation}

\stage{Step 2. Rounding the sums on successive intervals}
For the averaging identity used below, see Jacques
\cite[Appendix~A, opening display]{Jacques} and the discussion in
Jacques and Cambareri \cite[just before (2.5)]{JC}.
In the integral over $[0,1]$, the common shift is $1-w$.
In Section~\ref{sec:det} we could omit the last sum of errors before
a cut. Here we need it to recover the terminal of each departing copy.
We record both carries at each interior cut, one on each side.
We list the distinct points in
\[
\{0,2n\}\cup\bigcup_{i=1}^m\{U_i,U_i+n\}
\]
in increasing order as
\[
0=t_0<t_1<\cdots<t_r=2n.
\]
Then $r\le 2m+1$. We put
\[
\mathcal I_*=\{[t_{j-1},t_j):1\le j\le r\}.
\]
For each $I=[s_0,t)\in\mathcal I_*$, we put
\[
I^*=\{1\le i\le m:U_i\le s_0,\ t\le U_i+n\}.
\]
The last step compares the sums at $t-1$ and $t$, so we use
$I^*$ for both. Use one threshold $\vartheta$ uniform on
$[1/2,B]$, independent of the starts and the tuple, for all
copies and all sums on every interval. Recall
$[y]_\vartheta=\lfloor y+1-\vartheta\rfloor$. We write
$a'_{i,j}=[\beta^jx_i]_\vartheta$ for $0\le j\le n$ and
$e'_{i,j}=Pa'_{i,j+1}-Qa'_{i,j}$ for $0\le j<n$.
The carry is the difference between the rounded sum and the
sum of the rounded values. For $s_0\le u\le t$ put
\[
y_{I,u}=\sum_{i\in I^*}\beta^{u-U_i}x_i,\quad
B_{I,u}=[y_{I,u}]_\vartheta,\quad
c_{I,u}=B_{I,u}-\sum_{i\in I^*}a'_{i,u-U_i}.
\]
For $s_0\le u<t$, the summed phase satisfies
$y_{I,u+1}=\beta y_{I,u}$.
At an interior cut $t$ we have two lists. At a start the new
copies enter only the sum on the right. At an end the departing
copies enter only the sum on the left.

For example, take $\lambda=2/3$, $11/20\le B<3/5$ and
$\vartheta=11/20$. Suppose one copy continues through the
cut with phase $1/3$ and one starts there with phase $1/3$,
with no other copies present. On the left the carry is zero.
On the right each phase rounds to zero but their sum $2/3$
rounds to one. The carry is one.

We count both carries at each cut, even when they agree.
We claim that
\begin{equation}\label{eq:carry}
\E L_2\le C\delta K,\qquad
L_2=\sum_{I=[s_0,t)\in\mathcal I_*}\sum_{u=s_0}^t|c_{I,u}|.
\end{equation}

We fix $I=[s_0,t)\in\mathcal I_*$ and $s_0\le u\le t$. We write
\[
c=c_{I,u},\qquad z_i=z_{i,u-U_i}\quad(i\in I^*).
\]
Integer translation gives
\[
c=\Bigl[\sum_{i\in I^*} z_i\Bigr]_\vartheta-\sum_{i\in I^*}[z_i]_\vartheta.
\]
For real $x,y$, extend the rounding formula to $0\le w\le1$.
Then
\[
\int_0^1 |[x]_w-[y]_w|\,dw=|x-y|
\]
by monotonicity and $\int_0^1[x]_w\,dw=x$. For a nonempty active set,
choose $h_0$ maximizing $|z_i|$. Compare the first rounding with
$[z_{h_0}]_\vartheta$ and each remaining one with $[0]_\vartheta$.
The integrands are nonnegative, so we may bound each integral
over our threshold interval by the integral over the full unit
interval. Dividing by the length of the shorter interval gives
\[
\E_\vartheta|c|\le\frac{2}{B-1/2}\sum_{i\in I^*\setminus\{h_0\}}|z_i|
\le C_B\sum_{\substack{i,j\in I^*\\i<j}}\sqrt{|z_i|}\sqrt{|z_j|}.
\]
For the last inequality, pair each remaining modulus with the
largest one. Their geometric mean is at least the smaller
modulus. The empty set contributes zero.

Explicitly, for fixed starts and tuple,
\[
\E_\vartheta|c|=\frac{1}{B-1/2}\int_{1/2}^{B}
\left|\left[\sum_{i\in I^*}z_i\right]_w-
\sum_{i\in I^*}[z_i]_w\right|\,dw.
\]
In \eqref{eq:carry}, $\E$ also averages over the starts and the
tuple law $\pi$.

For each fixed $0\le u\le2n$, consider separately the copies
with $0\le u-U_i<n$ and those with $0<u-U_i\le n$. The first list contains the copies active on the step
starting at $u$, and the second contains those active
on the step ending at $u$. At a cut we
need both lists. Elsewhere we may count the same carry twice
in an upper bound. In either list set the weight of an absent copy
to zero. For a fixed tuple, the mean of $\sqrt{|z_i|}$ is at
most $(k+1)/(n(1-\sqrt\lambda))$ by the residual sum in
Section~\ref{sec:path}, since each possible local index comes
from at most one start. Distinct copies use independent starts.
We are averaging at fixed times without conditioning on a cut.
Summing the pair bound over both lists and all times gives
\[
\E L_2\le C\sum_{u=0}^{2n}\sum_{1\le i<j\le m}\frac{(k+1)^2}{n^2}\le C'\delta K ,
\]
as claimed.

\stage{One placement and one restriction}
Use the three scales $s_0'=aK$, $s_1'=D\delta K$, $s_2'=\delta K$.
To choose the starts and threshold together, average the sum
of the three ratios. By \eqref{eq:interfere} and \eqref{eq:carry} we may fix all starts
and one threshold so that, over the tuple law alone,
$\E_\pi\sum_{j=0}^2 L_j/s_j'\le H/2$ for a constant $H$ depending
only on $\lambda,B$.

Keep the set $\mathcal F$ of labelled tuples satisfying
$L_j\le Hs_j'$ for all three indices. If a tuple fails any
one test, the sum of the ratios exceeds $H$. By Markov's inequality, the retained mass satisfies
$\pi(\mathcal F)=\|h|_{\mathcal F}\|_2^2\ge 1/2$.
Thus \eqref{eq:retain} gives
\[
\|\mathcal P_{\mathcal F}\|_{\op}
\ge \|\mathcal P\|_{\op}/\sqrt2
\ge \|V\|_{\op}^m/\sqrt2 .
\]
From now on all positions, cuts, the threshold and the retained
columns are fixed. Only the digits in the operators remain random.

\stage{Step 3. Comparison with a single digit word}
Let $(D_u)_{u=0}^{2n-1}$ be a word of independent
Bernoulli digits of bias $v$. For $x\in\mathcal F$ set $y_u(x)=y_{I,u}$ for the
unique $I\in\mathcal I_*$ containing $u$. On the same labels as
$\mathcal P_{\mathcal F}$ define $W$ and $W_{\mathcal O}$ by
their respective column factors
\[
\ee\left(\sum_{u=0}^{2n-1}D_u y_u(x)\right),\qquad
\ee\left(\sum_{u\in\mathcal O}D_u y_u(x)\right).
\]
In $\mathcal P_{\mathcal F}$ retain only the digit of copy $i(u)$
at each $u\in\mathcal O$, omitting all other digits. Denote the
result by $R_0$. The selected $D_j^{(i)}$ have distinct index pairs $(i,j)$ and are independent.
Their joint law is that of $(D_u)_{u\in\mathcal O}$. By the
deletion estimate in Section~\ref{sec:length},
$\|\mathcal P_{\mathcal F}\|_{\op}\le\|R_0\|_{\op}$.

\emph{Times outside $\mathcal O$.}
Average $W$ over $(D_u)_{u\in[0,2n)\setminus\mathcal O}$. Conditional expectation is a
contraction in $L^q(\ell^2)$, also after any repetition of rows.
The resulting map is $W_{\mathcal O}$ with each input coordinate
multiplied by
\[
\prod_{\substack{0\le u<2n\\u\notin\mathcal O}}(1-v+v\ee(y_u)).
\]
We put $\kappa=\min_{v\in J}|1-2v|>0$. Each factor has modulus at least
$\kappa$. Since $-\log x\le(1-x)/\kappa$ on $[\kappa,1]$,
\[
-\log|1-v+v\ee(y_u)|\le(2\pi/\kappa)\dist(y_u,\Z).
\]
For every $x\in\mathcal F$,
\[
\sum_{\substack{0\le u<2n\\u\notin\mathcal O}}\dist(y_u(x),\Z)
\le\sum_{\substack{0\le u<2n\\u\notin\mathcal O}} l_u(x)
\le L_0(x)\le HaK.
\]
Thus the inverse diagonal multiplier has norm at most
$e^{C_JaK}$, giving
$\|W_{\mathcal O}\|_{\rm rep}\le e^{C_JaK}\|W\|_{\rm rep}$.

\emph{Times in $\mathcal O$.}
At $u\in\mathcal O$ the operator $R_0$ uses only the phase of
copy $i(u)$. The excess phase in $W_{\mathcal O}$, modulo one,
is $b_{u,x}=\sum_{i\in\mathcal E_u}z_{i,j_i(u)}$.
The factor $1+d_{u,x}D_u$, $d_{u,x}=\ee(-b_{u,x})-1$, cancels it.
Since $|d_{u,x}|\le 2$ and $|d_{u,x}|\le 2\pi l_u$,
\[
\max_{x\in\mathcal F}\sum_{u\in\mathcal O}|d_{u,x}|^2
\le4\pi\max_{x\in\mathcal F} L_1(x)\le4\pi H D\delta K .
\]
Apply \eqref{eq:pert2} with parameter $\sqrt\delta$ on the
$|\mathcal O|\le DK$ sites in $\mathcal O$. Combining the bounds gives
\begin{equation}\label{eq:compare}
\frac{\|V\|_{\op}^m}{\sqrt2}
\le\|R_0\|_{\op}
\le e^{C D\sqrt\delta K}\|W_{\mathcal O}\|_{\rm rep}
\le e^{C_J(\tau+D\sqrt\delta)K}\|W\|_{\rm rep}.
\end{equation}
Counting all $2n$ sites in the perturbation would introduce
$n\sqrt\delta/K\ge 1/\sqrt\delta$ in the rate per error.

\stage{Step 4. Recovering individual paths from rounded sums}
For each $I=[s_0,t)\in\mathcal I_*$ we shall sum over the
possible terminal integers $B_{I,t}$. Different tuples in the
same row can give the same terminal integers. We describe four
parts of a record which, together with the row and these integers,
identify the original tuple. We bound the number of records
simultaneously over all rows.

\emph{Individual lists.} For each labelled copy store
$(a'_0-a_0,U'_R,a_n-a'_n)$ with the threshold just fixed. As in
Section~\ref{sec:mask}, the list $U'_R$ includes a blank for
each nonzero shifted error of depth at most $R$. Its length gives
the shifted count. With the shifted past known, the list gives
the error at every depth greater than $R$. The first correction
takes us from the row's ordinary start to the shifted start.
The last takes us back from the shifted terminal to the ordinary
terminal. By the bound for $H_R(k)$ in Section~\ref{sec:mask}, the logarithm
of the number of choices is at most
\[
m\big[(2k+1)\sigma(R)+\log(8(k+1))\big].
\]

\emph{Carries.} We take the intervals $I=[s_0,t)$ in
chronological order. For each $I$, we record the signed
carries $c_{I,u}$ in increasing order of $u$, from $s_0$ to $t$.
At each interior cut, we record both carries, even when they agree.
The
incoming carry gives the rounded sum from the individual shifted
integers. Two consecutive carries on the same list let us recover
the sum of the shifted errors from the rounded sums.
There are $2n+r\le 6K/\delta$ entries since
$n<(m+1)k/\delta\le2K/\delta$ and $r\le3m$. The sum of their
absolute values is at most $H\delta K$. For $0<x<1$ assign each integer
$c$ weight $x^{|c|}$. Since $\sum_{c\in\Z}x^{|c|}=(1+x)/(1-x)$,
the logarithm of the number of carry sequences is at most
\[
H\delta K\log(1/x)+(2n+r)\log\frac{1+x}{1-x}
\le K\big[2H\delta\log(1/\delta)+16\delta\big]
\]
on taking $x=\delta^2<1/4$.

\emph{Errors at small depths.}
For each copy $i$ and local index $0\le j\le n$ put
$d'_{i,j}=\min\{\nu_P(a'_{i,j}),n-j\}$, using the full length
of that copy even when the current interval ends earlier. In particular, $d'_{i,n}=0$.
Order the pairs in
\[
T'_R=\{(i,j):1\le i\le m,\ 0\le j<n,\ d'_{i,j}\le R\}
\]
by increasing $(U_i+j,i)$, starting at rank one. Every pair in
$T'_R$ receives a rank, including those with zero error.
Record the rank and value of $e'_{i,j}$ precisely when
$e'_{i,j}\ne0$ and $i\in\mathcal E_{U_i+j}$.
At a time $u\in\mathcal O$ the error of copy $i(u)$ can be
recovered by subtraction.

By Lemma~\ref{lem:eligible} and $k'\le2k+1$ there are at most
$2m(k+1)(R+1)\le4K(R+1)$ ranks. Since $|z'|\le B|z|/(1-B)$,
each recorded error satisfies
\[
1\le |e'_{i,j}|\le \gamma r_{i,U_i+j},\qquad
\gamma=QB/(1-B).
\]
Both endpoints have been included in $L_0$. Hence there are at
most $\gamma H a K$ recorded ranks. Pad the list of ranks to length $4K(R+1)$ with absent entries.
At each rank assign weight
$y=a/(R+1)$ to every integer $e$ with $0<|e|<Q$ and weight one
to absence. We put
$E_R(a)=8(Q-1)a+\gamma Ha\log((R+1)/a)$.
The logarithm of the number of possibilities is bounded by
\[
\gamma HaK\log(1/y)+4K(R+1)\log(1+2(Q-1)y)\le K E_R(a).
\]
This bound also covers a budget larger than the whole rank list.

\emph{Position of a string in a list.} Even when we know both
rounded endpoints, we still need to identify the rounded sums
in between. On $I=[s_0,t)$ of length
$\ell$, abbreviate $B_{I,u},c_{I,u}$ to $B_u,c_u$. Given $B_{s_0}$
and $B_t$, the real terminal $y$ lies in
\[
[B_t+\vartheta-1,B_t+\vartheta)
\ \cap\ \beta^\ell[B_{s_0}+\vartheta-1,B_{s_0}+\vartheta).
\]
Order the rounded strings on this whole intersection
lexicographically. Each interior coordinate
$[\lambda^{t-u}y]_\vartheta$ is nondecreasing with at most one
jump. Both endpoints are fixed, so there are at most $\ell$
strings. Store just the index. Once both endpoints are known,
it selects the entire rounded string for this interval.
Over all intervals the cost is at most
\[
\sum_{I\in\mathcal I_*}\log |I|\le r\log(1+2n/r)
\le 3m\log(1+4k/(3\delta)),
\]
by concavity, monotonicity of $x\log(1+2n/x)$ and $n/m<2k/\delta$.

Let $\mathfrak D$ be the set of distinct records on $\mathcal F$
and put $N=|\mathfrak D|$. The ranges of the four parts are uniform
over all rows, even though the list for a given index depends on
the endpoints. Define
\[
\omega_\delta(k)=\frac{\log(8(k+1))+3\log(1+4k/(3\delta))}{k}.
\]
Adding the four bounds and using $K=mk$ gives
\begin{equation}\label{eq:tuplecount}
\frac{\log N}{K}\le(2+1/k)\sigma(R)+\omega_\delta(k)
+2H\delta\log(1/\delta)+16\delta+E_R(a).
\end{equation}

\stage{Recovering a tuple from successive terminals}
We fix a row tuple and a record. We prove by induction over
$I=[s_0,t)\in\mathcal I_*$ in chronological order that the
successive terminal integers determine the individual shifted
integers up to the end of the current interval.

At the start of an interval we already know the shifted integers
of the surviving copies. For each new copy the row gives the
ordinary start and the first field gives the correction. Add
the incoming carry from the second field to the sum of the
active shifted integers to get $B_{s_0}$. 
This value is fixed before we choose the next terminal.
At an interior cut, the two sums may involve different copies.
Thus $B_{s_0}$ need not equal the terminal integer of the
preceding interval. Once $B_t$ is specified, the two endpoints
determine the list of rounded strings. The index in the fourth
field identifies the entire string on this interval.

At time $s_0\le u<t$ the string and the carries give us the sum
of the shifted errors by the identity
\begin{equation}\label{eq:decode}
\sum_{i\in I^*}e'_{i,u-U_i}
=P B_{u+1}-Q B_u-P c_{u+1}+Q c_u .
\end{equation}
At $u=t-1$ both terms at $t$ still use $I^*$. At each time $u$, first assign
the ranks of all $(i,j_i(u))\in T'_R$ in increasing order of $i$,
using the current shifted integers. For each $i\in I^*$, we put
\[
p_i(u)=\#\{0\le \ell<j_i(u):e'_{i,\ell}\ne0\}.
\]
The following cases determine all the errors in \eqref{eq:decode}.
\begin{itemize}
\item Suppose $d'_{i,j_i(u)}>R$. Let $U'_R$ be the list
for copy $i$.
Since $d'_{i,\ell+1}=d'_{i,\ell}-1$ whenever $e'_{i,\ell}=0$,
we have
\[
e'_{i,j_i(u)}=
\begin{cases}
e, & \text{if } U'_R \text{ has } (d'_{i,j_i(u)},e)
\text{ in position } p_i(u)+1,\\
0, & \text{otherwise}.
\end{cases}
\]
\item If $d'_{i,j_i(u)}\le R$ and $i\in\mathcal E_u$, the third
part of the record gives the error at the assigned rank. An absent
entry means zero.
\item The only possible remaining error is that of copy $i(u)$
when $u\in\mathcal O$ and its depth is at most $R$. Subtract
the known errors from the sum in \eqref{eq:decode}.
\end{itemize}

For each $i\in I^*$, we put $j=j_i(u)$ and set
\[
a'_{i,j+1}=\frac{Q a'_{i,j}+e'_{i,j}}{P}.
\]
For each copy $i$, the next position in its list $U'_R$
before step $j=j_i(u)$ is $p_i(u)+1$.
It advances by one exactly when $e'_{i,j}\ne0$.
In particular, if $d'_{i,j}\le R$ and $e'_{i,j}=0$,
the rank counter increases by one while the list position
stays fixed. The rank counter runs across all copies and
continues through the cuts.

This induction applies to every sequence of terminal integers that occurs. Equal prefixes of
summed terminals force equal individual shifted histories
through the corresponding intervals. When a copy leaves, its
recorded difference $a_n-a'_n$ recovers $a_n$ from $a'_n$. Its given row has at
most one point with that $a_n$. Thus the complete sequence of
summed terminals identifies the labelled column tuple in its
row. Two continuations of a shorter prefix may still give
different columns.

\stage{Step 5. The norm for a fixed record}
We fix a record $\omega\in\mathfrak D$ and repeat the rows of its restriction $W_\omega$
arbitrarily. Each repeated row has its own input coefficients
and reads the same digit word. A history consists of the repeated
row label and the successive summed terminals already chosen.
Each distinct value of $B_t$ realized after this history
is one possible next choice, even if it admits several continuations. By the preceding argument the complete
histories index the columns bijectively. Relabelling the input
this way preserves its Euclidean length.

We fix $I=[s_0,t)\in\mathcal I_*$. The preceding choices determine
$B_{s_0}$. The possible
real terminals lie in the interval
$\beta^\ell[B_{s_0}+\vartheta-1,B_{s_0}+\vartheta)$ of length
$\beta^\ell$, where $\ell=t-s_0$. Rounding at a common threshold puts the integers
$B_t$ in an interval of length at most
$\beta^\ell+1\le2\beta^\ell$. Its location can depend on the history.

Two continuations with the same $B_t$ may have different
real terminal values $y_{I,t}$. To obtain the same factor
on $I$ for all such continuations, we replace $y_{I,u}$ by
$\lambda^{t-u}B_t$ for each $u\in I$ before applying the
estimate for successive choices.
To bound the original norm in terms of the new one,
put $c=1/2-\vartheta$. The ordinary
rounding of $y_{I,t}+c$ is $B_t$. Translating all real terminals
by $c$ multiplies the output by a common factor of modulus one
at each word. Keeping the original column labels, we apply
\eqref{eq:terminalchange} to replace $B_t$ by $y_{I,t}+c$ on
each interval. Since $|y_{I,t}+c-B_t|\le 1/2$, the original
operator norm is at most $\exp(\pi\lambda r/(1-\lambda))$ times
the operator norm for the integer terminal values.

For the integer trajectories the factor for the choice $B_t=b$ is $\ee(bY_I)$, where
\[
Y_I=\sum_{u=s_0}^{t-1}\lambda^{t-u}D_u .
\]
Reverse this block once for all histories. Its law is that of
$Y_\ell$ in Lemma~\ref{lem:dense}. Hold the later digit blocks
fixed and sum the contributions of all continuations of each
choice into one coefficient. Each incoming history now gives
one row of the lemma. The frequencies in that row are distinct,
and all rows use the same random point. The lemma gives the
joint bound \eqref{eq:jointstage} with $A_I=C_{\epsilon,2,J} e^{\epsilon\ell}$.
We take the Euclidean length over the histories before taking
the $L^q$ norm. Disjoint intervals have independent blocks, so
\eqref{eq:productstages} multiplies these bounds, integrating
in chronological order.

Since $\sum_{I\in\mathcal I_*}|I|=2n$, restoring the phases and taking
the supremum over repetitions gives
\[
\log\|W_\omega\|_{\rm rep}\le 2\epsilon n+rB_\epsilon,\qquad
B_\epsilon=\log\max\{1,C_{\epsilon,2,J}\}+\frac{\pi\lambda}{1-\lambda}.
\]
Apply \eqref{eq:splitcols} to the same partition by records in
every repetition of $W$, then take the supremum over repetitions.
This gives
\[
\|W\|_{\rm rep}\le
\left(\sum_{\omega\in\mathfrak D}\|W_\omega\|_{\rm rep}^2\right)^{1/2}
\le\sqrt N\,e^{2\epsilon n+rB_\epsilon}.
\]

\stage{Passage to the limit}
Insert the bound with the factor $\sqrt N$ into \eqref{eq:compare},
take logarithms and divide by $K=mk$. Since $r\le2m+1$, we have
\[
\frac{\log\|V\|_{\op}}{k}
\le C_J(\tau+D\sqrt\delta)
+\frac{\log 2+\log N}{2K}
+\frac{2\epsilon n}{K}
+\frac{(2+1/m)B_\epsilon}{k}.
\]
First take the limsup along the given sequence with the
auxiliary parameters fixed. The constant $B_\epsilon$ may be
large, but it is fixed while $k$ tends to infinity, so the last
term vanishes. For fixed $\delta>0$, $\omega_\delta(k)\to0$ in
\eqref{eq:tuplecount}. We write
$\Lambda=\limsup_{\ell\to\infty}\log\|V_\ell\|_{\op}/k_\ell$.
Since $K/n\to\delta$ and $a=\tau+D\delta$, we obtain
\[
\Lambda\le C_J(\tau+D\sqrt\delta)+\sigma(R)
+H\delta\log(1/\delta)+8\delta+\tfrac12 E_R(a)+2\epsilon/\delta.
\]
The term $2\epsilon/\delta$ explains the order of the remaining
limits. First let $\epsilon\downarrow0$ with $\delta$ fixed.
Then let $\delta\downarrow0$ with $D,\tau,R$ fixed.
No matter how large $D$ is, we can take $\delta>0$
arbitrarily small.
Both $D\sqrt\delta$ and $D\delta$ tend to zero. This leaves
$C_J\tau+\sigma(R)+E_R(\tau)/2$.

At fixed $R$, $E_R(\tau)/2\le C_R\tau\log(2/\tau)$ throughout
$0<\tau<1/2$. We have proved \eqref{eq:add}. The argument requires a single finite constant $L_*$
valid for all $\ell$, but the resulting upper bound
is independent of $L_*$. The bound still depends on the positive distance of
$J$ from $1/2$. In Step~3 we used this distance to invert the multiplier.
Together with Lemma~\ref{lem:loc}, the bound \eqref{eq:add}
will give Proposition~\ref{prop:away}.
\end{proof}

\newpage

\section{The fair bias and completion of the proof}\label{sec:fair}

We first combine Lemmas~\ref{lem:loc} and~\ref{lem:add} to prove
Theorem~\ref{thm:vec} uniformly on compact sets of biases away
from $1/2$. For $v=1/2$ we estimate the second moment of a single
row by varying the bias while keeping the coefficients fixed.
We then sum over the rows and deduce the scalar restriction
estimate needed in Theorem~\ref{thm:conditional}.

Throughout this section $\lambda=P/Q\in(1/2,1)$ is in lowest
terms and $\beta=Q/P$. We fix the auxiliary rounding bound $B$
and the scale factor $H$ of Section~\ref{sec:ar}
in terms of $\lambda$ alone.
For $0<v<1$ write
\[
C_s(v)=v^s+(1-v)^s\quad(1\le s<\infty),\qquad
M(v)=\max\{v,1-v\}.
\]
We omit the argument $v$ when the bias is fixed.
Recall from Section~\ref{sec:mask} that $\mathcal V_{n,k}(v)$
consists of the nonempty arrays in \eqref{eq:map} with common
length $n$, ordinary error count $k$ and digit probability $v$.

\begin{proposition}\label{prop:away}
Let $J\subset(0,1)$ be nonempty and compact with $1/2\notin J$.
Suppose that one of the following conditions holds.
\begin{itemize}
\item $2<s<\infty$, $q=2(1-1/s)$ and $C_s(v)\le\lambda^{s-1}$
for every $v\in J$.
\item $s=\infty$, $q=2$ and $M(v)\le\lambda$ for every $v\in J$.
\end{itemize}
For each $\epsilon>0$ there is a constant $C_{\epsilon,J}<\infty$,
depending only on $\lambda,s,J,\epsilon$, such that
\[
\|V\|_{\op}\le C_{\epsilon,J}e^{\epsilon k}
\]
for every $v\in J$, all integers $n\ge1$ and $0\le k\le n$,
and every $V\in\mathcal V_{n,k}(v)$.
\end{proposition}
\begin{proof}
Let $F_k$ be the supremum of $\log\|V\|_{\op}$ over all
$v\in J$, all lengths $n\ge\max\{1,k\}$ and all
$V\in\mathcal V_{n,k}(v)$, as in Section~\ref{sec:mask}.
Recall that $p=\limsup_{k\to\infty}F_k/k$ is finite and nonnegative.
If $p>0$, the argument preceding Lemma~\ref{lem:loc} gives a
sequence $V_\ell\in\mathcal V_{n_\ell,k_\ell}(v_\ell)$, $v_\ell\in J$,
such that
\[
k_\ell\to\infty,\qquad k_\ell/n_\ell\to0,\qquad
\frac{\log\|V_\ell\|_{\op}}{k_\ell}\longrightarrow p.
\]

We choose an integer $R\ge1$ with $\sigma(R)<p/8$ in
Lemma~\ref{lem:add}. With $C_R$ fixed, we choose $0<\tau<1/2$ so that
\[
C_J\tau+C_R\tau\log(2/\tau)<p/8.
\]
This order of choice is possible because the constants in
\eqref{eq:add} are independent of $\tau$ and $L_*$.

For all sufficiently large $\ell$, we have
$\log\|V_\ell\|_{\op}\ge(p-p\tau/16)k_\ell$ and $k_\ell\ge K_\tau$.
Lemma~\ref{lem:loc} therefore gives a nonempty restriction
$V_{\ell,0}$ and a set $\Gamma_\ell\subseteq[0,n_\ell)$ of steps with
\[
\log\|V_{\ell,0}\|_{\op}\ge pk_\ell/2,\qquad
|\Gamma_\ell|\le M_\tau k_\ell.
\]
Every retained path has at most $\tau k_\ell$ ordinary errors
outside $\Gamma_\ell$. Since restriction preserves the paths and their
labels, $V_{\ell,0}\in\mathcal V_{n_\ell,k_\ell}(v_\ell)$.
Thus Lemma~\ref{lem:add} applies to these restrictions with the
single constant $L_*=M_\tau$. It gives
\[
\frac p2\le\limsup_{\ell\to\infty}
\frac{\log\|V_{\ell,0}\|_{\op}}{k_\ell}
\le\sigma(R)+C_J\tau+C_R\tau\log(2/\tau)<\frac p4,
\]
a contradiction. Hence $p=0$. Taking $\xi=\epsilon$ in
\eqref{eq:p} gives $F_k\le\epsilon k+A_\epsilon$ for every
$k\ge0$. Exponentiating proves the assertion with the same
constant $e^{A_\epsilon}$ for all $v\in J$.
\end{proof}

\stage{The second moment of a fixed row}
In Step~3 of the proof of Lemma~\ref{lem:add}, we used
$\min_{v\in J}|1-2v|>0$ to invert a multiplier. This lower bound
vanishes at the fair bias. We instead use the dependence of the
second moment on $v$.

For integers $n\ge1$ and $0\le k\le n$, let $\mathcal X\subset\R$
be a nonempty finite family of paths as in Section~\ref{sec:families}.
Thus the paths have a common initial integer, exactly $k$ nonzero
ordinary errors each and pairwise distinct terminal integers.
For $c=(c_x)_{x\in\mathcal X}\in\mathbb C^{\mathcal X}$ define
\[
(Uc)(D)=\sum_{x\in\mathcal X}c_x\ee\left(\sum_{j=0}^{n-1}D_j\beta^jx\right),
\qquad \|c\|_2^2=\sum_{x\in\mathcal X}|c_x|^2.
\]
Here $\ee(y)=\exp(2\pi i y)$ and $\E_v$ denotes expectation on
$\{0,1\}^n$ for independent digits with $\Prob_v(D_j=1)=v$.

The distinction between a fixed input and the operator norm is
already visible in the one-digit example of Section~\ref{sec:families}.
For $\lambda=2/3$ and $\mathcal X=\{3/4,5/4\}$ the orthonormal inputs
$(1,1)/\sqrt2$ and $(1,-1)/\sqrt2$ give mean squares $2(1-v)$
and $2v$, respectively. Their outputs have disjoint supports.
Hence the squared operator norm at $q=2$ is $2\max\{1-v,v\}$,
which is not differentiable at $v=1/2$.

\begin{lemma}\label{lem:gram}
Let $U$ be a row of length $n$ and ordinary error count $k$
as defined above. For every fixed $c\in\mathbb C^{\mathcal X}$
with $\|c\|_2=1$, there is a real polynomial $g$ of degree at
most $n$ such that
\[
g(v)=\E_v|Uc|^2\quad(0\le v\le1),\qquad
\sup_{\substack{z\in\mathbb C\\|z-1/2|\le1}}|g(z)|\le e^{C(k+1)}.
\]
The constant $C>0$ depends only on $\lambda$.
\end{lemma}
\begin{proof}
For $x,y\in\mathcal X$ and $0\le j<n$ put
$u_j(x,y)=\ee(\beta^j(y-x))$. For $z\in\mathbb C$ define
\[
G_{xy}(z)=\prod_{j=0}^{n-1}\bigl(1+z(u_j(x,y)-1)\bigr),
\qquad g(z)=\sum_{x,y\in\mathcal X}\overline{c_x}c_yG_{xy}(z).
\]
Expanding the square and using independence gives
$g(v)=\E_v|Uc|^2$ on $[0,1]$. Thus $g$ has real coefficients,
and its degree is at most $n$.

Let $z_j(x)=\beta^jx-a_j(x)$ be the ordinary residual.
Since $\ee$ is periodic of period one, \eqref{eq:res} gives
\[
\sum_{j=0}^{n-1}|u_j(x,y)-1|
\le 2\pi\sum_{j=0}^{n-1}(|z_j(x)|+|z_j(y)|)
\le C_{\rm ph}(k+1).
\]
For $|z-1/2|\le1$ and $|u|=1$ we have
$|1+z(u-1)|\le|(1+u)/2|+|u-1|\le1+|u-1|$.
It follows that $|G_{xy}(z)|\le e^{C_{\rm ph}(k+1)}$ on the disk.

The initial integer and the error string determine the terminal
integer. Since these terminals are distinct, Corollary~\ref{cor:code}
gives $|\mathcal X|\le e^{C_{\rm str}k}$. By Cauchy--Schwarz,
\[
|g(z)|\le e^{C_{\rm ph}(k+1)}
\left(\sum_{x\in\mathcal X}|c_x|\right)^2
\le e^{C_{\rm ph}(k+1)+C_{\rm str}k}.
\]
This proves the claim with $C=C_{\rm ph}+C_{\rm str}$.
\end{proof}

Even for $k=1$, the degree of $G_{xy}$ can be $n$. For example,
let $\lambda=2/3$, $x=-\lambda^{n+1}$ and $y=\lambda^{n+1}$.
Both paths round to zero through time $n-1$ and end at $-1$ and
$1$, respectively. Since $0<\beta^j(y-x)\le8/9$ for $0\le j<n$,
each factor of $G_{xy}$ has degree one. We therefore use the
disk bound to approximate the even part of $g$ by a polynomial
whose degree depends only on $k$ and $\lambda$.

\stage{Approximation in the squared distance from $1/2$}
\begin{lemma}\label{lem:even}
Let $g$ and $C$ be as in Lemma~\ref{lem:gram}. We fix
$0<a<\lambda-1/2$ and put $C_*=(C+1)/\log 4$ and
$m=\lceil C_*(k+1)\rceil$. There is a real polynomial $Q_0$ of
degree at most $m$ with $Q_0(0)=g(1/2)$ such that
\begin{itemize}
\item for every real $t$ with $|t|\le a$,
\[
\left|\frac{g(1/2+t)+g(1/2-t)}2-Q_0(t^2)\right|
\le\tfrac13 e^{-(k+1)},
\]
\item for every $0<b<a$ and $\eta>0$,
\begin{equation}\label{eq:awaypoly}
\sup_{b^2\le u\le a^2}|Q_0(u)|\le A_{\eta,b}e^{\eta k}.
\end{equation}
\end{itemize}
The polynomial $Q_0$ is independent of $b$ and $\eta$.
The constant $A_{\eta,b}$ depends only on $\lambda$, $a$,
$b$, and $\eta$.
\end{lemma}
\begin{proof}
Let $N=\lfloor n/2\rfloor$. The even part of $g$ about $1/2$ is
\[
H_0(t)=\tfrac12\bigl(g(1/2+t)+g(1/2-t)\bigr)
=\sum_{j=0}^{N}\alpha_jt^{2j}.
\]
Since $2a<1$, Lemma~\ref{lem:gram} and Cauchy's coefficient
estimate on $|t|=2a$ give
$|\alpha_j|\le e^{C(k+1)}(2a)^{-2j}$ for $0\le j\le N$.
Set $Q_0(u)=\sum_{j=0}^{\min\{m,N\}}\alpha_j u^j$.
Then $Q_0(0)=H_0(0)=g(1/2)$, and for $|t|\le a$,
\[
|H_0(t)-Q_0(t^2)|\le e^{C(k+1)}\sum_{j=m+1}^{\infty}4^{-j}
=\tfrac13 e^{C(k+1)}4^{-m}\le\tfrac13 e^{-(k+1)}.
\]

We fix $0<b<a$ and $\eta>0$. For $b\le t\le a$ both probabilities
$1/2\pm t$ belong to the compact set
\[
J_b=[1/2-a,1/2-b]\cup[1/2+b,1/2+a].
\]
We have $1/2\notin J_b$ and $M(v)\le1/2+a<\lambda$ for every
$v\in J_b$. Apply Proposition~\ref{prop:away} with $s=\infty$,
$q=2$ and $\epsilon=\eta/2$ to the same row and unit input at
both biases. Squaring the norm bound and averaging yields
$0\le H_0(t)\le C_{\eta/2,J_b}^2e^{\eta k}$.
Taking $t=\sqrt u$ in the approximation estimate proves
\eqref{eq:awaypoly} with $A_{\eta,b}=C_{\eta/2,J_b}^2+1/3$.
\end{proof}

\stage{The value at the fair bias}
\begin{lemma}\label{lem:fairrow}
For every $\delta>0$ there is a constant $D_\delta<\infty$
depending only on $\lambda,\delta$ such that
\begin{equation}\label{eq:fairenergy}
\E_{1/2}|Uc|^2\le D_\delta e^{\delta k}
\end{equation}
for all integers $n\ge1$, $0\le k\le n$, every nonempty row
$U$ of length $n$ and ordinary error count $k$ in \eqref{eq:map},
and every complex input $c$ with $\|c\|_2=1$.
\end{lemma}
\begin{proof}
We fix $a=(\lambda-1/2)/2$ and take $Q_0,m,C_*$ from
Lemma~\ref{lem:even}. We estimate $Q_0(0)=\E_{1/2}|Uc|^2$
from its values on $[b^2,a^2]$ for $0<b<a$.
We use the maximum modulus principle to obtain a growth bound
with explicit dependence on $m$ and $b$. For comparison, see
the Chebyshev bound in \cite[Proposition~2.1]{BMW}.

We put
\[
A(x)=\frac{a^2+b^2+(a^2-b^2)x}{2},\qquad
\rho=\frac{a+b}{a-b},\qquad w_0=-\rho^{-1}.
\]
The map $A$ takes $[-1,1]$ onto $[b^2,a^2]$, and
$A((w_0+w_0^{-1})/2)=0$. For $w\ne0$ define
\[
F_0(w)=w^m Q_0\left(A\left(\frac{w+w^{-1}}2\right)\right).
\]
Since $\deg Q_0\le m$, multiplication by $w^m$ cancels all
negative powers of $w$. Thus $F_0$ extends to a polynomial.
For $w=e^{i\theta}$, $0\le\theta\le2\pi$, its modulus is
$|Q_0(A(\cos\theta))|$. Since $|w_0|<1$, the maximum modulus
principle and \eqref{eq:awaypoly} give
\[
Q_0(0)=\rho^m|F_0(w_0)|
\le\rho^m\sup_{b^2\le u\le a^2}|Q_0(u)|
\le\rho^m A_{\eta,b}e^{\eta k}.
\]
Using $m\le C_*(k+1)+1$, we conclude that
\[
\E_{1/2}|Uc|^2\le A_{\eta,b}\rho^{C_*+1}
\exp\bigl((\eta+C_*\log\rho)k\bigr).
\]
Take $\eta=\delta/2$ and $b=a\tanh(\delta/(4C_*))$.
Then $0<b<a$ and $\log\rho=\delta/(2C_*)$.
Once $\lambda$ and $\delta$ are fixed, we can use
the same $J_b$ for all $n$ and $k$, for every row
and every input. We only need the estimate for this
fixed value of $b$.
This proves \eqref{eq:fairenergy} with
$D_\delta=\max\{1,A_{\eta,b}\}\rho^{C_*+1}$, uniformly also
for $k=0$.
\end{proof}

\stage{From one row to the whole array}
\begin{proposition}\label{prop:fair}
Let $v=1/2$. For every $\epsilon>0$, every $1<q\le2$, all
integers $n\ge1$ and $0\le k\le n$, and every array $V$ in
\eqref{eq:map} of length $n$ and common ordinary error count $k$
such that within each nonempty row the initial integer is
constant and the terminal integers are pairwise distinct,
\[
\left(\E_{1/2}\|Vc\|_2^q\right)^{1/q}
\le\sqrt{D_{2\epsilon}}\,e^{\epsilon k}\|c\|_2
\]
for all complex coefficient arrays $c$. Here $D_{2\epsilon}$ is
the constant in Lemma~\ref{lem:fairrow}, independent of $q$, the
number of rows, their starting integers and their representatives.
\end{proposition}
\begin{proof}
Let $\Comp$ be the row index set. For $\alpha\in\Comp$, denote
the corresponding row by $U_\alpha$ and put
\[
c_\alpha=(c_{\alpha,x})_{x\in\mathcal X_\alpha},\qquad
r_\alpha^2=\sum_{x\in\mathcal X_\alpha}|c_{\alpha,x}|^2.
\]
If $r_\alpha>0$, we apply Lemma~\ref{lem:fairrow} to
$c_\alpha/r_\alpha$ with $\delta=2\epsilon$. This gives
\[
\E_{1/2}|U_\alpha c_\alpha|^2
\le D_{2\epsilon}e^{2\epsilon k}r_\alpha^2.
\]
The inequality also holds if $r_\alpha=0$, including empty rows.
All rows use the same word $D$. By linearity of expectation and
$\sum_{\alpha\in\Comp}r_\alpha^2=\|c\|_2^2$,
\begin{equation}\label{eq:rowenergies}
\E_{1/2}\|Vc\|_2^2
=\sum_{\alpha\in\Comp}\E_{1/2}|U_\alpha c_\alpha|^2
\le D_{2\epsilon}e^{2\epsilon k}\|c\|_2^2.
\end{equation}
Taking square roots proves the result at $q=2$. For $1<q<2$,
Jensen's inequality for $u\mapsto u^{q/2}$ gives
\[
\left(\E_{1/2}\|Vc\|_2^q\right)^{1/q}
\le\left(\E_{1/2}\|Vc\|_2^2\right)^{1/2}.
\]
The conclusion follows from \eqref{eq:rowenergies}.
\end{proof}

\begin{proof}[\hypertarget{vectorproof}{Proof of Theorem~\ref{thm:vec}}]
If $v\ne1/2$, we apply Proposition~\ref{prop:away} with $J=\{v\}$.
This covers equality in either digit condition of the theorem.
If $v=1/2$, take the supremum over all unit inputs in
Proposition~\ref{prop:fair}. Both $q=2(1-1/s)$ for finite $s>2$
and $q=2$ for $s=\infty$ are covered.

The bounds include $k=0$. In that case the initial integer and
the zero error string determine the terminal integer, so each
nonempty row has one column. Hence $\|Vc\|_2=\|c\|_2$ for every
word. An empty array has norm zero by convention.
\end{proof}

\stage{Scalar restriction on the circle}
We return to $\mu=\mu_{\lambda,v}$ and the period
$T>(1-\lambda)^{-1}$ of Section~\ref{sec:upper}. The support of
$\mu$ lies in $[0,T)$. Recall that for $h\in\Z$ and $K\ge0$,
\[
\maths(h)=\sum_{j=0}^{\infty}\sin^2(\pi\lambda^jh/T),
\qquad E_K=\{h\in\Z:\maths(h)\le K\}.
\]

\begin{corollary}\label{cor:scalar}
Let $\lambda\in(1/2,1)$ be rational and $0<v<1$.
We fix $2<s<\infty$ with $C_s<\lambda^{s-1}$.
We put $q=2(1-1/s)$ and fix $T>(1-\lambda)^{-1}$.
For every $\epsilon>0$ there exists $A_\epsilon<\infty$,
depending only on $\lambda,v,s,T,\epsilon$, such that for every
real $K\ge1$ and every trigonometric polynomial
$G(x)=\sum_{h\in E_K}c_h\ee(hx/T)$ with complex coefficients,
\[
\left(\int_{[0,T)}|G(x)|^q\,d\mu(x)\right)^{1/q}
\le A_\epsilon e^{\epsilon K}
\left(\sum_{h\in E_K}|c_h|^2\right)^{1/2}.
\]
\end{corollary}
\begin{proof}
The inequality $C_s<\lambda^{s-1}$ implies the first digit
condition of Theorem~\ref{thm:vec}. For each grid family
$H\subseteq\mathcal H_n$ in Section~\ref{sec:families}, we use
one row with representatives $x_h=\beta^{1-n}h/T$, $h\in H$.
Since $h\mapsto x_h$ is injective, the squared norm of the input
is $\sum_{h\in H}|c_h|^2$. Theorem~\ref{thm:vec} thus gives
\eqref{eq:gridfamily} for every $\delta>0$, uniformly in $n$
and $H$. Lemma~\ref{lem:gridfamily} gives precisely
\eqref{eq:rest} for the chosen $q$ and $T$.
\end{proof}

\begin{proposition}\label{prop:upper}
Let $\lambda\in(1/2,1)$ be rational, $0<v<1$ and $2<r<\infty$.
If $v^r+(1-v)^r<\lambda^{r-1}$, then $\mu_{\lambda,v}$ has a
density $f\in L^r(\R)$ with respect to Lebesgue measure.
\end{proposition}
\begin{proof}
By continuity of $u\mapsto C_u-\lambda^{u-1}$, we choose a finite
$s>r$ with $C_s<\lambda^{s-1}$. We fix $T>(1-\lambda)^{-1}$.
Corollary~\ref{cor:scalar} gives \eqref{eq:rest} for this $s$
and $T$. Theorem~\ref{thm:conditional} now applies. In particular,
if $F$ is the density on the circle with respect to
$d\mH(x)=dx/T$, then \eqref{eq:linegain} gives
\[
\left(\int_{\R}|f(x)|^r\,dx\right)^{1/r}
=T^{1/r-1}\left(\int_{[0,T)}F(x)^r\,d\mH(x)\right)^{1/r}
<\infty.\qedhere
\]
\end{proof}

In particular, the three steps in Example~\ref{ex:test} now give
$f\in L^{5/2}(\R)$ for $\lambda=4/7$ and $v=1/3$.
For the same parameters $C_3=1/3>(4/7)^2$, so
Section~\ref{sec:easy} excludes an $L^3$ density.

\stage{Completion of the classification}
Theorem~\ref{thm:ac} characterizes the absolute continuity of $\mu_{\lambda,v}$.
We now determine the finite exponents $r>1$ for which its density
belongs to $L^r(\mathbb{R})$.

\begin{proof}[Proof of Theorem~\ref{thm:main}]
Let $\lambda\in(1/2,1)$ be rational, $0<v<1$ and $1<r<\infty$.

\emph{Necessity.}
By Proposition~\ref{prop:overlap}, the overlap of the two
branches on a set of positive measure forces
$C_r<\lambda^{r-1}$ whenever $\mu_{\lambda,v}$ has an
$L^r(\R)$ density. This excludes equality even at $r=2$.

\emph{Sufficiency.}
Suppose $C_r<\lambda^{r-1}$. The three ranges are covered as follows.
\begin{itemize}
\item For $1<r<2$, Theorem~\ref{thm:lower} gives an $L^r$ density
for the average of the conditional laws, which equals $\mu_{\lambda,v}$.
\item For $r=2$, we have $C_2<\lambda$, so
Corollary~\ref{cor:square} gives an $L^2$ density by Plancherel's theorem.
\item For $2<r<\infty$, Proposition~\ref{prop:upper} gives an
$L^r$ density.
\end{itemize}
This proves \eqref{eq:crit}.
\end{proof}

For $\lambda=4/7$ and $v=3/10$, Example~\ref{ex:low} gives
$f\in L^{3/2}(\R)$ and $f\notin L^2(\R)$.
For the same $\lambda$ and $v=(1-1/\sqrt7)/2$, we have
$C_2=\lambda$. Since $C_1=1$, strict convexity of
$u\mapsto\log C_u$ gives $C_u<\lambda^{u-1}$ for $1<u<2$.
Thus the corresponding density belongs to $L^u(\R)$
for every $1<u<2$ but does not belong to $L^2(\R)$.
At the endpoints of the interval $[3/7,4/7]$ in
the \hyperref[sub:bias]{table in Section~\ref*{sec:spectrum}},
the equality $M=\lambda$ has a different consequence, as the following argument shows.

\begin{proof}[Proof of Corollary~\ref{cor:all}]
We put $M=\max\{v,1-v\}$.

\emph{Sufficiency.}
Suppose $M\le\lambda$. The calculation in case~\textup{(iii)} of
Section~\ref{sec:spectrum} gives $C_r<\lambda^{r-1}$ for every
finite $r>1$, even when $M=\lambda$.

We fix a density $f$ given by Theorem~\ref{thm:main} at $r=2$.
Its integral is one, so $f\in L^1(\R)$. For each finite $r>1$,
the $L^r$ density given by the same theorem agrees with $f$
almost everywhere by uniqueness of the Radon--Nikodym derivative.
Thus $f\in\bigcap_{1\le r<\infty}L^r(\R)$.

\emph{Necessity.}
If such a density exists, Theorem~\ref{thm:main} gives
\[
M^n\le C_n<\lambda^{n-1}\qquad(n=2,3,\ldots).
\]
Taking $n$th roots and letting $n\to\infty$ gives $M\le\lambda$.
For fair digits, $M=1/2<\lambda$.
\end{proof}

For example, if $\lambda=(Q-1)/Q$ with an integer $Q\ge3$,
the condition $M\le\lambda$ is equivalent to $1/Q\le v\le1-1/Q$.
Both endpoints are included. The argument gives no uniform bound
for the $L^r$ norms as $r\to\infty$ and makes no assertion about
$L^\infty(\R)$.

\newpage

\begingroup
\hypersetup{pageanchor=false,linkcolor=black}
\thispagestyle{empty}
\pdfbookmark[1]{Index of Mathematical Terms}{mathematical-terms}
{\Large\bfseries Index of Mathematical Terms\par}
\medskip
\setlength{\tabcolsep}{1.8pt}
\fontsize{8}{10}\selectfont
\renewcommand{\arraystretch}{1.43}
\newcommand{\TermEntry}[5]{\hyperlink{page.#4}{#1}& #2 &
  \hyperlink{#5.#3}{#3}&\hyperlink{page.#4}{#4}\\}
\begin{minipage}[t]{.474\linewidth}\vspace{0pt}
\begin{tabular*}{\linewidth}{@{\extracolsep{\fill}}llrr@{}}
\toprule
\textbf{Term} & \textbf{Notation} & \textbf{Sec.} & \textbf{Page}\\
\midrule
\TermEntry{Absolute continuity}{$\mu\ll dx$}{1}{2}{section}
\TermEntry{Admissible exponent}{$r$}{2}{7}{section}
\addlinespace[4pt]
\TermEntry{Bernoulli convolution}{$\mu_{\lambda,v}$}{1}{3}{section}
\TermEntry{Bias}{$v$}{1}{3}{section}
\addlinespace[4pt]
\TermEntry{Carry at a cut}{$c_{I,u}$}{21}{118}{section}
\TermEntry{Characteristic function}{$g_i$}{5}{19}{section}
\TermEntry{Component}{$(Vc)_\alpha$}{18}{97}{section}
\TermEntry{Conditional error entropy}{$h_j$}{7.1}{34}{subsection}
\TermEntry{Contraction ratio}{$\lambda=P/Q$}{1}{2}{section}
\TermEntry{Convolution semigroup}{$T_t$}{17}{88}{section}
\TermEntry{Coprimality}{$\gcd(P,Q)=1$}{6}{26}{section}
\TermEntry{Count distribution}{$\pi_i$}{10}{50}{section}
\TermEntry{Count word and law}{$\Omega,\ \Pi$}{10}{51}{section}
\TermEntry{Critical exponent}{$r_*$}{2}{7}{section}
\addlinespace[4pt]
\TermEntry{Dense block}{$k(B_i)\ge\alpha W$}{13}{63}{section}
\TermEntry{Density on the circle}{$F$}{16}{83}{section}
\TermEntry{Depth at a departure}{$D_i$}{7}{31}{section}
\TermEntry{Digits in a path family}{$D_j$}{18}{94}{section}
\TermEntry{Digits of the random series}{$X_j$}{1}{2}{section}
\TermEntry{Disintegration by counts}{}{10}{50}{section}
\TermEntry{Divisibility depth}{$\nu_P(a)$}{7}{31}{section}
\TermEntry{Dyadic grid}{$\mathcal D_j$}{5}{22}{section}
\addlinespace[4pt]
\TermEntry{Erd\H os--Kahane argument}{}{4}{17}{section}
\TermEntry{Error count}{$k(I)$}{4}{14}{section}
\TermEntry{Error sites}{$J$}{7}{31}{section}
\TermEntry{Exact overlaps}{}{1}{4}{section}
\TermEntry{Exponential separation}{}{5}{21}{section}
\addlinespace[4pt]
\TermEntry{Fair Bernoulli convolution}{$\mu_{\lambda,1/2}$}{1}{3}{section}
\TermEntry{Fourier decay}{}{10}{50}{section}
\TermEntry{Fourier dimension}{}{6}{30}{section}
\TermEntry{Fourier transform}{$\widehat\mu(\xi)$}{4}{14}{section}
\TermEntry{Frequency band}{$\mathcal B_n$}{4}{14}{section}
\TermEntry{Frequency cost}{$\maths(h),\ E_K$}{16}{83}{section}
\addlinespace[4pt]
\TermEntry{Growth rate per error}{$p$}{20}{105}{section}
\addlinespace[4pt]
\TermEntry{Hausdorff dimension}{$\dim_H\mu$}{1}{6}{section}
\TermEntry{Hausdorff--Young inequality}{}{2.1}{8}{subsection}
\bottomrule
\end{tabular*}
\end{minipage}\hfill%
\begin{minipage}[t]{.474\linewidth}\vspace{0pt}
\begin{tabular*}{\linewidth}{@{\extracolsep{\fill}}llrr@{}}
\toprule
\textbf{Term} & \textbf{Notation} & \textbf{Sec.} & \textbf{Page}\\
\midrule
\TermEntry{Large sieve}{}{19}{100}{section}
\TermEntry{Larger digit probability}{$M$}{2}{7}{section}
\TermEntry{Lebesgue decomposition}{}{3.1}{13}{subsection}
\TermEntry{Linear forms over $\mathbb Q$}{}{6}{28}{section}
\TermEntry{$L^s$ dimension}{$D_s(\nu)$}{5}{22}{section}
\TermEntry{Lyapunov exponent (abs.)}{$h$}{1}{4}{section}
\addlinespace[3.5pt]
\TermEntry{Nondense block}{$k(B_i)<\alpha W$}{13}{63}{section}
\addlinespace[3.5pt]
\TermEntry{Ordinary error}{$e_j$}{4}{14}{section}
\addlinespace[3.5pt]
\TermEntry{$p$-adic absolute value}{$|\cdot|_p$}{6}{28}{section}
\TermEntry{Parseval's identity}{}{16}{85}{section}
\TermEntry{Path entropy}{$\HH_n$}{7.1}{34}{subsection}
\TermEntry{Places of $\mathbb Q$}{}{6}{28}{section}
\TermEntry{Plancherel's theorem}{}{9}{48}{section}
\TermEntry{Power sum}{$C_r$}{2}{7}{section}
\TermEntry{Prefix information}{$-\log p_u$}{3.1}{13}{subsection}
\addlinespace[3.5pt]
\TermEntry{Rational root test}{}{5}{21}{section}
\TermEntry{Reciprocal ratio}{$\beta=1/\lambda$}{1}{3}{section}
\TermEntry{Refinement equation}{$f$}{3}{12}{section}
\TermEntry{R\'enyi entropy of a digit}{$H_r$}{2}{7}{section}
\TermEntry{Reversed phase vector}{$z(u,x)$}{5}{20}{section}
\TermEntry{Rounded integer and residual}{$a_j,\ z_j$}{4}{14}{section}
\addlinespace[3.5pt]
\TermEntry{Scalar restriction}{$E_K$}{16}{86}{section}
\TermEntry{Selected dense blocks}{$S$}{13}{63}{section}
\TermEntry{Self-similarity}{$S=X_0+\lambda S'$}{3}{12}{section}
\TermEntry{Shannon entropy of a digit}{$H(v)$}{1}{3}{section}
\TermEntry{Shifted rounding}{$[u]_\vartheta$}{4}{15}{section}
\TermEntry{Shmerkin's dimension formula}{$D_s(\nu)$}{5}{22}{section}
\TermEntry{Similarity dimension, order $r$}{$H_r/h$}{1}{4}{section}
\TermEntry{Singularity}{$\mu\perp dx$}{3.1}{13}{subsection}
\TermEntry{Sparse interval}{$J_j$}{13}{64}{section}
\TermEntry{Subspace Theorem}{}{6}{28}{section}
\addlinespace[3.5pt]
\TermEntry{Terminal integer}{$a_N$}{4}{14}{section}
\TermEntry{Truncated Fourier product}{$W_n(x)$}{4}{14}{section}
\addlinespace[3.5pt]
\TermEntry{Vector operator and norm}{$V,\ \norm V_{\op}$}{18}{97}{section}
\addlinespace[3.5pt]
\TermEntry{Weak convergence in $L^r$}{}{10}{49}{section}
\TermEntry{Weight and cost}{$w_\Omega(x),\ \cost_\Omega(x)$}{10}{51}{section}
\bottomrule
\end{tabular*}
\end{minipage}
\par
\clearpage
\addtocounter{page}{-1}
\endgroup

\newpage

\subsection*{Funding}

G.~C. is supported by the National Natural Science Foundation of China (NSFC), grant no.~12371126.
X.~F. is supported by the National Science and Technology Council (NSTC), Taiwan, grant no.~114-2115-M-A49-003-MY3.

\subsection*{Use of AI}
The research began before the AI age, and the current proof was developed by the authors over an extended period, during which conversations with OpenAI's ChatGPT (including GPT-4, GPT-4o, GPT-o3, GPT-4.1, GPT-5, GPT-5.1, GPT-5.2, GPT-5.3, GPT-5.4, GPT-5.5, GPT-5.6, GPT-6, GPT-6.1, GPT-6.2, and GPT-6.3) assisted with language editing, \LaTeX{} formatting, and localized mathematical development.
The authors have written the manuscript and take full responsibility for its content.

\begingroup\small
\setlength{\parskip}{0pt}
\phantomsection

\endgroup

\bigskip
\begingroup\small
\interlinepenalty=10000
\noindent\textbf{Guozheng Cheng}\hfill\texttt{gzhcheng@dlut.edu.cn}\par\nobreak\noindent School of Mathematical Sciences, Dalian University of Technology, Dalian, 116024, P. R. China\par\medskip
\noindent\textbf{Xiang Fang}\hfill\texttt{xfang@nycu.edu.tw}\par\nobreak\noindent Department of Applied Mathematics, National Yang Ming Chiao Tung University, Hsinchu, 300093, Taiwan\par\medskip
\noindent\textbf{Xueqing Ma}\hfill\texttt{maxueqing4680@mail.dlut.edu.cn}\par\nobreak\noindent School of Mathematical Sciences, Dalian University of Technology, Dalian, 116024, P. R. China\par\medskip
\noindent\textbf{Hongli Zhang}\hfill\texttt{zhanghongli1@mail.dlut.edu.cn}\par\nobreak\noindent School of Mathematical Sciences, Dalian University of Technology, Dalian, 116024, P. R. China\par\medskip
\endgroup
\end{document}